\documentclass[12pt]{amsart}
\usepackage{amssymb}
\IfFileExists{bbm.sty}{\usepackage{bbm}}{\let\mathbbm\mathrm}
\DeclareMathOperator{\wt}{wt}

\usepackage{color}
\definecolor{shadecolor}{gray}{0.875}
\usepackage{comment}

\numberwithin{equation}{section}

\theoremstyle{plain}
\newtheorem{defn}[subsection]{Definition}
\newtheorem{prop}[subsection]{Proposition}
\newtheorem{thm}[subsection]{Theorem}
\newtheorem{coro}[subsection]{Corollary}
\newtheorem{lemm}[subsection]{Lemma}

\theoremstyle{remark}
\newtheorem{exam}[subsection]{Example}
\newtheorem{rem}[subsection]{Remark}

\newcommand{\no}{\noindent}
\newcommand{\La}{\Lambda}
\newcommand{\la}{\lambda}
\newcommand{\al}{\alpha}
\newcommand{\eps}{\epsilon}
\newcommand{\ovl}{\overline}
\newcommand{\ba}{\backslash}
\newcommand{\ra}{\rightarrow}

\def\cA{{\mathcal A}}
\def\cF{{\mathcal F}}
\def\cG{{\mathcal G}}
\def\cH{{\mathcal H}}
\def\cI{{\mathcal I}}
\def\cJ{{\mathcal J}}
\def\cK{{\mathcal K}}
\def\cL{{\mathcal L}}
\def\cM{{\mathcal M}}

\def\cO{{\mathcal O}}
\def\cP{{\mathcal P}}
\def\cQ{{\mathcal Q}}
\def\cR{{\mathcal R}}
\def\cS{{\mathcal S}}
\def\cT{{\mathcal T}}
\def\cU{{\mathcal U}}
\def\cV{{\mathcal V}}
\def\cW{{\mathcal W}}
\def\cY{{\mathcal Y}}

\def\sC{{\mathsf C}}
\def\sD{{\mathsf D}}
\def\sH{{\mathsf H}}
\def\sI{{\mathsf I}}

\newcommand{\bump}{{\mathsf f}}
\newcommand{\nblocks}{{b_{\max}}}
\newcommand{\detord}{{\mathsf m}}
\newcommand{\dcut}{{d_{\rm cut}}}
\newcommand{\gapcoef}{{\gamma_{\rm gap}}}
\newcommand{\meshsize}{{\delta_{\rm mesh}}}
\def\sK{{\mathsf K}}
\def\sN{{\mathsf N}}
\def\sV{{\mathsf V}}
\def\sfb{{\mathsf e}}
\newcommand{\degF}{{n_F}}
\def\sn{{\mathsf n}}

\def\sx{{\mathbf x}}

\def\A{{\mathbb A}}
\def\F{{\mathbb F}}
\def\P{{\mathbf P}}
\def\Q{{\mathbb Q}}
\newcommand{\BBox}{\mathbb{B}}
\def\R{{\mathbb R}}
\def\Z{{\mathbb Z}}
\def\bA{{\mathbf A}}
\def\bk{{\mathbf k}}
\def\bh{{\mathbf h}}
\def\one{{\mathbf 1}}

\def\bG{{\mathrm G}}
\def\tbG{{\widetilde{\mathrm G}}}
\def\bH{{\mathrm H}}
\def\bfK{{\mathrm K}}

\def\ma{{\mathfrak a}}

\def\mc{{\mathfrak c}}
\def\md{{\mathfrak d}}
\def\mg{{\mathfrak g}}

\def\mn{{\mathfrak n}}
\def\mo{{\mathfrak o}}
\def\mfp{{\mathfrak p}}
\def\mq{{\mathfrak q}}
\def\mF{{\mathfrak F}}
\def\mR{{\mathfrak R}}
\def\mA{{\mathfrak A}}

\DeclareMathOperator{\Ad}{Ad}
\DeclareMathOperator{\Av}{Av}
\DeclareMathOperator{\Br}{Br}
\newcommand{\bb}{\mathbbm{b}}
\DeclareMathOperator{\End}{End}
\DeclareMathOperator{\Ins}{Ins}
\DeclareMathOperator{\GL}{GL}
\DeclareMathOperator{\Gal}{Gal}
\DeclareMathOperator{\Gr}{Gr}
\DeclareMathOperator{\Hom}{Hom}
\DeclareMathOperator{\Int}{Int}
\DeclareMathOperator{\Lie}{Lie}
\newcommand{\Nm}{\mathcal N}
\DeclareMathOperator{\Log}{Log}
\newcommand{\sP}{\mathsf P}
\DeclareMathOperator{\PGL}{PGL}
\DeclareMathOperator{\Pic}{Pic}
\DeclareMathOperator{\Res}{Res}
\DeclareMathOperator{\SL}{SL}
\DeclareMathOperator{\Spec}{Spec}
\DeclareMathOperator{\Val}{Val}
\DeclareMathOperator{\diag}{diag}
\DeclareMathOperator{\dv}{div}
\DeclareMathOperator{\im}{im}
\DeclareMathOperator{\inv}{inv}
\DeclareMathOperator{\ord}{ord}
\DeclareMathOperator{\red}{red}
\DeclareMathOperator{\rk}{rk}
\DeclareMathOperator{\tr}{tr}
\DeclareMathOperator{\vol}{vol}

\def\fin{{\rm fin}}
\newcommand{\Sha}{\mathrm{III}}
\newcommand{\Eff}{\La_{\rm eff}}
\newcommand{\BM}[1]{#1(\A)^{\Br(#1)}}

\def\cB{{\mathcal B}}
\def\cX{{\mathcal X}}
\def\sL{{\mathsf L}}
\def\C{{\mathbb C}}
\def\bB{{\mathrm B}}
\def\bC{{\mathrm C}}
\DeclareMathOperator{\pole}{pole}
\def\bL{{\mathrm L}}
\def\bM{{\mathrm M}}
\def\bN{{\mathrm N}}

\def\ga{{\mathbf G}_a}

\DeclareMathOperator{\Bl}{Bl}
\DeclareMathOperator{\SO}{SO}
\DeclareMathOperator{\supp}{supp}

\DeclareMathOperator{\Id}{Id}

\newcommand{\bigast}{\mathop{\vcenter{\hbox{\Large$*$}}}\limits}
\newcommand{\ZL}{Z_{\rm LST}}

\newcommand{\paperpart}[1]{\clearpage\part{#1}\medskip}
\newcommand{\dualspace}{\Pic(X)_\R^\vee}
\newcommand{\HH}{\mathrm H}
\newcommand{\Xstar}{\mathfrak{X}^*}
\newcommand{\Xco}{\mathfrak X_*}
\newcommand{\clX}{\overline{X(F)}}
\newcommand{\bT}{\mathrm T}
\newcommand{\bR}{\mathrm R}
\newcommand{\bP}{\mathrm P}
\newcommand{\gm}{\mathbf G_m}
\usepackage[hidelinks,bookmarksnumbered]{hyperref}
\hypersetup{
  pdftitle={Manin's conjecture for equivariant compactifications},
  pdfauthor={Ramin Takloo-Bighash, Sho Tanimoto, Yuri Tschinkel}}
\newcommand{\bQ}{\mathrm Q}
\newcommand{\notetarget}[1]{\phantomsection\label{nt:#1}}
\newcommand{\notegroup}[1]{\par\medskip\no{\bf #1}\par\nobreak\smallskip}
\newcommand{\notespace}{2.2pt}
\newcommand{\notationentry}[4]{%
  \par\noindent\hbox to\linewidth{%
    \parbox[t]{.27\linewidth}{\raggedright\hyperref[#1]{$#3$}}\hfil
    \parbox[t]{.57\linewidth}{\raggedright #4}\hfil
    \makebox[.135\linewidth][r]{\footnotesize\hyperref[#1]{#2, \pageref*{#1}}}}%
  \par\vspace{\notespace}}

\begin{document}
\raggedbottom

\author[R. Takloo-Bighash]{Ramin Takloo-Bighash}
\address{Department of Math, Stat, and Computer Science, UIC \\
Chicago, IL 60607, USA}
\email{rtakloo@math.uic.edu}

\author[S. Tanimoto]{Sho Tanimoto}
\address{Graduate School of Mathematics, Nagoya University \\
Furo-cho, Chikusa-ku, Nagoya \mbox{464-8602}, Japan}
\email{sho.tanimoto@math.nagoya-u.ac.jp}

\author[Yu. Tschinkel]{Yuri Tschinkel}
\address{Courant Institute of Mathematical Sciences, N.Y.U. \\
251 Mercer Street, New York, NY 10012, USA}
\email{tschinkel@cims.nyu.edu}
\address{Simons Foundation \\
160 Fifth Avenue, New York, NY 10010, USA}

\title[Manin's conjecture for equivariant compactifications]{Manin's
conjecture for equivariant compactifications of algebraic groups
and homogeneous spaces}
\date{December 18, 2026}

\begin{abstract}
We prove Manin's conjecture for smooth projective equivariant
compactifications of connected solvable linear groups, 
semi-simple groups, and for a class of spherical homogeneous spaces.
\end{abstract}

\maketitle

\section*{Introduction}
\label{sect:introduction}
\let\sectionalnumber\thesubsection
\let\sectionalequation\theequation
\renewcommand{\theequation}{\arabic{equation}}
\renewcommand{\thesubsection}{\arabic{subsection}}

\notetarget{field}
Let $F$ be a number field and $X$ a smooth projective equivariant
compactification of a homogeneous space $U$ over $F$. 
\notetarget{cases}
We consider the following cases:
\begin{itemize}
\item[$\mathbf{(S)}$] $U=\bG$ is a connected solvable linear algebraic group,
\item[$\mathbf{(H)}$] $U=\bH\ba\bG$, where $\bG$ is a connected, simply connected
semi-simple group, $\bH$ is connected reductive, and
$\bL:=[\bH,\bH]$ is spherical in $\bG$, 
\item[$\mathbf{(G)}$] $U=\bG$ is a connected semi-simple group.
\end{itemize}
Case $\mathbf{(S)}$ includes unipotent groups and arbitrary tori.
Write the reduced boundary as
\begin{equation} 
\label{eqn:boundary}
D=\cup_{j\in \mathcal J} D_j=X\setminus U,
\end{equation}
with $F$-irreducible components $D_j$. In $\mathbf{(S)}$, when
both a maximal torus and the unipotent radical are nontrivial,
we assume that $D_{\bar F}$ has strict normal crossings.

Let $\Pic(X)$ be the Picard group of $X$, a torsion-free $\Z$-module of finite rank 
$$
\mathsf{b}=\rk(\Pic(X)).
$$
The Galois group $\Gal(\bar F/F)$ acts on $\Pic(X_{\bar F})$. We write
$$
\beta(X):=\#\HH^1(F,\Pic(X_{\bar F}))
$$
for the order of the first Galois cohomology group.
Let 
$$
\Eff(X)\subset \Pic(X)_{\R}
$$ 
be the closed cone of effective divisor classes. For $t\in\dualspace$ put
$$
 \kappa(t)=\langle-K_X,t\rangle,\qquad t_j=\langle D_j,t\rangle .
 \notetarget{kappa}
$$
The slice
$$
 \Sigma_X:=\{t\in\Eff(X)^\vee\mid\kappa(t)=1\}
 \notetarget{cone}
$$
is compact since $-K_X$ is big (Lemma~\ref{lemm:big}).
Let $dt$ be the Lebesgue measure on $\dualspace$ for which the
dual Picard lattice has covolume one. On the hyperplane
$\kappa=1$ we use the quotient measure $dt/d\kappa$.\notetarget{slice}
We write
\begin{equation}
\label{eqn:lambda}
 \al(X):=\vol(\Sigma_X)=\int_{\Sigma_X}\frac{dt}{d\kappa}.
\end{equation}
\notetarget{constant}

Write $\A=\A_F$ for the adeles of $F$. 
A continuous adelic metrization $-\cK_X$ of $-K_X$ gives rise to a height
$$
H: X(F)\to \R_{>0}.
$$ 
Let 
$\omega_H$ be the associated Tamagawa measure on $X(\A)$ and 
$$
\tau(-\cK_X):= \int_{\overline{X(F)}} \omega_H
$$
the Tamagawa number defined by Peyre; it is the volume of the closure of $F$-rational points in $X(\A)$, in the adelic topology.  
Let
$$
 N(B):=\#\{x\in U(F)\mid H(x)\le B\}  \notetarget{count}
$$
be the counting function. In $\mathbf{(G)}$ the proof uses
Theorem~\hyperref[nt:heightineq]{$(\mathrm V_0)$} of
Section~\ref{sect:adjoint} for the cusp estimate. The proofs
in $\mathbf{(S)}$ and $\mathbf{(H)}$ are independent of this
inequality, as are those in $\mathbf{(G)}$ for compact adelic
quotient and for the blowup of the standard compactification
of $\PGL_2$ in
Example~\ref{exam:pgl2}, by Corollary~\ref{coro:compact}
and Proposition~\ref{prop:rankone}, respectively.

\begin{thm}
\label{thm:main}
Under the above assumptions, in all three cases,
\begin{equation}
\label{eqn:answer}
 N(B)\sim\al(X)\beta(X)\tau(-\cK_X)\,B\log(B)^{\mathsf{b}-1}, \quad B\ra\infty. 
\end{equation}
\end{thm}

This proves Manin's conjecture \cite{BM,FMT} with Peyre's
constant \cite{peyre} and exceptional set $D(F)$.
In Section~\ref{sect:criterion}
we prove the positivity of 
$$
\Theta:=\al(X)\beta(X)\tau(-\cK_X)
$$
and the equalities
$$
\overline{U(F)}=\clX=\BM{X},
$$ 
the Brauer unobstructed subset of $X(\A)$, in all three cases.

\subsection*{Background}
The asymptotic formula for flag varieties goes back to \cite{FMT}. The main outcome of that paper was the statement of Manin's conjecture, and the 
introduction of the method of {\em height zeta functions}, which, in this case, are Eisenstein series. This method, coupled with harmonic analysis on adelic groups, allowed
to settle toric varieties \cite{BTtor} and  
equivariant compactifications of vector groups \cite{CLTvec}.  
It also worked for bi-equivariant compactifications of certain nonabelian groups, e.g., wonderful compactifications of adjoint groups in \cite{STT} and 
unipotent groups in \cite{ST}. 
Other techniques were also tried, e.g.,   
adelic mixing, in \cite{GMO}, or the translation
of adelic periods, in \cite{GO,GTT}. Universal torsors gave yet another approach 
for spherical varieties of small rank
\cite{BBDGa,BBDGb}.

For the group of translations and dilations of the line over
$\Q$, the height zeta function argument of \cite[Theorem~5.1]{TT}
imposed additional conditions on the divisors of the two coordinates.
Wang \cite[Theorem~1.1]{wang} proved the asymptotic for strictly
split compactifications and standard Weil heights in the sense of
\cite[Definitions~2.3 and~2.4]{wang}. His normal crossings condition
is imposed on a suitable split resolution. In $\mathbf{(S)}$ we
allow an arbitrary $F$-torus acting on any unipotent radical.
This includes Borel subgroups of quasi-split reductive groups,
see Example~\ref{exam:unitary}.
In the mixed case we impose geometric strict normal crossings
on $X$ itself. In the unipotent
case we require only that right translations extend to $X$,
whereas the counting theorem of \cite{ST} uses both actions.
In $\mathbf{(H)}$ we allow stabilizers with characters and
infinitely many rational orbits.
We discuss the precise role of these features in
Section~\ref{sect:unfolding}.

\subsection*{The height coordinates}
Choose a basis of $\Pic(X)_\Q$ consisting of line bundles $L$,
starting with $-K_X$. Write $\cL$ for $L$ equipped with a fixed
adelic metric and $H_{\cL}$ for its height. For $-K_X$ we keep
the given metric, so that $H_{-\cK_X}=H$. For $x\in X(F)$ define
$\bh(x)\in\dualspace$ by
$$
 \langle L,\bh(x)\rangle=\log(H_{\cL}(x)) \notetarget{multi}
$$
on this basis and extend by linearity, using the induced
metrics on rational tensor products as in Section~\ref{sect:geom}.
In particular,
$$
 \kappa(\bh(x))=\log(H(x)).
$$
We count rational points whose height vectors lie in translates
of a fixed region in $\dualspace$. We also determine the limiting
measure of the rescaled height vectors
$$
 \bh(x)/\log(B),\qquad x\in U(F),\quad H(x)\le B.
$$
Write $\sC$ for continuous $\C$-valued functions, $\sC_c$
for those of compact support, and $\one_\Omega$ for the indicator
of $\Omega$. \notetarget{functions}

\begin{thm}
\label{thm:equi}
Under the assumptions of Theorem~\ref{thm:main}, let
$\phi\in\sC(X(\A))$ and $\psi\in\sC_c(\dualspace)$.
As $B\ra\infty$, the following limits hold:

\begin{itemize} 
\item 
for $u$ in the interior of
$\Eff(X)^\vee$,
\begin{equation}
\label{eqn:translatecount}
\begin{aligned}
 &\frac{1}{B^{\kappa(u)}}\sum_{x\in U(F)}
     \phi(x)\,\psi\big(\bh(x)-\log(B)u\big)\\
 &\qquad\longrightarrow
   \beta(X)\int_{\clX}\phi\,d\omega_H
   \int_{\dualspace}\psi(t)e^{\kappa(t)}\,dt ,
\end{aligned}
\end{equation}
uniformly for $u$ in compact subsets of this
interior; in $\mathbf{(S)}$ and $\mathbf{(H)}$
one may also let $u=u_B$ vary subject only to
$$
 \log(B)\langle L,u_B\rangle\ra+\infty,
       \quad\text{for every nonzero }L\in\Eff(X),
$$
\item 
\begin{equation}
\label{eqn:angular}
\begin{aligned}
 &\frac{1}{B\log(B)^{\mathsf{b}-1}}
   \sum_{\substack{x\in U(F)\\H(x)\le B}}
       \phi(x)\,\psi\left(\frac{\bh(x)}{\log(B)}\right)\\
 &\qquad\longrightarrow
   \beta(X)\int_{\clX}\phi\,d\omega_H
               \int_{\Sigma_X} \psi(t)\,\frac{dt}{d\kappa} .
\end{aligned}
\end{equation}
\end{itemize}
\end{thm}

In \eqref{eqn:angular}, the assumption of compact support
on $\psi$ may be omitted.
By continuous approximation, \eqref{eqn:translatecount} also holds
when $\psi$ is the characteristic function of a compact polyhedron
of positive volume in $\dualspace$, since its boundary has measure zero. Taking $\phi=1$ answers
Peyre's question \cite[Question~4.8]{Pey} in the common setting,
with exceptional set $D(F)$. Taking $\phi=\psi=1$ in \eqref{eqn:angular} gives
Theorem~\ref{thm:main}.

Theorem~\ref{thm:equi} allows continuous local tests at finitely
many places, including indicators of clopen conditions. By
approximation, one may also impose local conditions whose
boundaries have measure zero with respect to the corresponding
local measures. Integrality away from a nonempty divisor, or
a Campana condition of multiplicity greater than one on a
component, excludes simple contacts there at almost all places.
At good places splitting completely in a fixed field of definition
of the geometric components such contacts have local proportion
$\gg q_v^{-1}$, by the first contact calculation in
Section~\ref{sect:volume}. The sum of these proportions diverges
by Chebotarev, so the resulting adelic sets have
$\omega_H$-measure zero. Applying \eqref{eqn:angular}
first at finitely many places and then enlarging this set of places
gives only an upper bound of $o(B\log(B)^{\mathsf b-1})$ for
the count. Determining the leading term with the appropriate
$\mathsf a$- and $\mathsf b$-invariants requires a separate
analysis. See \cite{CLT12}, \cite{PSTVA} and \cite{Santens}.

\subsection*{The proof}
As already mentioned, the starting point is the count in a translate of a fixed box
in the dual Picard space. The local integrals determine the
limit of the adelic volume. To pass to rational points we
compare the corresponding averages on the adelic quotient.

At a good place $v$, a transverse contact with $D_j$ adds
$\log(q_v)$ to the $j$-th coordinate. Each geometric component
defined over the residue field contributes mass asymptotic to
$q_v^{-1}$. All other nonintegral contacts together have mass
$O(q_v^{-2})$. Separating one ideal sum per divisor gives
the volume of a translated box (Proposition~\ref{prop:volume}).

\notetarget{groupquotient}
We smooth at the identity and average a function or its period on
$$
[\bG]=\bG(F)\ba\bG(\A).
$$ 
For $\mathbf{(H)}$ and $\mathbf{(G)}$, the comparison
integral \eqref{eqn:comparisonmeasure} incorporates the Brauer
condition, the boundary index, and the character coordinates.
Integrating the translated limits parallel to $\ker(\kappa)$
gives the limiting measure on $\Sigma_X$.

In $\mathbf{(S)}$ write $\bG=\bT\ltimes\bN$. We sum over
$\bT(F)$ and integrate over $\bN(\A)$. The geometric boundary
divisors define a surjection from a quasi-trivial torus to $\bT$.
The automorphic characters trivial on the image of its adelic
points give the Brauer condition. The index of the boundary classes in $\Pic(X)$
enters twice, in the change of variables and in Ono's formula.
To replace the integral over $\bN(\A)$
by a sum over $\bN(F)$, we expand a test function on $[\bN]$
along successive central quotients. For each nontrivial character
we find an additive homomorphism on $\bN$ and a boundary
component where it has a pole. Averaging at first contacts
contracts the $\sL^2$-norm. Taking the absolute square removes the
central character and allows induction.
This argument also applies to the fibers in Part~III.

In Part~IV, we integrate over the kernels of the adelic absolute
values of the stabilizer characters. Integration in the remaining
directions supplies the missing height coordinates. Sphericity of
$\bL$ controls the exterior vectors used to prove equidistribution.

In Part~V, we first determine $\Eff(X)$.
Represent a multiple of an effective class by a boundary divisor
and take the evaluation vector at the identity in the dual of its
space of sections. For a semistable vector the pole orders are
nonnegative. Otherwise, one optimal cocharacter determines a
nonnegative combination of parabolic determinants giving a lower
bound at every boundary component, as in \eqref{eqn:domination}.

For the count, Theorem~\ref{thm:framecriterion} reduces the problem
to the sublinear bound \eqref{eqn:prelim} for depth in the cusp.
A large gap between successive minima of an adjoint lattice
singles out a rational subspace. In Lemma~\ref{lemm:finite-data}
we restrict the possible subspaces using
Theorem~\hyperref[nt:heightineq]{$(\mathrm V_0)$}, the rational-point
case of the bounded-degree height inequality discussed in
Appendix~\ref{sect:dictionary}. This yields the estimate
of Theorem~\ref{thm:avg}. Section~\ref{sect:boxes} explains which
arguments can be omitted in the compact case.
For Example~\ref{exam:pgl2} we give a direct cusp estimate in
Proposition~\ref{prop:rankone}.

In Part~VI, we provide examples to illustrate the methods and highlight subtleties. 

\subsection*{Acknowledgments} The first author is partially supported by a Simons Collaboration grant (Award number MPS-TSM-00007873). 
The second author was partially supported by JST FOREST program Grant number JPMJFR212Z and by JSPS KAKENHI Grant-in-Aid (B) 23K25764.

\subsection*{AI disclosure}
This project goes back to the work of the second and the third author on semi-direct products of tori and additive groups. The authors were able to isolate the main term, in agreement with Manin's conjecture, but were only able to control the error terms for the $ax+b$ group, and even there, with technical restrictions on the compactification \cite{TT}. Since 2015, the authors attempted to prove
Manin's conjecture for one-sided equivariant compactifications of split and nonsplit forms of $\PGL_2$. Again, they obtained full theorems only in very special cases, e.g., \cite{TBT}. In August 2026, 
the third author started using AI to prove Manin's conjecture for one-sided compactifications of $\PGL_2$ and other groups, with little success. The first breakthrough came on October 29, 2026, when he  was able to settle, with AI, vector-by-torus extensions. Showing the outcome to another AI, led to the proof for anisotropic forms of $\PGL_2$, on November 2.  
Next came the Heisenberg group, and shortly after, a general unipotent group. It involved teaching AI the orbit method, and insisting on structuring estimates based on the geometry of the boundary. On December 12,
the split-solvable case was also settled. However, the split $\PGL_2$ was still resisting. 
A real leap came from the introduction of ChatGPT Astra 6.3. After the third author showed it the proofs of the unipotent and the solvable case, 
it succeeded to produce a proof for one-sided equivariant compactifications of $\PGL_2$. It was based on a lattice counting argument and resembled Peyre's all height approach, from \cite{Peyre17} and \cite{Pey}. With this manuscript at hand, the first author asked AI to address general semi-simple groups and spherical varieties, and suggested to use dynamics and Vojta's conjecture. This settled the $\PGL_3$ case, and then all other groups followed. 

This paper was generated by AI and reworked in extended interactions with both ChatGPT and Claude. This is a preliminary version. 

\clearpage
\begingroup
\small
\setlength{\baselineskip}{14pt}
\tableofcontents
\endgroup

\clearpage
\section*{Notation and conventions}
\begingroup
\small
\no Entries link to their definitions. 
All actions are on
the right. 
Write $x\cdot g$ for the right action and $(R_g f)(x)=f(x\cdot g)$.
On columns $v\cdot g=\rho(g^{-1})v$, so $Y\cdot g=\Ad(g^{-1})Y$
on $\mg=\Lie(\bG)$. Roots refer to the usual action $\Ad(g)$.

\renewcommand{\notespace}{.85pt}
\notegroup{Fields and functions}
\notationentry{nt:field}{Int.}{F,\ \A}{Number field and its ring of adeles.}
\notationentry{nt:norm}{$\mathsection$\,1}{\degF}{Degree of $F$ over $\Q$.}
\notationentry{nt:places}{$\mathsection$\,1}{\Val(F),\ S,\ S_\infty}{Places, a finite set and infinite places.}
\notationentry{nt:places}{$\mathsection$\,1}{F_v,\ \mo_v,\ \bk_v}{Local field, integers and residue field.}
\notationentry{nt:places}{$\mathsection$\,1}{\mfp_v,\ \varpi_v,\ q_v}{Prime ideal, uniformizer and field size.}
\notationentry{nt:norm}{$\mathsection$\,1}{\Nm(\ma),\ \Nm_{F'/F}}{Absolute ideal norm and relative norm.}
\notationentry{nt:functions}{Int.}{\sC(Y),\ \sC_c(Y)}{Continuous functions, $\sC_c$ with compact support.}
\notationentry{nt:lp}{$\mathsection$\,5}{\sL^p(Y,\mu)}{Lebesgue space with respect to $\mu$.}
\notationentry{nt:functions}{Int.}{\one_\Omega}{Indicator function of $\Omega$.}
\notationentry{nt:weights}{$\mathsection$\,19}{\wt(\Omega),\ \Av(f)}{Relative weight and normalized average.}

\notegroup{The open orbit and the Picard group}
\notationentry{nt:groupquotient}{Int.}{[\bG]}{Adelic quotient $\bG(F)\ba\bG(\A)$.}
\notationentry{nt:cases}{Int.}{U,\ X,\ D}{Open orbit, ambient variety, boundary.}
\notationentry{nt:cases}{Int.}{\mathbf{(S)},\mathbf{(H)},\mathbf{(G)}}{The three cases of the main theorem.}
\notationentry{nt:chars}{$\mathsection$\,1}{\Gamma_F,\ \bar X}{Galois group and base change to $\bar F$.}
\notationentry{nt:chars}{$\mathsection$\,1}{\Xstar(\bH),\ \Xstar_F(\bH)}{Geometric and rational characters.}
\notationentry{nt:chars}{$\mathsection$\,1}{\Xco(\bT)}{Cocharacters of a torus.}
\notationentry{nt:components}{$\mathsection$\,1}{\cJ,\ \bar{\cJ}}{Boundary indices over $F$ and $\bar F$.}
\notationentry{nt:components}{$\mathsection$\,1}{D_{\bar{j}},\ F_j,\ n_j}{Chosen component above $D_j$, its field of definition and degree $[F_j:F]$.}
\notationentry{nt:components}{$\mathsection$\,1}{P_X,\ P_U}{Geometric Picard groups of $X$ and $U$.}
\notationentry{eqn:index}{$\mathsection$\,1}{\mathsf{b},\ \mathsf{r},\ \mathsf{s},\ i_U}{Picard rank, number of boundary divisors, rank of $P_U^{\Gamma_F}$ and lattice index.}
\notationentry{nt:cone}{Int.}{\Eff(X),\ \Eff(X)^\vee}{Closed effective cone and its dual.}
\notationentry{nt:kappa}{Int.}{\kappa(t),\ t_j}{Evaluation on $-K_X$ and on $D_j$.}
\notationentry{eqn:sigma}{$\mathsection$\,1}{\kappa_j,\ \sigma}{Boundary multiplicities and anticanonical section dual to the invariant form.}
\notationentry{eqn:lambda}{Int.}{\Sigma_X,\ \al(X)}{Anticanonical slice and its volume.}
\notationentry{nt:slice}{Int.}{dt,\ dt/d\kappa}{Lattice measure and slice measure.}

\notegroup{Heights}
\notationentry{nt:count}{Int.}{H,\ N(B)}{Anticanonical height and count on $U(F)$.}
\notationentry{nt:multi}{Int.}{L,\ \cL}{Line bundle and its metrization.}
\notationentry{nt:line}{$\mathsection$\,1}{H_{\cL},\ h_{\cL}}{Height and logarithmic height.}
\notationentry{nt:multi}{Int.}{\bh(x)}{Height vector in $\dualspace$.}
\notationentry{nt:local}{$\mathsection$\,1}{s_j,\ u_{j,v},\ u_j}{Boundary section, local and global heights.}

\clearpage
\renewcommand{\notespace}{.8pt}
\notegroup{Measures and smoothing}
\notationentry{nt:constant}{Int.}{\beta(X),\ \tau(-\cK_X)}{Cohomological factor and volume of $\clX$.}
\notationentry{nt:artin}{$\mathsection$\,2}{\la_v(M),\ \rho_M}{Artin factors and leading coefficient.}
\notationentry{nt:constant}{Int.}{\omega_H}{Tamagawa measure, see \eqref{eqn:peyre}.}
\notationentry{eqn:lattice}{$\mathsection$\,1}{dt,\ da}{Measures in the chosen coordinates.}
\notationentry{eqn:nu}{$\mathsection$\,2}{\nu}{Measure on the restricted product $U(\A)$.}
\notationentry{nt:brauer}{$\mathsection$\,2}{\Br_U,\ \Br_X,\ e_{\bb}(y)}{Brauer groups mod constants, evaluation.}
\notationentry{nt:idealresidue}{$\mathsection$\,3}{\mu_{j,S},\ \rho_{j,S}}{Ideal measure and residue away from $S$.}
\notationentry{nt:transport}{$\mathsection$\,4}{\bh_k(x)}{Height vector transported by $k\in\bG(\A)$.}
\notationentry{nt:smooth}{$\mathsection$\,4}{\bump,\ \Psi_\bump,\ \cS_t,\ \cS_{t,\bump}}{Bump, periodization and the two sums.}
\notationentry{nt:onetest}{$\mathsection$\,4}{\psi_0}{One-dimensional test function.}
\notationentry{eqn:comparisonmeasure}{$\mathsection$\,4}{\cS_t^{\rm ad}(\phi,\psi)}{Adelic integral compared with $\cS_{t,\bump}$.}

\notegroup{Solvable groups. Schubert cells}
\notationentry{nt:radical}{$\mathsection$\,5}{\bT,\ \bN}{Maximal torus and unipotent radical.}
\notationentry{nt:filtration}{$\mathsection$\,5}{\mn_k,\ \bN_k,\ \bC_k}{Lower central series and its quotients.}
\notationentry{nt:centralchar}{$\mathsection$\,5}{\vartheta,\ \ell}{Additive character and linear form.}
\notationentry{eqn:bracket}{$\mathsection$\,5}{f}{Additive homomorphism used locally.}
\notationentry{nt:average}{$\mathsection$\,6}{\jmath\in\cI,\ W_i,\ \mu_i}{Parameter, weights and measures.}
\notationentry{eqn:scalar}{$\mathsection$\,6}{\mathsf{y}_v,\ \mathsf{y},\ \mathsf{c}}{Local maps, product map and mass.}
\notationentry{nt:operator}{$\mathsection$\,6}{\widetilde\Omega_v(\jmath),\ \Pi_v(y_v)}{Local slice and its averaging operator.}
\notationentry{eqn:tube}{$\mathsection$\,6}{\Omega_{j,v}}{Tube of first contacts with $D_j^\circ$.}
\notationentry{nt:relations}{$\mathsection$\,7}{M_\bT,\ M_F}{Geometric and $F$-rational characters of $\bT$.}
\notationentry{nt:relations}{$\mathsection$\,7}{\La_\bT}{Lattice dual to $M_F$.}
\notationentry{nt:boundarymap}{$\mathsection$\,7}{v_{\bar j},\ v_j,\ V_D}{Cocharacters and boundary map.}
\notationentry{nt:boundarymap}{$\mathsection$\,7}{\La_D,\ i_\bT}{Boundary lattice and its index in $\Pic(X)$.}
\notationentry{eqn:torjac}{$\mathsection$\,7}{\operatorname{pr}}{Projection to $\dualspace$.}
\notationentry{nt:toruslog}{$\mathsection$\,7}{\ell_\bT}{Negative logarithms of character norms.}
\notationentry{nt:normone}{$\mathsection$\,7}{[\bT],\ [\bT]^1}{Adelic quotient and kernel of $\ell_\bT$.}
\notationentry{lemm:normmass}{$\mathsection$\,7}{s_\bT}{Order of $\Sha^1(F,\bT)$.}
\notationentry{eqn:boundarytorus}{$\mathsection$\,8}{\bR,\ q_D,\ q_j}{Boundary torus and maps to $\bT$.}
\notationentry{nt:torusphase}{$\mathsection$\,8}{\chi_j}{Hecke character $\chi\circ q_j$ of $F_j$.}
\notationentry{lemm:detect}{$\mathsection$\,8}{\mathcal E,\ e_\chi}{Characters trivial on $q_D(\bR(\A))$ and their extensions to $X(\A)$.}
\notationentry{sect:transverse}{$\mathsection$\,9}{\cV^\times,\ \pi_{\bT},\ \cV_1}{Punctured bundle, map and fiber over $1$.}
\notationentry{lemm:relativepole}{$\mathsection$\,9}{P_f,\ m_f}{Torus correction and remaining pole order.}
\notationentry{eqn:critical}{$\mathsection$\,10}{\mathsf{a},\ \mathsf{b},\ I}{Threshold, face invariant, critical indices.}
\notationentry{nt:critical}{$\mathsection$\,10}{\cO_I}{Functions on $\bN$ regular along $D_j$, $j\in I$.}
\notationentry{nt:quotient}{$\mathsection$\,10}{\mathsf{q},\ \bM,\ Y,\ \sigma_Y}{Quotient map, subgroup, base and section.}
\notationentry{thm:big}{$\mathsection$\,10}{\mathsf{c}_y}{Leading constant on a rational fiber.}
\notationentry{nt:uniprad}{$\mathsection$\,12}{\mathrm{R}_u(\bQ)}{Unipotent radical of $\bQ$.}
\notationentry{nt:cell}{$\mathsection$\,12}{X^\circ_{\varsigma},\ X_{\varsigma},\ \bN_{\varsigma}}{Cell, closure and acting group.}

\clearpage
\renewcommand{\notespace}{2.2pt}
\notegroup{Periods and the exceptional set}
\notationentry{nt:stabilizer}{$\mathsection$\,13}{\bG_z,\ z\cdot g}{Stabilizer of $z$ and right translation.}
\notationentry{nt:transportz}{$\mathsection$\,13}{\la_z(g),\ a_z(g)}{Height and character coordinates at $z\cdot g$.}
\notationentry{eqn:shift}{$\mathsection$\,13}{\Log_z(h)}{Logarithms of character norms.}
\notationentry{nt:kernel}{$\mathsection$\,13}{[\bG_z]^1}{Quotient of the character kernel.}
\notationentry{eqn:period}{$\mathsection$\,13}{\cP_z(\Psi;y,a)}{Normalized stabilizer period.}
\notationentry{nt:orbitsection}{$\mathsection$\,13}{\sigma_z}{Local section of the orbit map at $z$.}
\notationentry{lemm:lines}{$\mathsection$\,14}{L_{V,F'},\ L_V,\ B_V}{Fixed line bundle, norm class and zero locus of $\iota_V$.}
\notationentry{eqn:norm}{$\mathsection$\,14}{m_V(z,g)}{Log norm of a translated vector.}
\notationentry{eqn:comparison}{$\mathsection$\,14}{c_V(y)}{Correction for the fixed line.}
\notationentry{sect:upper}{$\mathsection$\,16}{\bH_V}{Stabilizer in $V=\bH_V\ba\bG$.}
\notationentry{nt:adjoint}{$\mathsection$\,16}{\mathsf{a}_Y,\ \mathsf{b}_Y,\ \cF_Y}{Threshold, face invariant and face.}
\notationentry{nt:iitaka}{$\mathsection$\,17}{d_Y}{Fiber dimension of the adjoint map.}
\notationentry{sect:exceptional}{$\mathsection$\,17}{\ZL,\ Z_0,\ldots,Z_3}{Exceptional set and its four parts.}

\notegroup{Semi-simple groups and the adjoint cone}
\notationentry{nt:cover}{$\mathsection$\,18}{\bG_i,\ \tbG,\ \pi}{Adjoint factors, simply connected cover and covering map.}
\notationentry{nt:central}{$\mathsection$\,1}{\bC_\pi,\ \Xstar(\bC_\pi),\ i_\bG}{Central kernel, its geometric characters and boundary index.}
\notationentry{nt:sha}{$\mathsection$\,18}{s_\bG}{Order of the kernel of localization.}
\notationentry{nt:minor}{$\mathsection$\,18}{A_j,\ c_{j,i},\ \detord_{j,i}}{Matrix, pole order and determinant order.}
\notationentry{nt:length}{$\mathsection$\,18}{M_W,\ \sigma_j(W)}{Basis matrix of $W$ and length at $D_j$.}
\notationentry{eqn:slopes}{$\mathsection$\,18}{\La_{\rm ad}}{Cone defined by the adjoint minors.}
\notationentry{eqn:parcone}{$\mathsection$\,18}{W_{\bQ},\ C_{\bQ}}{Parabolic Lie algebra and its divisor class.}
\notationentry{nt:orders}{$\mathsection$\,18}{\pole_j(v),\ C(v)}{Signed pole order and divisor of a vector.}
\notationentry{nt:optimal}{$\mathsection$\,18}{\bP_{\la},\ \chi_\la,\ q_\la}{Parabolic subgroup, trace character and squared norm associated with $\la$.}
\notationentry{nt:detchar}{$\mathsection$\,18}{\delta_{\bQ'},\ b_{\bQ'}/d}{Right determinant and weight in \eqref{eqn:domination}.}
\notationentry{coro:standard}{$\mathsection$\,18}{A^{\rm st}_j,\ k_j,\ \sigma^{\rm st}_j(W)}{Matrix, order and length for $\PGL_m$.}
\notationentry{nt:depth}{$\mathsection$\,18}{\iota,\ \sfb}{Faithful embedding and congruence depth.}
\notationentry{lemm:scalar}{$\mathsection$\,19}{\sN_j,\ \md_j}{Norm scale and integral ideal in $F_j$.}
\notationentry{nt:primes}{$\mathsection$\,19}{S_\Q,\ \cS,\ v(p)}{Excluded and split primes, chosen places.}
\notationentry{nt:level}{$\mathsection$\,20}{\mathfrak{s}\in\cS_\fin,\ \cQ}{Finite states and quotient by the covering image, rational points and level.}
\notationentry{eqn:fiber}{$\mathsection$\,20}{\cM_\bfK,\ \Gamma_{\mathfrak{s}}}{Level quotient and arithmetic group.}
\notationentry{nt:coarse}{$\mathsection$\,20}{\cM_c,\ m_c}{Fiber over $c$ and its normalized measure.}
\notationentry{nt:aut}{$\mathsection$\,20}{\cA_X}{Automorphic characters from $X$.}

\clearpage
\notegroup{Averages and Hecke operators in Part V}
\notationentry{nt:window}{$\mathsection$\,19}{m(\mathsf W),\ n(\mathsf W)}{Reciprocal prime sum and divisor count.}
\notationentry{lemm:marks}{$\mathsection$\,19}{x_{\mathsf W},\ I_{\mathsf W}}{Dyadic endpoint and eligible primes.}
\notationentry{lemm:marks}{$\mathsection$\,19}{\meshsize}{Relative mesh of the partition.}
\notationentry{nt:box}{$\mathsection$\,21}{x,\ \Av_{\boldsymbol{\sN}}}{Frame and average over an admissible box.}
\notationentry{nt:lie}{$\mathsection$\,21}{\La_{i,\mathfrak{s}},\ \la_i(x)}{Adjoint lattice and first minimum.}
\notationentry{nt:cusp}{$\mathsection$\,21}{\sD(x)}{Depth of a frame in the cusp.}
\notationentry{nt:allowed}{$\mathsection$\,23}{\mathfrak{P}(M_0)}{Allowed degree-one places for $M_0$.}
\notationentry{thm:avg}{$\mathsection$\,23}{\gapcoef}{Lower bound for the normalized gap.}
\notationentry{sect:tangent}{$\mathsection$\,25}{\cH_\La(W)}{Tangent lattice at the plane $W$.}
\notationentry{nt:finite}{$\mathsection$\,29}{G_{\sfb},\ G_{\sfb}^+}{Group modulo $q^{\sfb}$ and covering image.}
\notationentry{nt:projector}{$\mathsection$\,29}{\sP(\mu)}{Averaging a measure over $G_{\sfb}^+$.}
\notationentry{nt:stages}{$\mathsection$\,32}{\nblocks,\ N_{\sfb}}{Number of blocks and convolution bound.}
\notationentry{nt:slot}{$\mathsection$\,30}{\mathbf W_b,\ \sn_b}{Block of contacts and its modulus.}
\notationentry{eqn:censorrule}{$\mathsection$\,30}{\Ins_b}{Insertion rule for block $b$.}
\notationentry{eqn:censorrule}{$\mathsection$\,30}{h_b,\ \sH_b,\ \mathfrak{s}'_b}{Relative frame, product and new state.}
\notationentry{eqn:censorcost}{$\mathsection$\,30}{\Delta_b}{Bound for the log product of the moduli.}
\notationentry{nt:record}{$\mathsection$\,30}{\mF_b,\ \mF_b^+}{Partitions by the two records at $b$.}
\notationentry{nt:excess}{$\mathsection$\,30}{p_C(x),\ E_u(\cP)}{Relative weight and excess above $u$.}
\notationentry{nt:resweights}{$\mathsection$\,30}{\sx_b,\ \mu_b,\ \mu_b^+}{Residue and its two relative weights.}
\notationentry{nt:good}{$\mathsection$\,30}{\Omega_b,\ \nu_b,\ \cG}{Excluded set, restriction and retained tuples.}
\notationentry{nt:correspondence}{$\mathsection$\,31}{\cR_{q,a},\ T_{q,a}}{Local cosets and Hecke operator.}
\notationentry{eqn:laststate}{$\mathsection$\,31}{\cI_q}{Last insertion in frame coordinates.}
\notationentry{lemm:genhecke}{$\mathsection$\,31}{d_*,\ \ell_0,\ \ell}{Derivative orders in the Hecke estimates.}
\notationentry{defn:last}{$\mathsection$\,32}{\cF_0,\ \cF}{Depth restriction and subset under test.}
\notationentry{eqn:tailcomparison}{$\mathsection$\,32}{\dcut}{Depth threshold in the tail estimate.}
\notationentry{nt:uppertest}{$\mathsection$\,32}{\phi^+}{Upper test in the Hecke comparison.}
\notationentry{eqn:lastweights}{$\mathsection$\,32}{\xi_*,\ \mc_q,\ \xi_q}{Prime weights, last coset and its weights.}
\notationentry{nt:parameters}{$\mathsection$\,33}{d_{\max},\ T,\ s,\ Q}{Depth bound, list count, round and scale.}

\notegroup{Bundles over flag varieties}
\notationentry{nt:twist}{$\mathsection$\,42}{\eta,\ X\times^{\bP}\bG}{Twist and associated bundle.}
\notationentry{eqn:chambers}{$\mathsection$\,42}{\La_1^+,\ \La_2^+}{Positive Weyl chambers.}
\notationentry{nt:partial}{$\mathsection$\,42}{X^\circ_{\varsigma},\ E_{\varsigma}}{Stratum and partial Eisenstein series.}
\notationentry{nt:bundle}{$\mathsection$\,42}{\cT_i,\ \cV,\ L_i,\ L}{Bundles and their Pl\"ucker classes.}
\notationentry{eqn:secant}{$\mathsection$\,42}{T_i,\ \widetilde T}{Base planes and lift of the secant.}
\notationentry{prop:ordered}{$\mathsection$\,42}{f,\ \widetilde Y,\ M}{Ordering cover and pullback of $-K_Y$.}
\endgroup

\let\thesubsection\sectionalnumber
\let\theequation\sectionalequation
\paperpart{Heights, measures, and rational points}

\relpenalty=10000
\binoppenalty=10000

\section{Geometry and heights}
\label{sect:geom}

\subsection*{Boundary}
Let $X$ be a smooth projective $\bG$-equivariant compactification of the homogeneous space, $\bH\backslash \bG$, with $\bH=1$, in the group cases. Let 
$$
D=\cup_{j\in \mathcal J} D_j=X\setminus U \notetarget{components}
$$ 
be the boundary, as in \eqref{eqn:boundary}, 
with $F$-irreducible boundary divisors $D_j$ labeled by 
$$
\cJ=\{1,\ldots,\mathsf{r}\}, \quad \mathsf{r}=\#\cJ. 
$$
Let $\bar{\cJ}$ index the geometric irreducible components of
the boundary. For each $j\in\cJ$ choose $\bar{j}\in\bar{\cJ}$
above $j$. Let $F_j\subset\bar F$ be the field of definition
of $D_{\bar{j}}$ and put $n_j=[F_j:F]$. This choice identifies
the algebraic closure of $F$ in $F(D_j)$ with $F_j$.
We also write $D_{\bar{j}}$ for the corresponding divisor
on $X_{F_j}$.

\subsection*{The Picard group}
\notetarget{chars}
Put $\Gamma_F=\Gal(\bar F/F)$, $\bar X=X_{\bar F}$ and $\bar U=U_{\bar F}$.
Put 
$$
 P_X=\Pic(\bar X),\qquad P_U=\Pic(\bar U).
$$
We identify divisors with their classes in $\Pic$. 
The group $\Pic(X)=P_X^{\Gamma_F}$ is free. 
For an algebraic group $\bH$ put
$$
 \Xstar(\bH)=\Hom_{\bar F}(\bH_{\bar F},\gm),\qquad
 \Xstar_F(\bH)=\Xstar(\bH)^{\Gamma_F}.
$$
For a torus we write $\Xco$ for the dual lattice of cocharacters.
In $\mathbf{(G)}$, let 
$$
\pi:\tbG\ra\bG
$$ 
be the simply connected
cover and $\bC_\pi=\ker(\pi)$ be its central kernel.
\begin{prop}
\label{prop:pic}
There is an exact sequence of $\Gamma_F$-modules
\begin{equation}
\label{eqn:pic}
0\ra \Xstar(\bG)\ra\bigoplus_{\bar{j}\in\bar{\cJ}}\Z D_{\bar{j}}\ra P_X\ra P_U\ra0,
\end{equation}
where $\Gamma_F$ permutes the geometric boundary components
$D_{\bar{j}}$, and
$$
P_U=\begin{cases}
0 &\text{in }\mathbf{(S)},\\
\Xstar(\bH) &\text{in }\mathbf{(H)},\\
\Xstar(\bC_\pi) &\text{in }\mathbf{(G)}.
\end{cases}
$$
The classes of the
$D_j$, together with lifts of a basis of $P_U^{\Gamma_F}$ modulo
torsion, generate a sublattice of index $i_U$, where
\begin{equation}
\label{eqn:index}
 \begin{aligned}
 \mathsf{b}&=\mathsf{r}+\mathsf{s}-\rk(\Xstar_F(\bG)),\qquad
 \mathsf{s}=\rk(P_U^{\Gamma_F}),\\
 i_U&=\#\HH^1(F,\Xstar(\bG))\cdot\#(P_U^{\Gamma_F})_{\rm tors}.
 \end{aligned}
\end{equation}
In $\mathbf{(H)}$, every line bundle admits a
unique $\bG$-linearization. In $\mathbf{(G)}$, this holds for
the boundary bundles.
\end{prop}

\begin{proof}
{\em Step 1. The exact sequence.}
Since $\bar X$ is smooth and projective, restriction to $\bar U$ gives
an exact sequence
$$
0\ra \bar F[\bar U]^\times/\bar F^\times\ra\bigoplus_{\bar{j}\in\bar{\cJ}}\Z D_{\bar{j}}\ra P_X\ra P_U\ra0,
$$
in which an invertible regular function on $\bar U$ is mapped to its
divisor on $\bar X$. By a theorem of Rosenlicht, an invertible regular
function on a connected linear algebraic group over $\bar F$ is a
constant multiple of a character, see \cite[Proposition~1.2]{KKV}.
In the group cases $\bar U=\bG_{\bar F}$, so that the group of units
modulo constants is $\Xstar(\bG)$. In $\mathbf{(H)}$ an invertible
function on $\bar U$ pulls back to one on $\bG_{\bar F}$, and
$\Xstar(\bG)=0$ since $\bG$ is semi-simple. This gives \eqref{eqn:pic}.
Note that $\Xstar(\bG)=0$ except in $\mathbf{(S)}$.

\medskip\no{\em Step 2. The Picard group of $\bar U$.}
In $\mathbf{(S)}$ the variety $\bar U$ is the product of an affine
space and a torus, by the exponential map on the unipotent radical.
Thus $P_U=0$ in this case. Let $\bG'$
be a connected linear algebraic group over $\bar F$ and $\bH'$ a closed
subgroup. By \cite[Proposition~3.2(i)]{KKV} there is an exact sequence
\begin{equation}
\label{eqn:kkv}
\Xstar(\bG')\ra\Xstar(\bH')\ra\Pic(\bH'\ba\bG')\ra\Pic(\bG').
\end{equation}
The middle map sends a character $\chi$ of $\bH'$ to the class of the
homogeneous line bundle $L_\chi$. This is the quotient of
$\ga\times\bG'$ by the relation
$$
 (t,hg)\sim(\chi(h)t,g),\qquad h\in\bH',
$$
with the right action $[t,g]\cdot k=[t,gk]$ of $\bG'$. Let $e=[1,1]$ be
the frame of its fiber at the base point $o=\bH'\cdot 1$. Then
$e\cdot h=\chi(h)e$ for $h\in\bH'$. In other words, $\chi$ is the
character by which the stabilizer of $o$ acts on the fiber of the
bundle at $o$. A semi-simple simply connected group over $\bar F$ has
no nontrivial characters, and its Picard group is trivial
\cite[Lemma~6.9(iii)--(iv)]{Sansuc}. Applying \eqref{eqn:kkv} to $\bH\subset\bG$
in $\mathbf{(H)}$ and to $\bC_\pi\subset\tbG$ in $\mathbf{(G)}$, we
obtain $P_U=\Xstar(\bH)$, respectively $P_U=\Xstar(\bC_\pi)$. These
identifications are compatible with the action of $\Gamma_F$.

\medskip\no{\em Step 3. Galois invariants.}
The variety $\bar X$ is rational, by Step~2, the big
cell, or rationality of spherical varieties
\cite[Corollary~2.1.3]{Per}. Thus $P_X$ is free of finite rank. Since
$X$ has a rational point, $\Pic(X)=P_X^{\Gamma_F}$. The permutation
module $\oplus_{\bar{j}\in\bar{\cJ}}\Z D_{\bar{j}}$ has trivial first
cohomology, and its invariants are freely generated by the $D_j$,
$j\in\cJ$. Thus in $\mathbf{(S)}$, where $P_U=0$, we get
\begin{equation}
\label{eqn:solinv}
 0\ra\Xstar_F(\bG)\ra\Z^\cJ\ra\Pic(X)
 \ra\HH^1(F,\Xstar(\bG))\ra0 .
\end{equation}
The last group is finite since the action on the lattice factors
through a finite group. In the other cases $\Xstar(\bG)=0$,
so that the cokernel of $\Z^\cJ\hookrightarrow\Pic(X)$ is
$P_U^{\Gamma_F}$. This proves \eqref{eqn:index}.

\medskip\no{\em Step 4. Linearizations.}
Let $\Pic_{\bG}(\bar X)$ be the group of $\bG$-linearized line bundles
on $\bar X$. Since $\bG$ is connected and $\bar X$ is normal, there is
an exact sequence
$$
\Xstar(\bG)\ra\Pic_{\bG}(\bar X)\ra P_X\ra\Pic(\bG_{\bar F}),
$$
see \cite[Lemma~2.2 and Proposition~2.3]{KKV}. In $\mathbf{(H)}$ the two
outer groups vanish, so every line bundle on $\bar X$ has a unique
$\bG$-linearization. By uniqueness, the linearization of a line bundle
defined over $F$ is invariant under $\Gamma_F$, hence defined over $F$.
In $\mathbf{(G)}$ we still have $\Xstar(\bG)=0$, so linearizations are
unique when they exist. Each boundary divisor is $\bG$-stable, and the
bundle $\cO_X(D_j)$ carries the linearization fixing its canonical
section.
\end{proof}

For later use in the study of boundary orbits in Part~IV,
the assertions concerning the Picard
group and the effective cone in $\mathbf{(H)}$ apply more generally
when $U=\bH\ba\bG$ is spherical and $\bH$ is any closed subgroup.
In this generality we consider the divisorial part of $X\setminus U$.
When $U$ is affine this is the whole boundary. Indeed the rational
inverse to the open immersion extends off the divisorial boundary
by normality and affineness, and its composite with the immersion
is the identity there.

In $\mathbf{(S)}$ every line bundle on $\bar X$ is a product of
geometric boundary bundles and admits a linearization. By the
Borel fixed point theorem every nonempty complete linear system
on $\bar X$ contains an invariant divisor, necessarily supported on
the boundary. Averaging its class over a finite Galois group shows
that $\Eff(X)$ is generated by the $D_j$ over $\R$.
Over $F$, the $i_U$-th tensor power of each line bundle admits a
linearization by \eqref{eqn:solinv}. We treat the relations and
measures in Section~\ref{sect:split}. In the rest of Part~I, formulas using
independent boundary coordinates concern $\mathbf{(H)}$
and $\mathbf{(G)}$.

In these two cases we write $t_D=(t_j)_{j\in\cJ}$ and
$t_U=(a_1,\ldots,a_{\mathsf{s}})$ for the values of $t\in\dualspace$
on the boundary classes and on the chosen lifts, respectively. The dual
Picard lattice has covolume $i_U$ in coordinate measure. Thus
\begin{equation}
\label{eqn:lattice}
 dt=i_U^{-1}dt_1\cdots dt_{\mathsf{r}}\,da,\qquad
 da=da_1\cdots da_{\mathsf{s}} .
\end{equation}
For $\mathsf{s}=0$ the last factor has mass one.
\notetarget{central}
In $\mathbf{(G)}$ the boundary index is
$$
 i_\bG:=i_U=\#\Xstar_F(\bC_\pi)=\#\Xstar(\bC_\pi)^{\Gamma_F}.
$$
For instance, if $\mathsf{b}=1$ in this case then
$\kappa(t)=\kappa_1t_1$ and $dt=dt_1/i_\bG$. Thus the unique
point of $\Sigma_X$ has mass $1/(i_\bG\kappa_1)$.

\subsection*{The effective cone}
We recall some facts about complete spherical varieties, see
\cite[Sections~2 and~3.2]{Per}. They have finitely many geometric
$\bG$-orbits, each spherical, and are geometrically rational. On a
smooth projective spherical variety, divisor classes modulo linear
and numerical equivalence agree over $\Q$
\cite[Corollary~2.2.2]{Per}.

In $\mathbf{(H)}$ fix a Borel subgroup of $\bG_{\bar F}$. The Borel
invariant prime divisors on $\bar X$ are the geometric boundary
components and the closures of the {\em colors}, i.e., of the Borel
invariant prime divisors of $\bar U$. The classes of the latter
restrict to generators of $P_U$, since the open Borel orbit has trivial
Picard group. Relations among these classes account for the difference
between the number of colors and the rank of $P_U$. By
Proposition~\ref{prop:pic} every line bundle on $\bar X$ is linearized,
so the Borel fixed point theorem gives a Borel invariant member in
every nonempty complete linear system. Thus the geometric effective
cone is generated by the Borel invariant prime divisors. Averaging the
classes over the Galois group projects the geometric cone onto its
invariant part. The orbit sums of the divisors are effective over $F$,
even when the chosen Borel subgroup is not defined over $F$. In
particular, $\Eff(X)$ is rational polyhedral. More generally, every projective
$\Q$-factorial spherical variety is a Mori dream space, see
\cite{Brion1993} and \cite[Theorem~4.1.1]{Per}.

In $\mathbf{(S)}$ we have seen that $\Eff(X)$ is generated by the
boundary divisors. If $\bG$ is unipotent, these form a basis of
$\Pic(X)$ and the cone is simplicial. In $\mathbf{(G)}$, the
one-sided action is
not spherical. If both actions extend, the colors of
$\diag(\bG)\ba(\bG\times\bG)$ may account for a finite index in
the Picard lattice. For example, a matrix entry cuts out a color
for suitable Borels on $\PGL_2$. Its closure in $\P^3$ is a
hyperplane, whereas the boundary has degree two. Such colors
give no additional rays of the effective cone in the two-sided
case, by Corollary~\ref{coro:two-sided}. For a one-sided
action the parabolic classes of Theorem~\ref{thm:cone} can
give new rays, as in Example~\ref{exam:pgl2}.

\begin{lemm}
\label{lemm:big}
The anticanonical class $-K_X$ is big. In each group case, 
$$
-K_X= \sum_{j\in \mathcal J} \kappa_jD_j, \quad \kappa_j\ge1, 
$$ 
and for unipotent $\bG$ one has
$\kappa_j\ge2$.
\end{lemm}
\begin{proof}
In the group cases let $\delta$ be the wedge product of the vector
fields on $X$ induced by a basis of $\Lie(\bG)$. It is a global section
of $-K_X$ without zeros on $U$. Each of these fields is tangent to every
boundary component, so $\delta$ vanishes along each $D_j$. This gives
the formula with $\kappa_j\ge1$, see the proofs of
\cite[Lemma~2.4]{CLTvec} and \cite[Proposition~1.2]{TT}.

For vector groups see \cite[Theorem~2.7]{HT}. For unipotent
groups \cite[Proposition~7.3]{ST} allows a one-sided action.
We recall the argument
for a right action. Work at a general geometric point of a
boundary component with local equation $z$, away from all other
components. In the logarithmic tangent space the projection
onto the tangent space of the component has one-dimensional
kernel, generated by $z\partial_z$. The action fields project
to a space of dimension at most $n-1$. On the Lie algebra of
the stabilizer the remaining coordinate is the differential
of its character on the normal line, as is seen by applying
the fields to $z$ and dividing by $z$. This character is
trivial since the stabilizer is unipotent. Thus the logarithmic
determinant vanishes on the component. The ordinary determinant
has one further factor of $z$, giving $\kappa_j\ge2$.

The boundary classes span $\Pic(X)_\R$. Thus an ample class
is a real combination of the $D_j$, and $-K_X$ is the sum of a small
positive multiple of this class and of an effective class. Hence $-K_X$
is big.

In $\mathbf{(H)}$, the anticanonical class of $\bar X$ is the sum of
the geometric boundary components and of the closures of the colors,
the latter with positive integral coefficients
\cite[Theorem~3.3.9]{Per}. These divisors generate the geometric
effective cone, by the preceding description. Thus the anticanonical
class is interior to this cone, and $-K_X$ is big.
\end{proof}

\subsection*{Absolute values and heights}
Put 
$$
\degF=[F:\Q]. \notetarget{norm}
$$ 
Write 
$$
\Val(F)=S_{\rm fin}\cup S_\infty \notetarget{places}
$$ 
for the set of
places of $F$, partitioned into the finite and archimedean
places, and $S$ for a finite set of places. For $v\in S_{\rm fin}$
let $\mo_v$ be the ring of integers of $F_v$, $\varpi_v$ a uniformizer,
$\bk_v$ the residue field, and $q_v=\#\bk_v$. Normalize $|\cdot|_v$
by the action of $F_v^\times$ on additive Haar measure.
Write $\mo_F$ for the ring of integers, $\mfp_v$ for the maximal
ideal, $\A_\fin$ for the finite adeles and $F_\infty=F\otimes_\Q\R$.
For a nonzero integral ideal $\ma$ of a number field $F'$ set
$\Nm(\ma)=\#(\mo_{F'}/\ma)$, and write $\Nm(v)=\Nm(\mfp_v)$ for a
finite place. For a finite extension $F'/F$, we denote by
$\Nm_{F'/F}$ the relative norm on elements, ideles or line bundles.

All metrics are continuous and come from integral models outside
finitely many places. For a line bundle $L$ with metrization
$\cL$ put
$$
\notetarget{line}
 H_{\cL}(x)=\prod_v\|e_x\|_v^{-1},\qquad
 h_{\cL}(x)=\log(H_{\cL}(x)),\qquad 0\ne e_x\in L_x(F).
$$
We extend the
logarithms of the heights of a metrized basis by linearity and
use the functional $\bh(x)$ of the introduction. A change of basis,
with the induced metrics, preserves $\bh$, $H$
and $dt$. Any other fixed metrization of the same line bundle
changes its logarithmic height by $O(1)$.
In particular, we may use the classes of Proposition~\ref{prop:pic}
whenever they form a rational basis. Explicitly, for an identity
$mL=\sum_i a_iL_i$ with $m>0$ and integral $a_i$ in a basis
of $\Pic(X)_\Q$, choose an isomorphism over $F$ and take the
positive $m$-th root of the induced norm on $L^{\otimes m}$.
Two such isomorphisms differ by a scalar in $F^\times$, whose
absolute values have product one.

\begin{lemm}
\label{lemm:support}
For every effective line bundle $L$ the function
$\langle L,\bh(x)\rangle$ is bounded below on $U(F)$. If
$\Eff(X)$ is generated by finitely many effective classes then
there is a $t_0\in\Pic(X)_\R^\vee$ such that
\begin{equation}
\label{eqn:support}
\bh(U(F))\subset t_0+\Eff(X)^\vee .
\end{equation}
\end{lemm}
\begin{proof}
Take a nonzero section of a positive multiple of $L$ admitting
a linearization, using Proposition~\ref{prop:pic} and, in
the group cases, the finite index of the boundary classes.
The base locus of its complete linear system is invariant
and disjoint from $U$. A fixed basis of sections, the boundedness of
their norms on each $X(F_v)$ and the product formula give a lower
bound for the height on $U(F)$. At almost all $v$, the norms are
at most one. Applying this to finitely many generators and taking
a sufficiently large multiple of any point in the interior of $-\Eff(X)^\vee$
gives $t_0$.
\end{proof}
In particular \eqref{eqn:support} holds in all three cases.
For $\mathbf{(G)}$, the finite generation used here is proved in Theorem~\ref{thm:cone}. The lower bound applied to an effective multiple
of $-K_X-\eps L$, for a very ample $L$ and a sufficiently small
rational $\eps>0$, gives finiteness of $N(B)$, by Northcott's
theorem.

\subsection*{Boundary heights}
\notetarget{local}
For the canonical section $s_j$ of $\cO_X(D_j)$ put
$$
u_{j,v}(y_v):=-\log(\|s_j(y_v)\|_v),\qquad
u(y):=\sum_v u_v(y_v),\quad y\in U(\A),
$$
where $u_v=(u_{j,v})_{j\in\cJ}$. We use the restricted product
$U(\A)$ with respect to integral models of $U$. It is important
here to distinguish $U(\A)$ from $\prod_v U(F_v)\subset X(\A)$.
At almost all places $u_{j,v}$ is the intersection multiplicity
with $D_j$ times $\log(q_v)$.

In $\mathbf{(H)}$ and $\mathbf{(G)}$ the stabilizer acts on the
tangent space at the identity coset by $\Ad(h^{-1})$ modulo
$\Lie(\bH)$, with $\bH=1$ in $\mathbf{(G)}$. Its action on
$\det(\mg/\Lie(\bH))$, where $\mg=\Lie(\bG)$, is trivial.
Choose an invariant volume form $\sigma^\vee$ on $U$ over $F$
and let $\sigma$ be its dual section of $-K_X$. In $\mathbf{(S)}$
take $\sigma=\delta$ from Lemma~\ref{lemm:big}. Its dual form
is left invariant and need not be right invariant. Write
\begin{equation}
\label{eqn:sigma}
\dv(\sigma)=\sum_{j\in\cJ}\kappa_jD_j,\qquad
\kappa(t)=\sum_{j\in\cJ}\kappa_jt_j .
\end{equation}
Use the isomorphism $\bigotimes_j\cO_X(D_j)^{\otimes\kappa_j}
\simeq -K_X$ taking the product of the $s_j^{\otimes\kappa_j}$
to $\sigma$. With the induced boundary metrics, using the
character relations of Section~\ref{sect:split} in $\mathbf{(S)}$,
we have
$$
H(y)=\prod_v\|\sigma(y_v)\|_v^{-1}
      =\exp\left(\sum_j\kappa_j u_j(y)\right),\qquad y\in U(\A).
$$
Indeed, after clearing denominators the two identifications
with tensor products of the basis bundles differ at most by an
$F$-scalar. The same product formula applies to a rescaling of
$\sigma$ over $F$. Independent changes of the boundary metrics
would introduce a positive continuous factor on $X(\A)$.

\begin{rem}
\label{rem:characters}
The boundary coordinates alone need not determine $\bh$.
If $\mathsf{s}>0$, the cone $\Eff(X)^\vee$ is cut out also by inequalities involving
the character coordinates, even though $\kappa$ is independent of
them. This occurs for complementary planes in
Section~\ref{sect:planes}.
\end{rem}

\section{Adelic measures}
\label{sect:measures}

For later applications in $\mathbf{(H)}$ we allow a connected
nonreductive stabilizer in the definitions of the measures and
in Section~\ref{sect:volume}. In that generality, choose the
metrization giving $H$ directly on $-K_X$, without using
\eqref{eqn:sigma}.
\subsection*{Normalizations}
Use the self-dual additive measures $dx_v$ for the standard character
of $\A/F$ induced by $\tr_{F/\Q}$. Thus $dx_v$ is Lebesgue measure
at a real place, twice planar Lebesgue measure at a complex place,
and
$$
\vol(\mo_v)=(\Nm(\mathfrak d_v))^{-1/2},\qquad v\in S_{\rm fin},
$$
where $\mathfrak d_v$ is the different. These choices include the
factor $|d_F|^{-n/2}$ in dimension $n$, with $d_F$ the discriminant
of $F$, cf. \cite[p.~158]{Lai}.

\notetarget{artin}
For a finitely generated Galois module $M$ put
$$
\la_v(M):=
\begin{cases}
L_v(1,M_\Q),&v\in S_{\rm fin},\\
1,&v\in S_\infty,
\end{cases}
\,
\rho_M:=\lim_{s\ra1}\big((s-1)^{\rk(M^{\Gamma_F})}L(s,M_\Q)\big),
$$
where $M_\Q=M\otimes_\Z\Q$ and the Artin $L$-function omits the archimedean factors.
If $\Xstar(\bG)=0$, \eqref{eqn:pic} gives
\begin{equation}
\label{eqn:artin}
L(s,P_X\otimes\Q)=L(s,P_U\otimes\Q)\prod_{j\in\cJ}\zeta_{F_j}(s),\qquad
\rho_{P_X}=\rho_{P_U}\,\rho_{\oplus_{\bar{j}}\Z D_{\bar{j}}}.
\end{equation}
The quotient by the character factors in $\mathbf{(S)}$ is given
in \eqref{eqn:solmeas}.

In local coordinates $x_1,\ldots,x_n$ put
$$
d\omega_{H,v}:=
\|\partial_{x_1}\wedge\cdots\wedge\partial_{x_n}\|_{H,v}
\,dx_1\cdots dx_n.
$$
This measure is independent of the coordinates and gives mass zero
to the boundary. We use Peyre's normalization
\begin{equation}
\label{eqn:peyre}
d\omega_H:=\rho_{P_X}\prod_v\la_v(P_X)^{-1}d\omega_{H,v},\qquad
\tau(-\cK_X):=\omega_H(\clX).
\end{equation}
For $\mathbf{(H)}$ and $\mathbf{(G)}$ we also need
the following measure on $U(\A)$
\begin{equation}
\label{eqn:nu}
d\nu:=\rho_{P_U}\prod_v d\nu_v,\qquad
d\nu_v:=\la_v(P_U)^{-1}d\omega_{H,v}.
\end{equation}
Whenever the invariant form of \eqref{eqn:sigma} exists,
$$
d\omega_{H,v}=\|\sigma\|_v\,|\sigma^\vee|_v
$$
on $U(F_v)$.
This includes $\mathbf{(G)}$ and the reductive
stabilizers of $\mathbf{(H)}$.
Convergence of the products follows from
Lemma~\ref{lemm:local} and, in $\mathbf{(S)}$, from the same
calculation with the factors of Section~\ref{sect:split}.
In $\mathbf{(G)}$ we have $P_U\otimes\Q=0$. Write 
$$
dg_v=|\sigma^\vee|_v, \quad 
dg=\prod_vdg_v
$$ 
for the Tamagawa measure. Then
\begin{equation}
\label{eqn:groupnu}
 d\nu(g)=H(g)^{-1}dg,\,\,\,
 H_v(g_v)=\|\sigma(g_v)\|_{H,v}^{-1},\,\, H(g)=\prod_vH_v(g_v).
\end{equation}
Subscripts $p$, $\infty$ group places over the corresponding
place of $\Q$, so 
$$
H_p=\prod_{v\mid p}H_v, \quad 
u_p=\sum_{v\mid p}u_v.
$$
In $\mathbf{(H)}$, we use Tamagawa measure
$dg$ on $\bG$, with $\vol([\bG])=1$ \cite{Kot88},
see \cite[Theorem~B.0.3]{Kal}.

\subsection*{Brauer evaluations}
\notetarget{brauer}
We have 
$$
 \Br_U:=\Br(U)/\Br(F)\supset \Br(X)/\Br(F)=:\Br_X.
$$
Choose representatives vanishing at
the distinguished $F$-rational point. For $\bb\in\Br_U$ write
$$
e_{\bb}(y):=\prod_v e_{\bb,v}(y_v),\qquad
e_{\bb,v}(y_v):=\exp(2\pi i\inv_v(\bb(y_v))).
$$
We use one class at a time, without assuming finiteness of $\Br_U$.

\begin{lemm}
\label{lemm:brauersum}
We have
\begin{equation}
\label{eqn:brauer}
\Br_X\simeq\HH^1(F,P_X),\qquad
\sum_{\bb\in\Br_X}e_{\bb}=\beta(X)\one_{\BM{X}},
\end{equation}
and 
$$
\beta(X)=\#\Br_X.
$$
\end{lemm}
\begin{proof}
Since $\bar X$ is rational, $\Br(\bar X)=0$, by 
\cite[Chapter~6]{CTS}. Hochschild--Serre and the rational
point give the isomorphism. The Galois action on $P_X$ factors through a finite group, in particular, $\HH^1(F,P_X)$ is finitely generated and killed by the group order. At a fixed
adelic point the evaluation is a character of this
cohomology group, trivial precisely on the Brauer--Manin set.
Orthogonality gives the sum formula.
\end{proof}

\section{Volumes in height boxes}
\label{sect:volume}

We work in $\mathbf{(H)}$ and $\mathbf{(G)}$,
allowing connected stabilizers as in Section~\ref{sect:measures}.
Character relations in $\mathbf{(S)}$ are treated in
Sections~\ref{sect:split} and~\ref{sect:torus}. 

\begin{prop}
\label{prop:volume}
For any bounded box $\BBox\subset\R^{\mathsf{r}}$,
\begin{equation}
\label{eqn:bound}
\sup_{t\in\R^{\mathsf{r}}}\big(\nu(\{y\in U(\A)\mid u(y)\in t+\BBox\})\big)<\infty.
\end{equation}
Let $\phi\in\sC(X(\A))$, $\psi\in\sC_c(\R^{\mathsf{r}})$, and $\bb\in\Br_U$.
As $t_j\ra+\infty$ for all $j\in\cJ$, we have
\begin{align*}
&\int_{U(\A)}\phi(y)e_{\bb}(y)\psi(u(y)-t)\,d\nu(y)\\
&\quad\longrightarrow
\begin{cases}
\displaystyle\int_{X(\A)}\phi\,e_{\bb}\,d\omega_H
             \int_{\R^{\mathsf{r}}}\psi(w)\,dw,
      &\bb\in\Br_X,\\[6pt]
0,&\text{otherwise}.
\end{cases}
\end{align*}
\end{prop}

We prove the proposition by separating the contributions of the
boundary components, as in the regularization of height integrals
in \cite[Section 4]{CLT}. We keep the individual height variables
and work directly with measures. In $\mathbf{(H)}$ and
$\mathbf{(G)}$ all local calculations of first
contacts take place on smooth opens of the geometric divisors,
away from the other branches. The omitted loci have codimension
at least two in the smooth ambient variety. At good places,
reduction into them has mass $O(q_v^{-2})$, as proved below.
These bounds are summable, and Corollary~\ref{coro:delete}
will make them uniform on translated boxes. At the finitely
many other places we use the full local measures. This also
applies in Part~III, where the extra local factor at good places
is bounded by one. Only the logarithmic differential in
Section~\ref{sect:transverse} requires normal crossings.

\subsection*{Reduction at finite places}
Fix a finite set $S$ containing $S_\infty$. Enlarging $S$ as
necessary, take smooth models $\cG$, $\cX$, $\cU$ of $\bG$, $X$, $U$
over the ring of $S$-integers, with $\cX$ projective, $\cU$ open
in $\cX$, and with the given action, homogeneous structure and
metrizations. Write $U(\mo_v)=\cU(\mo_v)$ and similarly for $\bG$.
We include in $S$ the places ramified in $F/\Q$ and in a fixed
splitting field for the geometric components and lattices.

For each $j$ view the residue $\partial_j\bb$ on the chosen
component $D_{\bar{j}}$ over $F_j$. On a smooth dense open it is a finite cyclic character.
Let $\cJ_{\bb}\subset\cJ$ consist of the $j$ for which this character
is geometrically trivial. For $j\in\cJ_{\bb}$ it comes from a finite
order character of $F_j$. Denote by $\chi_j$ the corresponding ray
class character, with reciprocity normalized to give the local
phase at a transversal intersection. Thus $\chi_j=1$ precisely
when $\partial_j\bb=0$.

Write $e_j$ for the coordinate vectors of $\R^{\mathsf{r}}$ and $\delta_x$ for
unit mass at $x$. We use $\|\cdot\|_{\rm TV}$ for the total variation
norm of a finite complex measure.

\begin{lemm}
\label{lemm:local}
For $v\notin S$ and $q=q_v$ we have
\begin{equation}
\label{eqn:integral}
\nu_v(U(\mo_v))=1+O(q^{-2}).
\end{equation}
The measure $m_{\bb,v}:=(u_v)_*(e_{\bb,v}\nu_v)$ satisfies
\begin{equation}
\label{eqn:contact}
m_{\bb,v}=\delta_0+
\sum_{j\in\cJ_{\bb}}\ \sum_{\substack{\mq\mid v\ {\rm in}\ F_j\\ \Nm(\mq)=q}}
\frac{\chi_j(\mq)}{q}\,\delta_{(\log(q))e_j}+\varepsilon_{\bb,v},
\, \|\varepsilon_{\bb,v}\|_{\rm TV}\ll q^{-3/2}.
\end{equation}
\end{lemm}

\begin{proof}
{\em Step 1. Integral points.}
Lang's theorem and smooth reduction give
$$
\omega_{H,v}(U(\mo_v))=q^{-\dim(X)}\,
             \frac{\#\bG(\bk_v)}{\#\bH(\bk_v)} .
$$
For a connected linear group $\bG'$ over $\bk_v$ its order divided
by $q$ to the power of its dimension is
$$
1-q^{-1}\tr({\rm Fr}_v\mid\Xstar(\bG')\otimes\Q)+O(q^{-2}).
$$
Indeed, the unipotent radical contributes just its dimensional
power of $q$. For the reductive quotient use a rational Borel subgroup.
The codimension-one Bruhat cells of the flag variety cancel the
contribution of the simple roots in the character lattice of a
maximal torus. The remaining term in the quotient of orders is
canceled by $\la_v(P_U)^{-1}$. This proves \eqref{eqn:integral}.
The phase is one at integral points, since $\bb$ extends over $\cU$
after enlarging $S$.

\medskip\no{\em Step 2. First contacts.}
On each geometric boundary divisor keep a smooth dense open disjoint
from the other divisors, where all the residue characters are defined.
The omitted part of the boundary, including any components of higher
codimension, has codimension at least two in $X$. Reduction into it
has mass $O(q^{-2})$. On the remaining part, a rational reduction
lies on a Frobenius invariant branch. Such branches over $D_j$
correspond to the primes $\mq$ of $F_j$ of norm $q$ above $v$.
In local parameters a fraction $1-q^{-1}$ of the lifts have order
one in the normal parameter. The total mass of lifts of higher order
is $O(q^{-2})$. For lifts of order one we have $u_v=(\log(q))e_j$.

\medskip\no{\em Step 3. The phase.}
At such a lift, the phase is the value of the residue character on
Frobenius at the reduction. To see this, invert the order of $\bb$
in the model and extend its residue to the chosen smooth open,
enlarging $S$ as needed. In the henselian local ring at the
reduction, lift this character from the divisor to the ambient
ring. Indeed, both rings are henselian with the same residue field,
so their categories of finite \'etale covers are equivalent.
Subtract the cyclic class of the lifted character and a local
equation of the divisor, with the sign fixed by our residue
convention. The difference has zero residue there and is
unramified at all other height-one primes, including the vertical
prime since $\bb$ extends over $\cU$. Purity for the regular
local ring extends the difference over it \cite[Chapter~3]{CTS}.
Its evaluation belongs to $\Br(\mo_v)=0$. The equation has order
one on the lift, giving the asserted phase by local reciprocity. For $j\in\cJ_{\bb}$ the value
is $\chi_j(\mq)$, since the completion of $F_j$ at a degree-one
prime above $v\notin S$ is $F_v$.
The branch has $q^{n-1}+O(q^{n-3/2})$ points, $n=\dim(X)$, by
Lang--Weil \cite{GL,LW}. Each residue class has coordinate measure
$q^{-n}$ and $\la_v(P_U)^{-1}=1+O(q^{-1})$.

\medskip\no{\em Step 4. Geometrically nontrivial characters.}
For the other branches, let $C_0\ne0$ be the geometric image of the
residue character in a cyclic group $C$. The Frobenius values lie
in one coset of $C_0$. To count points with a prescribed value in
this coset, twist the corresponding $C$-torsor by the negative of
that value. Its $\#(C/C_0)$ geometric components are then defined
over $\bk_v$, and each point with the prescribed value has $\#C$
rational lifts. Lang--Weil gives
$$
q^{n-1}/\#C_0+O(q^{n-3/2})
$$
points of each value. The constants are uniform. Indeed, one may
choose a locally closed embedding of the torsor into projective
space, take the product over its $C$-translates, and use the Segre
embedding. The action then permutes tensor factors linearly.
For each twist, the ambient vector space descends by ordinary
linear descent. Over the algebraic closure, the component closures
and the deleted loci have the same degrees as before twisting.
Spreading out these finitely many data gives uniform bounds on
the degrees, and the deleted loci have smaller dimension. Thus,
\cite[Theorem~11.1]{GL} applies with a common constant. The sum of the phases over the
coset vanishes. This proves \eqref{eqn:contact}.
\end{proof}

For $\bb=0$, taking total masses in \eqref{eqn:contact} gives
$$
\la_v\Big(\bigoplus_{\bar{j}\in\bar{\cJ}}\Z D_{\bar{j}}\Big)^{-1}\nu_v(U(F_v))=1+O(q_v^{-3/2}).
$$
Together with \eqref{eqn:integral} and \eqref{eqn:artin} this proves
convergence in \eqref{eqn:peyre} and \eqref{eqn:nu}.

\subsection*{First contacts and twisted volumes}
We separate the passage from local first contacts to global
volumes. We will use it for unipotent groups in
Section~\ref{sect:averages}, for torus characters in
Section~\ref{sect:torus} and for the critical divisors of
Section~\ref{sect:bigbundles}. Fix $I'\subseteq I\subseteq\cJ$.
For $j\in I'$ let $\chi_j$ be a unitary Hecke character of $F_j$,
unramified outside the places above $S$ and trivial on the
positive diagonal at infinity. We evaluate $\chi_j(\mq)$ on
an idele with a uniformizer at $\mq$ and $1$ elsewhere, and extend
multiplicatively. Write $\rho_{F'}=\Res_{s=1}(\zeta_{F'}(s))$ and
$\zeta_{F_j,v}(1)=\prod_{\mq\mid v}(1-\Nm(\mq)^{-1})^{-1}$
at finite places, with value one at infinity.

On a restricted product $Y=\prod'_v Y_v$ take finite positive
local measures $\mu_v$, measurable maps $u_v:Y_v\ra\R^I$ and
measurable phases $\xi_v$ of absolute value one. For $v\notin S$
suppose $u_v\ge0$ coordinatewise and, on the reference set
$Y_v^0$, $u_v=0$ and $\xi_v=1$. Assume
$\mu_v(Y_v^0)>0$ and $\mu_v(Y_v^0)=1+O(q_v^{-1-\eps})$ with $0<\eps\le1$.
Put $\mu=\prod_v\mu_v$, $u=\sum_vu_v$ and $\xi=\prod_v\xi_v$.

\begin{lemm}[Twisted volumes in boxes]
\label{lemm:ideals}
Suppose that for $v\notin S$, writing $q=q_v$, we have
$$
 m_v:=(u_v)_*(\xi_v\mu_v)
 =\delta_0+\sum_{j\in I'}\sum_{\substack{\mq\mid v\ {\rm in}\ F_j\\
                              \Nm(\mq)=q}}
   \frac{\chi_j(\mq)}q\,\delta_{(\log(q))e_j}
   +O_{\rm TV}(q^{-1-\eps}),
$$
and that the untwisted measures $(u_v)_*\mu_v$ satisfy the
same estimate with $I'=I$ and all $\chi_j=1$.
Then $u_*\mu$ has uniformly bounded mass on translates of every
bounded box. For $\psi\in\sC_c(\R^I)$ and $\phi=\prod_v\phi_v$
with bounded measurable factors equal to one outside $S$, put
$$
 \cI_t=\int_Y\phi\,\xi\,\psi(u-t)\,d\mu .
$$
As all $t_j\ra+\infty$ for $j\in I$, we have $\cI_t\ra0$
if $I'\ne I$ or some $\chi_j\ne1$. Otherwise
$$
 \cI_t\longrightarrow
 \Big(\prod_{j\in I}\rho_{F_j}\Big)
 \prod_v\left(\frac{\int_{Y_v}\phi_v\xi_v\,d\mu_v}
                        {\prod_{j\in I}\zeta_{F_j,v}(1)}\right)
 \int_{\R^I}\psi(w)\,dw .
$$
\end{lemm}
\begin{proof}
{\em Step 1. Sums over ideals.}
For $j\in I'$ put
\begin{equation}
\label{eqn:ideals}
 \mu_{j,S}=\sum_{(\ma,S)=1}\frac{\chi_j(\ma)}{\Nm(\ma)}
                          \delta_{\log(\Nm(\ma))},
\end{equation}
summing over nonzero integral ideals of $F_j$ prime to $S$.
For $j\in I\setminus I'$ put $\mu_{j,S}=\delta_0$.
\notetarget{idealresidue}
Write $\rho_{j,S}=\rho_{F_j}\prod_{v\in S}\zeta_{F_j,v}(1)^{-1}$.
For $\chi_j=1$ the number of ideals prime to $S$ of norm
at most $x$ is $\rho_{j,S}x+o(x)$ by \cite[Theorem~1]{GRS}, or
directly over $\Q$. This bounds the
variation of every $\mu_{j,S}$ on unit intervals uniformly.
For $\chi_j\ne1$ the corresponding sum is $o(x)$ by
Lemma~\ref{lemm:unitary} below. For finite order characters
this also follows by summing the common main term for narrow
ray classes in \cite[Theorem~1]{GRS} against the character. Partial summation on
$e^{t+a}<\Nm(\ma)\le e^{t+b}$ and approximation by step functions
give, for $\psi_j\in\sC_c(\R)$,
$$
 \lim_{t\ra+\infty}\int_\R\psi_j(u-t)\,d\mu_{j,S}(u)=
 \begin{cases}
 \rho_{j,S}\int_\R\psi_j(w)\,dw,& j\in I',\ \chi_j=1,\\
 0,&\text{otherwise}.
 \end{cases}
$$

\medskip\no{\em Step 2. Regularization.}
For $v\notin S$ put
$$
 \theta_v=\bigast_{j\in I'}\ \bigast_{\mq\mid v\ {\rm in}\ F_j}
 \left(\delta_0-\frac{\chi_j(\mq)}{\Nm(\mq)}
             \delta_{(\log(\Nm(\mq)))e_j}\right).
$$
The terms of order $q_v^{-1}$ in $m_v*\theta_v$ cancel.
Primes of higher residue degree and products of two first order
terms contribute $O(q_v^{-2})$ in variation. Thus
$\|m_v*\theta_v-\delta_0\|_{\rm TV}\ll q_v^{-1-\eps}$, and
$\mu_{\rm reg}^S=\bigast_{v\notin S}(m_v*\theta_v)$ converges
in total variation to a finite measure on the nonnegative orthant.
On the restricted product outside $S$ we obtain
\begin{equation}
\label{eqn:convolution}
 \left(\sum_{v\notin S}u_v\right)_*
 \left(\prod_{v\notin S}\xi_v\mu_v\right)
 =\mu_{\rm reg}^S*\Big(\bigotimes_{j\in I}\mu_{j,S}\Big) .
\end{equation}
Indeed for finitely many places the inverse of each elementary
factor of $\theta_v$ is a geometric series for convolution.
Their product gives the sums \eqref{eqn:ideals} restricted to
ideals supported above those places. On bounded sets these
sums stabilize. Since both factors are supported on the
nonnegative orthant, convergence in total variation of the first
factor gives convergence on bounded sets. The product of the
masses of the remaining reference sets tends to one.
Exhaustion first gives local finiteness and the identity for
the untwisted measure, then the general identity by domination.

\medskip\no{\em Step 3. Translated limits.}
By Step~1 the tensor product has uniformly bounded variation on
translates of fixed boxes. Its translated limit follows first for
product tests and then by uniform approximation on boxes. Convolution with
a finite measure preserves the bound and multiplies the limit by
the total mass of that measure, by dominated convergence. Apply
this to $\mu_{\rm reg}^S$ and to the finitely many measures
$(u_v)_*(\phi_v\xi_v\mu_v)$ at $v\in S$. This gives the box
bound in the untwisted case and the asserted vanishing.
When $I'=I$ and all $\chi_j=1$, the mass of $\theta_v$ is
$\prod_{j\in I}\zeta_{F_j,v}(1)^{-1}$. Multiplying the masses
and the $\rho_{j,S}$ gives the formula, including the case
$I=\emptyset$ with mass one on $\R^0$.
\end{proof}

\begin{proof}[Proof of Proposition~\ref{prop:volume}]
Apply Lemma~\ref{lemm:ideals} with $I=\cJ$, $I'=\cJ_{\bb}$,
$\mu_v=\nu_v$ and $\xi_v=e_{\bb,v}$, using
Lemma~\ref{lemm:local} for $\bb$ and for zero. The reference
sets are $U(\mo_v)$, where $u_v=0$ and $e_{\bb,v}=1$.
The ray class characters are trivial on the positive diagonal. This gives
\eqref{eqn:bound}. For a product test enlarge $S$ to contain
its places. The limit vanishes if any residue is nonzero.
By purity \cite[Chapter~3]{CTS} the remaining classes are
exactly $\Br_X$. For such a class enlarge $S$ so that $\bb$
extends to $\cX$, hence $e_{\bb,v}=1$ outside $S$. Inserting
the global factor $\rho_{P_U}$, the limit is the one asserted
by \eqref{eqn:artin} and \eqref{eqn:peyre}. Conclude by density
of finite sums of product functions in $\sC(X(\A))$ and
\eqref{eqn:bound}.
\end{proof}

\begin{coro}
\label{coro:delete}
For a bounded box $\BBox$, $v\notin S$, and a measurable set
$\Omega_v\subset U(F_v)$ we have
\begin{equation}
\label{eqn:delete}
\nu(\{y\mid u(y)\in t+\BBox,\ y_v\in \Omega_v\})\ll_{\BBox} \nu_v(\Omega_v),
\end{equation}
uniformly in $v$ and $t$. For $v\in S$, the same estimate holds
with a constant depending on $v$.
\end{coro}
\begin{proof}
First bound the mass of a translated box in the product with $v$
omitted. Inserting $U(\mo_v)$ at $v$ leaves the center unchanged,
and its mass is bounded below by \eqref{eqn:integral}. Thus,
\eqref{eqn:bound} applies uniformly. Integrate this bound over $\Omega_v$
with the center shifted by $-u_v(y_v)$. At a fixed remaining place
insert a compact subset of positive mass with bounded $u_v$ and
enlarge the box by a fixed amount.
\end{proof}

In particular, in any translate of $\BBox$ the mass of points
nonintegral at a given good place $v$ is $O_{\BBox}(q_v^{-1})$.
For a fixed closed subset of codimension at least two in $X$, the
mass of points reducing into it at $v$ is $O_{\BBox}(q_v^{-2})$,
which is summable over $v$.

\section{From translated boxes to anticanonical heights}
\label{sect:criterion}

For $t\in\dualspace$ we estimate the weighted sum
\begin{equation}
\label{eqn:translated}
 \sum_{x\in U(F)}\!\frac{\phi(x)}{H(x)}\psi(\bh(x)-t)
 \longrightarrow
 \beta(X)\!\!\int_{\BM{X}}\!\!\!\!\!\phi\,d\omega_H
             \int_{\dualspace}\!\!\psi(w)\,dw .
\end{equation}
Here $\phi$ and $\psi$ are as in \eqref{eqn:translatecount},
$t=\log(B)u$ varies in the ranges specified there, and $dw$
is the lattice measure $dt$ in the variable $w$. Replacing
$\psi(w)$ by $e^{\kappa(w)}\psi(w)$ gives
\eqref{eqn:translatecount} with integration over $\BM{X}$, since
$$
 \frac{e^{\kappa(\bh(x)-t)}}{H(x)}=e^{-\kappa(t)}=B^{-\kappa(u)}.
$$
We prove that  
$$
\BM{X}=\clX
$$ 
at the end of this section.

\notetarget{transport}
We first consider $\mathbf{(H)}$ and $\mathbf{(G)}$.
In $\mathbf{(S)}$, the analogous comparison is proved directly in
Part~II. For a basis bundle $L$ as in Proposition~\ref{prop:pic}
with induced metric, choose $0\ne e_{x,L}\in L_x(F)$ above
$x\in U(F)$. The linearization gives a transported height
$$
\langle L,\bh_k(x)\rangle:=-\sum_v\log(\|e_{x,L}\cdot k_v\|_v),
\qquad k\in\bG(\A).
$$
Thus, 
$$
\bh_1(x)=\bh(x), \quad 
\bh_{\gamma k}(x)=\bh_k(x\cdot\gamma)\quad \text{ for } \gamma\in\bG(F),
$$
by the product formula. Its boundary coordinates are $u(x\cdot k)$.
In $\mathbf{(G)}$ we have $\bh_k(x)=u(xk)$.

\begin{lemm}
\label{lemm:variation}
Uniformly in $x\in U(F)$ and $g\in\bG(\A)$ we have
\begin{equation}
\label{eqn:continuity}
\|\bh_{gk}(x)-\bh_g(x)\|\ra0,\qquad k\ra1 .
\end{equation}
The difference is bounded for $k$ in a fixed compact set.
\end{lemm}
\begin{proof}
The ratio of a translated norm to the original norm is a positive
continuous function on $X(F_v)\times\bG(F_v)$. At almost every
place it is one on $X(F_v)\times\bG(\mo_v)$. Apply compactness at
the remaining places and add the logarithms. The same argument
applies to the ratios of local anticanonical heights.
\end{proof}

\subsection*{Smoothing}
\notetarget{smooth}
For $\phi\in\sC(X(\A))$ and $\psi\in\sC_c(\dualspace)$ put
\begin{align*}
\cS_t(k)&:=\sum_{x\in U(F)}e^{-\kappa(\bh_k(x))}
                  \phi(x\cdot k)\psi(\bh_k(x)-t),\\
\cS_{t,\bump}&:=\int_{\bG(\A)}\cS_t(k)\bump(k)\,dk ,\qquad
\Psi_\bump(g):=\sum_{\gamma\in\bG(F)}\bump(\gamma g).
\end{align*}
Here $\bump$ is nonnegative, continuous, compactly supported, of
integral one for Tamagawa measure, and invariant on the right by a
compact open subgroup at the finite places. This last property
will be called finite right level. The sum defining $\cS_t$ is
locally finite by Lemma~\ref{lemm:variation} and Northcott's
theorem. It is left invariant under $\bG(F)$. Hence
$$
 \cS_{t,\bump}=\int_{[\bG]}\cS_t(g)\Psi_\bump(g)\,dg,\qquad
 \int_{[\bG]}\Psi_\bump(g)\,dg=1.
$$
In $\mathbf{(G)}$, changing variables to $g=xk$ in each summand
gives the useful identity
\begin{equation}
\label{eqn:groupaverage}
 \cS_{t,\bump}=\int_{\bG(\A)}
       \Psi_\bump(g)\phi(g)\psi(u(g)-t)\,d\nu(g).
\end{equation}
For $\mathbf{(H)}$ the analogous formula is \eqref{eqn:smoothed}.

\subsection*{The comparison measure}
Let $i_U$ be the lattice index in \eqref{eqn:index} and 
\begin{align}
\label{eqn:comparisonmeasure}
 \cS_t^{\rm ad}(\phi,\psi)&:=
 \frac{\beta(X)}{i_U}
 \int_{U(\A)\cap\BM{X}}
       \phi(y)\psi_D(u(y)-t_D)\,d\nu(y),\\
 \psi_D(w)&:=\int_{\R^{\mathsf{s}}}\psi(w,a)\,da .\notag
\end{align}
In $\mathbf{(G)}$, the dual Picard lattice has covolume $i_\bG=i_U$,
in boundary coordinates, so 
$$
dt=i_\bG^{-1}\prod_j dt_j.
$$
For the surviving characters $\cA_X$ of
Section~\ref{sect:characters}, \eqref{eqn:tamagawa} gives
$$
 \frac{\#\cA_X}{\tau(\bG)}
   =\frac{\beta(X)/s_\bG}{i_\bG/s_\bG}
   =\frac{\beta(X)}{i_\bG}.
$$
This accounts for the index in \eqref{eqn:comparisonmeasure}.
Translation by $t_U$ preserves $da$. These integrals are uniformly
bounded by \eqref{eqn:bound}. As $t_j\ra+\infty$ for $1\le j\le\mathsf{r}$ we have
\begin{equation}
\label{eqn:meanlimit}
 \cS_t^{\rm ad}(\phi,\psi)\ \longrightarrow\
 \beta(X)\int_{\BM{X}}\phi\,d\omega_H
             \int_{\dualspace}\psi(w)\,dw .
\end{equation}
Indeed, insert \eqref{eqn:brauer} into \eqref{eqn:comparisonmeasure}
and apply Proposition~\ref{prop:volume} to each unramified class.
The factor $1/i_U$ converts the product of coordinate measures
to $dw$ by \eqref{eqn:lattice}.

The limit \eqref{eqn:meanlimit} holds irrespective of the other
inequalities defining $\Eff(X)^\vee$. It is the comparison of $\cS_{t,\bump}$
with $\cS_t^{\rm ad}(\phi,\psi)$ that restricts the directions of rational
points.

\begin{lemm}
\label{lemm:boxupper}
Suppose that for one fixed $\bump$ as above the sums
$\cS_{t,\bump}$ with $\phi=1$ are bounded uniformly in $t$ for
all nonnegative $\psi\in\sC_c(\dualspace)$. Then for every bounded box
$\BBox$ one has
\begin{equation}
\label{eqn:upper}
 \sup_t\left(\sum_{\substack{x\in U(F)\\ \bh(x)\in t+\BBox}}
             H(x)^{-1}\right)<\infty .
\end{equation}
In particular, in {\rm $\mathbf{(G)}$}, we have 
\eqref{eqn:upper} and 
$$
N(B)\ll B\log(B)^{\mathsf{b}-1}, \quad B\ge2.
$$
\end{lemm}

\begin{proof}
Take $\psi$ equal to one on the enlargement of $\BBox$ given by
Lemma~\ref{lemm:variation} for the support of $\bump$.
Each indicated point contributes $\gg_\bump H(x)^{-1}$ to the
smoothed sum. In $\mathbf{(G)}$ the hypothesis follows
from \eqref{eqn:groupaverage}, \eqref{eqn:bound}, and boundedness
of $\Psi_\bump$. In this case, every $u_j$ is bounded below and
$\kappa_j>0$. For $m\in\Z$ the slab $m\le\log(H)<m+1$ meets
$O((1+|m|)^{\mathsf{b}-1})$ unit boxes in the allowed orthant, by
projecting away one coordinate. Multiply the bound per box by
$e^{m+1}$ and sum from the fixed lower bound to $\log(B)$.
\end{proof}

\begin{prop}
\label{prop:criterion}
Consider {\rm $\mathbf{(H)}$} or
{\rm $\mathbf{(G)}$}. Fix nonzero generators $L_i$ of $\Eff(X)$.
For smooth metrics on the basis bundles and every $\bump$ as
above supported sufficiently close to the identity suppose that
\begin{enumerate}
\item for $\phi=1$ and each nonnegative $\psi$ one has
$\sup_t(\cS_{t,\bump})<\infty$,
\item for each $\phi,\psi$ one has
\begin{equation}
\label{eqn:target}
 \cS_{t,\bump}=\cS_t^{\rm ad}(\phi,\psi)+o(1)
\end{equation}
uniformly as $\min_i(\langle L_i,t\rangle)\ra\infty$ in
{\rm $\mathbf{(H)}$}, and uniformly for
$t=\log(B)u$ with $u$ in any fixed compact subset of the
interior of $\Eff(X)^\vee$ as $B\ra\infty$ in $\mathbf{(G)}$.
\end{enumerate}
Then the conclusions of Theorems~\ref{thm:main} and~\ref{thm:equi}
hold for continuous adelic metrics.
\end{prop}

A smooth metric is smooth at infinity and locally constant in
local frames at finite places. The finite generating sets are
given in Section~\ref{sect:geom} and Theorem~\ref{thm:cone}.
Since $L$ is a nonnegative linear combination of the $L_i$,
divergence of $\min_i(\langle L_i,t\rangle)$ is equivalent to
$\langle L,t\rangle\ra+\infty$ for every nonzero $L\in\Eff(X)$.

\begin{proof}[Proof of the translated limit]
All $t_j$ tend to infinity in these ranges. Thus
\eqref{eqn:meanlimit} and \eqref{eqn:target} give the limit of
$\cS_{t,\bump}$. Lemma~\ref{lemm:boxupper} gives \eqref{eqn:upper}.

Let the support of $\bump$ shrink to the identity. For fixed
$\phi,\psi$, the difference $\cS_{t,\bump}-\cS_t(1)$ tends uniformly to
zero. Indeed, on a fixed enlargement of the support of $\psi$ use
\eqref{eqn:continuity}, uniform continuity of the tests and
\eqref{eqn:upper}. This proves the translated limit for smooth metrics.

Finally, the log ratios of any given continuous metrics to fixed
smooth metrics are continuous on the compact adelic space, with
only finitely many nonzero local terms. Thus, the new height vector
is $\bh(x)+\mathbf m(x)$ for a continuous $\mathbf m:X(\A)\ra\dualspace$. The bound
\eqref{eqn:upper} persists, with an enlarged box. For the limiting
formula apply the smooth result to
$$
 (x,w)\mapsto\phi(x)e^{-\kappa(\mathbf m(x))}\psi(w+\mathbf m(x)),
$$
approximating on a fixed compact set by sums of product tests.
Translation invariance of $dw$ removes $\mathbf m(x)$ from the second
factor. The first factor changes $d\omega_H$ by precisely
the ratio of the anticanonical norms. This proves
\eqref{eqn:translated} for continuous metrics.
\end{proof}

\subsection*{The anticanonical height}
\begin{proof}[Proof of the second limit and conclusion]
Put
$$
 \mu=\sum_{x\in U(F)}\frac{\delta_{(x,\bh(x))}}{H(x)},\qquad
 d\mu_X=\beta(X)\one_{\BM{X}}\,d\omega_H .
$$
For $B>1$ put $z=\kappa(t)-\log(B)$ and consider the map
$$
 \pi_B(x,t)=\left(x,\frac{t}{\log(B)},z\right).
$$
We first prove vague convergence on
$X(\A)\times\dualspace\times\R$,
\begin{equation}
\label{eqn:slice}
 \log(B)^{1-\mathsf{b}}(\pi_B)_*\mu
   \ \longrightarrow\
   d\mu_X\otimes\left.\frac{dt}{d\kappa}\right|_{\Sigma_X}
          \otimes dz,\qquad B\ra\infty .
\end{equation}

Fix $t_*$ with $\kappa(t_*)=1$ and put $V_\kappa=\ker(\kappa)$.
Write $t=t'+\kappa(t)t_*$ and give $V_\kappa$ the measure $dv$
for which $dt=dv\,d\kappa$. Translation by $t_*$ carries $dv$
to the measure $dt/d\kappa$ of the introduction. Indeed, in the
coordinates $t=\kappa(t)(t_*+v)$, with $\kappa(t)>0$, we have
$$
 dt=\kappa(t)^{\mathsf{b}-1}\,d\kappa\,dv.
$$
\notetarget{onetest}
Fix $\phi\in\sC(X(\A))$, $\psi\in\sC_c(\dualspace)$ and
$\psi_0\in\sC_c(\R)$. Take a nonnegative $\rho\in\sC_c(V_\kappa)$ of
integral one. For $v\in V_\kappa$ put
$$
 I_B(v)=\int\phi(x)\psi_0(\kappa(t)-\log(B))\,
                 \rho(t'-\log(B)v)\,d\mu(x,t).
$$
The test in this integral is translated by $\log(B)(t_*+v)$.
For $t_*+v$ in the relative interior of $\Sigma_X$,
\eqref{eqn:translated} gives
$$
 I_B(v)\longrightarrow\int\phi\,d\mu_X\int_\R\psi_0(z)\,dz .
$$
Outside $\Sigma_X$, the integral eventually vanishes by
\eqref{eqn:support}. The relative boundary has measure zero.
By \eqref{eqn:upper} the integrals are bounded uniformly in
$v$ and $B$, also with absolute values inside.

On the support of the integrand,
$$
t/\log(B)=t_*+v+O(1/\log(B)).
$$
Both $t/\log(B)$ and $v$ stay
in fixed compact sets for $B\ge2$ by \eqref{eqn:support} and
compactness of $\Sigma_X$. Since
$$
 \int_{V_\kappa}\rho(t'-\log(B)v)\,dv=\log(B)^{1-\mathsf{b}},
$$
uniform continuity on these sets gives
\begin{align*}
 &\log(B)^{1-\mathsf{b}}\int\phi(x)\psi\left(\frac{t}{\log(B)}\right)
                      \psi_0(\kappa(t)-\log(B))\,d\mu(x,t)\\
 &\hspace{16mm}=\int_{V_\kappa} \psi(t_*+v) I_B(v)\,dv+o(1).
\end{align*}
Dominated convergence proves \eqref{eqn:slice} for product
tests. Positive cutoffs bound the masses of compact sets, so
approximation gives the assertion. This includes $\mathsf{b}=1$, when
$\rho(0)$ is the reciprocal of the mass of $V_\kappa=\{0\}$.

To obtain \eqref{eqn:angular}, integrate
$$
\phi(x)\psi(t)e^z\one_{\{z\le0\}}
$$ 
against the measures in
\eqref{eqn:slice}. Indeed, 
$$
z=\log(H(x))-\log(B), \quad \text{ and } \quad 
e^z/H(x)=1/B.
$$
For $z\le0$ the variable $t$ stays in a fixed
compact set even if $\psi$ has noncompact support. In fact,
\eqref{eqn:support} gives
$$
 \bh(x)=t_0+c,\qquad c\in\Eff(X)^\vee,\qquad
 0\le\kappa(c)\le\log(B)-\kappa(t_0).
$$
Fix $T>0$. On $-T\le z\le0$ both endpoints have limiting measure
zero. For $z<-T$ divide the range into unit intervals. Each corresponding
slab in $t_0+\Eff(X)^\vee$ meets $O(\log(B)^{\mathsf{b}-1})$ unit boxes
for $B\ge2$, by projection along $t_*$ onto $V_\kappa$.
Thus \eqref{eqn:upper} bounds the normalized tail by
$O(e^{-T})$. Since $\int_{-\infty}^0 e^z\,dz=1$, this proves
\eqref{eqn:angular} with $\BM{X}$ in place of $\clX$.

By reciprocity and continuity,
$$
\overline{U(F)}\subseteq\clX\subseteq\BM{X}.
$$
The last set is
open and closed by finiteness of $\Br_X$. Every neighborhood
of a point of it supports a continuous nonnegative test with
positive integral over it, by full support of \eqref{eqn:peyre}.
Taking $\psi=1$ shows that this neighborhood meets $U(F)$, which
proves both equalities. Taking also $\phi=1$ proves
Theorem~\ref{thm:main}, including positivity since $U(F)\ne\emptyset$.
This argument for the closure is independent of weak
approximation theorems. For the Brauer obstruction in this
setting see \cite{Sansuc,BorWA}.
\end{proof}

The same argument applies to $\psi=\one_\Omega$ if
$\vol(\partial\Omega\cap\Sigma_X)=0$. The passage from
\eqref{eqn:translated} to \eqref{eqn:angular} and the assertion
about the closure used only \eqref{eqn:support} and
\eqref{eqn:upper} in addition to the translated limit. We will
apply this argument also in $\mathbf{(S)}$.

\paperpart{Solvable groups}

\section{The lower central series}
\label{sect:reps}

\notetarget{radical}
In $\mathbf{(S)}$ the Levi decomposition over $F$ gives
$\bG=\bT\ltimes\bN$, with $\bT$ a maximal torus defined over $F$
and $\bN$ the unipotent radical. Indeed, a connected solvable reductive
group is a torus. For $g=an$ we
first sum over $a\in\bT(F)$ and integrate over $n\in\bN(\A)$.
To replace this integral by a sum over $\bN(F)$ we study the
distribution of $[n]$ in $[\bN]$.

Let $\bN$ be any unipotent group over $F$, with Lie algebra $\mn$.
The maps $\exp$ and $\log$ identify $\mn$ and $\bN$ as varieties.
Closed subgroups are connected and correspond to Lie subalgebras
\cite[Section~2.11]{ST}. In exponential coordinates Haar measure
is the product of the self-dual measures of
Section~\ref{sect:measures}, since translations are triangular
with diagonal entries one in a basis adapted to a central series.
Successive central fibers $\A/F$ give compactness and volume one
for $[\bN]=\bN(F)\ba\bN(\A)$.

\notetarget{filtration}
Put
$$
 \mn_1=\mn,\qquad \mn_{k+1}=[\mn,\mn_k],\qquad
 \bN_k=\exp(\mn_k),\qquad \bC_k=\bN_k/\bN_{k+1}.
$$
The vector group $\bC_k$ is central in $\bN/\bN_{k+1}$.
On $\bN_{k+1}(\A)$-invariant functions on $[\bN]$ the action of
$\bN_k(\A)$ factors through $[\bC_k]$, since rational elements
of $\bN_k$ can be moved to the left modulo $\bN_{k+1}(\A)$.

\notetarget{centralchar}
Write $\sL^p(Y,\mu)$ for the usual Lebesgue space, omitting $\mu$
when understood.\notetarget{lp} On $\sC([\bN])$ we use the
$\sL^2$-norm and right translation
$$
 (R_z\Phi)(x)=\Phi(x\cdot z),\qquad x\in[\bN],\quad z\in\bN(\A).
$$
Write $\vartheta=\prod_v\vartheta_v$ for the standard additive
character of $\A/F$. Since the dual of $\A/F$ is $F$, each
Fourier component $\Phi$ for the action of $[\bC_k]$ satisfies
\begin{equation}
\label{eqn:centralchar}
 R_z\Phi=\vartheta(\ell(\log(z)))\Phi,\qquad
 z\in\bN_k(\A),\quad \ell\in(\mn_k/\mn_{k+1})^*(F).
\end{equation}
Here $\ell$ acts on $\log(z)$ modulo $\mn_{k+1}$. All right
translates of $\Phi$ and their averages have the same central
character. Indeed, for $h\in\bN(\A)$,
$$
 R_zR_h\Phi=R_hR_{h^{-1}zh}\Phi
           =\vartheta(\ell(\log(z)))R_h\Phi ,
$$
since $h^{-1}zh\equiv z\bmod\bN_{k+1}(\A)$.

\begin{lemm}
\label{lemm:contraction}
Fix $\ell\ne0$ in \eqref{eqn:centralchar}. There is a nonzero
$F$-homomorphism $f:\bN\ra\ga$ such that at almost every finite
place $v$, for every $\bN(\mo_v)$-invariant $\Phi$ as in
\eqref{eqn:centralchar} and every positive measure $\lambda$
of mass one on $\bN(F_v)$,
$$
 \left\|\int R_g\Phi\,d\lambda(g)\right\|_2^2
 \le \|\Phi\|_2^2
 \begin{cases}
 \displaystyle\left|\int\vartheta_v(f(g))\,d\lambda(g)\right|^2,
       & k=1,\\[5pt]
 \displaystyle\sup_{u\in F_v}\big(\lambda(f^{-1}(u+\mo_v))\big),
       & k>1 .
 \end{cases}
$$
\end{lemm}

\begin{proof}
Embed $\bN(F_v)$ in $\bN(\A)$ at $v$. For $k=1$ the assertion
follows from \eqref{eqn:centralchar} with $f(g)=\ell(\log(g))$.
Suppose $k>1$.
Since $[\mn,\mn_{k-1}]=\mn_k$, choose $\xi\in\mn_{k-1}(F)$
such that
\begin{equation}
\label{eqn:bracket}
 f(g)=\ell([\log(g),\xi])
\end{equation}
is nonzero. This is a homomorphism since
$[\mn_2,\mn_{k-1}]\subseteq\mn_{k+1}$.
For $h=\exp(t\xi)$ we have
$$
 ghg^{-1}h^{-1}\equiv\exp(t[\log(g),\xi])
                  \pmod{\bN_{k+1}} ,
$$
as the bracket is central modulo $\mn_{k+1}$.

Outside finitely many places $\vartheta_v$ has conductor $\mo_v$
and $h\in\bN(\mo_v)$ for every $t\in\mo_v$. Since $R_h\Phi=\Phi$,
\eqref{eqn:centralchar} gives
$$
 R_g\Phi=R_{gh}\Phi=\vartheta_v(tf(g))R_hR_g\Phi .
$$
Taking the inner product with $\Phi$ shows that
$\langle R_g\Phi,\Phi\rangle=0$ unless $f(g)\in\mo_v$.
By unitarity,
$$
\langle R_g\Phi,R_{g'}\Phi\rangle
=\langle R_{(g')^{-1}g}\Phi,\Phi\rangle.
$$
Expanding the square and using additivity of $f$ bounds it by
$$
 \|\Phi\|_2^2\int\lambda\big(f^{-1}(f(g')+\mo_v)\big)\,d\lambda(g'),
$$
which proves the assertion.
\end{proof}

\section{Averages on a unipotent quotient}
\label{sect:averages}

The parameter $\jmath$ is the rational torus coordinate in
Section~\ref{sect:transverse}. It takes a single value for
unipotent groups and on each fiber in Section~\ref{sect:fibercount}.

\notetarget{average}
On $\cI\times\bN(\A)$, with $\cI$ countable, consider finite
positive measures
$$
 d\mu_i(\jmath,g)=W_i(\jmath,g)\,dg
$$
with counting measure in $\jmath$. For each $v$, let
$$
\mathsf y_v:\cI\times\bN(F_v)\ra Y_v
$$ 
be a measurable map to
a compact metrizable space with positive measure $\mu_v$ of mass one. Put
$$
 \mathsf y=\mathsf y(\jmath,g)=(\mathsf y_v(\jmath,g_v))_v,\quad
 Y=\prod_v Y_v,\qquad \mu=\prod_v\mu_v .
$$

\begin{prop}[Averaging on the compact quotient]
\label{prop:average}
Assume the following.
\begin{enumerate}
\item For some $\mathsf c\ge0$ and every continuous $\phi$ on
$Y$ depending on finitely many places,
\begin{equation}
\label{eqn:scalar}
 \int\phi(\mathsf y)\,d\mu_i\longrightarrow
             \mathsf c\int_Y\phi\,d\mu .
\end{equation}
\item For every nonzero $F$-homomorphism $f:\bN\ra\ga$ there
are clopen sets $\Omega_v\subset Y_v$ at finite places with
$q_v=p$ prime, satisfying {\rm(3)} and {\rm(4)} below, such that
$\sum_v\mu_v(\Omega_v)=\infty$.
\item For each $\jmath$ the slice
$$
 \widetilde\Omega_v(\jmath)=
 \{g_v\in\bN(F_v)\mid\mathsf y_v(\jmath,g_v)\in\Omega_v\}
$$
is compact open. With $\jmath$ and the other coordinates fixed,
$W_i$ is constant on this slice. There is a finite clopen
partition of $\Omega_v$ such that on the preimage of each
part the translated slice $g_v^{-1}\widetilde\Omega_v(\jmath)$
is fixed.
\item For normalized Haar measure $\lambda$ on any nonempty
slice, uniformly in $\jmath$,
\begin{equation}
\label{eqn:twoest}
 \sup_{u\in F_v}\big(\lambda(f^{-1}(u+\mo_v))\big)\ll_f p^{-1},
 \qquad
 \left|\int\vartheta_v(f(g))\,d\lambda(g)\right|\le\varrho_f<1 .
\end{equation}
\end{enumerate}
Then for $\Phi\in\sC([\bN])$ and $\phi\in\sC(Y)$,
$$
 \int\Phi([g])\phi(\mathsf y)\,d\mu_i\longrightarrow
 \mathsf c\int_{[\bN]}\Phi(x)\,dx\int_Y\phi\,d\mu .
$$
\end{prop}

\begin{proof}
{\em Step 1. Reduction to one central character.}
The masses tend to $\mathsf c$ by \eqref{eqn:scalar} with $\phi=1$,
so by uniform approximation we may take $\phi$ depending on
finitely many places. We argue by induction on $k$ for all such
$\phi$ and all $\Phi$ invariant under $\bN_{k+1}(\A)$. For
$k=0$ these $\Phi$ are constant and \eqref{eqn:scalar} applies.
For large $k$ there is no restriction on $\Phi$.

Let $k\ge1$. Averaging over small compact open subgroups of
$\bN(\A_\fin)$ approximates $\Phi$ uniformly and preserves
$\bN_{k+1}(\A)$-invariance by normality. Thus we may assume
$\Phi$ fixed by $\bN(\mo_v)$ at almost all finite places.
Convolution on $[\bC_k]$ with a continuous approximate identity
and uniform approximation of its kernels by trigonometric
polynomials reduce us to \eqref{eqn:centralchar}. These
convolutions preserve the level since $[\bC_k]$ acts centrally.
If $\ell=0$ then $\Phi$ is invariant under $\bN_k(\A)$, so
induction applies. For $\ell\ne0$ its mean vanishes by
translation invariance. We may assume $\|\Phi\|_2=1$.

\medskip\no{\em Step 2. Averaging over whole slices.}
Use {\rm(2)} for the $f$ of Lemma~\ref{lemm:contraction}.
Omit the places of $\phi$, the exceptional places in the lemma,
those where $\Phi$ is not fixed by $\bN(\mo_v)$ and finitely many
small primes. Fix a finite set $S_1$ of the remaining places.

\notetarget{operator}
For $v\in S_1$ define $\Pi_v(y_v)$ on each part of the partition
in {\rm(3)} by choosing any $(\jmath,g_v)$ mapping into it and setting
$$
 \Pi_v(y_v)=R_{g_v^{-1}}
     \int_{\widetilde\Omega_v(\jmath)}R_h\,d\lambda(h).
$$
This is the normalized average over
$g_v^{-1}\widetilde\Omega_v(\jmath)$, hence independent of the
choice. Put $\Pi_v(y_v)=0$ on parts with empty preimage and
$\Pi_v(y_v)=\Id$ outside $\Omega_v$.

For $y=(y_v)_v\in Y$ define a function on $[\bN]$ by
$$
 \Phi_{S_1}(\cdot,y)=\left(\prod_{v\in S_1}\Pi_v(y_v)\right)\Phi .
$$
For $y_v\in\Omega_v$, Lemma~\ref{lemm:contraction} and
\eqref{eqn:twoest} give a factor $\varrho<1$ in the $\sL^2$-norm,
uniformly in $v$ and the slice, since $R_{g_v^{-1}}$ is unitary.
Operators at distinct places commute. Each preserves
\eqref{eqn:centralchar} and invariance at the remaining places,
so successive application gives
$$
 \|\Phi_{S_1}(\cdot,y)\|_2\le
 \varrho^{\,\#\{v\in S_1\,\mid\,y_v\in\Omega_v\}} .
$$

We claim that
$$
 \int\Phi([g])\phi(\mathsf y)\,d\mu_i
 =\int\Phi_{S_1}([g],\mathsf y)\phi(\mathsf y)\,d\mu_i .
$$
Fix $\jmath$, the set of $v\in S_1$ with $\mathsf y_v\in\Omega_v$
and the coordinates outside this set. The remaining coordinates
range over a product of whole slices. At each such $v$ we may
use the actual pair $(\jmath,g_v)$ in the definition of $\Pi_v$.
Evaluating $R_{g_v^{-1}}R_h\Phi$ at $[g]$ replaces $g_v$ by $h$.
Thus the right hand side averages over this product, on which
$W_i$ and $\phi(\mathsf y)$ are constant. Fubini gives the claim.

\medskip\no{\em Step 3. Induction for the absolute square.}
Keep $y$ fixed and translate only $x\in[\bN]$. By
\eqref{eqn:centralchar}, for $z\in\bN_k(\A)$,
\begin{align*}
 \Phi_{S_1}(x\cdot z,y)&=\vartheta(\ell(\log(z)))\Phi_{S_1}(x,y),\\
 |\Phi_{S_1}(x\cdot z,y)|^2&=|\Phi_{S_1}(x,y)|^2 .
\end{align*}
We need no invariance of $g\mapsto\mathsf y(\jmath,g)$.

Now subdivide $Y$ into the finitely many clopen cylinders
$\Omega$ given by {\rm(3)} and the complements of the $\Omega_v$
for $v\in S_1$. On each cylinder $\Phi_{S_1}(\cdot,y)$ is a
fixed continuous function $\Phi_\Omega$, independent of $i$.
Thus
$$
 |\Phi_{S_1}(x,y)|^2|\phi(y)|^2
 =\sum_\Omega|\Phi_\Omega(x)|^2\one_\Omega(y)|\phi(y)|^2 .
$$
Each $|\Phi_\Omega|^2$ is $\bN_k(\A)$-invariant, as required at
$k-1$, and $\one_\Omega|\phi|^2$ is a continuous test on $Y$.
Apply Cauchy--Schwarz to the identity in Step~2. Since the
masses tend to $\mathsf c$, induction term by term gives
\begin{align*}
 &\limsup_i\left(\left|\int\Phi([g])\phi(\mathsf y)\,d\mu_i\right|^2\right)\\
 &\quad\le\mathsf c\lim_i\left(\int
       |\Phi_{S_1}([g],\mathsf y)|^2|\phi(\mathsf y)|^2\,d\mu_i\right)\\
 &\quad=\mathsf c^2\int_Y
       \|\Phi_{S_1}(\cdot,y)\|_2^2|\phi(y)|^2\,d\mu(y)\\
 &\quad\le\mathsf c^2\left(\int_Y|\phi|^2\,d\mu\right)
       \prod_{v\in S_1}\big(1-(1-\varrho^2)\mu_v(\Omega_v)\big).
\end{align*}
The last bound follows from Step~2 and the product measure,
since $\phi$ is independent of the coordinates in $S_1$.
We have kept $S_1$ fixed while passing to the limit in $i$.
Now let $S_1$ increase. The product tends to zero by {\rm(2)}.
\end{proof}

In our applications, the local coordinate on $\Omega_v$
determines $g_v$ continuously and the slice locally constantly.
Each compact open slice has an open left stabilizer, being a
finite union of sets $Kh$ with $K$ a compact open subgroup.
Thus the translated slice is locally constant on $\Omega_v$.
Compactness gives the finite clopen partition in {\rm(3)}.

\subsection*{First contacts}
Let $X$ be a smooth projective equivariant compactification of
$\bN$. We impose no condition on the boundary. By
Proposition~\ref{prop:pic}, the $D_j$ form a basis of $\Pic(X)$.
We use the coordinates $u_j$ of Section~\ref{sect:geom} and take
$\sigma^\vee$ to be the invariant form in exponential coordinates.
Thus $d\omega_{H,v}=H_v^{-1}dg_v$ on $\bN(F_v)$.

Put $D_j^\circ=(D_j)_{\rm sm}\setminus\bigcup_{i\ne j}D_i$.
At a good place in the sense of Section~\ref{sect:volume} put
\begin{equation}
\label{eqn:tube}
 \Omega_{j,v}=\{g\in\bN(F_v)\mid
 \red(g)\in D_j^\circ(\bk_v),\ (g,D_j)_v=1\}.
\end{equation}
Here the last condition means that a local equation of $D_j$
has order one at $g$.

\begin{lemm}
\label{lemm:tube}
The tube $\Omega_{j,v}$ is clopen in $X(F_v)$, stable under
$\bN(\mo_v)$, and on it $u_v=\log(q_v)e_j$ and
$H_v=q_v^{\kappa_j}$. Its relative mass for $\omega_{H,v}$ is
$$
 \frac{\#D_j^\circ(\bk_v)(q_v-1)}
      {q_v^{\dim(X)+1}\omega_{H,v}(X(F_v))}.
$$
At split primes the part over a single geometric component has
relative mass $q_v^{-1}+O(q_v^{-3/2})$.
\end{lemm}
\begin{proof}
The conditions depend only on reduction modulo $\mfp_v^2$ and
are preserved by integral right translations. Over each reduction
point take coordinates $x,y$ with $D_j=(x=0)$ and write
$x=\varpi_v w$. Then $w\in\mo_v^\times$, the centered coordinates
$y$ lie in $\mfp_v$, and the metric measure is
$q_v^{-1}dw\,dy$. This gives the formula. Apply Lang--Weil
\cite{LW} as in Lemma~\ref{lemm:local}.
\end{proof}

\begin{lemm}
\label{lemm:shell}
Suppose $f\in F[\bN]$ has a pole of order $m_f>0$ on a geometric
boundary prime. The part of \eqref{eqn:tube} over this prime
satisfies \eqref{eqn:twoest} at all sufficiently large rational
primes $p$ split completely in a fixed normal extension of $\Q$
containing $F$ and the fields of definition of the components.
\end{lemm}
\begin{proof}
Here $F_v=\Q_p$. Write $f=x^{-m_f}f_0(x,y)$ with $f_0$ regular
and generically a unit. The reduction points at which $f_0$
vanishes have proportion $O(p^{-1})$, by spreading out on
finitely many charts. Elsewhere, for fixed reduction of $y$,
the residue of $p^{m_f}f$ is a nonzero multiple of $\bar w^{-m_f}$,
with $\bar w$ uniform in $\F_p^\times$. Each value has at most
$m_f$ preimages, giving the first bound. For $m_f=1$ the
character average over $\bar w$ is $-1/(p-1)$. For $m_f>1$ the
derivative of $p^{m_f}f$ in $w$ is a unit for $p>m_f$. Changing
to this parameter on each residue ball gives integral zero.
In both cases the omitted points contribute $O(p^{-1})$.
\end{proof}

\subsection*{The case of a trivial torus}
For $t\in\dualspace$ and $\phi,\psi$ as in
\eqref{eqn:translatecount} put
\begin{align*}
 F_t(g)&=H(g)^{-1}\phi(g)\psi(u(g)-t),\\
 M(\phi,\psi)&=\int_{X(\A)}\phi\,d\omega_H\int_{\dualspace}\psi(w)\,dw .
\end{align*}

\begin{coro}
\label{coro:nilmean}
As $t_j\ra+\infty$ for every $j$, we have
$$
 \int_{\bN(\A)}\Phi([g])F_t(g)\,dg
 \longrightarrow M(\phi,\psi)\int_{[\bN]}\Phi\,dg
 \qquad(\Phi\in\sC([\bN])) .
$$
Moreover,
\begin{equation}
\label{eqn:niluniform}
 \sum_{\delta\in\bN(F)}F_t(\delta k)\longrightarrow M(\phi,\psi)
 \qquad\text{uniformly in }[k]\in[\bN].
\end{equation}
\end{coro}
\begin{proof}
First take $\psi\ge0$. Use Proposition~\ref{prop:average} with one
parameter value, $\mathsf y_v(g_v)=g_v$ in $X(F_v)$, weight
$H^{-1}\psi(u-t)$ and $\mu_v=\omega_{H,v}/\omega_{H,v}(X(F_v))$.
For \eqref{eqn:scalar} apply Lemma~\ref{lemm:ideals} with
$I'=I=\cJ$, local measures $H_v^{-1}dg_v$ and trivial phases.
At good places integral points have mass one, and first contacts
give \eqref{eqn:contact} with trivial characters. Since $P_X$
is the permutation lattice on the geometric boundary components,
\eqref{eqn:peyre} identifies the limit with $M(\phi,\psi)$.
The uniform box bound permits approximation by product tests.
Thus $\mathsf c=M(1,\psi)$.
Every nonzero homomorphism $\bN\ra\ga$ has a pole by properness
and normality of $X$. Lemmas~\ref{lemm:tube} and~\ref{lemm:shell}
give (2)--(4), since the reciprocal split primes have divergent
sum by Chebotarev. This proves the first assertion, by linearity.

By unfolding, the sums in \eqref{eqn:niluniform} therefore
converge against every continuous test on $[\bN]$. To see
uniformity, first use $\phi=1$ and a box indicator for $\psi$.
At $[k]$ the sum is bounded by a fixed multiple of the sum for
an enlarged box at $[kh]$ for all $h$ in a fixed compact
identity neighborhood $V$, by Lemma~\ref{lemm:variation}.
The volumes of $[k]V$ are bounded below. Indeed, cover $[\bN]$
by finitely many $[k_i]V_0$ with $V_0^{-1}V_0\subset V$.
If $[k]\in[k_i]V_0$ then $[k_i]V_0\subset[k]V$.
Integration and the adelic box bound give a uniform bound
for the sums. For continuous tests, uniform continuity and
Lemma~\ref{lemm:variation} on the enlarged box now give
equicontinuity. Compactness gives \eqref{eqn:niluniform}.
\end{proof}

Taking $k=1$ gives \eqref{eqn:translated}, since $X$ is rational,
$\BM{X}=X(\A)$ and $\beta(X)=1$. The cone is generated by the
$D_j$. Thus Section~\ref{sect:criterion} proves
Theorems~\ref{thm:main} and~\ref{thm:equi} for unipotent groups.
In fact, \eqref{eqn:angular} holds uniformly on the translates
$\bN(F)k$, with $u(\delta k)$ in place of $\bh(\delta)$.
Indeed, choose $k$ in a compact set of representatives. The
support bound then holds with a fixed enlargement, and
\eqref{eqn:niluniform} and the uniform box bound give the proof
of \eqref{eqn:slice} and the tail estimate along every sequence
of translates. Using $e^z W(e^z)$ in \eqref{eqn:slice} gives
the same uniformity for $W(H/B)$, $W\in\sC_c(\R_{>0})$, with
the limit multiplied by $\int_0^\infty W(y)\,dy$. Bounded locally
constant tests on $\bN(F_v)$ at finitely many finite places
are allowed, since the local boundaries have measure zero.

\section{The character relations}
\label{sect:split}

For $\bT=1$, Corollary~\ref{coro:nilmean} required no assumptions
on the boundary. Suppose now that $\dim(\bT)>0$ and write $g=an$
as in Section~\ref{sect:reps}. If $\bN=1$, the proof ends with
Corollary~\ref{coro:toric}. Otherwise we need first contacts
on which we can average with $a$ fixed. Only
Lemma~\ref{lemm:relativepole} uses normal crossings.

\subsection*{Divisors and measures}
\notetarget{relations}
Put $d=\dim(\bT)$ and
$$
 M_\bT=\Xstar(\bT),\qquad
 M_F=M_\bT^{\Gamma_F},\qquad \La_\bT=\Hom(M_F,\Z).
$$
For a geometric boundary component
$D_{\bar j}$ define $v_{\bar j}\in\Xco(\bT)$ by
$$
 \langle m,v_{\bar j}\rangle=\ord_{D_{\bar j}}(a^m),
 \qquad a^m=m(a),\quad m\in M_\bT .
$$
This cocharacter is defined over $F_j$. Its restriction
$v_j\in\La_\bT$ to $M_F$ depends only on $j$. \notetarget{boundarymap}Put
$$
 V_D:\Z^\cJ\ra\La_\bT,\qquad V_D u=\sum_j u_jv_j,\qquad
 \La_D=\sum_j\Z[D_j]\subset\Pic(X).
$$
By \eqref{eqn:solinv} we have
$$
 0\ra M_F\xrightarrow{V_D^\top}\Z^\cJ\ra \La_D\ra0,\qquad
 [\Pic(X):\La_D]=i_\bT:=\#\HH^1(F,M_\bT).
$$
In particular $V_D$ is onto. Choose an integral section of the map
to $\La_D$ and denote its transpose over $\R$ by $\operatorname{pr}$.
Then
$$
 \dualspace=\ker(V_{D,\R}),\qquad
 \Eff(X)^\vee=\dualspace\cap\R_{\ge0}^\cJ .
$$
For coordinate measure $du$ on $\R^\cJ$ and lattice measure $d\ell$
on $\La_{\bT,\R}$, the change of variables is
\begin{equation}
\label{eqn:torjac}
 (\operatorname{pr},V_D):\R^\cJ\xrightarrow{\ \sim\ }
       \dualspace\oplus \La_{\bT,\R},\qquad du=i_\bT\,dt\,d\ell .
\end{equation}
Indeed the section gives an integral decomposition on the dual
side with factors $\La_D^\vee$ and $\La_\bT$. The sublattice
$\Pic(X)^\vee\subset \La_D^\vee$ has index $i_\bT$ and covolume
one for $dt$.

Equip the chosen lifts of a basis of $\La_D$ with the metrics
induced by the heights of the introduction. For $m\in M_F$ give
the principal divisor of $a^m$ the trivial metric in the
trivialization taking its canonical section to $a^m$. This gives
metrics on all boundary bundles. \notetarget{toruslog}Put
$$
 \langle m,\ell_\bT(a)\rangle=-\log(|a^m|_\A)\qquad(m\in M_F).
$$
For $g=an\in\bG(\A)$ the construction and the product formula give
\begin{equation}
\label{eqn:relations}
 V_D(u(g))=\ell_\bT(a),\qquad H(g)=\exp\Big(\sum_j\kappa_j u_j(g)\Big).
\end{equation}
For rational $g$, $u(g)=\bh(g)$ under the identification above
and $\operatorname{pr}(u(g))=\bh(g)$.

Choose an invariant top form $\sigma_{\bT}^{\vee}$ over $F$ on $\bT$. The
product of $\sigma_{\bT}^{\vee}$ and the invariant form in exponential
coordinates on $\bN$ is left invariant on $\bG$, since left
translation sends $(a,n)$ to $(a_0a,(a^{-1}n_0a)n)$. Take this
product for $\sigma^\vee$ in Section~\ref{sect:geom}. Set
$$
 d^\times a_v=\la_v(M_\bT)|\sigma_{\bT}^{\vee}|_v,\qquad
 d\nu(g)=H(g)^{-1}d^\times a\,dn .
$$
By \eqref{eqn:pic},
\begin{equation}
\label{eqn:solmeas}
 d\nu_v=\la_v(M_\bT)d\omega_{H,v},\quad
 \la_v(P_X)=\frac{\prod_j\zeta_{F_j,v}(1)}{\la_v(M_\bT)},\quad
 \rho_{P_X}=\frac{\prod_j\rho_{F_j}}{\rho_{M_\bT}}.
\end{equation}
Local factors at infinity are one. At good places
$\nu_v(\bG(\mo_v))=1$, by the order formula
$\#\bT(\bk_v)=q_v^d/\la_v(M_\bT)$.

The map \notetarget{normone}$\ell_\bT$ descends to $[\bT]=\bT(F)\ba\bT(\A)$.
Its kernel is denoted by $[\bT]^1$. To specify a section,
use the real isomorphism $\Xco(\bT)_\R^{\Gamma_F}\simeq \La_{\bT,\R}$
given by restriction to $M_F$. For a
cocharacter $\lambda$ defined over $F$ send $t\lambda$ to
$\lambda(\exp(-t/\degF))$ at every infinite place and to $1$
elsewhere, extending additively in $\La_{\bT,\R}$. This is a section
since the local degrees at infinity sum to $\degF$.
Disintegrate $d^\times a$ modulo counting measure on $\bT(F)$
as $d[a]=dc\,d\ell$.

\begin{lemm}[Measure of the norm-one quotient]
\label{lemm:normmass}
The group $[\bT]^1$ is compact and
$$
 \int_{[\bT]^1}dc=\rho_{M_\bT}\,\frac{i_\bT}{s_\bT},
 \qquad s_\bT:=\#\Sha^1(F,\bT),
$$
where $\Sha^i$ denotes the kernel of localization at all places.
\end{lemm}
\begin{proof}
For compactness and the normalization of the measure see
\cite[\S2A, Definition~2.4 and the preceding discussion]{LOYY}.
Ono's formula \cite{OnoTori} is stated in
\cite[\S2B, Theorem~2.5]{LOYY}. In the logarithmic coordinates
of a basis of $M_F$ the quotient measure is $d\ell$. The self-dual measures of Section~\ref{sect:measures}
include the factor $|d_F|^{-d/2}$, so the Tamagawa measure on
the norm-one quotient is $dc/\rho_{M_\bT}$.
\end{proof}

\section{Averaging over the torus}
\label{sect:torus}

The inclusion of character lattices in \eqref{eqn:pic} gives
a surjection of tori
\begin{equation}
\label{eqn:boundarytorus}
 q_D:\bR=\prod_j\bR_j\longrightarrow\bT,\qquad
 \bR_j=\Res_{F_j/F}\gm .
\end{equation}
Its restriction to $\bR_j$ is
$q_j=\Nm_{F_j/F}\circ\Res_{F_j/F}(v_{\bar j})$, where the
norm takes values in $\bT$. Extend each character $\chi$ of
$[\bT]^1$ trivially along the section of Section~\ref{sect:split}.
\notetarget{torusphase}The Hecke character $\chi_j=\chi\circ q_j$ of $F_j$ is trivial
on the positive diagonal at infinity. Indeed $q_j$ sends this
diagonal into the section by the $F$-cocharacter
$\sum_{\sigma:F_j\hookrightarrow\bar F}\sigma v_{\bar j}$,
where the embeddings fix $F$.

\begin{lemm}[Hecke characters]
\label{lemm:unitary}
For a nontrivial unitary idele class character $\chi$ of $F'$
trivial on the positive diagonal at infinity and a finite set
$S$ containing the ramified places,
$$
 \sum_{\substack{\Nm(\ma)\le x\\(\ma,S)=1}}\chi(\ma)=o(x).
$$
\end{lemm}
\begin{proof}
Since $\chi\ne1$ is trivial on the positive diagonal, it is
not a power $|\cdot|_{\A_{F'}}^{it}$. Thus $L(s,\chi)$ is entire
\cite{Hecke1,Hecke2}, \cite[Main Theorem~4.4.1]{Tate}.
Write a superscript $S$ for omission of the finite Euler factors
in $S$. For $c=0,1,i$ the series
\begin{align*}
 &\sum_{(\ma,S)=1}\frac{1+\Re(c\chi(\ma))}{\Nm(\ma)^s}\\
 &\qquad=\zeta_{F'}^S(s)+
 \tfrac12\big(cL^S(s,\chi)+\bar c L^S(s,\bar\chi)\big)
\end{align*}
has nonnegative coefficients. On $\Re(s)\ge1$ its only pole
is simple at $s=1$, with residue independent of $c$.
By Wiener--Ikehara \cite[Ch.~XV, \S3]{LangANT} the three
partial sums have the same linear main term with error $o(x)$.
Subtracting the case $c=0$ gives the assertion for the real
and imaginary parts.
\end{proof}

\begin{lemm}[Characters and Brauer classes]
\label{lemm:detect}
Put
$$
 \mathcal E=\{\chi\in\widehat{[\bT]^1}\mid
                       \chi_j=1\text{ for every }j\}.
$$
The value at $g=an$ of a class in $\Br_X$ depends only on $a$.
Evaluation gives a surjection $\Br_X\ra\mathcal E$ with kernel of
order $s_\bT$. Each $\chi\in\mathcal E$ thus extends to a
locally constant function $e_\chi$ on $X(\A)$ and
\begin{equation}
\label{eqn:torbrauer}
 s_\bT\sum_{\chi\in\mathcal E}e_\chi
       =\beta(X)\one_{\BM{X}} .
\end{equation}
\end{lemm}
\begin{proof}
Write $\Br_e$ for the algebraic Brauer group normalized at the
identity. Restriction to $\bG$ is injective on $\Br_X$ and,
as $\bG\simeq\bT\times\bA^{\dim\bN}$, homotopy invariance
identifies its image with a subgroup of $\Br_e(\bT)$.
Under the functorial identification
$\Br_e(\bT)=\HH^2(F,M_\bT)$ \cite[Lemma~4.1]{LoughranTori}, we claim
that this subgroup is
$$
 \ker\big(\HH^2(F,M_\bT)\xrightarrow{q_D^*}\HH^2(F,\Xstar(\bR))\big).
$$
Indeed $\bR$ is open in affine space. By properness the map
$\bR\ra\bT\hookrightarrow X$ extends in codimension one on
the corresponding projective space. Purity then makes the
pullbacks of classes from $X$ constant, hence zero after
normalization. Conversely,
the kernel has order $\beta(X)$ by \eqref{eqn:pic}, since
$\Xstar(\bR)$ is the permutation lattice of geometric boundary
divisors and has trivial first cohomology. This proves the claim.

By \cite[Theorem~4.5]{LoughranTori}, evaluation maps
$\Br_e(\bT)$ onto the finite order characters of $[\bT]$.
Under the above identification, compatible with localization,
its kernel is
$$
 B(\bT)=\ker\Big(\HH^2(F,M_\bT)\longrightarrow
                  \prod_v\HH^2(F_v,M_\bT)\Big)=\Sha^2(F,M_\bT).
$$
By \cite[(4.5)]{LoughranTori} this group is dual to
$\Sha^1(F,\bT)$, hence has order $s_\bT$. The quasi-trivial
torus $\bR$ is $F$-rational, so $B(\bR)=0$ by
\cite[Corollary~4.6]{LoughranTori}.

Every $\chi\in\mathcal E$ has
finite order. In fact a Galois-equivariant rational splitting
of the character inclusion, after clearing denominators, gives
a map $\bT\ra\bR$ whose composite with $q_D$ is multiplication
by a positive integer. Thus any lift of $\chi$ to $\Br_e(\bT)$
pulls back to zero on $\bR$. Conversely evaluation of every
class in $\ker(q_D^*)$ kills $q_D(\bR(\A))$ and is trivial
on the connected real section. This proves the assertion about
evaluation, including its kernel.

Each evaluation is locally constant on $X(\A)$, since the class
extends to a proper model outside finitely many places. Its values
on the dense subset $\bG(\A)$ determine it. Thus \eqref{eqn:brauer}
gives \eqref{eqn:torbrauer}.
\end{proof}

\begin{lemm}
\label{lemm:torusbox}
For $\chi$ as above, $\phi\in\sC(X(\A))$ and $\psi\in\sC_c(\R^\cJ)$
the integrals
$$
 \int_{\bG(\A)}\phi(g)\chi(a)\psi(u(g)-t)\,d\nu(g)
$$
are bounded uniformly in $t$. As all $t_j\ra+\infty$ their limit is
$$
 \begin{cases}
 \displaystyle \rho_{M_\bT}\int_{X(\A)}\phi e_\chi\,d\omega_H
                    \int_{\R^\cJ}\psi(w)\,dw,&\chi\in\mathcal E,\\[4pt]
 0,&\chi\notin\mathcal E .
 \end{cases}
$$
\end{lemm}

\begin{proof}
First take a product test $\phi$ with factors one outside a
finite set $S$. Enlarge $S$ to contain the bad places and the
ramification of $\chi$. For $v\notin S$ the image of
$\chi_v(a)\,d\nu_v$ under $u_v$ is
$$
 \delta_0+
 \frac1{q_v}\sum_j\sum_{\substack{\mq\mid v\ {\rm in}\ F_j\\
                                  \Nm(\mq)=q_v}}
 \chi_j(\mq)\,\delta_{(\log(q_v))e_j}
       +O_{\rm TV}(q_v^{-3/2}).
$$
Indeed a Frobenius-fixed geometric branch above $D_j$ corresponds
to a degree-one prime $\mq$ as indicated. On a first contact
the valuation of $a$ over an unramified splitting field is the
cocharacter of this branch, by taking orders of all $a^m$.
The same holds for the image under $q_j$ of a uniformizer in
the $\mq$-factor and units elsewhere. Their ratio belongs to
$\bT(\mo_v)$, giving the asserted phase. The mass at zero is
one by \eqref{eqn:solmeas}. The error follows from Lang--Weil
and the codimension two estimate of Section~\ref{sect:volume},
including intersections of conjugate branches.

Apply Lemma~\ref{lemm:ideals} with $I'=I=\cJ$, local measures
$\nu_v$ and phases $\chi_v(a)$. The untwisted expansion is the
one above for $\chi=1$. This gives the uniform box bound and
the zero limit if some $\chi_j\ne1$. For $\chi=1$ the measure
in the limit is
$$
 \Big(\prod_j\rho_{F_j}\Big)
 \prod_v\frac{\la_v(M_\bT)d\omega_{H,v}}{\prod_j\zeta_{F_j,v}(1)}
     =\rho_{M_\bT}\,d\omega_H
$$
by \eqref{eqn:solmeas} and \eqref{eqn:peyre}. The box bound
allows uniform approximation by sums of product tests.
For $\chi\in\mathcal E$ apply the untwisted result to $\phi e_\chi$.
\end{proof}

\begin{prop}
\label{prop:torus}
Let $\phi\in\sC(X(\A))$ and $\psi\in\sC_c(\dualspace)$. The sums
\begin{equation}
\label{eqn:partial}
 \sum_{\gamma\in\bT(F)}
 \int_{\bN(\A)}
   \phi(\gamma n)\psi(\operatorname{pr}(u(\gamma n))-t)H(\gamma n)^{-1}\,dn
\end{equation}
are bounded uniformly in $t\in\dualspace$. As all $t_j\ra+\infty$
they tend to
$$
 \beta(X)\int_{\BM{X}}\phi\,d\omega_H
                \int_{\dualspace}\psi(w)\,dw .
$$
\end{prop}

\begin{proof}
For $\Phi\in\sC_c([\bT])$ we have
\begin{align*}
 &\int_{\bG(\A)}\Phi([a])\phi(g)
       \psi(\operatorname{pr}(u(g))-t)\,d\nu(g)\\
 &\quad\longrightarrow s_\bT\sum_{\chi\in\mathcal E}
 \left(\int_{[\bT]}\Phi\,\overline{\chi}\,d[a]\right)
 \left(\int_{X(\A)}\phi e_\chi\,d\omega_H\right)
 \int_{\dualspace}\psi(w)\,dw .
\end{align*}
Indeed, for $\Phi([a])=\chi_0(a)\psi_{\bT}(\ell_\bT(a))$
with $\psi_{\bT}\in\sC_c(\La_{\bT,\R})$, orthogonality gives
$$
 \int_{[\bT]}\Phi([a])\overline{\chi(a)}\,d[a]
 =\one_{\{\chi=\chi_0\}}\int_{[\bT]^1}dc
                 \int_{\La_{\bT,\R}}\psi_{\bT}(\ell)\,d\ell .
$$
On the left of the limit formula use the box test
$\psi(\operatorname{pr}(w))\psi_{\bT}(V_D(w))$, compactly
supported by \eqref{eqn:torjac}. Since $V_D(t)=0$,
Lemma~\ref{lemm:torusbox} gives zero unless $\chi_0\in\mathcal E$.
In that case the factor multiplying the integral of
$\phi e_{\chi_0}$ and the two test integrals is
$$
 i_\bT\rho_{M_\bT}=s_\bT\int_{[\bT]^1}dc
$$
by \eqref{eqn:torjac} and Lemma~\ref{lemm:normmass}.
Finite sums of these tests approximate $\Phi$ uniformly with
support in a fixed compact set. The untwisted bound controls
the error uniformly in $t$.

For $\Phi$ periodize a nonnegative bump of integral one supported
near the identity of $\bT(\A)$. Take its support in the common
kernel of the finitely many characters in $\mathcal E$.
Every character integral on the right is one, giving the asserted
limit by \eqref{eqn:torbrauer}.
Unfold $a=\gamma k$ and change variables $n'=knk^{-1}$. Then $an=\gamma n'k$ and
$dn'=|\det(\Ad(k)|_{\Lie(\bN)})|_\A\,dn$, with modulus tending uniformly
to one. Right translation by $k$ changes $u$ and $\log(H)$ by
uniformly small amounts by compactness, the boundary
linearizations and integral invariance at good places.
First majorize a fixed box by a continuous cutoff equal to one
on its enlargement. Positivity gives a uniform bound in
\eqref{eqn:partial}. Next shrink the bump. Uniform continuity of
the tests and the bound on the enlarged box make the difference
from \eqref{eqn:partial} arbitrarily small uniformly in $t$.
\end{proof}

\begin{coro}[Toric varieties]
\label{coro:toric}
Theorems~\ref{thm:main} and~\ref{thm:equi} hold for every smooth
projective equivariant compactification of an $F$-torus, with
any continuous adelic metric on $-K_X$.
\end{coro}
\begin{proof}
For $\gamma\in\bT(F)$ we have
$\operatorname{pr}(u(\gamma))=\bh(\gamma)$. Thus for $\bN=1$
Proposition~\ref{prop:torus} gives \eqref{eqn:translated}
directly. Majorizing a box indicator by a continuous cutoff
gives \eqref{eqn:upper}. The $D_j$ generate $\Eff(X)$,
so Section~\ref{sect:criterion} applies.
\end{proof}

The proof of the anticanonical asymptotic in \cite{BTtor}
uses Poisson summation to express the height zeta function as
an integral over automorphic characters. Here the character
expansion is on the compact group $[\bT]^1$. The translated
limits and the distribution on $\Sigma_X$ follow without
Poisson summation.

\section{Transverse contacts at fixed torus coordinate}
\label{sect:transverse}

Write $g=an$, with $a\in\bT$ and $n\in\bN$. To apply
Proposition~\ref{prop:average} we need to detect variation of
$f(n)$ with $a$ fixed, for every nonzero $F$-homomorphism
$f:\bN\ra\ga$. The leading term of a pole of $f(n)$ may depend
only on $a$, as in
Section~\ref{sect:triangular}.

Work over $\bar F$. For any geometric component $D'$ of $D_j$,
write $v_{D'}$ for its cocharacter and $D'^\circ$ for the
complement in $D'$ of the other geometric boundary components.
Write $\cV^\times$ for the normal bundle over $D'^\circ$ with the zero
section removed. For a nonzero regular function $h$ on $\bG$
of order $r$ at $D'$ write $\operatorname{in}(h)$ for its
leading form on $\cV^\times$. In local coordinates $(x,y)$ with
$D'=(x=0)$ it is
$$
 \operatorname{in}(h)(y,w)=w^r(x^{-r}h)(0,y),
$$
where $w$ is the normal coordinate induced by $x$. The expression
is independent of the choice of $x$. It is regular on $\cV^\times$,
since $x^{-r}h$ has no divisorial poles near $D'^\circ$.
For $h=a^\chi$, $\chi\in\Xstar(\bT)$, the order is
$\langle\chi,v_{D'}\rangle$ and $x^{-r}h$ is a unit. The leading
forms multiply, so they define a morphism
$$
 \pi_{\bT}=\operatorname{in}(a):\cV^\times\ra\bT,\qquad
 \chi\circ\pi_{\bT}=\operatorname{in}(a^\chi).
$$

\begin{lemm}
\label{lemm:relativepole}
Let $0\ne f:\bN\ra\ga$ be an $F$-homomorphism. There are a
geometric boundary component $D'$ and a Laurent polynomial $P_f$
on $\bT$ such that $f(n)-P_f(a)$ has a pole of order $m_f>0$
at $D'$. The differential of its leading form along a general
fiber of $\pi_{\bT}$ is not identically zero. These data are
defined over a finite extension of $F$.
\end{lemm}

\begin{proof}
{\em Step 1. A pole which survives subtraction.}
Work over $\bar F$. Conjugation acts on
$\Hom(\bN,\ga)\simeq(\mn/[\mn,\mn])^*$. Write
$$
 f=\sum_\lambda f_\lambda,\qquad
 f_\lambda(bnb^{-1})=b^\lambda f_\lambda(n),\quad b\in\bT .
$$
Each $f_\lambda$ is additive. Since $(an)b=(ab)(b^{-1}nb)$,
the function $an\mapsto f_\lambda(n)$ has right weight $-\lambda$.

Choose $f_{\lambda_0}\ne0$ and put
$$
 \omega_{\lambda_0}=df_{\lambda_0}+f_{\lambda_0}\,d\log(a^{\lambda_0})
      =a^{-\lambda_0}d(a^{\lambda_0}f_{\lambda_0}).
$$
On a suitable one-parameter subgroup $t\mapsto\exp(t\xi)$ of
$\bN$ this form restricts to a nonzero multiple of $dt$.
The map extends to $\P^1$ by properness. At infinity, with
$s=1/t$, each local boundary parameter pulls back to $s^e u$
with $u$ a unit. Its logarithmic differential pulls back to
$e\,ds/s+du/u$, whereas $dt=-ds/s^2$. Hence $\omega_{\lambda_0}$ cannot be
logarithmic on $X$. Since $D$ has normal crossings, the sheaf
of logarithmic differentials is locally free. By normality a
rational section regular in codimension one extends to $X$.
Thus $\omega_{\lambda_0}$, regular on $\bG$, fails to be logarithmic at
the generic point of some $D'$.

Fix this $D'$. Replacing $f_{\lambda_0}$ by
$f_{\lambda_0}-c a^{-\lambda_0}$ leaves $\omega_{\lambda_0}$ unchanged.
If the difference were regular at the generic point of $D'$,
the first expression for $\omega_{\lambda_0}$ would be logarithmic there,
since $d\log(a^{\lambda_0})$ is logarithmic. Thus the difference
has a pole for every $c\in\bar F$.

\medskip\no{\em Step 2. The leading forms.}
Since $\bT$ is connected, its right action preserves each
geometric boundary component and induces an action on $\cV^\times$.
Passing to leading forms in the transformation rule for
the characters gives
$$
 \pi_{\bT}(u\cdot b)=\pi_{\bT}(u)b .
$$
Thus for $\cV_1=\pi_{\bT}^{-1}(1)$ we have an isomorphism
$$
 \cV_1\times\bT\xrightarrow{\ \sim\ }\cV^\times,\qquad (z,b)\mapsto z\cdot b .
$$
Its inverse sends $u$ to $(u\cdot\pi_{\bT}(u)^{-1},\pi_{\bT}(u))$.
Thus $\cV_1$ is smooth and geometrically integral of dimension $\dim(\bN)$.

For a summand having a pole write
$\operatorname{in}(f_\lambda)(z,b)=b^{-\lambda}h_\lambda(z)$.
If $h_\lambda=c_\lambda$ is constant, it is nonzero and the
leading form equals $c_\lambda\operatorname{in}(a^{-\lambda})$.
In particular the order is $-\langle\lambda,v_{D'}\rangle$, by
homogeneity under scaling the normal vector. Subtract
$c_\lambda a^{-\lambda}$ from this summand. The order increases.
If a pole remains, its leading form cannot again be constant
on $\cV_1$, since the weight is unchanged and such a form would
have the original degree.

\medskip\no{\em Step 3. Variation along the fibers.}
Let $P_f$ be the sum of the subtracted monomials. By Step~1
at least one pole remains. Let $m_f$ be the largest remaining
pole order and $I_f$ the set of weights attaining it. The sum
of the corresponding leading forms is
$$
 \sum_{\lambda\in I_f} b^{-\lambda} h_\lambda(z),
$$
where the $h_\lambda$ now denote the corrected coefficients,
all nonconstant. In characteristic zero we may choose $z_0\in \cV_1$
and $\xi_0\in T_{z_0}\cV_1$ with $dh_\lambda|_{z_0}(\xi_0)\ne0$
for at least one $\lambda$. The Laurent polynomial
$$
 Q_f(b)=\sum_{\lambda\in I_f} b^{-\lambda}dh_\lambda|_{z_0}(\xi_0)
$$
is nonzero by independence of the characters. Thus the leading
forms do not cancel, and on every fiber with $Q_f(b)\ne0$
their sum has nonzero differential at $(z_0,b)$ along that
fiber. All choices are defined over a finite extension of $F$.
\end{proof}

\begin{prop}
\label{prop:soltube}
For $\mathsf y_v(a,n_v)=an_v\in X(F_v)$ and $a\in\bT(F)$,
conditions {\rm(2)--(4)} of Proposition~\ref{prop:average} hold
with the normalized local measures and weights
$$
 \mu_v=\frac{\omega_{H,v}}{\omega_{H,v}(X(F_v))},\qquad
 W_t(a,n)=H(an)^{-1}\psi(\operatorname{pr}(u(an))-t),
$$
where $0\le\psi\in\sC_c(\dualspace)$.
\end{prop}

\begin{proof}
{\em Step 1. The tubes.}
Fix $0\ne f:\bN\ra\ga$ and the data of
Lemma~\ref{lemm:relativepole}. Put $d_{\bN}=\dim(\bN)$.
Take a finite normal extension of $\Q$ containing $F$, a
splitting field of $\bT$ and the fields of definition of these
data, including $D'$, $z_0$ and $\xi_0$.
Spread out the product $\cV^\times=\cV_1\times\bT$, the leading forms
and the identity defining $Q_f$. At all sufficiently large
rational primes $p$ splitting completely in this extension,
choose a place above $p$ and let $v$ be its restriction to $F$.
Then $F_v=\Q_p$, the reduction of $\cV_1$ is smooth and
geometrically integral, and $Q_f$ remains nonzero.

Let $\Omega_v$ consist of the points $g=an_v\in\bG(F_v)$ with
$\red(g)\in D'^\circ(\F_p)$ and $(g,D')_v=1$ satisfying
$$
 b=v_{D'}(p)^{-1}a\in\bT(\Z_p),\qquad Q_f(\bar b)\ne0 .
$$
Here bars denote reduction modulo $p$. A first contact has
$x=pw$ with $w\in\Z_p^\times$.
For $a^\chi=x^r u_\chi$ with $u_\chi$ a unit, we have
$b^\chi=w^r u_\chi(pw,y)$. Thus $b$ is integral and
$\bar b=\pi_{\bT}(\bar y,\bar w)$. These conditions define a clopen
set $\Omega_v$ in $X(F_v)$, contained in $\bG(F_v)$, since
they depend only on reduction modulo $p^2$.

Over each reduction point in $D'^\circ$, $\bar w$ specifies a
nonzero normal vector. Thus the residue balls in $(w,y)$ are
indexed by the points of $\cV^\times(\F_p)$ over $Q_f\ne0$. Each has
$\omega_{H,v}$-mass $p^{-\dim(X)-1}$, since
$d\omega_{H,v}=p^{-1}dw\,dy$ in these coordinates. The excluded
parameters number $O_f(p^{d-1})$, where $d=\dim(\bT)$.
By Lang--Weil,
$$
\#\cV_1(\F_p)=p^{d_{\bN}}(1+O_f(p^{-1/2})), \quad 
\omega_{H,v}(X(F_v))=1+O(p^{-1/2}).
$$
Hence
$$
 \mu_v(\Omega_v)=
 \frac{\#\cV_1(\F_p)\,(p^d+O_f(p^{d-1}))}
 {p^{\dim(X)+1}\omega_{H,v}(X(F_v))}
 =p^{-1}+O_f(p^{-3/2}).
$$
Chebotarev gives the divergence in {\rm(2)}.

\medskip\no{\em Step 2. The partition in {\rm(3)}.}
On $\Omega_v$ we have $u_v=\log(p)e_j$ and $H_v=p^{\kappa_j}$.
Thus with $a$ and all other coordinates fixed, $W_t$ is constant
on the entire slice. In the coordinates $(a,n_v)$ the set
$\Omega_v$ is compact open. Cover it by finitely many compact
open rectangles contained in it and refine their first factors
into disjoint compact opens $U_i$. We obtain
$$
 \Omega_v=\bigsqcup_i U_i\times V_i,\qquad
 \widetilde\Omega_v(a)=V_i\quad\text{for }a\in U_i .
$$
The $V_i$ are compact open, and the other slices are empty.
For each $i$ choose a compact open subgroup $\bfK_i\subset\bN(F_v)$
with $\bfK_i V_i=V_i$. Indeed, cover $V_i$ by finitely many
sets $\bfK h$ contained in $V_i$ and intersect the corresponding
subgroups. Write $V_i=\bigsqcup_l\bfK_i n_{il}$. On the preimage
of $U_i\times\bfK_i n_{il}$, writing $n_v=k n_{il}$, we have
$$
 n_v^{-1}\widetilde\Omega_v(a)
      =n_{il}^{-1}k^{-1}V_i=n_{il}^{-1}V_i .
$$
These rectangles give the required finite clopen partition
of $\Omega_v$, independent of $a$ and $t$. Averaging in
Proposition~\ref{prop:average} uses all of $V_i$.

\medskip\no{\em Step 3. Haar measure at fixed $a$.}
Fix $a\in\bT(F_v)$ with nonempty slice, so $b$ itself is fixed.
The reduction of the map $(w,y)\mapsto b$ is the smooth
projection $\pi_{\bT}$. At each reduction point above $\bar b$,
complete the $d$ coordinates of $b$ by $d_{\bN}$ parameters
$y'$ from $(w,y)$ so that the Jacobian is a unit.
Hensel's lemma gives an analytic bijection of residue balls
preserving additive measure. In particular every lift $b$
of $\bar b$ occurs on each of these balls.

In split coordinates $\sigma_{\bT}^{\vee}$ differs from the product of the
logarithmic differentials by a scalar which is a unit at the
places under consideration, after finitely many omissions. Thus
$d^\times a_v=\la_v(M_\bT)\,db$ in the unit coordinates $b$.
By \eqref{eqn:solmeas} we have
$$
 p^{-\kappa_j}db\,dn_v=p^{-1}dw\,dy=p^{-1}db\,dy'.
$$
This is a pointwise Jacobian identity. Hence on every fixed
slice $dn_v=p^{\kappa_j-1}dy'$. Its residue balls are indexed
by $\cV_1(\F_p)$ and all have the same Haar mass.

\medskip\no{\em Step 4. The estimates in {\rm(4)}.}
Put $h(an_v)=f(n_v)-P_f(a)$. In the scaled coordinates
$$
 p^{m_f}h(an_v)=w^{-m_f}(x^{m_f}h)(pw,y).
$$
The right hand side is integral since $w$ is a unit and
$x^{m_f}h$ is regular near $D'^\circ$. On the slice it reduces
to $\operatorname{in}(h)$ on $\cV_1\times\{\bar b\}$. Its
differential along this fiber is nonzero at the reduction of
$z_0$, since its value on $\bar\xi_0$ is $Q_f(\bar b)$. Thus each
level set and the critical locus on $\cV_1$ have dimension at
most $d_{\bN}-1$. On a fixed finite affine cover their defining
equations have bounded degrees, so each has
$O_f(p^{d_{\bN}-1})$ points, uniformly in $\bar b$ and the
level. By Step~3 and Lang--Weil each residue value has
relative mass at most $\mathsf c_f/p$ for a fixed $\mathsf c_f\ge1$.
The condition $f(n_v)\in u+\Z_p$ fixes at most one such value.
This proves the first bound in \eqref{eqn:twoest}.

Subtracting $P_f(a)$ only rotates the character average.
Recall that $\vartheta_v$ has conductor $\Z_p$ at these places.
If $m_f>1$, on each noncritical residue ball one of the
derivatives in $y'$ is a unit. Use the integral function above
as a coordinate on that ball. The character is nontrivial on
$p^{1-m_f}\Z_p$, so the integral vanishes there. The critical
balls have total relative mass $O_f(p^{-1})$.

If $m_f=1$, the values of $\vartheta_v(h(an_v))$ are $p$-th
roots of unity, each of mass at most $\mathsf c_f/p$. For a nonzero mean, the arc of
angular radius $\delta=\pi/(4\mathsf c_f)$ about its direction
has mass at most $\mathsf c_f(\delta/\pi+2/p)\le1/2$ for
large $p$. Projection onto this direction bounds the modulus
of the mean by $(1+\cos(\delta))/2<1$. This proves the second
bound in \eqref{eqn:twoest} uniformly in $a$.
\end{proof}

\begin{proof}[Conclusion of the proof in $\mathbf{(S)}$]
It remains to consider $\bT\ne1$ and $\bN\ne1$.
Let $\phi$ and $\psi$ be as in Proposition~\ref{prop:torus}.
For $g=\gamma n$ with $\gamma\in\bT(F)$ and $n\in\bN(\A)$ put
$$
 F_t(g)=H(g)^{-1}\phi(g)\psi(\operatorname{pr}(u(g))-t).
$$
For $\psi\ge0$ we apply Proposition~\ref{prop:average} with
$\cI=\bT(F)$ and $\mathsf y_v(\gamma,n_v)=\gamma n_v$.
The points $\gamma n$ all belong to $\BM{X}$ by
Lemma~\ref{lemm:detect} and reciprocity. The restriction of
$\omega_H$ to this set need not be a product. Partition it into
finitely many disjoint nonempty clopen rectangles
$C=\prod_v C_v$ by fixing the local evaluations of $\Br_X$ at
a finite set $S_0$ outside which all are trivial. Thus
$C_v=X(F_v)$ outside $S_0$. For each rectangle use the weight
$\one_C(\gamma n)W_t(\gamma,n)$ and the normalized measures
$$
 d\mu_v^C=\frac{\one_{C_v}\,d\omega_{H,v}}{\omega_{H,v}(C_v)} .
$$
By \eqref{eqn:peyre} and Proposition~\ref{prop:torus}, condition
{\rm(1)} holds with
$$
 \mathsf c=\beta(X)\omega_H(C)\int_{\dualspace}\psi(w)\,dw .
$$
Apply Proposition~\ref{prop:soltube} outside $S_0$.
The slices, their weights up to a constant factor, and their
local measures there are unchanged, giving {\rm(2)--(4)}.
Sum over the rectangles.
By linearity, for all
$\psi\in\sC_c(\dualspace)$ and $\Phi\in\sC([\bN])$, as all
$t_j\ra+\infty$,
\begin{align*}
 &\sum_{\gamma\in\bT(F)}
    \int_{\bN(\A)}\Phi([n]) F_t(\gamma n)\,dn\\
 &\qquad\longrightarrow
   \beta(X)\int_{[\bN]}\Phi\,dn\int_{\BM{X}}\phi\,d\omega_H
                         \int_{\dualspace}\psi(w)\,dw.
\end{align*}

Unfolding gives $\int_{[\bN]}\Phi([k])\sum_{x\in\bG(F)}F_t(xk)\,dk$
on the left.
For $k$ near $1$ in $\bN(\A)$, right translation changes
$u$ and $\log(H)$ uniformly by $o(1)$ by the boundary
linearizations. The box bound of Proposition~\ref{prop:torus}
and the compactness argument of Corollary~\ref{coro:nilmean}
therefore give \eqref{eqn:upper} and uniform convergence of the
periodized sums on $[\bN]$. At $k=1$ this gives \eqref{eqn:translated}.
As the $D_j$ generate $\Eff(X)$, the conditions $t_j\ra+\infty$
give exactly the required range. Apply Section~\ref{sect:criterion}.
\end{proof}

\begin{exam}[A biquadratic norm torus]
\label{exam:bit}
Let $F'/F$ be biquadratic with group $\Gamma$. Let
$\bT=\Res^1_{F'/F}\gm$ act on $\bN=\Res_{F'/F}\ga$ by
multiplication. For any smooth projective toric compactification
$Y$ of $\bT$ take $X=Y\times\P^4$. In the coordinates $an$ the
right action
$$
 (a,n)\cdot(b,n_0)=(ab,b^{-1}n+n_0)
$$
extends to $X$, and the geometric boundary has strict normal
crossings. Here $M_\bT=\Z[\Gamma]/\Z\sum_{\gamma\in\Gamma}\gamma$.
Thus $M_F=0$ and for $i>0$ and $C\subseteq\Gamma$,
$\HH^i(C,M_\bT)=\HH^{i+1}(C,\Z)$ by Shapiro's lemma. In particular
$i_\bT=4$. The boundary classes are independent over $\Q$.
The product volume form has simple poles along the toric divisors
and a pole of order five at infinity on $\P^4$. Consequently
\eqref{eqn:torjac} gives
$$
 \al(X)=\frac{1}{20\,(\mathsf{b}-1)!}.
$$

We have
$$
 \HH^1(F,P_X)=\HH^1(\Gamma,P_X)
       \simeq\HH^2(\Gamma,M_\bT)=\HH^3(\Gamma,\Z)\simeq\Z/2 .
$$
Indeed each geometric boundary divisor is defined over $F'$. In
\eqref{eqn:pic} each toric ray has proper, hence cyclic,
stabilizer $C$, since $\bT$ is anisotropic. Its contribution
to the map on $\HH^2$ factors through
$\HH^2(C,M_\bT)=\HH^3(C,\Z)=0$. The hyperplane at infinity has
zero cocharacter. This proves the middle isomorphism, and the
last follows from the K\"unneth formula.

By Lemma~\ref{lemm:detect}, $\Sha^2(F,M_\bT)$ is contained in this
group of order two, viewed in $\HH^2(F,M_\bT)$ by inflation.
Localization is restriction to a decomposition group followed
by inflation. The latter is injective since $\HH^1(F'_w,M_\bT)=0$
at every place $w$ of $F'$. This gives
$$
\begin{array}{c|c|c}
 F'\quad(F=\Q)&s_\bT&\#\mathcal E\\ \hline
 \Q(\sqrt{2},\sqrt{3})&1&2\\
 \Q(\sqrt{13},\sqrt{17})&2&1
\end{array}
$$
In both rows $s_\bT\cdot\#\mathcal E=\beta(X)=2$.
In the first, $2$ is a nonsquare unit and $3$ a uniformizer
in $\Q_3$, so the decomposition group at $3$ is $\Gamma$. For the
nontrivial $\chi\in\mathcal E$, \eqref{eqn:torbrauer} gives
$$
 \BM{X}=\{x\in X(\A):e_\chi(x)=1\}\subsetneq X(\A).
$$
Thus weak approximation fails.
In the second, $13$ and $17$ are the only ramified primes.
Each splits in the other quadratic field, so every decomposition
group is cyclic. Thus
$$
 \Sha^1(\Q,\bT)\simeq\Z/2,\qquad \BM{X}=X(\A).
$$
\end{exam}

\begin{exam}[A Borel subgroup of a quasi-split unitary group]
\label{exam:unitary}
Let $F'/F$ be quadratic, with involution $z\mapsto\bar z$.
Take the upper triangular Borel subgroup $\bG=\bT\ltimes\bN$
of the special unitary group in three variables for the
Hermitian form with ones on the anti-diagonal and zeros elsewhere.
Its diagonal torus is
$$
 \bT=\Res_{F'/F}\gm,\qquad
 z\longmapsto\diag(z,\bar z/z,\bar z^{-1}).
$$
Write the elements of $\mn=\Lie(\bN)$ as
$$
 \xi(x,u)=
 \begin{pmatrix}0&x&u\\0&0&-\bar x\\0&0&0\end{pmatrix},
 \qquad x,u\in F',\quad u+\bar u=0 .
$$
Conjugation by $z$ sends $(x,u)$ to $((z^2/\bar z)x,z\bar z u)$.
The commutator algebra is the line $x=0$. Thus every nonzero
$F$-homomorphism $\bN\ra\ga$ has the form
$$
 f(\exp \xi(x,u))=\tr_{F'/F}(cx),\qquad c\in F'^\times .
$$
Over $\bar F$ the trace is the sum of two nonzero terms,
with weights $z^2/\bar z$ and $\bar z^2/z$ in the decomposition
of Lemma~\ref{lemm:relativepole}. Galois interchanges them.

On $Y=\Res_{F'/F}\P^1$ let $D_0$ be the sum of the two
geometric zero divisors. Put $L=\cO_Y(D_0)$ with its canonical
section $s_0$ and take the bundle of lines
$$
 X=\P_Y\big(\cO_Y\oplus(L\otimes_F\mn)\big).
$$
Its restriction to either geometric ruling of $Y$ is
$\P_{\P^1}(\cO\oplus\cO(1)^{\oplus3})$, a nontrivial projective
bundle since the summands have different degrees.
Over $\bT$ embed $a\exp\xi$ as $[1:s_0(a)\xi]$ above $a$.
For right multiplication by $b\exp\xi_0$ the base point becomes
$ab$ and the new Lie algebra coordinate is
$$
 \xi'+\xi_0+\tfrac12[\xi',\xi_0],\qquad \xi'=\Ad(b^{-1})\xi,
$$
since $\mn$ has nilpotency class two. The linear part extends
using the $\bT$-linearization of $L$ fixing $s_0$. The translation
is by the global section $s_0\xi_0$ of $L\otimes_F\mn$.
Thus the action extends to $X$ by homogenization. Over $\bar F$
the boundary consists of the inverse images of the four coordinate
divisors on $\P^1\times\P^1$ and the relative hyperplane at
infinity. It has strict normal crossings.

At this hyperplane, over $\bT$, trivialize $L$ by $s_0$ and
write the fiber coordinates as $[r:\xi]$. In a chart fixing one
nonzero coordinate of $\xi$, let $w$ be the normal coordinate
induced by $r$. Then $\pi_{\bT}$ is projection to $a$ and
$$
 \operatorname{in}(f)=\tr_{F'/F}(cx)/w .
$$
As the charts vary, $\xi/w$ identifies each fiber of
$\pi_{\bT}$ with $\mn\setminus\{0\}$. The leading form is a
nonzero linear form in these coordinates, so we can take
$P_f=0$ and $m_f=1$.

Let $A$ be the pullback of $[D_0]$ and $\Delta$ the relative
hyperplane class. Since $-K_Y=2[D_0]$ and the determinant
of the vector bundle is $L^{\otimes3}$, we have
$$
 \Pic(X)=\Z A\oplus\Z \Delta,\qquad -K_X=5A+4\Delta
$$
by the projective bundle formula. The boundary generates the
positive quadrant and $P_X$ is a permutation lattice. Thus
$$
 \mathsf b=2,\qquad \al(X)=\frac{1}{20},\qquad \beta(X)=1.
$$
\end{exam}

\paperpart{Bruhat cells}
\section{Big line bundles and fibers}
\label{sect:bigbundles}

For the anticanonical height on a smooth Schubert variety,
the open cell is an instance of $\mathbf{(S)}$, with trivial torus.
For other heights
some boundary components may cease to contribute to the exponent.
We first give the argument on a unipotent compactification.

Let $\bN$ be a unipotent group of positive dimension, $X$ a
smooth projective right equivariant compactification, and $\cL$
a metrized big line bundle with underlying bundle $L$. Write
$$
 L=\sum_j\lambda_jD_j,\qquad -K_X=\sum_j\kappa_jD_j,
 \qquad \lambda_j>0 .
$$
Put
\begin{equation}
\label{eqn:critical}
 \mathsf{a}=\mathsf{a}(X,L)=\max_j\left(\frac{\kappa_j}{\lambda_j}\right),\;
 I=\{j:\kappa_j=\mathsf{a}\lambda_j\},\; \mathsf{b}=\mathsf{b}(X,L)=\#I.
\end{equation}
Thus $\mathsf{a}$ is the least real number with $K_X+\mathsf{a}L$ effective
as a real class, and $\mathsf{b}$ is the codimension of the smallest
face containing that class. In Part~III the letter $\mathsf{b}$ has this
meaning. We call the components indexed by $I$ critical.
For a height $H_{\cL}$ and a subset $W$ of rational points write
$$
 N(W,H_{\cL};B)=\#\{x\in W\mid H_{\cL}(x)\le B\}.
$$

\begin{thm}
\label{thm:big}
For every nonempty Zariski open $W\subset\bN$,
$$
 N(W(F),H_{\cL};B)\sim \mathsf{c}(W,\cL) B^{\mathsf{a}}\log(B)^{\mathsf{b}-1}.
$$
There is a connected $F$-subgroup $\bM\subseteq\bN$ such that
for $Y=\bM\ba\bN$ and a section $\sigma_Y:Y\ra\bN$ the constant is
the convergent sum over $y\in Y(F)$ with $\bM \sigma_Y(y)\cap W\ne\emptyset$
of the positive numbers
$$
 \mathsf{c}_y=\frac{\prod_{j\in I}(\rho_{F_j}/\lambda_j)}{\mathsf{a}(\mathsf{b}-1)!}
 \prod_v\left(\int_{\bM(F_v)}H_{\cL,v}(m \sigma_Y(y))^{-\mathsf{a}}\,dm_v
                   \prod_{j\in I}\zeta_{F_j,v}(1)^{-1}\right).
$$
Use the boundary section for $H_{\cL,v}$ and Tamagawa measure
on $\bM$.
\end{thm}

\subsection*{Construction of the quotient}
\notetarget{critical}
Consider the algebra
$$
 \cO_I=\{h\in F[\bN]:\ord_{D_j}(h)\ge0\text{ for } j\in I\}.
$$
It is stable under right translations. Exhaust $\cO_I$ by finitely
generated stable subalgebras, using local finiteness of the
translation action. For each such algebra the orbit of the
image of $1$ in its spectrum is dense and closed, hence the
entire spectrum. Here we use the closed orbit theorem for a
unipotent group acting on an affine variety \cite[Theorem~2]{rosenlicht}.
In characteristic zero the orbit map identifies this spectrum
with the homogeneous space of the stabilizer. Choose a subalgebra
with stabilizer $\bM$ of least dimension. On enlarging it the
stabilizer is contained in $\bM$ and has the same dimension,
hence is equal to $\bM$ since unipotent subgroups are connected.
The resulting map of homogeneous spaces is an isomorphism.
\notetarget{quotient}
We conclude that
$$
             \cO_I=F[Y],\qquad \mathsf{q}:\bN\ra Y=\bM\ba\bN .
$$
This is the restriction of the adjoint fibration in the sense
of Batyrev and Tschinkel \cite{BTpolar}. Indeed, clear the
denominators of $K_X+\mathsf{a}L$ and divide sections of its multiples by
the corresponding powers of the boundary section. Their union
on the open orbit is exactly $\cO_I$, since the pole allowances
grow on every noncritical component and vanish on the critical
ones. Finitely many generators thus realize the map on the
orbit. In the fiber formula the factors with $j\in I$ give
the residues and the other boundary orders occur in the
convergent local densities. This realizes the sum of fiber
contributions of \cite{BTpolar} with our relative heights.
For vector groups, \cite[Theorem~7.4]{CLTvec} 
obtained such a
sum, with a power saving for smooth metrics. Here $\bM$ need not be normal.
Choose exponential coordinates adapted to a chain of subgroups
from $\bM$ to $\bN$, each normal of codimension one in the next.
Such a chain exists by the normalizer property of nilpotent Lie
algebras. Successive one-parameter complements identify
$Y$ with an affine space and give a polynomial section $\sigma_Y$
taking $0$ to $1$. Write
$$
                   g=m \sigma_Y(y),\qquad dg=dm\,dy .
$$
The measures are the corresponding products of self-dual
measures, by successive disintegration along the normal subgroups.

The coordinate functions of $\mathsf{q}$ extend over the open part of each
critical component by normality. Also $\bM$ has positive dimension.
Indeed, if $\cO_I=F[\bN]$, the inverse rational map $X\dashrightarrow\bN$
would extend at the generic point of a critical divisor by affineness.
Its composite with $\bN\hookrightarrow X$ would agree with the
identity there, which is impossible. For every nonzero homomorphism
$f:\bM\ra\ga$ the regular function
$$
                    f^\sharp(m \sigma_Y(y))=f(m)
$$
does not belong to $\cO_I$, since it is nonconstant on the identity
fiber. Consequently it has a pole on a critical prime. In
particular when $I=\cJ$ we have $\bM=\bN$ by properness of $X$.

\subsection*{Local integrals}
Use the section of $L$ with divisor $\sum_j\lambda_jD_j$ to
define $H_{\cL,v}$ on $\bN(F_v)$. Define
\begin{align*}
 I_v&=\int_{\bN(F_v)}H_{\cL,v}(g)^{-\mathsf{a}}\,dg_v,\\
 I_{y,v}&=\int_{\bM(F_v)}H_{\cL,v}(m \sigma_Y(y))^{-\mathsf{a}}\,dm_v.
\end{align*}
Choose boundary metrics inducing the given metric on $L$ and
the corresponding metric on $-K_X$. The first integrand with
measure is
$$
 d\omega_{H,v}\prod_j\|s_j\|_v^{\mathsf{a}\lambda_j-\kappa_j},
$$
up to the choice of scalar in the invariant form, fixed by
$dg$. All the exponents are nonnegative. Thus $I_v$ is finite
and positive. Disintegration gives finiteness of $I_{y,v}$ for
almost all $y$. Translation by $\sigma_Y(y)^{-1}\sigma_Y(y')$ compares the
heights for any two fibers with bounded ratio, by compactness
of $X(F_v)$ and the boundary linearizations. This proves
finiteness for every $y$.
The relevant identity is
$$
 m \sigma_Y(y')=m \sigma_Y(y)\,[\sigma_Y(y)^{-1}\sigma_Y(y')] .
$$
For integral $y,y'$ at a good place the bracket belongs to
$\bN(\mo_v)$. Right translation by this element preserves the
height and the tube and leaves $m$ unchanged. This argument
uses the section of the homogeneous space and does not require
$\bM$ to be normal in $\bN$.

Keep one height coordinate for each critical divisor. Distribute
the noncritical part of $\log(H_{\cL,v})$ equally among the
$\mathsf b$ critical terms by putting
$$
 u^I_{j,v}=u_{j,v}+
 \frac{1}{\mathsf b\lambda_j}\sum_{k\notin I}\lambda_k u_{k,v},
 \qquad j\in I .
$$
Thus $\sum_{j\in I}\lambda_j u^I_{j,v}=\log(H_{\cL,v})$.
These coordinates are bounded below at every place and nonnegative
at good places. Write $\mu_{\cL,v}$ for the image of
$H_{\cL,v}^{-\mathsf{a}}dg_v$ under $u^I_v=(u^I_{j,v})_{j\in I}$
and $\mu_{\cL,y,v}$ for the corresponding measure on the same
space $\R^I$ obtained from the fiber.
Let $r_j(v)$ be the number of geometric components of $D_j$
fixed by Frobenius. For a fixed $\eps>0$ sufficiently small,
at all good places we have
\begin{equation}
\label{eqn:criticalmeasure}
 \mu_{\cL,v}=\delta_0+\sum_{j\in I}\frac{r_j(v)}{q_v}
                 \delta_{(\log(q_v))e_j}
              +O_{\rm TV}(q_v^{-1-\eps}).
\end{equation}
Indeed on a first contact with $D_j$, $j\in I$, we have
$u^I_v=(\log(q_v))e_j$ and the extra metric factors are one. All contacts with the complement of the open strata have
mass $O(q_v^{-2})$, as do higher orders at smooth points.
At first contacts on a noncritical component the gain is
$q_v^{-(\mathsf{a}\lambda_j-\kappa_j)}$. This proves the estimate by
the calculation of Section~\ref{sect:volume}.

At good places $\mathsf{q}$ is integral on $\bN(\mo_v)$ and on all the
critical first contact tubes, by the extension just proved.
For any $y\in Y(\mo_v)$ right translation by $\sigma_Y(y)\in\bN(\mo_v)$
identifies the slice at zero with the slice at $y$, preserving
each of these sets and all boundary heights. Since $Y(\mo_v)$ has volume
one, the image measure on each integral fiber equals the
restriction of the full integral to $\mathsf{q}^{-1}(Y(\mo_v))$, pushed
forward by $u^I_v$. In particular,
\begin{equation}
\label{eqn:badbase}
 \int_{\mathsf{q}(g)\notin Y(\mo_v)}H_{\cL,v}(g)^{-\mathsf{a}}\,dg_v
      \ll q_v^{-1-\eps}.
\end{equation}
It follows that \eqref{eqn:criticalmeasure} holds for $\mu_{\cL,y,v}$
when $y$ is integral. In this case
$H_{\cL,v}(m\sigma_Y(y))^{-\mathsf a}dm_v$ gives $\bM(\mo_v)$
mass one.

\section{Volumes and rational points on the fibers}
\label{sect:fibercount}

For $y\in Y(F)$ write $V_y(B)$ for the $dm$-volume in $\bM(\A)$
given by $H_{\cL}(m \sigma_Y(y))\le B$ and $V(B)$ for the corresponding
$dg$-volume in $\bN(\A)$.

\begin{prop}
\label{prop:fibervolume}
We have $V_y(B)\sim \mathsf{c}_y B^{\mathsf{a}}\log(B)^{\mathsf{b}-1}$, where
\begin{equation}
\label{eqn:fiberconstant}
 \mathsf{c}_y=\frac{\prod_{j\in I}(\rho_{F_j}/\lambda_j)}
            {\mathsf{a}(\mathsf{b}-1)!}
 \prod_v\left(I_{y,v}\prod_{j\in I}\zeta_{F_j,v}(1)^{-1}\right)>0 .
\end{equation}
The analogous formula for $V(B)$ holds with $I_v$ in place
of $I_{y,v}$ and constant denoted by $\mathsf{c}$. On any fixed finite
set of places the normalized restricted Haar measures converge
to the product of the local measures weighted by $H_{\cL,v}^{-\mathsf{a}}$
and normalized to mass one.
\end{prop}
\begin{proof}
Fix $y$ and enlarge $S$ to include the places where $y$ is
nonintegral and those of a product test $\phi=\prod_v\phi_v$
with bounded continuous factors, equal to one off $S$.
Apply Lemma~\ref{lemm:ideals} to the fiber with $I'=I$,
trivial phases, coordinates $u^I=\sum_v u^I_v$ and measure
$H_{\cL}^{-\mathsf a}dm$. Indeed $r_j(v)$ counts the degree-one
primes of $F_j$ over $v$, so \eqref{eqn:criticalmeasure} gives
the required expansion. We obtain a uniform box bound and,
as all critical coordinates of $t$ tend to infinity,
$$
 \int_{\bM(\A)}\phi\,\psi(u^I-t)H_{\cL}^{-\mathsf a}\,dm
 \longrightarrow A_y(\phi)\int_{\R^I}\psi(w)\,dw,
$$
where $\psi\in\sC_c(\R^I)$ and
$$
 A_y(\phi)=\Big(\prod_{j\in I}\rho_{F_j}\Big)
 \prod_v\left(
 \frac{\int_{\bM(F_v)}\phi_v(m)H_{\cL,v}(m\sigma_Y(y))^{-\mathsf a}\,dm_v}
 {\prod_{j\in I}\zeta_{F_j,v}(1)}\right).
$$
For $\phi=1$ the local ratios are positive and equal to
$1+O(q_v^{-1-\eps})$ outside $S$.

Put $\lambda(t)=\sum_{j\in I}\lambda_j t_j$. The measure in
height coordinates is supported in a translate of $\R_{\ge0}^I$.
The proof of \eqref{eqn:slice} therefore applies with this
orthant and $\lambda$ in place of $\Eff(X)^\vee$ and $\kappa$.
The slice $\lambda=1$ has measure
$$
 \int_{\substack{t\ge0\\\lambda(t)=1}}\frac{dt}{d\lambda}
 =\frac{1}{(\mathsf b-1)!\prod_{j\in I}\lambda_j},
$$
by the substitution $t_j\mapsto\lambda_jt_j$. In the variable
$z=\lambda(u^I)-\log(B)$ integrate $e^{\mathsf a z}\one_{\{z\le0\}}$.
The unit slabs in the proof of \eqref{eqn:angular} bound the
normalized tail $z<-T$ by $O_\phi(e^{-\mathsf a T})$. Hence
$$
 \lim_{B\ra\infty}
 \frac{\int_{H_{\cL}(m\sigma_Y(y))\le B}\phi(m)\,dm}
      {B^{\mathsf a}\log(B)^{\mathsf b-1}}
 =\frac{A_y(\phi)}
        {\mathsf a(\mathsf b-1)!\prod_{j\in I}\lambda_j}.
$$
Taking $\phi=1$ gives \eqref{eqn:fiberconstant}. Dividing by
this case gives the stated local limits for product tests.
Tightness of the projections gives tightness on any finite
product, where product tests determine the limit.
The identical argument with $dg$ and $\mu_{\cL,v}$ gives the
assertions on $\bN(\A)$.
\end{proof}

\begin{prop}
\label{prop:fiberrational}
The number of $m\in\bM(F)$ with $H_{\cL}(m \sigma_Y(y))\le B$ is
asymptotic to $V_y(B)$. The same holds after removing any
proper closed subset of this fiber.
\end{prop}
\begin{proof}
Take $Y_v$ in Proposition~\ref{prop:average} to be the local
closure of the fiber in $X(F_v)$, with $\mathsf{y}_v=m_v \sigma_Y(y)$. Use
the indicator of the height ball divided by $V_y(B)$ as weight.
Proposition~\ref{prop:fibervolume} gives \eqref{eqn:scalar}.
Choose a critical geometric prime where $f^\sharp$ has a pole.
At the split primes of Lemma~\ref{lemm:shell}, Lang--Weil
and invariance over integral base points give the first contact
tube of this component mass $p^{-1}+O(p^{-3/2})$ on the fiber.
By \eqref{eqn:criticalmeasure} the total mass is $1+O(p^{-1})$,
so normalization changes this estimate by $O(p^{-2})$.
The local height is constant there, and $m_v$ is recovered
continuously by right translation by $\sigma_Y(y)^{-1}$.
This gives {\rm(3)} for the single parameter value.
The pushforward under $f$ of normalized Haar measure on this
slice equals the pushforward under $f^\sharp$ of normalized
Haar measure on the whole tube. Indeed all its base
coordinates are integral, and $m \sigma_Y(y')$ belongs to the
tube for one integral $y'$ if and only if it does for every
integral $y'$. Only the restriction to $\bM$ needs to be
additive in Proposition~\ref{prop:average}.
Apply Lemma~\ref{lemm:shell} to the regular function $f^\sharp$
on $\bN$ to get \eqref{eqn:twoest}. Thus we may insert
a continuous function of $[m]$ of mean one without changing
the limit, also in the presence of local tests.

Periodize a nonnegative bump of integral one in $\bM(\A)$.
After unfolding, $m$ runs through rational points translated
on the right by $k$ in its support. On $X$ the translation is
by $\sigma_Y(y)^{-1}k\sigma_Y(y)$. For fixed $y$ and $\eps>0$ the height distortion lies
between $e^{-\eps}$ and $e^{\eps}$ for a sufficiently
small bump. The two volumes at $Be^{\pm\eps}$ divided by
$V_y(B)$ tend to $e^{\pm \mathsf{a}\eps}$. Letting $\eps$ tend
to zero proves the assertion, with continuous local tests by
uniform continuity. A proper closed subset of the fiber has
measure zero at any one place. Its projective closure also has
zero limiting mass there. This proves the last assertion.
\end{proof}

\begin{proof}[Proof of Theorem~\ref{thm:big}]
{\em Step 1. Tightness.}
We verify that the sum over rational fibers can be truncated
uniformly. The images under $\mathsf{q}$ of the normalized full volume
measures of the height balls are tight on $Y(\A)$ as $B$ tends
to infinity. For a good $v$ the volume outside that place at
bound $R$ is at most $V(R)$ by inserting $\bN(\mo_v)$ there.
Since $H_{\cL,v}\ge1$, the relative volume of the part of the
height ball where $\mathsf{q}(g_v)\notin Y(\mo_v)$ is at most
$$
 \int_{\mathsf{q}(g_v)\notin Y(\mo_v)}
     \frac{V(B/H_{\cL,v}(g_v))}{V(B)}\,dg_v
 \ll\int_{\mathsf{q}(g_v)\notin Y(\mo_v)}H_{\cL,v}^{-\mathsf{a}}\,dg_v
 \ll q_v^{-1-\eps}.
$$
Here we used Proposition~\ref{prop:fibervolume} and the global
lower bound for $H_{\cL}$. The sum outside a finite set is
arbitrarily small. At the remaining places tightness follows
from the convergence of the projected measures in
Proposition~\ref{prop:fibervolume}.

\medskip\no{\em Step 2. Truncation of the sum over the fibers.}
Choose a relatively compact identity neighborhood $\Omega_0$ of
positive measure in $\bN(\A)$ whose rational left translates
are disjoint. On $g\Omega_0$ the height is at most $\mathsf{c}_{\Omega_0} H_{\cL}(g)$
for fixed $\mathsf{c}_{\Omega_0}$. If $\mathsf{q}(g\Omega_0)$ meets a given compact $C\subset Y(\A)$
then $\mathsf{q}(g)\in C\,\overline{\Omega_0}^{-1}$ by the right action. This
last compact contains only finitely many rational base points.
Consequently the count outside those fibers times $\vol(\Omega_0)$ is
bounded by the volume at $\mathsf{c}_{\Omega_0} B$ mapping outside $C$. After
division by $B^{\mathsf{a}}\log(B)^{\mathsf{b}-1}$ its upper limit can be made
arbitrarily small. Proposition~\ref{prop:fiberrational} now gives
$$
 \mathsf{c}(W,\cL)=
 \sum_{\substack{y\in Y(F)\\ \bM \sigma_Y(y)\cap W\ne\emptyset}} \mathsf{c}_y .
$$
The sum is positive since $\bN(F)$ is Zariski dense. The comparison
with the full adelic volume takes the form
$$
             \frac{\mathsf{c}_y}{\mathsf{c}}=\prod_v\frac{I_{y,v}}{I_v}.
$$
Each local ratio is the density at $y$ of the image under $\mathsf{q}$
of the normalized local measure, with respect to $dy_v$. These
densities are continuous by the uniform comparison of nearby
fibers under right translation, and the product converges by
\eqref{eqn:badbase}. For the anticanonical class all primes are critical, so there is a
single term, equal to $\al(X)\tau(-\cK_X)$.
\end{proof}

\subsection*{Example}
Take $X=\P^1\times\P^1$ over $\Q$ with the usual maximum heights
and $L=\cO(1,m)$, $m\ge2$. The first boundary component is critical
and the base is the second affine
line. For the usual height $H_1$ on the affine line we have,
for $\Re(s)>2$,
\begin{align*}
 \zeta_{H_1}(s)&=\sum_{x\in\Q}H_1(x)^{-s}
        =4\frac{\zeta(s-1)}{\zeta(s)}-1,\\
 I_1(s)&=\int_{\A_\Q}H_1(x)^{-s}\,dx
        =\frac{2s}{s-1}\frac{\zeta(s-1)}{\zeta(s)} .
\end{align*}
The first identity follows by counting primitive pairs modulo
sign and removing infinity. In the second the real integral
is $2s/(s-1)$ and the finite factors are geometric series.
The residues at $2$ agree. The rational and adelic leading
constants are this residue divided by two, multiplied by
$\zeta_{H_1}(2m)$ and $I_1(2m)$ respectively. Indeed
$$
 \zeta_{H_1}(2m)-I_1(2m)=
 \frac{2(2m-2)}{2m-1}\frac{\zeta(2m-1)}{\zeta(2m)}-1>0.
$$
The contribution of the affine fiber above $y\in\Q$ is precisely
$$
 \frac{2}{\zeta(2)}H_1(y)^{-2m}.
$$
Deleting that fiber subtracts this amount from the leading
coefficient, although its base point has adelic measure zero.

\section{Schubert varieties}
\label{sect:schubert}

\notetarget{cell}
Let $\bG$ be split semi-simple and fix a split maximal torus
$\bT\subseteq\bB\subseteq\bP$, with $\bB$ a Borel subgroup and
$\bP$ a parabolic. Write $W_{\bG}$ and $W_{\bP}$ for the Weyl
groups of $\bG$ and the Levi subgroup of $\bP$ containing $\bT$.
For $w\in W_{\bG}$ we denote by $\dot w\in N_{\bG}(\bT)(F)$ a
representative of $w$.
For a minimal coset representative $\varsigma$ in $W_{\bP}\ba W_{\bG}$
of length $d>0$, put
$$
 X^\circ_{\varsigma}=\bP\ba\bP\dot{\varsigma}\bB,\qquad
 X_{\varsigma}=\overline{X^\circ_{\varsigma}}\subseteq\bP\ba\bG . \notetarget{uniprad}
$$
For any parabolic $\bQ$, we write $\mathrm{R}_u(\bQ)$ for its
unipotent radical, the largest connected normal unipotent subgroup of $\bQ$.
The map $n\mapsto\bP\dot{\varsigma} n$ identifies the Bruhat cell
$X^\circ_{\varsigma}$ with the unipotent group
$$
 \bN_{\varsigma}=\mathrm{R}_u(\bB)\cap\dot{\varsigma}^{-1}\mathrm{R}_u(\bP^-)\dot{\varsigma}
$$
acting by right translation. Here $\bP^-$ is the opposite parabolic
with the same Levi. We write $L_\lambda$ for the
homogeneous line bundle with right fiber character $\lambda$ at
$\bP 1$, passing to the simply connected cover when necessary.
In particular dominant weights give globally generated bundles
when they are characters of the parabolic.

\begin{coro}
\label{coro:schubert}
Let $\pi:\widetilde X_{\varsigma}\ra X_{\varsigma}$ be the Bott--Samelson resolution for a reduced
word $\varsigma=s_{i_1}\cdots s_{i_d}$. For a metrized big line bundle
$\cL$ on $\widetilde X_{\varsigma}$ and every nonempty open $W\subset X^\circ_{\varsigma}$ we have
$$
 N(W(F),H_{\cL};B)\sim \mathsf{c}(W,\cL)B^{\mathsf{a}(\widetilde X_{\varsigma},L)}
                         \log(B)^{\mathsf{b}(\widetilde X_{\varsigma},L)-1}.
$$
For $L$ pulled back from a dominant weight $\lambda$ on
$\bP\ba\bG$ assume $\langle\lambda,\beta_j^\vee\rangle>0$ for
all $j$, as holds for an ample weight. Then
the coefficients in \eqref{eqn:critical} are
\begin{equation}
\label{eqn:roots}
 \lambda_j=\langle\lambda,\beta_j^\vee\rangle,\qquad
 \kappa_j=1+\langle\rho,\beta_j^\vee\rangle,\qquad
 \beta_j=s_{i_1}\cdots s_{i_{j-1}}(\alpha_{i_j}),
\end{equation}
where $\rho$ is half the sum of positive roots.
\end{coro}

\begin{proof}
Write $\bP_{i_j}$ for the minimal parabolic attached to $s_{i_j}$.
On $\prod_j\bP_{i_j}$ take the equivalence
$$
 (p_1,\ldots,p_d)\sim
 (b_0^{-1}p_1b_1,\ldots,b_{d-1}^{-1}p_d b_d),
 \quad b_0,\ldots,b_{d-1}\in\bB,\quad b_d=1 .
$$
The resulting Bott--Samelson variety $\widetilde X_{\varsigma}$ has a right $\bB$-action
on the last factor. The map to $\bP p_1\cdots p_d$ is
$\bB$-equivariant and is an isomorphism over $X^\circ_{\varsigma}$. The boundary
prime $D_j$ is given by $p_j\in\bB$. Forgetting the first factor
at each stage gives a tower of $\P^1$-bundles. These bundles
with their sections give an integral Picard basis and a strict
normal crossings divisor \cite[Proposition~2.2.6]{BrionFlag}.
Apply Theorem~\ref{thm:big}.

To compute the orders in \eqref{eqn:roots}, let $v_\lambda$
be a highest weight vector in the irreducible representation
$V_\lambda$ of highest weight $\lambda$, with the right action
$v\cdot g=g^{-1}v$. The line over $\bP g$ is spanned by
$v_\lambda\cdot g$ and its dual defines $L_\lambda$. The $\varsigma^{-1}\lambda$ coordinate
is nonzero on $X^\circ_{\varsigma}$, since the positive root
groups raise the usual weights. Its divisor on $\widetilde X_{\varsigma}$ is therefore
supported on the $D_j$. To compute the order at $D_j$, take $p_k=\dot s_{i_k}$
for $k\ne j$ and vary $p_j$ through the negative simple root
subgroup at the identity. This curve is transverse to $D_j$ and
misses the other boundary primes. The inverse prefix gives an
extremal vector of weight $s_{i_{j-1}}\cdots s_{i_1}\lambda$.
By reducedness it is highest for $\alpha_{i_j}$, with string
length $\langle\lambda,\beta_j^\vee\rangle$. The bottom of the
string gives the desired coordinate after the inverse suffix,
and its order is the string length. For the second formula use
$$
 \omega_{\widetilde X_{\varsigma}}\Big(\sum_j D_j\Big)=\pi_{\bB}^*L_{-\rho}
$$
for the product map $\pi_{\bB}$ to $\bB\ba\bG$, cf.
\cite[Proposition~2.2.7]{BrionFlag}. Indeed the product of the
left side with $\pi_{\bB}^*L_\rho$ has degree $-2+1+1=0$
on the $\P^1$-fiber obtained by varying $p_1$. Thus it comes from the shorter
word. Restriction to the identity section and adjunction give
the same product at that stage. Induction gives the formula
for every root system. The $\beta_j$ form the
inversion set of $\varsigma^{-1}$. None is a positive Levi root of $\bP$,
so that an ample weight on $\bP\ba\bG$ gives positive $\lambda_j$.
\end{proof}

\subsection*{Relative Bruhat cells}
Now let $\bG$ be semi-simple over $F$, with rational parabolics
$\bP_0\subseteq\bP$, where $\bP_0$ is minimal. Let $\bM_0$ be the
centralizer of a maximal split torus in $\bP_0$. Choose an opposite
$\bP^-$ with common Levi containing $\bM_0$. For a relative Weyl
group element $\varsigma$ with rational representative
$\dot{\varsigma}$, put
$$
 X^\circ_{\varsigma}=\bP\ba\bP\dot{\varsigma}\bP_0,\qquad
 X_{\varsigma}=\overline{X^\circ_{\varsigma}} .
$$
The unipotent group
$\mathrm{R}_u(\bP_0)\cap\dot{\varsigma}^{-1}\mathrm{R}_u(\bP^-)\dot{\varsigma}$
acts simply transitively from the right on $X^\circ_{\varsigma}$.
Indeed, over a splitting field choose a maximal torus in $\bM_0$
and adjust $\dot{\varsigma}$ by $\bM_0$ to normalize it.
The resulting absolute Weyl element $\varsigma'$ normalizes
$W_{\bP_0}\subseteq W_{\bP}$, so
$W_{\bP}\varsigma' W_{\bP_0}=W_{\bP}\varsigma'$.
Hence the relative cell is one absolute Bruhat cell. For a Borel
subgroup in $\bP_0$ containing the torus, its parameters correspond
to the positive roots carried by $\varsigma'$ into the roots
of $\mathrm{R}_u(\bP^-)$. None belongs to $\bM_0$, which proves the claim.

\begin{coro}
\label{coro:relative}
For a positive-dimensional relative cell $X^\circ_{\varsigma}$
and a metrized big line bundle on $X_{\varsigma}$, the asymptotic
of Corollary~\ref{coro:schubert} holds on every nonempty open
$W\subset X^\circ_{\varsigma}$, with the invariants of the pullback
to a smooth equivariant resolution over $F$. The integer $\mathsf{b}$ counts
Galois orbits of critical geometric primes. If $X_{\varsigma}$ is
smooth and the height anticanonical, the coefficient is Peyre's
constant.
\end{coro}
\begin{proof}
Take an equivariant resolution preserving $X^\circ_{\varsigma}$
\cite{bierstone-milman}. Compare over a splitting field with
a Bott--Samelson model on a common smooth equivariant refinement.
At the threshold $\mathsf{a}$, the pullback of $K+\mathsf{a}L$ has nonnegative
boundary coefficients. Passing to the canonical class of the
refinement adds a strictly positive discrepancy at each exceptional
prime and preserves the coefficients on strict transforms.
Thus the threshold and critical valuations agree. The geometric
boundary basis descends by orbit sums by Proposition~\ref{prop:pic}.
Apply Theorem~\ref{thm:big} to the pullback, which preserves
heights on $X^\circ_{\varsigma}$. In the smooth anticanonical
case use $\mathbf{(S)}$ on $X_{\varsigma}$ itself. The group is
unipotent, so no condition on the boundary is needed.
\end{proof}

\paperpart{Spherical homogeneous spaces}

\section{Rational orbits and adelic periods}
\label{sect:unfolding}

In this part, $\bG$ is simply connected and semi-simple.
Write $U=\bH\ba\bG$, $o=\bH 1$ and $z\cdot g$ for right
translation. For $z=o\cdot a$ over $\bar F$ the stabilizer is
$a^{-1}\bH a$. The orbit of a rational point $z$ under $\bG(F)$
is parametrized by $\bG_z(F)\ba\bG(F)$.
We first consider $\mathbf{(H)}$ and explain how the extra coordinates
of Proposition~\ref{prop:pic} enter the count.
\subsection*{Counting via adelic periods}
Gorodnik and Oh \cite[Theorem 1.1]{GO} count rational points on
homogeneous spaces by translating adelic periods, assuming 
that the stabilizer is semi-simple and maximal among proper connected
$F$-subgroups, that the height bundle has a section with nonvanishing
locus $U$, and that $\bG(F_v)$ acts transitively on $U(F_v)$ for
almost all $v$.
By Borovoi \cite[Appendix A, Theorem A.1.2]{GO}, the last condition
is equivalent to finiteness of $U(F)/\bG(F)$.
For diagonal embeddings, Gorodnik, Takloo-Bighash and Tschinkel
\cite{GTT} use multiple mixing. Blomer, Br\"udern, Derenthal and
Gagliardi use universal torsors to count points on spherical Fano
varieties of semi-simple rank one, in  \cite{BBDGa} and \cite{BBDGb}, with a thin exceptional set in one case.
In our setting, $\bH$ may have nontrivial characters and need not be
maximal. We sum over all rational orbits. 

For $z\in U(F)$ let
$$
\bG_z=\{g\in\bG\mid z\cdot g=z\} \notetarget{stabilizer}
$$ 
be its stabilizer. In the absence of
$F$-characters of $\bG_z$, the periods in question are
$$
\frac{1}{\tau(\bG_z)}\int_{[\bG_z]}\Psi(hg)\,dh,\qquad
\Psi\in\sC_c([\bG]).
$$
In general, we integrate over the kernel of the adelic absolute values
of the characters. The remaining variables give precisely the height
coordinates coming from $\Pic(U)$.

We show that in the resulting integrals the periods can be replaced
by the mean of $\Psi$ on $[\bG]$. The difficulty is to exclude both
escape of mass and concentration on a proper subgroup, as the
stabilizers vary. In particular, a split torus may centralize $\bL$,
as in the block embedding $\SL_{n-1}\subset\SL_n$.
We use polynomial nondivergence and the description of weak
limits of total mass one in \cite[Theorems 7.2 and 1.7(2)]{GO}.

The role of sphericity of $\bL$ is quite specific. In each irreducible
constituent of an exterior power of $\Lie(\bG)$ the space of
$\bL$-fixed vectors has dimension at most one. A finite collection of
lines thus suffices for both parts of the argument. The products of
local norms of vectors on these lines are controlled by heights of
effective divisors, up to terms supported on sets of codimension at
least two. The estimates of Section~\ref{sect:volume} control these
terms in measure. We prove equidistribution in Section~\ref{sect:periods}
and verify Proposition~\ref{prop:criterion} in Section~\ref{sect:proofs}.

On real arithmetic quotients, Zhang \cite{ZhO,ZhB} studies limits
of translates for observable subgroups and gives a nondivergence
criterion in terms of parabolic exterior vectors. Wieser \cite{Wie}
obtains effective estimates allowing nontrivial centralizers.
For effective equidistribution on anisotropic adelic quotients,
see Einsiedler, Lindenstrauss, Mohammadi and Wieser \cite{ELMW}.

\subsection*{The sphericity condition}
Work over $\bar F$. Write $\mathfrak b$ for the Lie algebra
of a Borel subgroup and $\mathfrak l$ for the derived algebra
of $\Lie(\bH)$. The necessary and sufficient condition is
$$
             \mathfrak b+\Ad(g^{-1})\mathfrak l=\mg_{\bar F}
             \quad\text{for some }g\in\bG(\bar F).
$$
This is surjectivity of the orbit differential at $\bL g$ in $\bL\ba\bG$.
One can thus check the rank over the function field of the big
cell. Equivalently, in the classification of connected reductive
spherical subgroups one takes a semi-simple spherical subgroup
$\bL$ and adjoins any torus in its centralizer. Indeed the
connected center of $\bH$ is such a torus and the product has
derived group $\bL$. For the classification and the criterion
in terms of the colors see \cite[Section~1 and Proposition~2.3]{BrP}.

Here are some geometric pairs, up to central isogeny. In the
block entries $p,q\ge1$ and $\mathrm S$ imposes determinant one.
$$
\begin{array}{lll}
 \bG & \bH & \mathbf{(H)}\\ \hline
 \bG_1\times\bG_1 & \diag(\bG_1)&\text{yes}\\
 \SL_n &\SO_n,\quad n\ge3&\text{yes}\\
 \SL_{2n}& \mathrm{Sp}_{2n},\quad n\ge2 &\text{yes}\\
 \SL_{p+q}&\mathrm{S}(\GL_p\times\GL_q),\quad p<q &\text{yes}\\
 \SL_{p+q}&\SL_p\times\SL_q,\quad p<q&\text{yes}\\
 \SL_{2p}&\mathrm{S}(\GL_p\times\GL_p)&\text{no}\\
 \SL_{2p}&\SL_p\times\SL_p&\text{no}\\
 \bG&\text{a torus}&\text{no}
\end{array}
$$
In the first three rows the stabilizer is semi-simple and symmetric.
For the block rows let $\SL_{p+q}$ act on subspaces of column vectors
by $P\cdot g=g^{-1}P$, and let $\bB$ be the upper triangular Borel
subgroup. Decompose the space of column vectors into the span of
the $p$ sums $e_i+e_{p+q+1-i}$ and the span of the $p$ differences
$e_i-e_{p+q+1-i}$ together with the $q-p$ middle basis vectors.
The stabilizer of this decomposition is the centralizer of the
involution which interchanges $e_i$ and $e_{p+q+1-i}$ for $i\le p$
and acts as $-1$ on the middle vectors. An upper triangular matrix
commutes with this involution precisely when its outer block is
diagonal, with entries paired by $i\mapsto p+q+1-i$, its middle
block is upper triangular, and all its other entries vanish.
Thus the stabilizer in $\bB$ has dimension
$$
p+(q-p)(q-p+1)/2-1,
$$
and the $\bB$-orbit of the decomposition has dimension $2pq$.
It is therefore open, which gives sphericity of
$\mathrm{S}(\GL_p\times\GL_q)$. On the first summand the stabilizer
in $\bB$ acts through the $p$ paired diagonal entries. For $p<q$
their product takes arbitrary values, compensated by the determinant
of the middle block. Thus this stabilizer is transitive on the fiber
of $(\SL_p\times\SL_q)\ba\SL_{p+q}$ over the decomposition, a
one-dimensional torus, and $\bB$ has an open orbit there as well.
For $p=q$ there is no middle block and the product has square one,
so that no Borel subgroup has an open orbit on
$(\SL_p\times\SL_p)\ba\SL_{2p}$. Finally, a torus has trivial
derived group, and a Borel subgroup is proper.

\subsection*{The boundary}
When $-K_X$ is nef we compare the count on $U$ with the count off
the exceptional set of \cite[Conjecture 5.2]{LST}.
In Section~\ref{sect:upper} we establish upper bounds on spherical
orbits, allowing disconnected stabilizers. For connected stabilizers
we obtain the predicted power of the logarithm.
Section~\ref{sect:exceptional} gives a sufficient condition for the
two counts to have the same leading term. It holds, in particular,
when $\mathsf{b}=1$ or the weight lattice of $U_{\bar F}$ is saturated.
We apply these results to the block embedding, symmetric ternary
forms, and complementary planes, including a unitary form, in
Sections~\ref{sect:block}--\ref{sect:planes}.

For example, consider the action $M\cdot g=g^{\rm t}Mg$ of $\SL_3$ on symmetric ternary forms
of determinant one. Over $\bar F$ the stabilizer is $\SO_3$.
Over $F$ there are infinitely many orbits, and the stabilizers need not
be isomorphic over $F_v$. On the smooth Fano compactification obtained
by blowing up the singular locus of the cubic fivefold
$\det(M)=t^3$ in $\P^6$, with $M$ symmetric, we find
$$
N(B)\sim \frac{1}{12}\,\tau(-\cK_X) B\log(B).
$$
In this example the exceptional set of Lehmann, Sengupta and Tanimoto
\cite[Definition 5.1]{LST} consists precisely of the rational points
on the boundary, see Section~\ref{sect:ternary}.

\subsection*{Height coordinates on the group}
\notetarget{transportz}
For the rest of this section it suffices that $\bH$ be connected.
In particular we allow nonreductive stabilizers when studying
boundary orbits.

Let $z\in U(F)$ and put $\Omega_z=z\cdot\bG(\A)$. The groups $\bG_z$
are inner forms of $\bH$. Indeed, if $z=o\cdot a$ with
$a\in\bG(\bar F)$ then $h\mapsto aha^{-1}$ identifies $\bG_z$ with
$\bH$ over $\bar F$. The induced identification of character
lattices is canonical and Galois equivariant, since changing $a$
gives an inner automorphism of $\bH$.

Write $\la_z(g)=\bh_g(z)$ for the height of
Section~\ref{sect:criterion} transported under right translation
by $g$. Thus for each basis bundle $L$ with its induced metric
and a fixed $0\ne e_{z,L}\in L_z(F)$ we have
$$
\langle L,\la_z(g)\rangle=-\sum_v\log(\|e_{z,L}\cdot g_v\|_v),
\qquad g\in\bG(\A).
$$
Let $\chi$ be the character of $\bG_z$ on the fiber of $L$ at $z$.
Since
$$
e_{z,L}\cdot(hg)=\chi(h)(e_{z,L}\cdot g),
$$
the product formula and the negative logarithm in the height give
\begin{align}
\la_z(\gamma)&=\bh(z\cdot\gamma),\qquad \gamma\in\bG(F),
     \label{eqn:rational}\\
\la_z(hg)&=\la_z(g)-(0,\Log_z(h)),\qquad h\in\bG_z(\A),
     \label{eqn:shift}\\
\Log_z(h)(\chi)&=\log(|\chi(h)|_\A),\qquad \chi\in \Xstar_F(\bG_z).
     \notag
\end{align}
The first $\mathsf{r}$ coordinates of $\la_z(g)$ are $u(z\cdot g)$, since the
canonical sections of the boundary bundles are invariant.
We denote the remaining $\mathsf{s}$ coordinates by $a_z(g)$. By
Proposition~\ref{prop:pic} the characters of the corresponding
bundles form a basis of $\Xstar_F(\bG_z)$, and we write $\Log_z$ in
this basis. The map $\Log_z$ is onto $\R^{\mathsf{s}}$, as is seen on a split
torus at infinity. In particular $\la_z(\gamma k)=\bh_k(z\cdot\gamma)$
and the uniform estimate \eqref{eqn:continuity} applies.

Here and throughout the argument for a connected stabilizer,
$\kappa(t)=\langle -K_X,t\rangle$ uses the full class, with
metrics on the chosen generators inducing the metric on $-K_X$.
On a boundary orbit we use the anticanonical class of its smooth
compactification. If the stabilizer acts nontrivially on the
determinant of the tangent space, \eqref{eqn:sigma} need not
hold and character coordinates contribute to $\kappa$.

\subsection*{Periods}
\notetarget{kernel}
For the stabilizer at $z$ put
$$
\bG_z(\A)^1:=\ker(\Log_z),\qquad [\bG_z]^1:=\bG_z(F)\ba\bG_z(\A)^1.
$$
We use Lebesgue measure $da$ dual to the integral character lattice.
With this convention the Tamagawa measure on $[\bG_z]^1$ has mass
$\tau(\bG_z)$. Write $d\bar h$ for its normalization to mass one.
For 
$$
\Psi\in\sC_c([\bG]), \quad y\in\Omega_z, \quad \text{ and } \quad a\in\R^{\mathsf{s}}
$$ 
put
\begin{equation}
\label{eqn:period}
\cP_z(\Psi;y,a):=\int_{[\bG_z]^1}\Psi(hg)\,d\bar h,
\qquad z\cdot g=y,\quad a_z(g)=a .
\end{equation}
For each $y$ the choices of $g$ form a coset $\bG_z(\A)g$
before prescribing $a$. By \eqref{eqn:shift}, prescribing $a$
cuts it down to a single coset $\bG_z(\A)^1g$. Thus the period
is well defined by right invariance of $d\bar h$.
We endow $[\bG]$ with Tamagawa measure $dg$, of total mass one
by \cite{Kot88}, see also \cite[Theorem~B.0.3]{Kal}.

\begin{prop}
\label{prop:unfold}
Let $\Phi$ be a nonnegative measurable function on $U(\A)\times\R^{\mathsf{s}}$
and $\Psi\ge0$. Then
\begin{align}
\label{eqn:unfold}
&\int_{\bG_z(F)\ba\bG(\A)}
  \Phi(z\cdot g,a_z(g))\,e^{-\kappa(\la_z(g))}\Psi(g)\,dg\\
&\qquad=\tau(\bG_z)\int_{\Omega_z}\int_{\R^{\mathsf{s}}}
       \Phi(y,a)\cP_z(\Psi;y,a)\,da\,d\nu(y).\notag
\end{align}
The identity holds also for absolutely integrable tests.
\end{prop}

\begin{proof}
{\em Step 1. Sections.}
\notetarget{orbitsection}
Choose local sections $\sigma_z(y)$ with $z\cdot \sigma_z(y)=y$ and write
$g=h \sigma_z(y)$ with $h\in\bG_z(\A)$. The orbit map is smooth. At almost
all places, integral points lift to integral points by Lang's theorem
and smooth lifting, so these sections give the restricted product
disintegration over $\Omega_z$.

\medskip\no{\em Step 2. The local densities.}
Choose a rational frame $e_z$ of $\det(T_zU)$ and write
$$
h_z(g):=-\sum_v\log(\|e_z\cdot g_v\|_{H,v})=\kappa(\la_z(g)).
$$
Use the right invariant differential on $\bG$. For $g=h \sigma_z(y)$
we have
$$
 dg\,g^{-1}=dh\,h^{-1}+\Ad(h)\big(d\sigma_z(y)\,\sigma_z(y)^{-1}\big).
$$
The vertical block gives right Haar measure on $\bG_z$.
Modulo $\Lie(\bG_z)$ the horizontal block identifies tangent
vectors at $y$ with those at $z$ by the differential of
$x\mapsto x\cdot g^{-1}$, with $g$ fixed. Indeed, for a path
$g(t)$ through $g$ its projection translated back to $z$ is
$z\cdot(g(t)g^{-1})$. The determinant of this block is the
reciprocal of the coefficient of $e_z\cdot g$ in the coordinate
frame, up to a fixed rational scalar. Relative to $d\omega_{H,v}$
the density is therefore $\|e_z\cdot g_v\|_{H,v}^{-1}$, with
the scalar canceling globally by the product formula.

\medskip\no{\em Step 3. Convergence factors.}
The geometric character lattice of $\bG_z$ is $P_U$, and $\bG$ has
no characters. Dividing the Tamagawa factors of $\bG$ by those of
$\bG_z$ therefore gives $\rho_{P_U}\prod_v\la_v(P_U)^{-1}$ in the
quotient, as in \eqref{eqn:nu}. Consequently
\begin{equation}
\label{eqn:right}
dg=e^{h_z(g)}\,d\nu(y)\,d_{\rm r}h,
\end{equation}
where $d_{\rm r}h$ is right Tamagawa measure on $\bG_z(\A)$ modulo
left rational points.

\medskip\no{\em Step 4. The character variables.}
The modular character of $\bG_z(\A)$ is the adelic absolute value of
an $F$-character, hence trivial on $\bG_z(\A)^1$. Right translates of
Haar measure on this kernel give the measures on the fibers of
$\Log_z$, each of mass $\tau(\bG_z)$. At fixed $y$ the remaining change
of variables is
$$
a=a_z(\sigma_z(y))-\Log_z(h),
$$
of absolute Jacobian one. In \eqref{eqn:unfold} the factor
$e^{h_z(g)}$ of \eqref{eqn:right} cancels $e^{-\kappa(\la_z(g))}$, and
integration in $da$ gives the identity.
\end{proof}

\medskip\no{\em The sign in \eqref{eqn:right}.}
Identify $\bB\ba\SL_2$ with the projective line of rows by
taking the last row, for $\bB$ upper triangular. The base point
is $z=[0:1]$. There are no boundary coordinates. In the coordinate
$[u:1]$ right multiplication by $h=\diag(a,a^{-1})$ sends
$u$ to $a^2u$. Thus the right tangent character is $a^2$ and
$$
h_z(hg)-h_z(g)=-2\log(|a|_\A).
$$
In coordinates
$h=n(u)\diag(a,a^{-1})$, right Haar measure is $du\,d^\times a$
up to a constant. Left multiplication by $\diag(c,c^{-1})$
scales this measure by $|c|_\A^2$, exactly canceled by the change
of $e^{h_z(g)}$ in \eqref{eqn:right}. The entire exponent here
comes from the character coordinate.

\begin{rem}
\label{rem:cover}
The calculation of \eqref{eqn:right} applies to any homogeneous space \(W\) with connected stabilizer and a metrization of \(-K_W\). For a finite equivariant étale map \(p:W\to V\) to an orbit in a smooth compactification \(Y\) of \(V\), we use
\[
-K_W=p^*(-K_Y|_V).
\]
In \eqref{eqn:nu} the local measure is then
the analytic pullback of the metric measure on $V(F_v)$.
In the convergence factors we replace $P_U$ by the geometric
character lattice of the stabilizer on $W$.
\end{rem}

\subsection*{Rational orbits in an adelic orbit}
Recall $\Br_U$ and $e_{\bb}$ from Section~\ref{sect:measures}.

\begin{lemm}
\label{lemm:orbits}
For a connected stabilizer $\bH$ the group $\Br_U$ is finite and
\begin{equation}
\label{eqn:orbits}
\sum_{z\in U(F)/\bG(F)}\tau(\bG_z)\one_{\Omega_z}(y)
       =\sum_{\bb\in\Br_U}e_{\bb}(y),\qquad y\in U(\A).
\end{equation}
\end{lemm}
\begin{proof}
{\em Step 1. The support.}
For $\bG$ simply connected semi-simple and $\bH$ connected,
the map $g\mapsto o\cdot g$ is a right $\bH$-torsor for
$g\ast h=h^{-1}g$ on the fibers. This torsor identifies
$\Pic(\bH)$ with the subgroup of $\Br(U)$ vanishing at $o$,
hence with $\Br_U$
\cite[Proposition~2.10(ii)]{CTX}. By
\cite[Theorem~3.2(ii)]{CTX} orthogonality of $y$ to $\Br_U$ is
equivalent to vanishing of the sum of the local pairings of the
transporter classes in $\HH^1(F_v,\bH)$ with every element of
$\Pic(\bH)$. These classes are trivial almost everywhere by
Lang's theorem and smooth lifting. Since $\bG$ satisfies the
Hasse principle (including the exceptional case settled in \cite{Cher}),
\cite[Theorem~3.3]{CTX} then gives
$y=z\cdot g$ with $z\in U(F)$ and $g\in\bG(\A)$. Conversely, such a
point gives trivial total pairing by reciprocity. This uses
the adelic orbit criterion, with no prescribed integral model
at the bad places.

\medskip\no{\em Step 2. The multiplicity.}
If $z$ is such a point, the rational orbits in $\Omega_z$ are
parametrized by
$$
\ker^1(F,\bG_z):=
\ker\left(\HH^1(F,\bG_z)\ra\prod_v\HH^1(F_v,\bG_z)\right).
$$
Indeed the transporter of two rational points defines a locally
trivial class, and each such class maps to the trivial class for
$\bG$. We have
\begin{equation}
\label{eqn:mass}
\tau(\bG_z)\cdot\#\ker^1(F,\bG_z)
=\#\big(\pi_1(\bG_{z,{\rm red}})_{\Gamma_F}\big)_{\rm tors}
=\#\Pic(\bH).
\end{equation}
Here $\pi_1$ denotes the algebraic fundamental group of the reductive
quotient. For reductive groups, see \cite{Sansuc,Kot,Kot88}
and \cite[Theorem~B.0.4 and
Corollary~B.0.5]{Kal}. Inner twisting preserves the Galois module
$\pi_1$.
In characteristic zero, the unipotent radical and its twists are
split. Successive additive quotients give trivial first cohomology
and Tamagawa number one. A Levi decomposition therefore gives the
same formula, since the determinant of the action on the radical
has adelic absolute value one on the character kernel.
For a rationally represented adelic orbit $\Omega$, put
$$
m_\Omega=\#((\Omega\cap U(F))/\bG(F)).
$$
For each representative
$z$ we have $m_\Omega=\#\ker^1(F,\bG_z)$, hence
$$
 m_\Omega\,\tau(\bG_z)=\#\Pic(\bH),
$$
by \eqref{eqn:mass}. Thus the orbit criterion determines the
support, and this identity gives the multiplicity there. Character
orthogonality proves \eqref{eqn:orbits}.
\end{proof}

\subsection*{Averaging}
Write $\Psi=\Psi_\bump$, as in Section~\ref{sect:criterion}, and
$\Omega_\bump=\supp(\bump)$.
For a nonnegative function $I_z$ on $\bG_z(F)\ba\bG(\A)$,
unfolding gives
\begin{equation}
\label{eqn:average}
\int_{\bG_z(F)\ba\bG(\A)} I_z(g)\Psi(g)\,dg
 =\sum_{\gamma\in\bG_z(F)\ba\bG(F)}
          \int_{\bG(\A)} I_z(\gamma k)\bump(k)\,dk .
\end{equation}
Indeed, fix representatives $\gamma$ for the indicated cosets.
Write the summation index in $\Psi(g)$ uniquely as
$\gamma^{-1}\delta$ with $\delta\in\bG_z(F)$. Unfold the sum
over $\delta$ and set $g=\gamma k$. Thus, the left side bounds
the number of points $z\cdot\gamma$ for which $I_z(\gamma k)\ge1$,
for all $k\in\Omega_\bump$.

\section{Equidistribution of periods}
\label{sect:periods}

Assume $\mathbf{(H)}$. Put
$\mg=\Lie(\bG)$, with $w\cdot g=\Ad(g^{-1})w$. Over a
finite Galois extension $F'/F$ decompose the exterior powers
of this right module
$$
\bigwedge^d\mg_{F'}=\bigoplus V,\qquad 1\le d\le\dim(\bG),
$$
into absolutely irreducible summands. Fix the projections onto these
summands. In what follows $V$ runs over the nontrivial summands
with $V^{\bL}\ne0$.

\subsection*{Fixed vectors and heights}

\begin{lemm}
\label{lemm:lines}
For each $V$ the space $V^{\bL}$ has dimension one. There are a
linearized line bundle $L_{V,F'}$ on $X_{F'}$ and an equivariant map
$$
\iota_V\,:\,L_{V,F'}^{-1}\ra V\otimes\cO_{X_{F'}}
$$
whose image at $z\in U$ is the line fixed by $[\bG_z,\bG_z]$.
The zero locus $B_V$ of $\iota_V$ has codimension at least two.
The class
$$
L_V:=\frac{1}{[F':F]}\,[\Nm_{F'/F}(L_{V,F'})]\in\Pic(X)_\Q
$$
is effective and nonzero.
\end{lemm}
\begin{proof}
The multiplicity assertion uses only the open Borel orbit.
Reductivity of the stabilizer ensures that its derived group
is semi-simple, a property used for the periods below.
Suppose that $v_1,v_2$ are independent fixed vectors. For a
nonzero Borel eigenvector $f\in V^\vee$ the functions
$$
 \bL g\longmapsto f(v_i\cdot g),\qquad i=1,2 ,
$$
are independent, since the translates of $f$ span $V^\vee$.
Their ratio is Borel invariant, contradicting sphericity of
$\bL\ba\bG$. Since $\bL$ is normal in $\bH$, the fixed line
is $\bH$-stable. The required equivariant map on the open orbit
is
$$
 U_{F'}\longrightarrow\P(V),\qquad \bH g\longmapsto V^{\bL}\cdot g.
$$

Intersect the generic line with the trivial bundle and take the
reflexive hull. This is a line bundle by smoothness. Its inclusion
in the trivial bundle extends by normality. The construction is
equivariant by uniqueness of the saturated extension in codimension
one. At every prime divisor the inclusion is primitive, and over
$U_{F'}$ it is the tautological inclusion. This proves the assertion
about $B_V$. Dualizing gives sections of $L_{V,F'}$. The map to $\P(V)$
is nonconstant, since $V$ has no $\bG$-invariant line. Thus $L_{V,F'}$
is effective and nontrivial. Its norm has positive intersection
with an ample complete intersection curve.
\end{proof}

Use maximum norms in fixed bases, with the absolute values of $F'$.
For each $V$ and $z\in U(F)$ choose a nonzero $F'$-vector $v_z$
on the fixed line in $V$ and put
\begin{equation}
\label{eqn:norm}
m_V(z,g):=\frac{1}{[F':F]}\sum_{w\in\Val(F')}\log(\|v_z\cdot g_w\|_w) .
\end{equation}
The product formula gives independence of the $F'$-vector.
It is essential to retain the scalar factors of the translated
vectors. Multiplication by an idele $c$ changes \eqref{eqn:norm}
by $[F':F]^{-1}\log(|c|_{\A_{F'}})$, without changing any local
projective point.

\begin{lemm}
\label{lemm:comparison}
There are functions $c_V$ on $U(\A)$ such that
\begin{equation}
\label{eqn:comparison}
m_V(z,g)=\langle L_V,\la_z(g)\rangle+c_V(z\cdot g)+O(1)
\end{equation}
uniformly in $z,g$. For every bounded box $\BBox\subset\R^{\mathsf{r}}$,
$$
\lim_{R\ra\infty}\Big(\sup_t\big(
\nu(\{y\mid u(y)\in t+\BBox,\ \max_V(|c_V(y)|)>R\})\big)\Big)=0.
$$
\end{lemm}
\begin{proof}
Metrize $L_{V,F'}$ adelically and take
$$
c_V(y)=\frac{1}{[F':F]}\sum_w\log(\|\iota_V(y_w)\|_w)
$$
with the operator norms. Pull $v_z$ back to a frame of $L_{V,F'}^{-1}$
at $z$ and transport it by $g$ to $z\cdot g$. The sum of its logarithmic
norms gives the height coordinate for $L_{V,F'}$, with positive sign.
For the norm bundle the local norm of a norm frame at $v$ is the
product over $w\mid v$, with no additional local degree. Comparing
with the basis metrizations on $X$ proves \eqref{eqn:comparison}.

Outside finitely many places the local norm of the inclusion is one
unless the reduction meets the union of the conjugates of $B_V$.
This union has codimension at least two. By \eqref{eqn:delete} the
mass in any box of points meeting it outside a growing finite set
tends to zero. At the remaining places exhaust $U(F_v)$ by compact
sets, on which the logarithms are bounded, and use
\eqref{eqn:delete} again. There are only finitely many $V$.
\end{proof}

\begin{lemm}
\label{lemm:GOlevel}
Let $S=S_\infty\cup\{v_*\}$, where $\bG$ is split at the finite
place $v_*$. Fix a compact open level $\bfK^S$ outside $S$, put
$\bG_S=\prod_{v\in S}\bG(F_v)$ and let
$\Gamma=\bG(F)\cap(\bG_S\bfK^S)$, viewed in $\bG_S$.
Fix a degree bound in a faithful matrix representation.
For each standard maximal proper $F$-parabolic subgroup
$\bP\subset\bG$, choose a nonzero rational top exterior vector
$w_{\bP}$ of the Lie algebra of its unipotent radical.
Fix product norms.

There is a finite set $\Xi\subset\bG(F)$, depending only on the
reduction data and the level, with the following property. For
$\eps,\delta>0$ there is a compact $C\subset\Gamma\ba\bG_S$, depending
also on the degree, the norms, $\eps$ and $\delta$, such that for
every path $p(t)$ in $\bG_S$ which is polynomial of the given degree
at $v_*$ and constant at the other places of $S$, and for every ball
$|t|_{v_*}<T$ with $T>1$, one of the following holds.
\begin{enumerate}
\item The class of $p(t)$ lies in $C$ for all $t$ in a subset of the
ball of relative additive Haar measure at least $1-\eps$.
\item For some standard maximal proper $F$-parabolic subgroup
$\bP$, some $\gamma\in\Gamma$ and some $\xi\in\Xi$, one has
\begin{equation}
\label{eqn:GO}
 \prod_{v\in S}\|w_{\bP}\cdot(\xi^{-1}\gamma^{-1}p(t)_v)\|_v\le\delta
                  \quad\text{throughout the ball}.
\end{equation}
\end{enumerate}
\end{lemm}
\begin{proof}
For identity components outside $v_*$ this is
\cite[Theorem~7.2 and Section~7.3]{GO}. The exterior vectors carry
the right action just defined. The finite set $\Xi$ comes from
reduction theory for $\Gamma$.
In passing to a smaller level of finite index one can enlarge
$\Xi$ by left multiplication by representatives for the cosets
of the new lattice in the old one, and take the full inverse
image of the compact set. For arbitrary levels one can first
pass to a common smaller level. In the anisotropic case the
quotient is compact.

Fix a compact identity neighborhood $C_\infty$ in the
archimedean group. Strong approximation away from $v_*$
applies because $\bG$ is simply connected and every simple
factor is noncompact there. Approximating in the archimedean
factors and imposing $\bfK^S$ at the other places shows that
$\Gamma$ projects densely to the archimedean group. Choose
$\gamma_0\in\Gamma$ so that the constant components of
$\gamma_0 p(t)$ form $c\in C_\infty$. Extend $c$ by one at $v_*$
and set $p_0(t)=\gamma_0 p(t)c^{-1}$. Its degree has not increased.
Put
$$
 \mathsf{c}_\infty=\max\left(1,\max_{\bP}\sup_{c\in C_\infty}
                  \prod_{v\mid\infty}\|\rho_{\bP}(c_v^{-1})\|_{\rm op}\right)
$$
where $\rho_{\bP}$ is the corresponding exterior power of $\Ad$. Apply the
single-place result with threshold $\delta/\mathsf{c}_\infty$, after allowing
for the fixed norm equivalences. If its first alternative holds
with a compact set $C_0$, then the first alternative holds for $p(t)$
with $C=C_0 C_\infty$. In the other case use
$$
 w_{\bP}\cdot(\xi^{-1}\gamma^{-1}\gamma_0 p(t))
    =\big(w_{\bP}\cdot(\xi^{-1}\gamma^{-1}p_0(t))\big)\cdot c .
$$
Thus \eqref{eqn:GO} holds for $p(t)$ with $\gamma_0^{-1}\gamma\in\Gamma$
in place of $\gamma$ and with the same $\bP$ and $\xi$.
\end{proof}

\subsection*{A criterion for equidistribution}
A finite place $v$ is {\em strongly isotropic} for a semi-simple group
if every nontrivial connected normal $F_v$-subgroup has noncompact
$F_v$-points. For a sequence $z_i\in U(F)$ put
$$
\bL_i:=[\bG_{z_i},\bG_{z_i}],\qquad
\pi_i\,:\,\widetilde{\bL}_i\ra\bL_i
$$
for the derived stabilizers and their simply connected covers.
Fix $g_i\in\bG(\A)$.

\begin{thm}
\label{thm:period}
Let $\mu_i$ be the pushforward of normalized Haar measure on
$[\widetilde{\bL}_i]$ under $\widetilde h\mapsto\pi_i(\widetilde h)g_i$.
Assume that at some fixed finite place $v_*$ the group $\bG$ is
split and all $\bL_i$ are strongly isotropic. If
\begin{equation}
\label{eqn:diverge}
m_V(z_i,g_i)\ra+\infty\qquad\text{for every }V,
\end{equation}
then $\mu_i$ converge weakly to $dg$. Moreover, for
$\Psi\in\sC_c([\bG])$,
$$
\cP_{z_i}(\Psi;z_i\cdot g_i,a_{z_i}(g_i))
       \ra\int_{[\bG]}\Psi\,dg .
$$
\end{thm}

\begin{proof}
We give the argument in three steps. All translations on $[\bG]$
are on the right, as in \cite{GO}.

\medskip
\no
{\em Step 1. Rational vectors.}
Fix product formula norms from $F$-bases of the exterior powers.
There cannot be, along a subsequence, rational vectors
$w_i\in\bigwedge^d\mg$ fixed by $\bL_i$, but not by $\bG$, with
\begin{equation}
\label{eqn:obstruction}
\prod_v\|w_i\cdot g_{i,v}\|_v\ll1.
\end{equation}
Indeed, after passing to a subsequence, project onto a fixed
nontrivial summand on which the projections of $w_i$ are nonzero.
Since the $\bL_i$ are geometrically conjugate to $\bL$, this is
one of our $V$. By Lemma~\ref{lemm:lines} the projections are
${F'}^\times$-multiples of $v_{z_i}$. The product of operator norms
of the projection is bounded, with local bounds one almost everywhere.
Passing from $F$ to $F'$ raises the norm product in
\eqref{eqn:obstruction} to the power $[F':F]$. This contradicts
\eqref{eqn:diverge}.

\medskip
\no
{\em Step 2. Tightness.}
The centralizers of the $\bL_i$ need not be anisotropic, as required
in \cite[Theorem 1.7(1)]{GO}. We deduce
tightness from polynomial nondivergence.

Fix the data of Lemma~\ref{lemm:GOlevel}. Strong approximation
identifies $[\bG]/\bfK^S$ with $\Gamma\ba\bG_S$, and projection
to this quotient is proper. For each $\eps>0$ apply the lemma
with $\delta=1$ and write $C_\eps$ for its compact set.
Since $\Gamma$ projects into $\bfK^S$ outside $S$ and $\Xi$ is finite,
$$
 \prod_{v\notin S}\|w_{\bP}\cdot(\xi^{-1}\gamma^{-1})\|_v\ll 1
$$
uniformly in $\bP$, $\gamma\in\Gamma$ and $\xi\in\Xi$.

Choose a one-parameter unipotent subgroup $n_i(t)$ in
$\pi_i(\widetilde{\bL}_i(F_{v_*}))$ with nontrivial projection to
each almost simple factor, as in \cite[Lemma 6.5]{GO}.
Its conjugates generate a Zariski dense subgroup of
$(\bL_i)_{F_{v_*}}$. For almost all $h=\pi_i(\widetilde h)$, with respect
to Haar measure on the covering group, every rational line preserved
by $h_{v_*}n_i(t)h_{v_*}^{-1}$ for all $t$ is preserved by $\bL_i$.
Indeed for a given line the condition on the conjugator is algebraic.
Its inverse image on the cover either has measure zero or is the
whole group. In the latter case use normal generation. There are
only countably many rational lines. Since $\bL_i$ is semi-simple,
a preserved line is fixed pointwise.

For such an $h$, write $hg_i=\gamma_0(b_S,k)$ with $\gamma_0\in\bG(F)$,
$b_S\in\bG_S$ and $k\in\bfK^S$. The path $hn_i(t)g_i$ projects to
the class of
$$
p(t)=\gamma_0^{-1}h n_i(t)h^{-1}\gamma_0\, b_S
$$
in $\Gamma\ba\bG_S$, with $n_i(t)$ supported at $v_*$.
The degrees are bounded by nilpotence in a fixed representation.
Suppose \eqref{eqn:GO} occurs for arbitrarily large balls. For
fixed $i,h$, evaluation at zero bounds the $S$-product of norms
of $w_{\bP}\cdot(\xi^{-1}\gamma^{-1})$ by a constant depending on
$b_S$. Together with the bound outside $S$, Northcott's theorem
leaves only finitely many lines $[w_{\bP}\cdot(\xi^{-1}\gamma^{-1})]$.

Pass to a sequence of balls of radii tending to infinity on which
$\bP$ and the line are fixed. Write $w_{\bP}\cdot(\xi^{-1}\gamma^{-1})=cw$
with $w$ a fixed rational representative. The product of $|c|_v$
outside $S$ is bounded above, so the product in $S$ is bounded
below. By \eqref{eqn:GO} the polynomial vector $w\cdot p(t)_{v_*}$
is bounded on arbitrarily large balls and hence constant.
The formula for $p(t)$ now shows that
$w\cdot\gamma_0^{-1}$ is fixed by $h_{v_*}n_i(t)h_{v_*}^{-1}$.
Take a pair $(\gamma,\xi)$ giving this line and satisfying
\eqref{eqn:GO} on one of these balls. The vector
$w'=w_{\bP}\cdot(\xi^{-1}\gamma^{-1}\gamma_0^{-1})$ is fixed by $\bL_i$
by the choice of $h$. It is not fixed by $\bG$, since
the Lie algebra of the unipotent radical is not an ideal of $\mg$.
At zero we get
$$
 \prod_v\|w'\cdot g_{i,v}\|_v
  =\prod_v\|w'\cdot(hg_i)_v\|_v\ll1 .
$$
For fixed $\eps$ and level, both the outside-$S$ bound and the
threshold in \eqref{eqn:GO} are independent of $i,h$. The
representative $w$ was used only to infer constancy of the
polynomial. If a recurring line occurred for arbitrarily large
$i$ and even one such $h$ for each of these $i$, the resulting
vectors $w'$ would contradict Step~1 along that subsequence.
This excludes recurring obstruction lines for every sufficiently
large $i$ and almost every $h$. The radius beyond which the first
alternative of Lemma~\ref{lemm:GOlevel} holds may depend on $i,h$.

For each such $i$ the lower limiting proportion in $C_\eps$ is at
least $1-\eps$ for almost every $h$. Keeping $i$ fixed, integrate
on $[\widetilde{\bL}_i]$ and apply Fatou's lemma along expanding balls.
Right invariance under a lift of $n_i(t)$ shows that $\mu_i$ gives
the inverse image of $C_\eps$ mass at least $1-\eps$.
This proves tightness.

\medskip
\no
{\em Step 3. The limiting subgroup.}
By Step~2, every subsequence has a further subsequence converging
weakly to a measure of total mass one. Fix such a subsequence
and retain the index $i$. We recall the description of this limit
in \cite[Theorem~1.7(2)]{GO} in our simply connected setting.
The theorem applies to translates of the images of normalized
Haar measures from the simply connected covers of connected
semi-simple $F$-subgroups sharing a strongly isotropic place.
After passing to a further subsequence, there is a connected
$F$-subgroup $\bM$ and there are
$\gamma_i\in\bG(F)$ such that
$\gamma_i\bL_i\gamma_i^{-1}\subseteq\bM$ for all large $i$.
For each compact open finite level there is a finite-index
normal subgroup $\bM(\A)^\circ\subset\bM(\A)$ containing $\bM(F)$ and
the image of the simply connected cover of its semi-simple part,
and a $g\in\bG(\A)$, such that the limit on tests of this level
is the translate by $g$ of the normalized invariant measure on
$[1]\bM(\A)^\circ$.
One can choose $l_i\in\pi_i(\widetilde{\bL}_i(\A))$ with
$\gamma_i l_i g_i\ra g$. We need the covering assertion only
when $\bM=\bG$.

Here each $\bL_i$ is the derived group of an inner form of the
connected reductive stabilizer, hence connected semi-simple.
The hypothesis supplies the same $v_*$ for the entire sequence.
The translations belong to the covering image because $\bG$
is simply connected. We do not use the further assertion of
\cite[Theorem~1.7(2)]{GO} that $\bM$ is semi-simple when the
centralizers are anisotropic. No identification of the rational
forms $\bL_i$ is necessary.

A proper $\bM$ cannot be normal. Otherwise the spherical space
$\bL_i\ba\bG$ would dominate the positive-dimensional semi-simple
group $\bM\ba\bG$ with its right translation action. A Borel subgroup
cannot have an open orbit there. If $\bM$ is proper, a rational
top exterior vector $w$ of $\Lie(\bM)$ thus spans a line which
is not $\bG$-stable. Indeed, stability would make $\Lie(\bM)$
an ideal. The vector $w\cdot\gamma_i$ is fixed by $\bL_i$, by
semisimplicity, and
$$
(w\cdot\gamma_i)\cdot g_i=w\cdot(\gamma_i l_i g_i)
$$
has bounded adelic norm product. This contradicts Step 1.
Hence $\bM=\bG$. The group in the conclusion of
\cite[Theorem 1.7(2)]{GO} contains the image of the simply connected
cover of $\bG(\A)$, which is all of $\bG(\A)$. The limit is Haar
at every compact open level, and hence on $[\bG]$.

Finally replace $g_i$ by $hg_i$ with $h\in\bG_{z_i}(\A)^1$.
The scalar by which $h$ acts on the fixed line is given by a
$F'$-character. Its norm is an $F$-character, of adelic absolute
value one on $\bG_{z_i}(\A)^1$. Thus \eqref{eqn:norm} is unchanged
and convergence is uniform in $h$, by applying the first assertion
to any sequence of such translates. Averaging the simply connected
periods at $hg_i$ over $[\bG_{z_i}]^1$ gives \eqref{eqn:period}.
Indeed the inner integral is well defined on this quotient by
rational conjugation and its lift to the cover. Before translation
by $g_i$, the resulting measure has mass one and is invariant
under right translation by $\bG_{z_i}(\A)^1$, by a change of
variable in $h$. It is therefore the normalized invariant
measure on $[\bG_{z_i}]^1$.
\end{proof}

\begin{rem}
For a general spherical $\bH$, the group $\bL$ need not be spherical.
For example, a maximal torus in $\SL_2$ has trivial derived group.
When $\dim(V^{\bL})>1$, a rational obstruction vector need not project
to a multiple of a prescribed vector. Step 1 then gives no reduction
to a fixed finite collection of heights.
\end{rem}

\subsection*{Mean values on boxes}

\begin{coro}
\label{coro:mean}
Let $\BBox\subset\dualspace$ be a bounded box, $\Psi\in\sC_c([\bG])$,
and $\ovl\Psi=\int_{[\bG]}\Psi\,dg$.
As $\langle L,t\rangle\ra\infty$ for every nonzero $L\in\Eff(X)$ we have
$$
\sum_{z\in U(F)/\bG(F)}\tau(\bG_z)
\int_{\Omega_z}\int_{\R^{\mathsf{s}}}
 \one_{t+\BBox}(u(y),a)
 \cdot|\cP_z(\Psi;y,a)-\ovl\Psi|\,da\,d\nu(y)\ra0 .
$$
\end{coro}

\begin{proof}
By \eqref{eqn:orbits}, the total multiplicity at any $y$ is at most
$\#\Br_U$. Proposition~\ref{prop:volume} bounds the total mass of
the boxes. Given $\eps>0$, choose a sufficiently large good finite
place $v_*$ splitting $\bG$ and $\bH$, by Chebotarev.
The condition $y_{v_*}\in U(\mo_{v_*})$ discards mass
$O_{\BBox}(q_{v_*}^{-1})<\eps$, by Corollary~\ref{coro:delete}.
At such an integral point Lang's theorem and smooth lifting put
$y_{v_*}$ in the local orbit of $o$. Thus for every $z$ with
$y\in\Omega_z$ the group $[\bG_z,\bG_z]$ is split at the same
place $v_*$. This place may depend on $\eps$ but stays fixed
along the entire sequence in Theorem~\ref{thm:period}.

By Lemma~\ref{lemm:comparison} discard mass at most $\eps$ more
so that all the $c_V$ are bounded. On what remains, if
$z\cdot g=y$ and $a_z(g)=a$, then
$$
m_V(z,g)=\langle L_V,t\rangle+O_{\eps,\BBox}(1)\ra+\infty
$$
uniformly, since $L_V$ is nonzero effective.
Theorem~\ref{thm:period} gives uniform convergence of the periods
there, since otherwise a contrary sequence would violate the theorem.
The discarded part contributes $O(\eps\|\Psi\|_\infty)$.
Now let $\eps$ tend to zero.
\end{proof}

\section{Counting on the open orbit}
\label{sect:proofs}

\begin{prop}
\label{prop:openperiod}
In $\mathbf{(H)}$ the smoothed sums $\cS_{t,\bump}$ are bounded
uniformly in $t$ for fixed tests. They satisfy \eqref{eqn:target}
as $\langle L,t\rangle\ra+\infty$ for every nonzero $L\in\Eff(X)$.
\end{prop}
\begin{proof}
Let $\bump$ and $\Psi$ be as in \eqref{eqn:average}.
With the tests in \eqref{eqn:translated} put
$$
I_z(g):=H(z\cdot g)^{-1}\phi(z\cdot g)\psi(\la_z(g)-t).
$$
For $x=z\cdot\gamma$ we have $\bh_k(x)=\la_z(\gamma k)$ and
$$
\exp(\kappa(\bh_k(x)))=H(x\cdot k).
$$
Consequently, $\cS_{t,\bump}$
of Section~\ref{sect:criterion} is the sum of the left sides of
\eqref{eqn:average} over $U(F)/\bG(F)$. By \eqref{eqn:unfold}
it is
\begin{align}
\label{eqn:smoothed}
\sum_z\tau(\bG_z)\int_{\Omega_z}\int_{\R^{\mathsf{s}}}
\phi(y)\psi((u(y),a)-t)\cP_z(\Psi;y,a)\,da\,d\nu(y).
\end{align}
The sum converges absolutely, uniformly bounded in $t$, by
\eqref{eqn:orbits}, \eqref{eqn:bound} and boundedness of $\Psi$.

Since $\ovl\Psi=1$, Corollary~\ref{coro:mean} allows us to replace
the periods in \eqref{eqn:smoothed} by one, with error $o(1)$.
Applying \eqref{eqn:orbits} we obtain
$$
\cS_{t,\bump}=\sum_{\bb\in\Br_U}\int_{U(\A)}
 \phi(y)e_{\bb}(y)\psi_D(u(y)-t_D)\,d\nu(y)+o(1),
$$
where 
$$
\psi_D(w):=\int_{\R^{\mathsf{s}}}\psi(w,a)\,da.
$$
Each boundary coordinate $t_j$ tends to infinity, since the $D_j$
are effective. By Proposition~\ref{prop:volume} the classes outside
$\Br_X$ contribute $o(1)$ to the integral. For the remaining
classes \eqref{eqn:brauer} gives
$$
 \sum_{\bb\in\Br_X} e_{\bb}(y)=\beta(X)\one_{\BM{X}}(y).
$$
Since $i_U=1$, the resulting integral is
$\cS_t^{\rm ad}(\phi,\psi)$. This proves \eqref{eqn:target}.
\end{proof}

\begin{proof}[Proof of Theorems~\ref{thm:main} and~\ref{thm:equi}
in case {\rm $\mathbf{(H)}$}]
Apply Proposition~\ref{prop:criterion} with
Proposition~\ref{prop:openperiod}. The divergence condition
is equivalent to divergence on a finite set of generators, by
Section~\ref{sect:geom}.
\end{proof}

\section{Upper bounds on spherical orbits}
\label{sect:upper}

Let $V=\bH_V\ba\bG$ be a spherical homogeneous space of positive
dimension and $Y$ a smooth projective equivariant compactification
of $V$. We allow $\bH_V$ to be disconnected or nonreductive.
\notetarget{adjoint}
For a big and nef $\Q$-divisor $M$ on $Y$ put
\begin{align*}
\mathsf{a}_Y&:=\inf(\{a\in\R\mid K_Y+aM\in\Eff(Y)\}),\\
\cF_Y&:=\Eff(Y)^\vee\cap(K_Y+\mathsf{a}_YM)^\perp,\qquad \mathsf{b}_Y:=\dim(\cF_Y) .
\end{align*}
These are the invariants $\mathsf{a}(Y,M)$ and $\mathsf{b}(Y,M)$ of
\cite[Section 4]{LST}. Since $-K_Y$ is big, $\mathsf{a}_Y>0$.
It is the maximum of $\langle-K_Y,t\rangle$ on the compact slice
$\langle M,t\rangle=1$ of $\Eff(Y)^\vee$. In particular, $\mathsf{b}_Y\ge1$,
and rational polyhedrality gives an effective multiple of
$K_Y+\mathsf{a}_YM$.

\begin{thm}
\label{thm:upper}
For the height vector $\bh_Y$ of Section~\ref{sect:geom} and $B\ge2$,
$$
\#\{x\in V(F)\mid \langle M,\bh_Y(x)\rangle\le\log(B)\}
 \ll B^{\mathsf{a}_Y}\log(B)^m
$$
for some $m$ depending on the fixed data.
If $\bH_V$ is connected one may take $m=\mathsf{b}_Y-1$.
\end{thm}

The bound holds for any fixed logarithmic height of $M$, since
it differs from $\langle M,\bh_Y(x)\rangle$ by $O(1)$.

\subsection*{Connected stabilizers}
\begin{proof}[Proof for connected $\bH_V$]
For any bounded box $\BBox$ we claim that
\begin{equation}
\label{eqn:sharp}
\#\{x\in V(F)\mid\bh_Y(x)\in t+\BBox\}\ll_{\BBox} e^{\langle-K_Y,t\rangle}.
\end{equation}
Indeed in \eqref{eqn:average} take the indicator of
$\la_z(g)\in t+\BBox^+$, enlarging $\BBox$ by a fixed amount for $\Omega_\bump$.
On this box $e^{h_z(g)}\ll_{\BBox} e^{\langle-K_Y,t\rangle}$ by
\eqref{eqn:right}. Bound $\Psi$ by its supremum and apply
\eqref{eqn:unfold}. The character variables range over a box of
bounded volume, and \eqref{eqn:bound} bounds the remaining mass
after summation by \eqref{eqn:orbits}. This proves \eqref{eqn:sharp}.

Cover the height region by unit cubes, using
Lemma~\ref{lemm:support}. A fixed enlargement of the translated cone
and the height bound contains these cubes. Since the exponential
varies by a bounded factor on each cube, after translation it
suffices to estimate
$$
\int_{\substack{t\in\Eff(Y)^\vee\\ \langle M,t\rangle\le R}}
     e^{\langle-K_Y,t\rangle}\,dt,\qquad R=\log(B)+O(1).
$$
Triangulate $\Eff(Y)^\vee$. In a simplicial cone normalize the rays $r_i$
by $\langle M,r_i\rangle=1$ and put $t=\sum_i x_i r_i$.
The integrand is
$$
e^{\mathsf{a}_Y R}\exp\left(-\mathsf{a}_Y\left(R-\sum_i x_i\right)
   -\sum_i(\mathsf{a}_Y-\langle-K_Y,r_i\rangle)x_i\right).
$$
At most $\mathsf{b}_Y$ coefficients in the last sum vanish.
If $k>0$ vanish, integrate in those variables at fixed sum $x$,
with density $x^{k-1}/(k-1)!$. The integral in $R-\sum_i x_i$
and the remaining variables is bounded by exponential decay.
This gives 
$$
O(e^{\mathsf{a}_Y R}(1+R)^{k-1}).
$$
For $k=0$ simply omit
the factor $\exp(-\mathsf{a}_Y(R-\sum_i x_i))$.
\end{proof}

\subsection*{Disconnected stabilizers}
Fix an ample line bundle $L$ on $Y$ and metrizations $\cL$
and $-\cK_Y$ of $L$ and $-K_Y$. We shall prove the joint bound
\begin{equation}
\label{eqn:joint}
\#\{x\in V(F)\mid h_{\cL}(x)\le R,\ h_{-\cK_Y}(x)\le R'\}
       \ll e^{R'}(1+R)^m
\end{equation}
for $R\ge1$, $R'\in\R$, on the whole orbit.
For $c$ sufficiently large both $cM-L$ and $K_Y+\mathsf{a}_YM$ have
effective multiples. Their heights are bounded below on $V(F)$
as in Lemma~\ref{lemm:support}. Thus \eqref{eqn:joint} with
$$
R=c\log(B)+O(1), \quad \text{ and } \quad R'=\mathsf{a}_Y\log(B)+O(1)
$$ 
suffices.

Put $W=\bH_V^\circ\ba\bG$ and $\pi_0(\bH_V)=\bH_V/\bH_V^\circ$.
The map $W\ra V$ is a right $\pi_0(\bH_V)$-torsor for
$$
 (\bH_V^\circ g)\cdot\bar h=\bH_V^\circ h^{-1}g,\qquad h\in\bH_V .
$$
This action commutes with the right action of $\bG$.
The finite group scheme $\pi_0(\bH_V)$ is commutative. Indeed, over $\bar F$
choose a Borel subgroup $\bB$ having an open orbit through the base
point of $V$. Its inverse image in $W$ is a single $\bB$-orbit,
since every orbit there has full dimension by finiteness, and
$W$ is irreducible. Thus
\begin{equation}
\label{eqn:components}
\bB\cap\bH_V\ra \pi_0(\bH_V)\quad\text{is surjective}.
\end{equation}
The intersection with the unipotent radical of $\bB$ is connected,
so the surjection factors through a subgroup of a torus.

For a right torsor $P_\xi$ of class $\xi\in\HH^1(F,\pi_0(\bH_V))$ put
$$
W_\xi:=\operatorname{Isom}_{\pi_0(\bH_V)}(P_\xi\times V,W),\qquad
p_\xi\,:\,W_\xi\ra V .
$$
These are finite \'etale covers, geometrically homogeneous under
$\bG$, with connected stabilizers. Every rational point of $V$
lifts to the twist given by the class of its fiber.

\subsection*{Ramification of the twists}
Enlarge a fixed finite set $S$ to include the archimedean places,
the bad places of the models and torsor, and the primes dividing
$\#\pi_0(\bH_V)$. Take $\Omega_\bump$ integral outside $S$. For $y\in V(\A)$ put
$$
T(y):=\{v\notin S\mid y_v\notin V(\mo_v)\},\qquad
q_T:=\prod_{v\in T}q_v .
$$
The set $T(y)$ is unchanged by $\Omega_\bump$. For $x\in V(F)$ with
$h_{\cL}(x)\le R$ we have
\begin{equation}
\label{eqn:primes}
\log(q_{T(x)})\ll R .
\end{equation}
Indeed, for $l$ large, sections of $lL$ vanishing on $Y\setminus V$
cut out that complement set-theoretically. Fix a basis and choose
a section nonzero at $x$. Every $v\in T(x)$ contributes at least
$\log(q_v)$ to its logarithmic height and all other terms together
are bounded below.

An adelic lift of $y$ to $W_\xi$ forces $\xi$ to be unramified
outside $S\cup T(y)$, by specialization of the finite \'etale torsor.
For any finite $T$ disjoint from $S$ we have
\begin{equation}
\label{eqn:twists}
\#\{\xi\mid \xi\text{ unramified outside }S\cup T\}\ll \mathsf{c}_1^{\#T}.
\end{equation}
In fact at $v\in T$ restriction to inertia is a homomorphism
from procyclic tame inertia, with at most $\#\pi_0(\bH_V)$ choices.
Two classes with the same restrictions differ by a class unramified
outside $S$.

To see finiteness for fixed $S$ and to control the Tamagawa factors,
choose a finite Galois extension splitting $\pi_0(\bH_V)$, the character
lattice of $\bH_V^\circ$ and the algebraic fundamental group of its
reductive quotient. Combining the corresponding Galois quotient
with a cocycle representing $\xi$ gives a homomorphism into a fixed
finite semidirect product. Its kernel defines a Galois extension
$F_\xi/F$ of bounded degree. Enlarge $S$ by the primes ramified
in the fixed extension and those dividing the group order. Then
$F_\xi/F$ is tame at $T$ and unramified outside $S\cup T$. Since
there are only finitely many local extensions of bounded degree
at places in $S$,
\begin{equation}
\label{eqn:disc}
\log(2|d_{F_\xi}|)\ll 1+\log(q_T).
\end{equation}
For $T=\emptyset$, Hermite--Minkowski gives finitely many fields
and hence finitely many classes, proving \eqref{eqn:twists}.

For $z\in W_\xi(F)$ write $\Xstar_\xi=\Xstar(\bG_z)$
for the geometric character lattice of the stabilizer. Choose
$p\in P_\xi(\bar F)$ and write $z(p)=\bH_V^\circ a$ in $W$.
If $\gamma(p)=p\cdot c_\gamma$ then
$\bH_V^\circ\gamma(a)=(\bH_V^\circ a)\cdot c_\gamma$.
Consequently $a\gamma(a)^{-1}\in\bH_V$ maps to $c_\gamma$.
Conjugation by $a$ identifies $\bG_z=a^{-1}\bH_V^\circ a$
with $\bH_V^\circ$ over $\bar F$ and transports the Galois action
to $\Int(a\gamma(a)^{-1})\circ\gamma$. Since conjugation by
$\bH_V^\circ$ acts trivially on the character lattice and on
$\pi_1$, both Galois actions factor
through the above finite group. In particular, the right side
of \eqref{eqn:mass} is bounded independently of $\xi$.
For a Galois extension $F'/F$ of bounded degree and an Artin
character $\chi$ of bounded degree, the upper estimate of
\cite[Theorem~1.1]{CLZ} gives
$$
 \left|\lim_{s\to1}\big((s-1)^{\langle\chi,1\rangle}
                           L(s,\chi)\big)\right|
 \ll (1+\log(|d_{F'}|))^{\degF\chi(1)-\langle\chi,1\rangle}.
$$
Indeed, for the normal closure $\widetilde{F'}/\Q$ inflate
$\chi$ to $\Gal(\widetilde{F'}/F)$ and induce to
$\Gal(\widetilde{F'}/\Q)$. The subgroup index is $[F:\Q]$, so
the induced degree is $\degF\chi(1)$, and the multiplicity
of the trivial character is unchanged by Frobenius reciprocity.
The discriminant in the cited upper bound is that of $F'$.
The constant depends only on $\degF=[F:\Q]$ and the two degree
bounds. A trivial summand contributes $\rho_F$ and the zero
representation gives the factor one. If $|d_{F'}|=1$, then
$F'=F=\Q$ and this already suffices.
Put $m_0=\rk(\Xstar(\bH_V^\circ))$. Applying this to
$\Xstar_\xi\otimes\C$ over $F_\xi/F$ and using \eqref{eqn:disc} gives

\begin{equation}
\label{eqn:artin-bound}
|\rho_{\Xstar_\xi}|\ll (1+\log(q_T))^{m_1}
\end{equation}
with $m_1=\degF m_0$.

\subsection*{Uniformity in the character coordinates}
For $z\in W_\xi(F)$ choose a basis $(\chi_j)$ of $\Xstar_F(\bG_z)$.
We need functions $a_{z,j}$ on $\bG(\A)$ shifted by
$-\log(|\chi_j(h)|_\A)$ under $g\mapsto hg$, $h\in\bG_z(\A)$, with
\begin{equation}
\label{eqn:aux}
|a_{z,j}(\gamma k)|\ll R
\quad\text{if}\quad h_{\cL}(p_\xi(z\cdot\gamma))\le R,
\quad \gamma\in\bG(F),\ k\in\Omega_\bump ,
\end{equation}
uniformly in the twist. The corresponding bundles on $W_\xi$
need not descend to $Y$.

Normalize $Y$ in $F(W)$ and take a smooth projective equivariant
resolution $\hat p:\widehat W\ra Y$ unchanged over $W$.
The action lifts to the normalization by normality after taking
the product with $\bG$, and to the resolution by functoriality
for smooth maps \cite{Wlo}. In the fixed geometric character
lattice only finitely many invariant sublattices occur, one for
each possible Galois image. Choose bases once and for all.
The resulting finite list of homogeneous line bundles extends
to linearized bundles $L_j$ on $\widehat W$, by Proposition~\ref{prop:pic}. Define these data over a
fixed finite extension, using metrics obtained by writing each
bundle as a difference of very ample bundles with projective metrics.

Choose $F''/F$ of bounded degree containing this extension and
trivializing $P_\xi$. Using the resulting point $\hat z\in W(F'')$
and rational frames over $F''$, put
$$
a_{z,j}(g):=-\frac{1}{[F'':F]}
\sum_{w\in\Val(F'')}\log(\|e_{\hat z,j}\cdot g_w\|_w) .
$$
Since $\chi_j$ is defined over $F$, these functions have the
required shifts. For $l$ sufficiently large the bundles
$l\hat p^*L\pm L_j$ are big, since $\hat p$ is generically finite.
Powers with sections have no base points on $W$. As in
Lemma~\ref{lemm:support}, a fixed basis of sections gives lower
height bounds uniform after division by $[F'':F]$.
This proves \eqref{eqn:aux} for $k=1$. Translation by $\Omega_\bump$ costs
$O(1)$ by properness and the fixed models, since at each remaining
place only finitely many local extensions of bounded degree occur.

\subsection*{Local estimates}
Write $d\nu_{\xi,v}$ for the pullback of the metric measure on
$V(F_v)$ multiplied by $\la_v(\Xstar_\xi)^{-1}$, as in
Remark~\ref{rem:cover}. For $v\notin S$ we have, uniformly in $\xi$,
\begin{align*}
\nu_{\xi,v}(p_\xi^{-1}(V(\mo_v)))
   &=
\begin{cases}
1+O(q_v^{-2}),&\xi\text{ unramified at }v,\\
0,&\text{otherwise},
\end{cases}\\
\nu_{\xi,v}(p_\xi^{-1}(V(F_v)\setminus V(\mo_v)))&\ll q_v^{-1}.
\end{align*}
All inverse images here are taken on local points. In the unramified
case twist the integral model over $\mo_v$. Its homogeneous special
fiber has a rational point by Lang's theorem, which lifts by
smoothness. The stabilizer of a lift has local character lattice
$\Xstar_\xi$, by transport within the twist. Finiteness of $p_\xi$
extends all lifts of integral points to the model.
The proof of \eqref{eqn:integral} now applies uniformly, since the
root data and finite actions range over fixed lists.
In the ramified case the torsor cannot be the fiber at an integral
point. For the second estimate use reduction into the boundary on
$Y$, the bounded degree of $p_\xi$ and boundedness of the Artin
multipliers. At $v\in S$ the whole local mass is bounded uniformly
by the same degree argument and compactness of $Y(F_v)$.

\begin{proof}[Conclusion of the proof of Theorem~\ref{thm:upper}]
Sum over twists having rational points. In \eqref{eqn:average}
on $W_\xi$ take $I_z$ to be the indicator of
$$
|a_{z,j}(g)|\le \mathsf{c}R,\qquad
\log(q_{T(p_\xi(z\cdot g))})\le \mathsf{c}R,\qquad
h_z(g)\le R'+\mathsf{c} .
$$
Here $h_z$ is formed using the metric pulled back from $-K_Y$.
These inequalities hold at $\gamma k$ for every point counted
in \eqref{eqn:joint} and $k\in\Omega_\bump$, by \eqref{eqn:primes},
\eqref{eqn:aux} and bounded change of the determinant norm.
By \eqref{eqn:right} the integral in the stabilizer variables costs
at most a constant times
$$
e^{R'}(1+R)^{\rk(\Xstar_\xi)}\tau(\bG_z).
$$
Sum first within an adelic orbit by \eqref{eqn:mass}, then over
disjoint adelic orbits of the twist. Partition the remaining integral
according to the exact set $T$ of nonintegral places.
By \eqref{eqn:twists}, \eqref{eqn:artin-bound} and the local
estimates, the count is bounded by a constant times
\begin{align*}
e^{R'}(1+R)^{m_2}\sum_{q_T\le e^{\mathsf{c}R}}\prod_{v\in T}\frac{\mathsf{c}_2}{q_v}
&\le e^{R'}(1+R)^{m_2}\prod_{q_v\le e^{\mathsf{c}R}}(1+\mathsf{c}_2/q_v)\\
&\ll e^{R'}(1+R)^m .
\end{align*}
More explicitly, let $\mathsf{c}_{\partial}$ be a common constant in the
nonintegral local estimate just proved. In \eqref{eqn:twists}
we may take $\mathsf{c}_1=\#\pi_0(\bH_V)$, and in the last display we may take
$\mathsf{c}_2=\mathsf{c}_1\mathsf{c}_{\partial}$, $m_2=(\degF+1)m_0$. Since
$$
\sum_{q_v\le X}q_v^{-1}\le \degF\log(\log(X))+O_F(1),
$$ 
for $X\ge3$,
one admissible exponent is
$$
m=(\degF+1)m_0+\lceil \degF \mathsf{c}_2\rceil.
$$
This proves \eqref{eqn:joint}.
\end{proof}

\section{The exceptional set}
\label{sect:exceptional}

In $\mathbf{(H)}$ assume that $-K_X$ is nef. Write
$$
\ZL=Z_0\cup Z_1\cup Z_2\cup Z_3
$$ 
for the exceptional set of
\cite[Definition~5.1]{LST}. The adjoint divisor is zero, so
$$
(\mathsf{a}_X,\mathsf{b}_X)=(1,\mathsf{b}), \quad d_X=n,
$$ 
and the adjoint map is constant.
Here $Z_0=\mathbf B_+(-K_X)(F)$ is the set of rational points
in the augmented base locus.

For the other sets, consider $F$-thin maps $f:Y\ra X$ with $Y$
smooth projective and geometrically integral, i.e., maps generically
finite onto their images with no rational section over $X$.
Put $M=f^*(-K_X)$. If $M$ is not big the image lies in
$\mathbf B_+(-K_X)$, by restricting an ample plus effective
decomposition. For big $M$ use the invariants of
Section~\ref{sect:upper} in the numerical spaces over $F$.
For a source of dimension zero the threshold is $-\infty$.
\notetarget{iitaka}
For the positive thresholds in question put
$$
d_Y:=\dim(Y)-\kappa_{\rm Iit}(K_Y+\mathsf{a}_YM),
$$
where $\kappa_{\rm Iit}$ denotes the Iitaka dimension.
Compare pairs lexicographically.
\begin{itemize}
\item $Z_1$ is the union of $f(Y(F))$ with $d_Y<d_X$ and
$(\mathsf{a}_Y,\mathsf{b}_Y)\ge(1,\mathsf{b})$.
\item $Z_2$ is the corresponding union with $d_Y=d_X$ and
$$
(\mathsf{a}_Y,\mathsf{b}_Y)>(1,\mathsf{b}),
$$
or with $d_Y=d_X$, equality of the pairs,
and $f_*$ noninjective on $\cF_Y$.
\item $Z_3$ would require $d_Y>d_X$ and $(\mathsf{a}_Y,\mathsf{b}_Y)\ge(1,\mathsf{b})$.
It is empty here, since $X$ is adjoint rigid.
\end{itemize}

\begin{prop}
\label{prop:exceptional}
One has $\ZL\cap U(F)=\emptyset$.
For each positive-dimensional geometric boundary orbit $V$ having
an $F$-point outside $\mathbf B_+(-K_X)$, take a smooth projective
equivariant resolution $f:Y\ra\ovl V$ isomorphic over $V$ and put
$M=f^*(-K_X)$. Assume that the geometric stabilizer on $V$ is
connected whenever $\mathsf{a}_Y=1$ and $\mathsf{b}_Y<\mathsf{b}$. Then
\begin{equation}
\label{eqn:LST}
N(X(F)\setminus\ZL,H;B)\sim\Theta\cdot B\log(B)^{\mathsf{b}-1}.
\end{equation}
In particular, the conclusion holds if $\mathsf{b}=1$.
\end{prop}

\begin{proof}
Translations by $\bG(F)$ preserve $\ZL$. They preserve the
augmented base locus, and postcomposition with a translation
preserves $f^*(-K_X)$ and the face condition. Since $\bar X$
is rational of positive dimension, $X$ is geometrically
uniruled. The class $-K_X$ is big by Lemma~\ref{lemm:big} and
nef by hypothesis. Thus \cite[Theorem~5.7]{LST} applies and
$\ZL$ is contained in a thin set.

Each orbit $z\cdot\bG(F)$ in $U(F)$ is nonthin. Indeed,
$g\mapsto z\cdot g$ has geometrically integral generic fiber
since $\bG_z$ is connected. Thus a generically finite integral
cover of $U$ of degree greater than one stays generically
integral of the same degree on pullback to $\bG$. Thinness
of the orbit would contradict the Hilbert property of $\bG$
\cite[Proposition~1.1]{Bo}. Hence $\ZL\cap U(F)=\emptyset$.

There are finitely many geometric boundary orbits, and any such
orbit with an $F$-point descends to $F$. By functorial resolution
\cite{Wlo} we may take $f$ as above. The restriction of an ample plus effective
decomposition avoiding the generic point of $V$ shows that $M$ is
big. It is nef by pullback, and $Y$ is spherical. If $(\mathsf{a}_Y,\mathsf{b}_Y)\ge(1,\mathsf{b})$, the effective
multiple of $K_Y+\mathsf{a}_YM$ gives $d_Y\le\dim(Y)<d_X$.
Thus $Z_1$ contains $V(F)$. If $\mathsf{a}_Y<1$, Theorem~\ref{thm:upper}
gives $O(B^{\mathsf{a}_Y}\log(B)^m)$ points. If $\mathsf{a}_Y=1$ and $\mathsf{b}_Y<\mathsf{b}$,
the same theorem gives $O(B\log(B)^{\mathsf{b}_Y-1})$ by the connectedness
assumption. Since $\mathsf{b}_Y\ge1$, this last case cannot occur for $\mathsf{b}=1$.
Zero-dimensional orbits contribute $O(1)$.
Now apply Theorem~\ref{thm:main}.
\end{proof}

For $\mathsf{a}_Y=1$ and $\mathsf{b}_Y<\mathsf{b}$ the bound for a disconnected stabilizer
does not suffice. The following criterion avoids this case.

\begin{coro}
\label{coro:saturated}
If the lattice of weights of rational Borel eigenfunctions on
$U_{\bar F}$ is saturated in the character lattice of the Borel,
then \eqref{eqn:LST} holds on every smooth projective equivariant
weak Fano compactification of $U$.
\end{coro}
\begin{proof}
Work over $\bar F$. For an orbit $V$ choose $\bB$ and $\bH_V$
as in \eqref{eqn:components}. The weights on $V$ are the characters
of $\bB$ trivial on $\bB\cap\bH_V$. By Knop's formula
\cite[Proposition 3.1]{GH}, this lattice is the intersection of
the weight lattice of $U_{\bar F}$ with the annihilator of the
colored cone of $V$. In particular it is saturated.
Thus the image of $\bB\cap\bH_V$ in the torus quotient of $\bB$
is connected. The kernel is unipotent and connected, so
\eqref{eqn:components} implies that $\bH_V$ is connected.
Apply Proposition~\ref{prop:exceptional}.
\end{proof}

\addtocontents{toc}{\protect\newpage}
\paperpart{Semi-simple groups}
\section{One-sided compactifications and adjoint minors}
\label{sect:adjoint}

In case $\mathbf{(G)}$, $\mathsf{r}=\mathsf{b}$, $\mathsf{s}=0$ and
$\dualspace=\R^{\cJ}$ in boundary coordinates. The adelic volume
uses the simplex
$\Delta=\{t\mid\kappa(t)=1,\ t_j\ge0\}$ (Remark~\ref{rem:adelic}).
Rational points use $\Sigma_X$, only a third of $\Delta$ in
Example~\ref{exam:pgl2}, accounting for the cancellation in \cite{TBT}.
We determine this smaller region by the same minors that measure
the indices of the adjoint lattices in Section~\ref{sect:lattices}.
For the count there is a further difficulty. A first contact with
the boundary may give only part of a Hecke correspondence. We shall
recover the full average by varying other prime divisors.

Sections~\ref{sect:lattices}--\ref{sect:depth} use the cone to
exclude large gaps between consecutive minima. From these sections
Theorem~\ref{thm:framecriterion} needs only \eqref{eqn:prelim},
with no rate of decay.

\subsection*{The height inequality}
We use the rational-point case of \cite[Conjecture~22.5(b)]{V}
only for the estimate of Theorem~\ref{thm:avg}.
Appendix~\ref{sect:dictionary} deduces it from \cite[Theorem~A]{OA}
as recorded in \cite{Su}. See also \cite{AAC}.

\medskip
\no
\notetarget{heightineq}%
{\bf Theorem $(\mathrm V_0)$.}
{\em Let $X$ be a smooth projective geometrically integral variety
over $F$, $L$ a very ample line bundle on $X$, and $\eps>0$.
There is a proper closed subset $E_{\rm V}\subset X$ such that for every
choice of adelic metrizations $\cK_X$ and $\cL$ of $K_X$ and $L$
the logarithmic heights relative to $F$ satisfy}
\begin{equation}
\label{eqn:vojta}
 h_{\cK_X}(x)\le\eps h_{\cL}(x)+O(1),\qquad
 x\in X(F)\setminus E_{\rm V}(F).
\end{equation}
{\em The implied constant may depend on the chosen metrics.}

\subsection*{The central isogeny}
\notetarget{cover}
Write $\bG^{\rm ad}=\prod_i\bG_i$ with $F$-simple factors,
$\pi:\tbG=\prod_{i=1}^e\tbG_i\ra\bG$ for the simply connected cover
and $\bC_\pi=\ker(\pi)$. Put $\mg=\Lie(\bG)=\bigoplus_i\mg_i$,
$\mg_i=\Lie(\bG_i)$, $d_i=\dim_F(\mg_i)$.
By \eqref{eqn:index}, $i_\bG=\#\Xstar_F(\bC_\pi)$.
Write $\Br_e$ for algebraic Brauer classes vanishing at the identity. By Hochschild--Serre and
$\Br(\bar X)=0$, we have 
$$
\Br_X=\Br_e(X)=\HH^1(F,P_X), \quad \text{ and } 
\Br_e(\bG)=\HH^1(F,\Xstar(\bC_\pi)).
$$
Purity gives
\begin{equation}\label{eqn:residue}
 0\ra\Br_e(X)\ra\Br_e(\bG)
 \xrightarrow{\ \partial\ }\bigoplus_j\HH^1(F_j,\Q/\Z).
\end{equation}
Indeed every residue becomes zero over $\bar F$ since the geometric
ramification index is one. It comes by inflation from $F_j$, the
constant field of $F(D_j)$. This is also the target obtained from
\eqref{eqn:pic} by Shapiro's lemma.

The kernel of localization \notetarget{sha}$\Sha^1(F,\Xstar(\bC_\pi))$, of order
$s_\bG$, lies in $\Br_e(X)$ by Chebotarev applied to the residues.
We have
\begin{equation}\label{eqn:tamagawa}
 \tau(\bG)=\vol([\bG])=i_\bG/s_\bG .
\end{equation}
In fact $\Pic(\bG)=\Xstar_F(\bC_\pi)$ by Proposition~\ref{prop:pic}.
Away from type $E_8$, \cite[Theorems~8.5 and 10.1]{Sansuc}
identify $s_\bG$ with the order of the Hasse kernel and give
$\tau(\bG)/\tau(\tbG)=i_\bG/s_\bG$. The absolute $E_8$ factors
together descend to a direct factor, being centerless and Galois
stable. They leave $\bC_\pi$ unchanged and have trivial Hasse
kernel \cite{Cher}. All simply connected factors have Tamagawa
number one \cite{Kot88}, see \cite[Theorem~B.0.3]{Kal}. Equivalently, in \cite[(5.1.1)]{Kot}
the complex points of the dual center identify with $\Xstar(\bC_\pi)$
as Galois modules. Its character group is
$\Xco(\bT)/\pi_*\Xco(\pi^{-1}\bT)$ for a maximal torus $\bT$, in
perfect pairing with $\Xstar(\bC_\pi)$ into $\Q/\Z$.

\subsection*{Orders and lengths}
\notetarget{minor}
Fix a basis of $\mg_i$. At the generic point of $D_{\bar j}$ over
$F_j$, with local ring $\cO$ and uniformizer $s$, set
$$
 A_j=s^{c_j}\Ad_i(g),\qquad \detord_j=\ord(\det(A_j))=d_i c_j,
$$
where $g$ is generic and $c_j$ is least making $A_j$ integral.
The determinant of $\Ad_i$ is one, so $c_j\ge0$ and $A_j$ is
primitive. We also write $c_{j,i},\detord_{j,i}$.
\notetarget{length}
For an $r$-plane $W\subset\mg_i$ over $F$ with basis matrix $M_W$
put $W_\cO=M_W\cO^r$ and
$$
 \begin{aligned}
 \sigma_j(W)&=\operatorname{length}_\cO
 \big(W_\cO/(W_\cO\cap A_j\cO^{d_i})\big)\\
 &=-\min_{|I|=r}\Big(\ord\big(\det((A_j^{-1}M_W)_I)\big)\Big).
 \end{aligned}
$$
Indeed $A_j^{-1}M_W$ has an integral left inverse $M_W'A_j$,
where $M_W'M_W=1$. Its Smith exponents are nonpositive and
their negatives sum to the length. This works also for any
integral nonsingular square matrix and saturated plane over a
discrete valuation ring. The quotient embeds in the cokernel
of $A_j$, so $0\le\sigma_j(W)\le \detord_j$.

Define $\La_{\rm ad}$ by $x_j=\langle D_j,x\rangle\ge0$ and
\begin{equation}\label{eqn:slopes}
 \sum_j\big(\sigma_j(W)-r\detord_j/d_i\big)x_j\ge0,\qquad
 0<r=\dim(W)<d_i ,
\end{equation}
for all $i,W$. For every maximal proper $F$-parabolic
$\bQ\subset\bG_i$ set $W_{\bQ}=\Lie(\bQ)$ and
$C_{\bQ}=\sum_j(\sigma_j(W_{\bQ})-\dim(W_{\bQ})c_j)D_j$.
Conjugate subgroups may give different coefficients.

The following assertion and its geometric proof work over every
field of characteristic zero.
\begin{thm}[The effective cone]
\label{thm:cone}
For every smooth projective compactification in
{\rm $\mathbf{(G)}$}, with no condition on the boundary,
\begin{equation}
\label{eqn:parcone}
 \Eff(X)=\sum_j\R_{\ge0}[D_j]+
        \sum_{i,\bQ}\R_{\ge0}[C_{\bQ}],\qquad
 \Eff(X)^\vee=\La_{\rm ad}.
\end{equation}
In \eqref{eqn:slopes} it suffices to use the $W_{\bQ}$.
One may equally use $\Lie(\mathrm{R}_u(\bQ))$, where $\mathrm{R}_u$ denotes the
unipotent radical. Only finitely many distinct classes occur.
In particular both cones are rational polyhedral. If $\bG$ is
$F$-anisotropic the boundary classes generate $\Eff(X)$.
\end{thm}
\begin{proof}
{\em Step 1. Orders of vectors.}
\notetarget{orders}
In a rational representation $V$ with right action $v\cdot g=\rho(g^{-1})v$ over $F$ put
$\pole_j(v)=-\ord_{D_{\bar j}}(v\cdot g)$ for $v\ne0$, taking the
minimum coordinate order. The coordinates are sections of
$C(v)=\sum_j \pole_j(v)D_j$ without common zero on $\bG$, since the
orders agree on conjugate components. For a Pl\"ucker vector $w$
of $W$ the length formula gives $\pole_j(w)=\sigma_j(W)-rc_j$.
Its class is nonzero for $0<r<d_i$, since a trivial multiple
would make the orbit map constant. Indeed $\mg_i$ is irreducible
over $F$, as its geometric simple ideals are permuted transitively.
This gives $\Eff(X)^\vee\subseteq\La_{\rm ad}$.

Conversely, by Proposition~\ref{prop:pic} a multiple of any
effective integral class is represented by $D'=\sum_j n'_jD_j$.
On the dual of the space of sections
$$
 \HH^0(X,\cO_X(D'))\subset F[\bG]
$$
take
$(v\cdot g)(f)=v(f(\,\cdot\,g))$, possible by right invariance of
the boundary primes. Evaluation $v$ at $1$ then translates to
evaluation at $g$, so $v\ne0$ and $\pole_j(v)\le n'_j$. We bound
these orders simultaneously.

\smallskip\no
{\em Step 2. The optimal cocharacter.}
If $v$ is geometrically semistable, a homogeneous invariant of
positive degree taking value one at $v$ shows that every
$\pole_j(v)\ge0$. Otherwise use Kempf's rationality theorem
\cite{Kempf} with the invariant integral form
$(\la,\mu)=\sum_{\alpha}\langle\alpha,\la\rangle
\langle\alpha,\mu\rangle$ on cocharacters of a common maximal
torus, summing over all geometric roots. It is positive definite
by semi-simplicity. Choose an $F$-cocharacter $\la$ maximizing
the least occupied right weight $m=m(v,\la)$ divided by
$\|\la\|$ among nonzero geometric cocharacters. Thus $m>0$
and the right weights use $\rho(\la(t)^{-1})$. Write
$v=\sum_a v_a$ in the weight spaces $V_a$.

\notetarget{optimal}
Put 
$$
\bL=\operatorname{Cent}_{\bG}(\la), \quad 
\bP=\bP_\la=\{p\mid l=\lim_{t\ra0}(\la(t)^{-1}p\la(t))
\text{ exists}\}.$$
This proper parabolic preserves $V_{\ge m}$
and acts on its lowest quotient by $l\in\bL$, since a block from
weight $a$ to $b$ acquires the factor $t^{b-a}$.
On the right adjoint weight spaces $\mg(a)$ put
$$
 \chi_\la(l)=\prod_a\det(\Ad(l^{-1})|_{\mg(a)})^a,\qquad
 q_\la=\|\la\|^2.
$$
Then $\langle\chi_\la,\mu\rangle=(\la,\mu)$ on $\bL$, the two
minus signs on each root space canceling.

As in Ramanan--Ramanathan \cite[Proposition~1.12]{RRflag},
$v_m$ is semistable under $\bM=(\ker(\chi_\la|_{\bL}))^\circ$.
Otherwise Hilbert--Mumford supplies a geometric cocharacter
$\mu$ of $\bM$ with $m(v_m,\mu)>0$. For large $N$ the
simultaneous weights and $(\la,\mu)=0$ give
$$
 \frac{m(v,N\la+\mu)}{\|N\la+\mu\|}
 =\frac{Nm+m(v_m,\mu)}{\sqrt{N^2q_\la+\|\mu\|^2}}
 >\frac{m}{\|\la\|},
$$
a contradiction.
Take a homogeneous $\bM$-invariant $\Psi$ of degree $d>0$
on $V_m$ with $\Psi(v_m)=1$. Invariance and evaluation are linear
conditions in fixed degree, so we can take $\Psi$ over $F$.
Pull back by the isogeny $(h,t)\mapsto h\la(t)$ from
$\bM\times\gm$ to $\bL$. Then $\Psi$ transforms by $t^{dm}$.
Thus $\xi(l)=\Psi(v_m\cdot l)$ is a character with
$\xi/d=(m/q_\la)\chi_\la$ in rational additive notation.
Inflate to $\bP$.

\smallskip\no
{\em Step 3. Parabolic determinants.}
\notetarget{detchar}
On maximal proper $F$-parabolics $\bQ'\supseteq\bP$ put
$\delta_{\bQ'}(p)=\det(\Ad(p^{-1})|_{\Lie(\bQ')})$, also the
determinant on the unipotent radical since the Levi determinant
is one. We have $\xi=\sum_{\bQ'}b_{\bQ'}\delta_{\bQ'}|_{\bP}$
with positive rational coefficients. Indeed, make $\bP$ standard
over $\bar F$ with $\la$ antidominant. For a simple root $\alpha$,
reflection invariance gives
$$
 \langle\chi_\la,\alpha^\vee\rangle
 =\tfrac12\|\alpha^\vee\|^2\langle\alpha,\la\rangle ,
$$
negative exactly off the Levi nodes and zero on them. The maximal $F$-overgroups
in question omit one Galois orbit of these remaining nodes each,
using the based action obtained by conjugating the torus and Borel
back within $\bP$. This conjugation preserves every overgroup
and its characters. The negative sum of the positive roots outside
the Levi of $\bQ'$ is $\delta_{\bQ'}$. It pairs to zero off its
omitted orbit and strictly negatively there, since the full positive
sum pairs to two and the Levi sum nonpositively. Thus the ratios
of the pairings of $\xi$ and $\delta_{\bQ'}$ on each omitted orbit
are constant and positive, giving the assertion since the coroots
span. Each $\bQ'$ comes from one $\bQ\subset\bG_i$, the other
factors contributing determinant one.

\smallskip\no
{\em Step 4. Simultaneous comparison.}
For any discretely valued extension of $F$ with order $\nu$
trivial on $F^\times$ and any group element $y$ over it, write $y=pk$
over the fraction field of the strict henselization, with
$p\in\bP$ and $k$ integral.
Indeed $\bP y$ extends by properness of $\bP\ba\bG$ and lifts
by smoothness. The uniformizer is unchanged, and $k$ preserves
coordinate orders. For a generator $w_{\bQ}$ of $\det(W_{\bQ})$,
$$
 d\nu(v\cdot y)\le d\nu(v_m\cdot l)
 \le\nu(\Psi(v_m\cdot l))=\nu(\xi(p)),\quad
 \nu(w_{\bQ}\cdot y)=\nu(\delta_{\bQ'}(p)).
$$
The latter equality holds for either determinant line, also by
factoring with $\bQ'$ alone. Taking $y=g$ at each boundary prime
gives
\begin{equation}\label{eqn:domination}
 \pole_j(v)\ge\sum_{\bQ'\supseteq\bP}(b_{\bQ'}/d)\,\pole_j(w_{\bQ}).
\end{equation}
Only $p,k$ vary with the prime. Subtraction leaves a nonnegative
boundary divisor in $D'$. Finiteness follows from the bounds on
the lengths, and Step~1 gives the asserted duality.
\end{proof}

\begin{coro}
\label{coro:two-sided}
If left translations also extend, the boundary generates
$\Eff(X)$.
\end{coro}
\begin{proof}
Over $\bar F$, positive order of $w\cdot g$ at a boundary prime
would hold for the whole span of $w\cdot a$, $a\in\bG(\bar F)$,
by left invariance of the prime. The matrix on that submodule
would vanish upon reduction, contradicting determinant one.
Thus every $C_{\bQ}$ has nonnegative coefficients.
\end{proof}

\begin{rem}[Computing the cone]\label{rem:conecompute}
Over $\bar F$ intersect each Pl\"ucker orbit of maximal parabolics
with the linear conditions $\ord_D(w\cdot g)\ge a$ for each
geometric prime $D$. These are kernels obtained by clearing poles
and comparing coefficients modulo a fixed power of a uniformizer,
using linear relations among residue functions. Excluding the next
order tests each of the finitely many exact order tuples by geometric
nonemptiness. Average the resulting divisors and boundary primes
over Galois. This computes $\Eff(X)$ from the equations without
testing rational solubility of the strata, since the sum of the
conjugates of any effective geometric divisor descends.
\end{rem}

\begin{coro}
\label{coro:standard}
Suppose $\bG^{\rm ad}=\PGL_m$. At each $D_{\bar{j}}$ represent the
image of $g$ by a primitive integral $m\times m$ matrix $A^{\rm st}_j$,
unique up to an integral unit. Put $k_j=\ord(\det(A^{\rm st}_j))$.
For an $r$-plane $W\subset F^m$, $0<r<m$, write
$$
 \sigma^{\rm st}_j(W)=\operatorname{length}_{\cO}
 \big(W_\cO/(W_\cO\cap A^{\rm st}_j\cO^m)\big).
$$
For its stabilizer $\bQ$ in $\PGL_m$ we have
\begin{equation}
\label{eqn:stdcone}
        C_{\bQ}=\sum_j\big(m\,\sigma^{\rm st}_j(W)-r k_j\big)D_j .
\end{equation}
For $m=2$, at most $\#\cJ$ lines need to be tested in addition
to the boundary inequalities. It suffices to use those $F$-lines
whose scalar extension to a residue field is the image of the
rank one reduction of some $A^{\rm st}_j$.
\end{coro}
\begin{proof}
On $\Hom(F^m/W,W)$ the right determinant of a Levi element $h$
is $\det(h_W)^{-m}\det(h)^r$. By Step~4 of Theorem~\ref{thm:cone} this gives the same
orders as the line $\det(W)^{\otimes m}\otimes\det(F^m)^{-r}$
in the corresponding tensor representation, on which scalars
act trivially. The length formula gives order
$-m\sigma^{\rm st}_j(W)+rk_j$. When $m=2$, writing $W=Fu$,
put $e_j(W)=\ord(\operatorname{adj}(A^{\rm st}_j)u)$.
The coefficient is $k_j-2e_j(W)$. The order is positive only
for a singular reduction and
a line in the kernel of the reduced adjugate, precisely the image
of the reduced matrix.
\end{proof}

\subsection*{Rational points and local cosets}
An ample complete intersection satisfies the inequalities strictly.
For each distinct linear form $l$ in \eqref{eqn:slopes}, the
product formula applied to a minor as in Step~1 of
Theorem~\ref{thm:cone} gives
\begin{equation}\label{eqn:rationalslope}
 l(u(\gamma))\ge-O(1)\qquad(\gamma\in\bG(F)),
\end{equation}
uniformly in $\gamma$. Indeed, for each of the finitely many forms
$l$ fix one pair $(i,W)$ giving $l$ and a Pl\"ucker vector of $W$.
For each $\gamma$ choose a minor nonzero at $\gamma$ from the
finite list of coordinates of the translated vector. The norms of
these sections are bounded at every place, by one at almost all
places. Thus the bound is independent of the choice of minor.

For every $i$ some $\detord_{j,i}>0$ by properness and nonconstancy of $\Ad_i$.
On dense smooth opens away from other components keep the cleared
matrices primitive. A transverse contact then has a pole of order
$c_{j,i}$ in some entry when $\detord_{j,i}>0$.
\notetarget{depth}
Fix a closed embedding $\iota:\bG\hookrightarrow\SL_N$ and
$\sfb>2a_\iota$, where $a_\iota$ bounds the pole orders in
$\iota(g)^{\pm1}$. At good places let $\bfK_v=\bG(\mo_v)$.
For $k\equiv1\bmod\mfp_v^\sfb$, conjugation by a contact costs
at most $2a_\iota$ digits in $\iota(k)-1$. Thus $g_v^{-1}kg_v\in
\bfK_v$ by the closed integral embedding. The action on
$g_v\bfK_v$ factors through reduction modulo $\mfp_v^\sfb$.

At completely split primes the Cartan representatives
$\mu(\varpi_v)$ belong to a fixed finite list of types. The weights
of $\iota$ span rationally and their pairings with $\mu$ are bounded
by $a_\iota$ in an integral weight basis outside finitely many primes.
For $\detord_{j,i}>0$ at least one absolute factor above $i$ is moved.
In Example~\ref{exam:pgl2} both $k_j=1$, with representative
$\diag(p,1)$ in either case. Of the $p+1$ column lines modulo $p$,
the first label allows $p$ and the second just the remaining line.

\section{Squarefree products of ideal norms}
\label{sect:ideals}

For the fields $F_j$ put $\rho_j=\rho_{F_j}=\Res_{s=1}(\zeta_{F_j}(s))$.
Fix a finite set $S_\Q$ of rational
primes and a modulus $\mn$ supported at precisely the places above
them. Write $[\md]_\mn$ for the class in
$\mathrm{Cl}_j(\mn)=\mathrm{Cl}_{F_j}^+(\mn\mo_{F_j})$, including
all real places. The number of integral ideals prime to $\mn$ in
each class of norm $\le T$ is
\begin{equation}\label{eqn:normclass}
 \rho_j(\mn)T+O_{F_j,\mn}(T^{1-1/(\degF n_j)}),\qquad
 \rho_j(\mn)=\frac{\rho_j}{|\mathrm{Cl}_j(\mn)|}
               \prod_{p\in S_\Q} \zeta_{F_j,p}(1)^{-1}
\end{equation}
by \cite[Theorem~1]{GRS}, or ordinary progressions in degree one.
In particular the unrestricted count is $O(T)$.
\begin{lemm}
\label{lemm:scalar}
Fix classes $a_j\in\mathrm{Cl}_j(\mn)$ and nondegenerate intervals
$I_j\subset[1,2]$. For positive real numbers $\sN_j$, count tuples
of integral ideals $\md_j$ of $F_j$ coprime to $\mn$ with
$$
       \Nm(\md_j)\in \sN_j I_j,\qquad
       [\md_j]_{\mn}=a_j,\qquad
                      \prod_j \Nm(\md_j)\ \text{squarefree}.
$$
As $\min_j(\sN_j)\ra\infty$ their number is asymptotic to
\begin{equation}
\label{eqn:idealdensity}
   \prod_j\big(\rho_j(\mn)|I_j|\sN_j\big)\,
      \prod_{p\notin S_\Q}
       \left[\left(1+\frac{n_p}{p}\right)\prod_j \zeta_{F_j,p}(1)^{-1}\right],
\end{equation}
where $n_p$ counts prime ideals of absolute norm $p$ over the list of
fields $F_j$, with labels counted separately. The product converges to a
positive number.
\end{lemm}
\begin{proof}
Dividing by a fixed ideal $\mc$ prime to $\mn$ multiplies the
class by $[\mc]_\mn^{-1}$ and the scale by $1/\Nm(\mc)$.
Thus at finitely many primes inclusion-exclusion gives the
indicated densities, allowing no divisor or one of norm $p$.
Each factor is $1+O(p^{-2})$. A violation requires one higher
degree divisor or two divisors over $p$, allowing repetitions
and different labels. The linear bound after division gives
$O(p^{-2}\prod_j\sN_j)$ for their boundedly many choices, proving
uniform summability of the tail.
\end{proof}

\notetarget{weights}
Write $\Av$ for a normalized average and $\wt(A)=\Av(\one_A)$.
For a finite set with weights $w(x)\ge0$ of sum one,
$\Av(f)=\sum_x w(x)f(x)$. On products we multiply the
weights and integrate against the indicated local measures
of mass one when present.
Prescribe divisibility at distinct $p\notin S_\Q$ by one labeled
prime $\mfp$ of norm $p$ each. Uniformly when the minimum divided
scale tends to infinity and $\sum_p1/p=o(1)$ over the list,
\begin{equation}\label{eqn:divweights}
 \wt(\mfp\mid\md_j\text{ at all prescriptions})=
 (1+o(1))\prod_p p^{-1}.
\end{equation}
Indeed apply Lemma~\ref{lemm:scalar} once after all divisions.
Discarding residual collisions costs $O(\sum_p1/p)$ in relative
mass by the linear bound. Likewise $\wt(p\mid\prod_j\Nm(\md_j))
\ll1/p$ even without division hypotheses. Summing with weight
$\log(p)$ up to $B^\nu$ gives $O(1+\nu\log(B))$.

\subsection*{Marking prime divisors}
\notetarget{primes}
Take a finite Galois extension $F_0/\Q$ splitting $\bG$ and its
absolute factors and containing all $F_j$ and their narrow ray
class fields. Let $\cS$ consist of the completely split primes outside fixed
exclusions including $S_\Q$. For $p\in\cS$ distinguish $v(p)$ over $p$
and, for each $j$, one $\mfp_j(p)$ over $v(p)$. Its class is
trivial by reciprocity \cite[Chapter~VI]{Neu}. With
$\delta_{\rm sp}=1/[F_0:\Q]$, the Chebotarev estimate of
V.~K.~Murty recalled in \cite[(1.2)]{TZ} and
partial summation give, for fixed $0<a<b$,
$$
 \begin{gathered}
 \#(\cS\cap[aR,bR))\sim\delta_{\rm sp}(b-a)R/\log(R),\\ 
 \sum_{p\in\cS\cap[U,V)}p^{-1}
 =\delta_{\rm sp}\log(\log(V)/\log(U))+o(1)\end{gathered}
$$
uniformly for $V>U\ra\infty$ in the second formula, since the
field and any exceptional zero are fixed.

\notetarget{window}
Use disjoint windows $\mathsf W$ of these primes in unions of dyadic
intervals, each with one label $j$, least primes tending uniformly
to infinity. Put 
$$
m(\mathsf W)=\sum_{p\in\mathsf W}1/p\quad \text{  and } 
n(\mathsf W)=\#\{p\in\mathsf W\mid\mfp_j(p)\mid\md_j\}.
$$
Mark one such divisor per window. Write $\mathbf p$ for the
marked primes, $\boldsymbol{\md}'$ for the divided tuple and
$\Av_{\mathbf p}$ for the box average at the exactly divided
scales. Reinsertion includes the local factors, with test zero
on collisions.

\begin{lemm}
\label{lemm:marks}
\leavevmode
\begin{enumerate}
\item
Take a fixed number $h$ of windows with $\min_{\mathsf W}(m(\mathsf W))\ra\infty$.
Assume that division by at most two primes per window leaves all
scales tending uniformly to infinity. For $|f|\le1$ we have
$$
 \Av(f)=\sum_{\mathbf p}
   \left(\prod_{\mathsf W}\frac{1}{p_{\mathsf W}m(\mathsf W)}\right)
   \Av_{\mathbf p}\big(f(\boldsymbol{\md}'\mathbf p)\big)+o(1).
$$
The error is uniform in $f$. The same assertion holds with any
fixed subset of the marks already removed, starting with the
corresponding divided scales. Subdivide the dyadic intervals into
intervals of relative length at most $\meshsize$. Replacing each divisor
in the divided scales by the left endpoint of its interval costs
$O_h(\meshsize)+o(1)$, even for tests depending also on $\mathbf p$.
\item
Allow the number of windows to grow. On $$
\cU=\{n(\mathsf W)\ge m(\mathsf W)/2
\text{ for all }\mathsf W\}
$$ 
give each list of marks of a tuple weight
$\prod_{\mathsf W}n(\mathsf W)^{-1}$ in the inner sum. Let
$A(\boldsymbol{\md}',\mathbf p)\ge0$ depend on at most $h$ specified marks, and
remove only these marks to form $\boldsymbol{\md}'$. Suppose all resulting scales
tend uniformly to infinity. Then
\begin{align*}
 \Av(\one_\cU A)
 &\ll_h\sum_{\mathbf p}\left(\prod_{\mathsf W}\frac{1}{p_{\mathsf W} m(\mathsf W)}\right)
                 \Av_{\mathbf p}(A(\boldsymbol{\md}',\mathbf p)),\\
 \Av(\one_\cU A)
 &\ll_h\int\sum_{p_{\mathsf W}\in I_{\mathsf W}\ \forall \mathsf W}
            \left(\prod_{\mathsf W}\frac{1}{p_{\mathsf W} m(I_{\mathsf W})}\right)
                 A(\boldsymbol{\md}',\mathbf p)\,d\upsilon(\boldsymbol{\md}',\mathbf I).
\end{align*}
Here $\Av_{\mathbf p}$ uses the exact divided scales. For each used window
$\mathsf W$, write $I_{\mathsf W}=\mathsf W\cap[x_{\mathsf W},2x_{\mathsf W})$
for a nonempty dyadic block and put $m(I_{\mathsf W})=\sum_{p\in I_{\mathsf W}}1/p$.
All products involve only the used slots.
The positive measure $\upsilon$ of mass $O_h(1)$ is independent
of $A$. For fixed dyadic intervals it gives each residual tuple in
the enlarged divided box mass
$$
  \left(\prod_j\sN_j\right)^{-1}
          \prod_{\mathsf W}\frac{x_{\mathsf W} m(I_{\mathsf W})}{m(\mathsf W)}
$$
times its product of local measures. Inadmissible insertions are
assigned test value zero.

\end{enumerate}
\end{lemm}
\begin{proof}
For (1) give each marked list weight $\prod_{\mathsf W}1/m(\mathsf W)$
over the original tuple. This defines a positive measure, without further normalization,
whose density on forgetting the marks is
$\vartheta=\prod_{\mathsf W}n(\mathsf W)/m(\mathsf W)$.
In fact, if 
$$
\sum_{\mathsf W}1/m(\mathsf W)=o(1) \quad \text{  and } \quad 
\sum_{\mathsf W}1/\min(\mathsf W)=o(1),
$$
even for a growing list
with the same double division hypothesis, expansion by \eqref{eqn:divweights}
gives
$$
 \Av(\vartheta)=1+o(1),\qquad
 \Av(\vartheta^2)\le(1+o(1))\prod_{\mathsf W}(1+1/m(\mathsf W))=1+o(1).
$$
The extra term counts a repeated divisor. Hence $\vartheta\ra1$
in $\sL^1$. Dividing out the list gives the formula by
\eqref{eqn:divweights}, also after prior divisions. For bounded $h$ the
endpoint changes affect only strips of relative width $O_h(\meshsize)$,
of relative mass $O_h(\meshsize)+o(1)$ by \eqref{eqn:normclass}
and Lemma~\ref{lemm:scalar}.

For (2) sum out unused marks. Each remaining list on $\cU$ costs
at most $\prod_{\mathsf W}2/m(\mathsf W)$. Drop $\cU$ and divide
as before to get the first bound. For the second, enlarge the
divided intervals over each dyadic choice. There are
$O_h(\prod_j\sN_j/\prod_{\mathsf W}x_{\mathsf W})$ residual
tuples, each determining the input on reinsertion. Use
$1\le2x_{\mathsf W}/p_{\mathsf W}$ to obtain the stated measure.
Its mass is bounded since $\sum_I m(I)=m(\mathsf W)$.

For later use, the second bound also holds for the marked measure
in the proof of (1) with
a growing list, without $\cU$, if the residual weights defining
$\upsilon$ are multiplied by the product of
$n(\mathsf W)/m(\mathsf W)$ over unused windows. Indeed those
counts are unchanged by the used insertions. Expanding this
product and applying the unrestricted linear bound after division
by the unused prime ideals
shows that the same mass bound holds, since each unused normalized
reciprocal sum is one.
\end{proof}

\section{Local contact measures and automorphic characters}
\label{sect:characters}

Use smooth metrics until applying Proposition~\ref{prop:criterion}.
At finite places they are invariant under sufficiently small
compact opens by local constancy and compactness.
Since $P_U$ is finite, $d\nu=H^{-1}dg$,
$\la_v(P_X)=\prod_j\zeta_{F_j,v}(1)$ at finite places and
$\rho_{P_X}=\prod_j\rho_j$ by \eqref{eqn:artin}.
Normalize $dy=dg/\tau(\bG)$ on $[\bG]$.

\subsection*{First contacts}
Write $\omega_p=\prod_{v\mid p}\omega_{H,v}$.
Use the good models of Lemma~\ref{lemm:local}, shrinking the
smooth opens of the geometric components for the primitivity
conditions above and the finitely many characters below.
At a good $p$ retain $\bfK_p=\prod_{v\mid p}\bG(\mo_v)$,
of mass $k_p=1+O(p^{-2})$ and $u_p=0$, or a single transverse
contact (normal order one) at $v$ with $q_v=p$, integral elsewhere
above $p$. The Frobenius-fixed components correspond to
$\mfp\mid v$ of norm $p$ in $F_j$. By Steps~1--3 of that lemma,
\begin{equation}\label{eqn:local}
 H_p=p^{\kappa_j},\quad u_p=\log(p)e_j,\quad
 \omega_p(\text{type }j,\mfp)=p^{-1}(1+O(p^{-1/2})).
\end{equation}
The omitted mass is $O(p^{-2})$, including simultaneous contacts
and $q_v>p$. Thus the total is $1+n_p/p+O(p^{-3/2})$.
We use also the point bounds there \cite[Theorem~11.1]{GL},
\cite{LW}. In fixed ambient dimension a bounded-degree locus of
dimension $\le r$ has $O(q_v^r)$ points, by projection or successive
hyperplane sections. In particular further fixed shrinkings cost
$O(1/p)$ in relative contact mass.

Denote by $\omega_{j,\mfp}$ the restriction to this type normalized
to mass one. It is normalized Haar measure on the type since
$H_p$ is constant. We use its image on the right cosets
$g_v\bfK_v$ without assuming that the type is a union of cosets
or that their weights agree.

\subsection*{Two finite quotients}
\notetarget{level}
Choose a product compact open $\bfK\subset\bG(\A_\fin)$
preserving the metrics and coordinate Lie lattices, inside the
kernels of all evaluation characters of $\Br_e(X)$. At good
places use the integral groups. Write $\bG_\infty=\bG(F_\infty)$.
We use the finite double coset set $\cS_\fin$ to parametrize the
charts at this level. The quotient $\cQ$ indexes the fibers on
which we shall integrate. Put
$$
 \cS_\fin:=\bG(F)\ba\bG(\A_\fin)/\bfK,\quad
 N_*:=\pi(\tbG(\A)),\quad \cQ:=\bG(\A)/(\bG(F) N_*\bfK).
$$
The first set is finite by Borel \cite[Theorem~5.1]{borel63} applied after
restriction of scalars and inversion, since the levels are commensurable.
Use representatives $c_{\mathfrak{s}}$ for $\mathfrak{s}\in\cS_\fin$, equal to one off a fixed
finite set. Define
\begin{equation}
\label{eqn:fiber}
\begin{aligned}
 \cM_\bfK:=[\bG]/\bfK&=\coprod_{\mathfrak{s}\in\cS_\fin}\Gamma_{\mathfrak{s}}\ba\bG_\infty,\\
 \Gamma_{\mathfrak{s}} z^{-1}&\longmapsto \bG(F)(z^{-1},c_{\mathfrak{s}})\bfK .
\end{aligned}
\end{equation}
where
$$
 \Gamma_{\mathfrak{s}}:=\{\gamma\in\bG(F)\mid \gamma_\fin\in c_{\mathfrak{s}} \bfK c_{\mathfrak{s}}^{-1}\}.
$$
More explicitly, $g_\fin\bfK$ determines a unique state
$\mathfrak{s}$ and admits a rational representative, called a frame,
\begin{equation}
\label{eqn:frame}
                 Y_0\in \bG(F),\qquad Y_{0,\fin}c_{\mathfrak{s}}\bfK=g_\fin \bfK ,
\end{equation}
unique up to right multiplication by $\Gamma_{\mathfrak{s}}$. We write $(z,\mathfrak{s})$
for the point represented by $\Gamma_{\mathfrak{s}} z^{-1}$, so replacing $z$
by $z\gamma$ for $\gamma\in\Gamma_{\mathfrak{s}}$ has no effect. Right
translation by $a\in\bG_\infty$ sends $(z,\mathfrak{s})$ to $(a^{-1}z,\mathfrak{s})$.
We impose no sign condition on $Y_0$.

\notetarget{coarse}
The local connecting maps to $\HH^1(F_v,\bC_\pi)$ have common
kernel $N_*$ on the adeles by finiteness of $\pi$, which ensures
integrality of lifts at good integral places. Thus $\cQ$ is
abelian, discrete by openness at infinity, and finite by the
invariant measure of mass one induced by $dy$. Write $m_c$ for normalized
restriction to the fiber $\cM_c$ of $c\in\cQ$. The classes have
equal mass, whereas states need not and can meet several fibers.

\subsection*{Characters}
\notetarget{aut}
By \cite[(2.12), Theorem~2.9]{LTT}, each $\chi\in\widehat{\cQ}$,
being of finite order and trivial on $\bG(F)$, is evaluation
$\chi_{\bb}=e_{\bb}$ for some $\bb\in\Br_e(\bG)$. Evaluation
is multiplicative and trivial on $N_*$ by pullback. Its kernel
on classes is $\Sha^1(F,\Xstar(\bC_\pi))$. Indeed triviality
gives local triviality at every finite place by the perfect local
pairing. In a finite Galois quotient realizing the module and
cocycle, Chebotarev then gives trivial restriction to all cyclic
subgroups, including the archimedean decomposition groups.
Thus $\cA_X=\{\chi_{\bb}\mid\bb\in\Br_e(X)\}\subset\widehat{\cQ}$
has order $\beta(X)/s_\bG$, and
\begin{equation}\label{eqn:orth}
 \sum_{\chi\in\cA_X}\chi(z)=(\beta(X)/s_\bG)\one_{\BM{X}}(z),
 \qquad\omega_H(\BM{X})>0 .
\end{equation}
Indeed evaluations on $X(\A)$ are locally constant, with only
finitely many places involved. The group adeles are dense in
the product topology, and the identity has a neighborhood in
the indicated set. Its identification with $\overline{\bG(F)}$
also follows from \cite[Theorem~8.12 and Corollary~8.13]{Sansuc}.

Choose lifts $\bb$ and use the ray characters $\chi_j$ of
Section~\ref{sect:volume} for their residues in \eqref{eqn:residue}.
Enlarge $S_\Q,\mn$ to accommodate the conductors. All choices
of split primes in Section~\ref{sect:ideals} use this final modulus.
\begin{lemm}
\label{lemm:reschar}
At a retained contact of type $(j,\mfp)$,
\begin{equation}
\label{eqn:classsur}
                  \chi_v(g_v)=\chi_j(\mfp).
\end{equation}
The characters $\chi_j$ are independent of the lift. All are
principal precisely when $\chi\in\cA_X$.
\end{lemm}
\begin{proof}
Every residue here is geometrically trivial. Step~3 of the proof
of Lemma~\ref{lemm:local} therefore gives \eqref{eqn:classsur}
pointwise, with the sign fixed by evaluation on a uniformizer.
Two lifts differ by an everywhere locally trivial class, hence
have the same residues. Apply \eqref{eqn:residue} and reciprocity.
\end{proof}

By Proposition~\ref{prop:volume}, the limit for $\chi\,d\nu$ is $\chi\,d\omega_H\,du_0$ for $\chi\in\cA_X$
and zero otherwise, where $du_0=\prod_jdu_j=i_\bG\,du$
by \eqref{eqn:lattice}.

\section{An equidistribution criterion}
\label{sect:boxes}

\begin{defn}
\label{defn:box}
Fix $\zeta>0$ and, for each $j\in\cJ$, a narrow ray class
$a_j\in\mathrm{Cl}_j(\mn)$ and a nondegenerate interval $I_j\subset[1,2]$.\par\nopagebreak

Let $B>1$. A tuple of positive real numbers
$\boldsymbol{\sN}=(\sN_j)_{j\in\cJ}$ is {\em admissible} if
$$
 B^\zeta\le \sN_j\le B^{1/\zeta}\qquad (j\in\cJ)
$$
and
$$
 l\big((\log(\sN_j))_{j\in\cJ}\big)\ge\zeta\log(B)
$$
for every nonzero linear form $l$ on the left of \eqref{eqn:slopes}.

The corresponding {\em admissible box} consists of the tuples
$(\md_j)_{j\in\cJ}$ of integral ideals of the fields $F_j$, each coprime
to $\mn$, such that
$$
 \Nm(\md_j)\in\sN_j I_j,\qquad [\md_j]_{\mn}=a_j
 \qquad (j\in\cJ)
$$
and $\prod_{j\in\cJ}\Nm(\md_j)$ is squarefree.
\end{defn}
\notetarget{box}
Fix cosets above $S_\Q$. For each ideal tuple in the box, sum
over the contact cosets at $\mfp\mid\md_j$ with product weights
$\prod_j\prod_{\mfp\mid\md_j}\omega_{j,\mfp}(g_v\bfK_v)$.
Use the fixed cosets above $S_\Q$ and integral cosets at all
remaining places. Squarefreeness gives just one $(j,\mfp)$
above each prime of the product. Averaging these sums equally
over the tuples defines $\Av_{\boldsymbol{\sN}}$ and
$\wt_{\boldsymbol{\sN}}$ on
$$
 x=\bG(F)(1,g_\fin)\bfK=(Y_{0,\infty},\mathfrak{s})
$$
by \eqref{eqn:frame}. The fiber $\cM_c$ is fixed since for all
$\chi\in\widehat{\cQ}$, \eqref{eqn:classsur} gives
$\chi(c)=\prod_{p\in S_\Q}\prod_{v\mid p}\chi_v(g_v)
\prod_j\chi_j(a_j)$.

\notetarget{lie}
With coordinate lattices $\mg_i(\mo_w)$ write
$$\La_{i,\mathfrak{s}}=\mg_i(F)\cap\prod_{w<\infty}
\Ad_i(c_{\mathfrak{s},w})\mg_i(\mo_w).$$ Define
\begin{equation}\label{eqn:minimum}
 \la_i(g,\mathfrak{s})=\min_{0\ne u\in\La_{i,\mathfrak{s}}}
                        \big(\|\Ad_i(g)u\|_\infty\big),
\end{equation}
using ordinary coordinate moduli at all embeddings and their
maximum. This is well defined by $\Gamma_{\mathfrak{s}}$-stability.
\begin{defn}
\label{defn:depth}
\notetarget{cusp}
For the frame $x$ above put
$$
\sD(x):=\max\big(0,\max_i(-\log(\la_i(x)))\big) .
$$
We refer to $\sD(x)$ as the depth in the cusp.
\end{defn}
For example, on the blowup in Example~\ref{exam:pgl2} the
only additional margin on the two scales is
$\sN_1/\sN_2\ge B^\zeta$, after reducing $\zeta$ if necessary.
The local cosets prescribe a sublattice of $\Z^2$ of index
$a_1a_2$, where $a_j$ is the norm of the ideal with label $j$.
Its endomorphisms of trace zero give the lattice in
\eqref{eqn:minimum} up to bounded factors. Proposition~\ref{prop:rankone}
estimates its minimum directly.

We keep the margins, intervals, classes, exceptional places,
cosets and level fixed. All limits are uniform in admissible scales
for these choices.
\begin{thm}
\label{thm:framecriterion}
Suppose that on every admissible box
\begin{equation}
\label{eqn:prelim}
\wt_{\boldsymbol{\sN}}(\sD(x)>\eps\log(B))=o(1)\qquad(\eps>0).
\end{equation}
Then for each bounded continuous $\phi$ on $\cM_c$,
$$
 \lim_{B\ra\infty}\big(\Av_{\boldsymbol{\sN}}(\phi)\big)
                =\int_{\cM_c}\phi\,dm_c .
$$
Moreover, the conclusions of Theorems~\ref{thm:main}
and~\ref{thm:equi} hold in case {\rm $\mathbf{(G)}$}.
\end{thm}
Sections~\ref{sect:lattices}--\ref{sect:depth} prove \eqref{eqn:prelim}
using \eqref{eqn:vojta}. Independently,
Sections~\ref{sect:avoidance}--\ref{sect:comparison} compare
a last insertion with a Hecke average. We apply this comparison
twice, to cusp indicators in Section~\ref{sect:improvement} and to
smooth functions in Section~\ref{sect:equidistribution}. Thus
Section~\ref{sect:groupconclusion} needs only \eqref{eqn:prelim},
which also follows directly in Proposition~\ref{prop:rankone}.

\begin{coro}
\label{coro:compact}
If every $F$-simple factor is $F$-anisotropic, the conclusions
of Theorems~\ref{thm:main} and~\ref{thm:equi} follow without using
Theorem~\hyperref[nt:heightineq]{$(\mathrm V_0)$}. In this case
$$
 \al(X)=\frac{1}{i_\bG(\mathsf{b}-1)!\prod_j\kappa_j}.
$$
\end{coro}
\begin{proof}
By the compactness criterion the quotient is compact. The
positive minima are continuous (locally only finitely many
vectors compete), hence bounded below. Apply
Theorem~\ref{thm:framecriterion} and compute the simplex volume
by Theorem~\ref{thm:cone} and \eqref{eqn:lattice}.
\end{proof}

\section{Lattices at the boundary}
\label{sect:lattices}

Fix an adjoint factor, $d=d_i$. At a contact of label $j$ with
$F_{j,\mfp}=F_v=\Q_p$, impose the local lattice
$M_v=p^{c_j}\Ad_i(g_v)\mo_v^d$. It depends only on the coset.
For a local equation $s$, the matrix $A_j=s^{c_j}\Ad_i$ of
Section~\ref{sect:adjoint} is regular along the component away
from the other divisors by normality. Thus at good places $M_v$
is integral of index $p^{\detord_j}$, since $s/p$ is a unit.

On a smooth dense affine open $\cY$ of $D_{\bar j}$ over $F_j$,
lift \'etale coordinates to $X_{F_j}$. Together with $s$ they
are \'etale along $\cY$, identifying the completion there with
the formal product in $(s,y)$. At good places the unit Jacobian and \eqref{eqn:local}
identify the normalized restriction to this chart with the
product of normalized additive measure on $p\Z_p^\times$ and
normalized smooth measure on $\cY(\Z_p)$, with equal mass per
residue point and Haar measure in the coordinates above it. Fixed shrinkings cost $O(1/p)$ in relative mass.

Truncating $A_j$ modulo $s^{\detord_j+1}$ gives a polynomial matrix
$\mathsf A(s,y)$ with regular coefficients and
\begin{equation}\label{eqn:qmodel}
 \det(\mathsf A)=s^{\detord_j}(1+s f),\qquad M_v=\mathsf A(s,y)\Z_p^d .
\end{equation}
Indeed both lattices contain $p^{\detord_j}\Z_p^d$ by the adjugate
identity and agree modulo it. Likewise over the completed
generic discrete valuation ring,
\begin{equation}\label{eqn:qsig}
 \sigma_j(W)=\detord_j-\min_I\Big(\ord_s\big(\det([\,\mathsf A\mid M_W\,]_I)\big)\Big) ,
\end{equation}
where $M_W$ is an $F$-basis matrix. The minimum over $d$ columns gives the colength of the sum
of the two modules. The length $\sigma_{\mfp}(W)$ of the image
of $W_v\cap\mo_v^d$ modulo $M_v$ uses the same formula with
$\ord_p$ and a saturated local basis.

Let $M\subset\mo_F^d$ impose just the contact lattices, of total
index $\sI=\prod_p p^{\detord_{j(p)}}$. Write $\mu_r$ for successive minima
over $F$ using the house, the maximum coordinate modulus over all embeddings.

\begin{lemm}
\label{lemm:liecompare}
For the frame $x$ of Section~\ref{sect:boxes} we have
\begin{equation}
\label{eqn:Liecompare}
 \la_i(x)\gg \mu_1(M)\sI^{-1/(d\degF)},\qquad
 \prod_{r=1}^d\mu_r(M)\asymp \sI^{1/\degF}.
\end{equation}
\end{lemm}
\begin{proof}
By \eqref{eqn:frame} the lattice for $\la_i(x)$ is
$F^d\cap\Ad_i(g_\fin)\prod_{w<\infty}\mo_w^d$. Multiply it into
$M$ by a fixed integer clearing the data above $S_\Q$ and a
nonzero element of $\prod_v(\mfp_v\cap\mo_F)^{c_{j(v)}}$ over the contacts.
This ideal has norm $\sI^{1/d}$, so Minkowski gives such an element
of house $\ll\sI^{1/(d\degF)}$.

The real minima numbered $\degF(r-1)+1$ through $\degF r$ are
comparable to $\mu_r$ by dimension and multiplication by a fixed
integral basis of $F$. Thus Minkowski's second theorem
\cite[Chapter~VIII, Section~4.3, Theorem~V]{Cassels} gives
$$
 \left(\prod_{r=1}^d\mu_r\right)^{\degF}
 \asymp\operatorname{covol}(M)\asymp\sI,
$$
where $\operatorname{covol}(M)$ is the volume of a fundamental
domain of $M$ in $M\otimes_\Z\R$. The comparison with covolume
holds uniformly on subspaces with the induced Euclidean norms.
\end{proof}

\section{Averaging over one prime}
\label{sect:local}

More generally let $\tilde F/F$ be finite, $\cY/\tilde F$ smooth,
geometrically integral and affine of dimension $m_\cY\ge0$, and
$\mathsf A$ a $d\times d$ polynomial matrix in $s$ with regular
coefficients on $\cY$. Assume $\det(\mathsf A)=s^{\detord}u(s,y)$ with
$\detord\ge0$ and $u(0,y)$ nowhere zero. This includes \eqref{eqn:qmodel}
and row conditions $(\cR v)_h\in p^{a_h}\Z_p$ for polynomial $\cR$
invertible at $s=0$ and integers $a_h\ge0$, by taking $\mathsf A=\operatorname{adj}(\cR)\diag(s^{a_h})$, with $\detord=\sum_h a_h$.

\notetarget{allowed}%
For $x_*\ge2$ and a full lattice $M_0\subset\mo_F^d$ of index $\sI_0$,
let $\mathfrak P(M_0)$ consist of the absolute degree-one places
$\mfp$ of $\tilde F$ above $v$ of $F$ and $x_*\le p<2x_*$,
$p\nmid\sI_0$, omitting fixed bad and ramified primes.
Call the product measure in $(s,y)$ of Section~\ref{sect:lattices}
the smooth measure. Let $\wt_{\mfp}$ be any positive measure
of mass one dominated by $\mathsf{c}_{\rm dom}$ times the smooth
measure. It may depend on $M_0,x_*$. Change $M_0$ only at $v$ to form
\begin{equation}\label{eqn:test}
 M_v=\mathsf A(s,y)\Z_p^d,\qquad [\mo_F^d:M]=\sI_0p^\detord .
\end{equation}
For an $F$-plane $W$ set, with generic order in
$\tilde F(\cY)[[s]]$,
\begin{align}
 \sigma_{\mfp}(W)&=\log_p([M_0\cap W:M\cap W]),\label{eqn:actual}\\
 \sigma(W)&=\detord-\min_I\Big(\ord_s\big(\det([\,\mathsf A\mid M_W\,]_I)\big)\Big) .
 \label{eqn:generic}
\end{align}
Then $0\le\sigma_{\mfp}(W)\le\sigma(W)\le \detord$ by
\eqref{eqn:qsig}. A change of basis over $F_v$ preserves the generic order. In a saturated local basis the coefficients
below the generic order still vanish and the others are integral.

For any full lattice $\La$ put
$$
g_r(\La)=\degF\log(\mu_{r+1}(\La)/\mu_r(\La)), \quad 1\le r<d.
$$
At a positive gap write $W_r(\La)$ for the $r$-plane spanned by
vectors of length at most $\mu_r(\La)$.

\begin{thm}[Averaged estimate]
\label{thm:avg}
For fixed $\mathsf{c},\gapcoef>0$ and the above local system, some $\eps_*>0$
gives, uniformly in $M_0$ of index $\sI_0\le {x_*}^{\mathsf{c}}$,
\begin{equation}
\label{eqn:avg}
 \frac{\log(x_*)}{{x_*}}\sum_{\mfp\in\mathfrak{P}(M_0)}
 \wt_{\mfp}\left(\exists r\colon
   \begin{array}{l}
       g_r(M)\ge\gapcoef\log(x_*),\\
       \sigma_{\mfp}(W_r(M))<\sigma(W_r(M))
   \end{array}\right)\ll \mathsf{c}_{\rm dom}{x_*}^{-\eps_*}.
\end{equation}
The exponent is independent of $\mathsf{c}_{\rm dom}$. The implicit
constant and threshold may be ineffective, since
Lemma~\ref{lemm:finite-data} uses the exceptional sets and
constants in \hyperref[nt:heightineq]{$(\mathrm V_0)$}.
\end{thm}

The set in \eqref{eqn:avg} is empty for $d=1$ or $\detord=0$. Fix $r$ and retain
$W=W_r(M)$ when both conditions hold. Use the smooth measure
until the last step. Write $h$ for logarithmic Pl\"ucker height.

\begin{lemm}[Heights and fixed planes]
\label{lemm:atom}
Every retained plane satisfies $h(W)\ll_{\mathsf{c}}\log(x_*)$. More generally,
for any $H\ge2$ and any fixed plane with $h(W)\le \mathsf{c}'\log(H)$
there is a positive integer $E(W)\le H^{O_{\mathsf{c}'}(1)}$ such that at
every good degree-one place with $p\nmid E(W)$ the smooth measure
of $\sigma_{\mfp}(W)<\sigma(W)$ is $O(1/p)$. Here the local length is that of the image of
$W_v\cap\mo_v^d$ in $\mo_v^d/\mathsf A(s,y)\mo_v^d$, computed
in a saturated basis. This definition works even for $p\mid\sI_0$,
where the global index interpretation in \eqref{eqn:actual}
is unnecessary.
\end{lemm}
\begin{proof}
Wedge the minimum vectors, of house at most $\sI_0 p^\detord$ since
$M\supset\sI_0 p^\detord\mo_F^d$. For the second claim choose a basis
with an identity minor. Its entries are signed Pl\"ucker ratios.
The leading coefficient of a minimizing minor in \eqref{eqn:generic}
belongs to a fixed finite-dimensional space of regular functions
over $\tilde F$. In a fixed basis, its coordinates have height
$O_{\mathsf{c}'}(\log(H))$ by expansion. Exclude all denominators
and the numerator of one nonzero coordinate. Their ideal norms
give the asserted product bound on excluded primes. The function
basis stays independent after fixed exclusions by a nonzero
evaluation minor at algebraic points. Thus the coefficient vanishes
on a proportion $O(1/p)$ by Lang--Weil \cite{LW}, see
\cite[Theorem~11.1]{GL}, and the bounded-degree estimate of
Section~\ref{sect:characters}. Elsewhere $\ord_p(s)=1$ gives equality.
\end{proof}

Shrink once to make $\cY$ finite \'etale of degree $e_\cY$ over
$U_{\tilde F}$ for a principal open $U\subset\bA_F^{m_\cY}$, with
the coordinate algebra of $V=\cY\ra U$ free as a module
over the base, viewing $\cY$ over $F$. Use separating Noether normalization, generic freeness and
norms to shrink over $F$. For $m_\cY=0$ take $U=\Spec F$.
The shrinking is fixed before averaging, at a cost of $O(1/p)$.
The specified component at $\mfp$ is the one given by
$\tilde F_{\mfp}=F_v=\Q_p$.

Put $a_+=\detord+2$. Sum over all $(s,z)$ modulo $p^{a_+}$
in $1+m_\cY$ coordinates with $\ord_p(s)=1$ and $\bar z\in U(\F_p)$.
For each such pair count every rational sheet of the specified
component above $\bar z$ with weight
$p^{-a_+(1+m_\cY)}/e_\cY$, lifting it uniquely over $z$.
The total weight is
\begin{equation}\label{eqn:sheetweights}
 \frac{1-1/p}{p}\frac{\#\cY(\F_p)}{e_\cY p^{m_\cY}}\asymp p^{-1}.
\end{equation}
Normalization gives the smooth measure on this open for tests of $M_v$,
since the residues determine the lattice by the adjugate identity.

\section{Averages along an arithmetic progression}
\label{sect:progression}

Use the same coordinates in \eqref{eqn:sheetweights} at several
positions so their height enters the estimate only once. Put
$N_\theta=\lfloor x_*^\theta\rfloor$ with $0<\theta<1/2$ and
$N_0=2a_++4$. Let $\Av_\Xi$ denote the arithmetic mean over
the integer points $\Xi=(\al,z)$ in $[1,x_*^{N_0}]^{1+m_\cY}$.
For $1\le t\le N_\theta$ put $s_t=\al+t$. At each
$\mfp\in\mathfrak P(M_0)$ use the single residue vector
$(s_t,z)$ and sum over the sheets giving retained planes,
each with weight $1/e_\cY$. Sum over $\mfp$. Divide by
$M_*=(N_0+2)[\tilde F:\Q]$. This gives a measure $\nu_{\Xi,t}$
of mass at most one, since $s_t\le2x_*^{N_0}$ has at most
$N_0+1$ marked rational prime divisors.

Let $\nu$ denote the corresponding sum with the arithmetic
mean over all residue vectors at each prime, again dividing
by $M_*$. By \eqref{eqn:sheetweights}, the mass $m_0=\|\nu\|$ is
bounded and comparable to $x_*^{-1}$ times the sum of the
smooth measures of the retained sets on this open.
Moreover
\begin{equation}\label{eqn:maxmass}
 \sup_W(\nu(\{W\}))\ll_{\mathsf{c}}x_*^{-1}.
\end{equation}
Indeed Lemma~\ref{lemm:atom} bounds each contribution by $O(p^{-2})$
except at $O_{\mathsf{c}}(1)$ primes dividing $E(W)$ in this range,
where it is $O(p^{-1})$.

\begin{lemm}
\label{lemm:two}
For any position $t$ and any two distinct positions $t,t'$ one has,
as comparisons of positive measures,
$$
 \Av_\Xi\nu_{\Xi,t}\asymp\nu,\qquad
 \Av_\Xi(\nu_{\Xi,t}\otimes\nu_{\Xi,t'})\ll\nu\otimes\nu .
$$
\end{lemm}
\begin{proof}
For distinct positions, $0<|t-t'|<x_*$, so the primes must be
distinct. Uniformity up to relative error $O(x_*^{-4})$ for one
or two prescribed residue vectors follows by interval counting
and the Chinese remainder theorem, since the joint modulus is
$O(x_*^{2a_+})$. Sum the positive weights.
\end{proof}

On $S=\P^1\times\Gr(r,d)$ put
$\rho_\Xi=N_\theta^{-1}\sum_t\delta_t\otimes\nu_{\Xi,t}$.

\begin{lemm}
\label{lemm:progression}
Let $k\ge1$ and let $\cW\subset S^k$ be a fixed closed
$F$-subvariety of dimension at most $2k-1$. Then
\begin{equation}
\label{eqn:esc}
 \Av_\Xi\big(\rho_\Xi^{\otimes k}(\cW)\big)
    \ll_{\cW,\mathsf{c},\theta} N_\theta^{-1/4}\sqrt{\log(x_*)}.
\end{equation}
If $\cW$ contains the supports of all these product measures,
the left hand side is $\gg_k m_0^k$.
\end{lemm}
\begin{proof}
Reduce $\rho_\Xi$ to $\mu$ on $S(\F_q)$ at the specified places
of Section~\ref{sect:ideals} over the split primes
$q\in[Q_0,2Q_0]$, $Q_0=\sqrt{N_\theta}$. With counting measure,
\begin{equation}\label{eqn:pairbound}
 \Av_{\Xi,q}\|\mu\|_2^2\ll N_\theta^{-1}
   +Q_0^{-1}(x_*^{-1}+Q_0^{-1}\log(x_*)) .
\end{equation}
Indeed equal positions cost at most $1/N_\theta$. At most
$N_\theta^2/q$ distinct ordered positions agree modulo $q$.
Lemma~\ref{lemm:two} bounds their plane pairs by the same
$\nu\otimes\nu$ for every $q$. Equal planes cost
$O(x_*^{-1})$ by \eqref{eqn:maxmass}. Distinct planes agree
only at primes dividing the denominators or a nonzero cross-minor
of normalized Pl\"ucker coordinates. By Lemma~\ref{lemm:atom}
these norms are $x_*^{O_{\mathsf{c}}(1)}$, allowing $O_{\mathsf{c},\theta}(1)$
of the $\gg Q_0/\log(Q_0)$ primes.

Over $\F_q$ we have $\mu^{\otimes k}(\cW)\ll_\cW\sqrt q\,\|\mu\|_2$.
For $k=1$ use the point bound and Cauchy--Schwarz. Projecting
away the last factor, fibers of dimension at most one give this
same bound uniformly by bounded degree and $\|\mu\|\le1$.
The locus of fibers of dimension at least two is closed of dimension at most $2k-3$
by properness and the fiber dimension theorem, so induction
applies there. These bounds hold on projective models after
excluding finitely many vertical components. Reduction preserves
membership, so averaging and \eqref{eqn:pairbound} give \eqref{eqn:esc}.
Under full containment the average is
$\Av_\Xi(\|\rho_\Xi\|^k)\ge(\Av_\Xi\|\rho_\Xi\|)^k\gg_k m_0^k$
by the power mean inequality and Lemma~\ref{lemm:two}.
\end{proof}

\section{Tangent lattices and heights}
\label{sect:tangent}

In $T_W\Gr(r,d)=\Hom_F(W,F^d/W)$ use the lattice
$$
 \cH_\La(W)=\Hom_{\mo_F}(\La\cap W,\La/(\La\cap W))
$$
and the maximum of the archimedean operator norms for the
induced Euclidean or Hermitian metrics. Locally this is the
integral tangent lattice for the Grassmannian of summands of
$\La_v$, by writing nearby planes as graphs. Thus a change of
basis transports it by the differential. Compare \cite[Section~3]{BHW}.

\begin{lemm}
\label{lemm:tangap}
If $W=W_r(\La)$ and $g_r(\La)\ge\gapcoef\log(x_*)$, every nonzero member of
$\cH_\La(W)$ has norm $\gg_{F,d}{x_*}^{\gapcoef/\degF}$ for sufficiently large ${x_*}$.
\end{lemm}
\begin{proof}
One of $r$ independent vectors of lengths $\le\mu_r$ has nonzero
image. Lift that image to $\La$ and round the coefficients of its
archimedean projections onto $W$ in these vectors modulo $\mo_F$
in $F\otimes_\Q\R$. Subtraction gives a lift outside $W$ of length
at most a constant times the quotient norm plus $O_F(d\mu_r)$.
Thus the quotient norm is $\gg\mu_{r+1}$ by the gap. Divide by $\mu_r$.
\end{proof}

For a metrized vector bundle $\cV$ on a smooth projective variety,
using model lattices at good places, continuous lattice norms elsewhere at
finite places and smooth metrics at infinity, we have
\begin{equation}\label{eqn:detheight}
 \log(\operatorname{covol}(\cV_x))=h_{\det(\cV)^\vee}(x)+O(1)
\end{equation}
for the lattice of finite-integral vectors. In an $F$-basis both
sides use the norm of the determinant ideal and archimedean basis
volumes with complex multiplicity two, up to fixed normalization
\cite{Pey}. Fixed bundle maps have bounded norms and bounded
denominators by compactness and spreading out.

\begin{prop}[Comparison on a resolution]
\label{prop:tangent}
Let $\widetilde{\cW}$ be smooth projective with morphisms
$$
      e:\widetilde{\cW}\ra(\P^1)^a,\qquad W_i:\widetilde{\cW}\ra\Gr(r,d),\quad 1\le i\le k .
$$
Suppose the combined differential is injective at $x\in \widetilde{\cW}(F)$. Suppose
that at this point $W_i(x)$ is the short plane of a lattice $M_i$ with gap
at least $\gapcoef\log(x_*)$. Assume that for every finite-integral tangent
vector $\xi$ with $de(\xi)=0$,
$$
              m_*\,dW_i(\xi)\in\cH_{M_i}(W_i(x))
$$
for all $i$, with a positive integer $m_*$ bounded independently of ${x_*},x$.
Then
\begin{equation}
\label{eqn:tangentbound}
 h_{\cK_{\widetilde{\cW}}}(x)\ \ge\ (\dim(\widetilde{\cW})-a)\gapcoef\log(x_*)
                         -2\sum_{j=1}^a h(e_j(x))-O(1).
\end{equation}
The constant may depend on the fixed variety, maps, metrics and bound on
$m_*$.
\end{prop}
\begin{proof}
By \eqref{eqn:detheight} compute the logarithmic covolume of $T_x \widetilde{\cW}$,
adding those of the saturated kernel of $de_x$ and its quotient.
For $l=\rk(de_x)$ the kernel contributes at least
$(\dim(\widetilde{\cW})-l)\gapcoef\log(x_*)-O(1)$ by Minkowski in real dimension
$\degF(\dim(\widetilde{\cW})-l)$. Indeed each nonzero vector maps nontrivially
under some $dW_i$, so Lemma~\ref{lemm:tangap} bounds its length
below. Project $de_x$ onto $l$ independent coordinates.
The quotient then embeds with bounded norm and denominators into
the product of the corresponding tangent lines. Its covolume is at
least a fixed multiple of theirs, by the determinant bound and
finite index after clearing denominators. Use $T_{\P^1}=\cO(2)$,
\eqref{eqn:detheight} and nonnegative scalar heights. Zero ranks
contribute zero.
\end{proof}

Let $A_0$ have columns realizing successive minima of $M_0$. Then
\begin{equation}\label{eqn:background}
 [M_0:A_0\mo_F^d]\ll_{F,d}1,\qquad
 \sum_{u,v}h([1:(A_0)_{uv}])\le\degF d^2\mathsf{c}\log(x_*).
\end{equation}
Indeed the norm of $\det(A_0)$ is $\ll\prod_r\mu_r(M_0)^{\degF}
\asymp\sI_0$ by Section~\ref{sect:lattices}, while the height bound follows from
$\mu_d(M_0)\le\sI_0$.

\section{Vojta's inequality on a simultaneous resolution}
\label{sect:resolution}

In $\cP=(\P^1)^{k_0}\times S^k$, $k_0=d^2+1+m_\cY$, take
$A_0,\al,z$ and any $(t_i,W_i)_{i=1}^k$ in the support of
$\rho_\Xi^{\otimes k}$. For each position choose a contributing
mark, giving the lattice $M_i$ of \eqref{eqn:test}. Positions
may repeat. We call these contributing tuples. For them the $a=k_0+k$ scalar coordinates
$e=(A_0,\al,z,t_1,\ldots,t_k)$ satisfy by \eqref{eqn:background}
\begin{equation}\label{eqn:cost}
 \sum_j h(e_j)\le(\mathsf{c}_0+\degF k\theta)\log(x_*),
 \quad\mathsf{c}_0=\degF(d^2\mathsf{c}+(1+m_\cY)N_0).
\end{equation}

To treat all local sheets at once, choose a basis of the coordinate
algebra of $V/U$ in Section~\ref{sect:local} as a module of rank $n_V=e_\cY[\tilde F:F]$
over the base. Acting on $d$ copies of this algebra, $\mathsf A(s,y)$
gives an ordinary $n_V d\times n_V d$
matrix $C(s,z)$ over $U$ with polynomial dependence on $s$.
Take the open $\cP^\circ$ where $e$ is affine, $z\in U$, and
$A_0$ and all $C_i=C(\al+t_i,z)$ are invertible. It contains
every contributing tuple. Indeed at the $i$th mark $z$ reduces
into $U$, and on every geometric sheet $u(\al+t_i,y)$ is a
unit since $\ord_p(\al+t_i)=1$. Thus $\det(C_i)\ne0$.

\begin{lemm}[Simultaneous resolution]
\label{lemm:resolution}
Let $\cW\subset\cP$ be geometrically integral, closed and meeting
$\cP^\circ$. There is a smooth projective resolution $\rho:\widetilde{\cW}\ra\cW$,
an isomorphism over a dense open, such that the lifts of contributing
tuples in that open satisfy the integrality condition of
Proposition~\ref{prop:tangent} for all sufficiently large ${x_*}$.
\end{lemm}
\begin{proof}
Resolve the closure of the graph on $\cW\cap\cP^\circ$ of the maps
\begin{equation}\label{eqn:sheet}
 A_0^{-1}W_i\in\Gr(r,d),\qquad
 C_i^{-1}(W_i\otimes F^{n_V})\in\Gr(n_V r,n_V d)
\end{equation}
by \cite[Theorems~1.0.2--1.0.3]{Wlo}. Take the dense isomorphism
open inside $\cP^\circ$. On $\ker(de)$ both matrices are constant
to first order. By Section~\ref{sect:tangent}, the first maps
give integrality of $dW_i$ for $A_0\mo_F^d$ up to a fixed
denominator, hence for $M_0$ by \eqref{eqn:background}, multiplying
also by a common multiple of the bounded indices.

At the $i$th mark all models and maps are good for large $x_*$,
so the second differential is integral. Over $\Z_p$ the algebra at
$z$ splits as $\Z_p\times R$ by the chosen Hensel sheet.
This is an integral splitting of the chosen module and hence of the
saturated lattice of the transformed plane. Since $dz=0$ the
splitting is fixed to first order. The first block of the differential is the
transform of $dW_i$ by $\mathsf A(\al+t_i,y)^{-1}$ on that sheet.
Thus $dW_i$ is integral for $(M_i)_v$ by transport of tangent
lattices. At all other places $M_i$ agrees with $M_0$.
\end{proof}

\begin{lemm}[Dimension bound]
\label{lemm:finite-data}
Choose $\theta,k$ such that
$$
 0<\theta<\min\left(\frac12,\frac{\gapcoef}{8\degF}\right),\quad k>k_0,\quad
 (k-k_0)\gapcoef-2\mathsf{c}_0-2\degF k\theta>2.
$$
For all sufficiently large ${x_*}$, every contributing tuple lies in
a fixed closed subset of $\cP$ of dimension less than $2k$, uniformly
in $M_0$.
\end{lemm}
\begin{proof}
Take the Zariski closure over all admissible backgrounds and all
$x_*\ge X_0$. These closures stabilize by Noetherianity. In each
component $\cW$ of the stable closure the tuples off the other
components remain dense at every large threshold. Thus $\cW$
meets $\cP^\circ$ and is geometrically integral, since otherwise
its rational points lie in the intersections of geometric components.

If $\dim(\cW)\ge2k$, take the resolution $\widetilde{\cW}$ of
Lemma~\ref{lemm:resolution}. On its isomorphism open the tuple
coordinates have jointly injective differential.
Proposition~\ref{prop:tangent} and \eqref{eqn:cost} give
$h_{\cK_{\widetilde{\cW}}}>2\log(x_*)-O(1)$ there on the lifted tuples.
For a fixed very ample embedding the inverse rational map is
given on a dense open by forms of fixed multidegree. Thus the
embedding height is $\le \mathsf{c}_{\widetilde{\cW}}\log(x_*)+O(1)$ by
Lemma~\ref{lemm:atom} and \eqref{eqn:cost}. Apply
\hyperref[nt:heightineq]{$(\mathrm V_0)$} with
$\eps<1/(1+\mathsf{c}_{\widetilde{\cW}})$. The upper bound $\log(x_*)+O(1)$ off a proper
closed set contradicts the lower bound on the dense tail.
\end{proof}

\begin{prop}
\label{prop:lowdim}
With these choices the supports of $\rho_\Xi^{\otimes k}$ for all
sufficiently large ${x_*}$ lie in a single closed subset of $S^k$ of
dimension at most $2k-1$.
\end{prop}
\begin{proof}
Project the preceding closed subset by the proper map $\cP\ra S^k$.
\end{proof}

\begin{proof}[Proof of Theorem~\ref{thm:avg}]
Apply Lemma~\ref{lemm:progression} to the closed subset of
Proposition~\ref{prop:lowdim}. We get $m_0^k\ll x_*^{-\theta/4}\sqrt{\log(x_*)}$. By \eqref{eqn:sheetweights}
the contribution of this rank to \eqref{eqn:avg} for smooth measure
is $\ll m_0\log(x_*)+x_*^{-1}$, including the discarded charts
by the prime number theorem. Sum over ranks, take $\eps_*>0$
smaller than every $\theta/(4k)$ and use domination.
\end{proof}

\section{The bound for the depth in the cusp}
\label{sect:depth}

Fix an adjoint factor as in Section~\ref{sect:lattices}. For every
$F$-plane $W$ of dimension $0<r<d$, Step~1 of
Theorem~\ref{thm:cone} gives a nonzero minor class. Thus on
admissible boxes we have
\begin{equation}\label{eqn:margins}
 \begin{gathered}
 \zeta\log(B)\le\log(\sN_j)\le\log(B)/\zeta,\\
 l_W=\sum_j(\sigma_j(W)-r\detord_j/d)\log(\sN_j)
      \ge\zeta\log(B).
 \end{gathered}
\end{equation}

\begin{prop}
\label{prop:initialdepth}
For every fixed $\eps>0$ there is a $\delta_0>0$ such that on
admissible boxes, in each factor,
\begin{equation}
\label{eqn:sublinear}
 \wt\big(\max_{r<d}(g_r(M))\ge\eps \log(B)\big)\ll B^{-\delta_0}.
\end{equation}
With a possibly smaller exponent,
$\wt(\sD(x)>\eps \log(B))\ll B^{-\delta_0}$. In particular
\eqref{eqn:prelim} holds.
\end{prop}
\begin{proof}
Take $g_r(M)\ge\eps \log(B)$ and $W=W_r(M)$. The logarithmic covolume
of $W\cap M$ gives
\begin{align}
 h(W)+\sum_p\sigma_{\mfp}(W)\log(p)
 &=\degF\sum_{a\le r}\log(\mu_a(M))+O(1)\notag\\
 &\le\tfrac rd\log(\sI)-\tfrac{r(d-r)}d g_r(M)+O(1).
 \label{eqn:heightgap}
\end{align}
Indeed \eqref{eqn:detheight} for the tautological bundle gives
$h(W)+O(1)$ before imposing the contact indices. Apply the
minima comparison of Section~\ref{sect:lattices} on $W$ and on
$F^d$. The two means of $\degF\log(\mu_a)$ on either side of the
gap differ by at least $g_r(M)$. Since
$\log(\Nm(\md_j))=\log(\sN_j)+O(1)$, subtraction gives
\begin{equation}\label{eqn:forcing}
 \sum_p(\sigma_{j(p)}(W)-\sigma_{\mfp}(W))\log(p)
 \ge h(W)+l_W+\tfrac{r(d-r)}d g_r(M)-O(1).
\end{equation}

Call the primes contributing positively to the left hand side deficient. Put
$\detord_{\max}=\max(1,\max_j(\detord_j))$ and take
$2\delta \detord_{\max}<\min(\zeta/2,\eps/\degF)$, $\delta>0$.
By \eqref{eqn:margins} and \eqref{eqn:forcing}, since each loss
is at most $\detord_{\max}\log(p)$, we may delete one deficient $p\ge B^\delta$
or delete smaller deficient primes until their product reaches
$B^\delta$. Write $P$ for the deleted product, $M'$ for the
remaining lattice and $\mathfrak e_j$ for the residual ideals.

Sum over all deletions. By Lemma~\ref{lemm:scalar} each tuple
has weight bounded by a constant times
$
 \prod_j\sN_j^{-1}\ll P^{-1}\prod_j\Nm(\mathfrak e_j)^{-1}.
$
The residual reciprocal weights sum to $O((1+\log(B))^{|\cJ|})$ by
partial summation up to $2\sN_j$. Thus for fixed residual data
it suffices to save a power in the sum over insertions with
the product of the local contact weights multiplied by $1/P$. We can drop the box restrictions,
keeping inserted primes distinct and outside the residual support.

For $P=p$ large, group insertions by label and dyadic scale
$B^\delta\ll x_*\ll B^{1/\zeta}$. Now $M'$ has index
$B^{O(1)}\le x_*^{O_\delta(1)}$ and the gap exceeds
$\gapcoef\log(x_*)$ for some fixed $\gapcoef>0$. Hence
Theorem~\ref{thm:avg} with \eqref{eqn:qmodel} gives
$O(x_*^{-\eps_*}/\log(x_*))$ per interval on the chart.
The complementary mass costs $O(x_*^{-1})$. There are $O(\log(B))$
intervals.

Otherwise $B^\delta\le P<B^{2\delta}$. Since
$P^{\detord_{\max}}M'\subset M\subset M'$,
$$
 \mu_r(M')\le\mu_r(M)<P^{-\detord_{\max}}\mu_{r+1}(M)\le\mu_{r+1}(M').
$$
Thus $W=W_r(M')$ is fixed, of height $O(\log(B))$ by the index bound.
Multiplying the integers of Lemma~\ref{lemm:atom} over labels
gives $E\le B^{O(1)}$. For $p\nmid E$ deficiency costs $O(1/p)$,
including the discarded chart. Inserting distinct primes with
boundedly many labels and places therefore costs at most
$$
 B^{-\delta/2}\prod_{p\mid E}(1+\mathsf{c}p^{-1/2})
                \prod_{p\nmid E}(1+\mathsf{c}p^{-3/2})
 \ll B^{-\delta/2}\exp(O(\sqrt{\log(B)})),
$$
using $P^{-1}\le B^{-\delta/2}P^{-1/2}$ and $\omega(E)=O(\log(B))$.
Both savings absorb the residual sum. Sum over ranks and use
\eqref{eqn:Liecompare}, which gives
$-\log(\la_i(x))\le (d-1)\max_r(g_r(M))/\degF+O(1)$, then sum
over factors.
\end{proof}

\section{Rational frames and polynomial interpolation}
\label{sect:avoidance}

We turn to the equidistribution assertion of Theorem~\ref{thm:framecriterion}.
To test the residues at $q$ we delete and reinsert blocks of larger
prime divisors. We first show that few rational frames from one
block lie in a prescribed proper subvariety. Uniformity in its
equations will let us interpolate at many $q$ at once.

Measure degrees on the closure $X_\iota$ of
$g\mapsto[\iota(g):1]$ in $\P(\mathrm{Mat}_N\oplus F)$, where
right translations are linear. Put
$$
 |g|_\iota=\max_{v\mid\infty}\Big(\max\big(\|\iota(g_v)\|,\|\iota(g_v)^{-1}\|\big)\Big)
$$
for $g\in\bG_\infty$ or $\bG(F)$, using Euclidean or Hermitian
operator norms.

\subsection*{A local test by poles}
For a fixed $F$-representation $\rho:\bG\ra\GL(\sV)$ write $w\cdot g=\rho(g^{-1})w$.
For $w\in\sV(F)\setminus\sV^\bG$ some coordinate has a pole on
the original $X$ by properness and normality. Thus the maximum
pole order $\pole_j(w)$ of Section~\ref{sect:adjoint} is positive for
some label $j$, independently of scaling and choice of conjugate
component. Suppose $Fw$ has a nonzero integral representative
of house $\le B^{\mathsf{c}_0}$ in a fixed basis. At degree-one
places $v$ of norm $p$, with $w_v$ a primitive local generator,
the normalized contact measure of such a label satisfies
\begin{equation}\label{eqn:polecontact}
 \wt\big(\min_h\big(\ord_v((w_v\cdot g_v)_h)\big)>-\pole_j(w)\big)\ll p^{-1}
\end{equation}
outside $O_{\mathsf{c}_0,\rho}(1+\log(B))$ rational primes
depending on the line and label alone. The minimum is unchanged
on $g_v\bfK_v$ at good places.

Indeed clear the fixed matrix poles by a power of a local equation
and expand through that order in \'etale coordinates. As in the
fixed-plane argument of Lemma~\ref{lemm:atom}, the leading
coefficient in a coordinate attaining the pole is a nonzero
combination of a fixed list of functions on the component. In a
basis of their span over $F_j$, one nonzero coefficient has norm
$\le B^{O(1)}$ after clearing fixed denominators. Exclude its
prime divisors and those of one nonzero entry of the integral
representative. Independence of the basis persists by a fixed
nonsingular evaluation minor. The zero locus and any fixed shrinking
cost $O(1/p)$ by the point estimates of Section~\ref{sect:characters}.
Elsewhere a unit normal digit gives the required order.

\subsection*{Blocks of primes}
With $n=\dim(\bG)$, use $n$ layers of $n^2+1$ positions, numbered consecutively
$1\le k\le s_*=n(n^2+1)$. At each position take one slot per
label $j$, with scales
$$
 R_k\le R_{k,j}\le\widehat R_k,\quad
 R_{k+1}\ge\widehat R_k^{\mathsf{c}_{\rm sep}},\quad
 \widehat R_{s_*}=B^{o(1)},\quad \log(B)=R_1^{o(1)},
$$
where $\mathsf{c}_{\rm sep}$ is sufficiently large and fixed.
In each slot sum over $p\in\cS\cap[R_{k,j},2R_{k,j})$
with nonnegative weights of sum one and maximum
$R_{k,j}^{-1+o(1)}$. Use the specified ideal over $v(p)$ and
sum over cosets with the weights of Section~\ref{sect:characters}.
The weight of a block is the product of its slot weights.

Start with $Y_{0,\fin}c_{\mathfrak{s}_{\rm in}}\bfK$,
$Y_0\in\bG(F)$. Assume the nonstandard finite support has prime
product $\le B^{\mathsf{c}_0}$ and a common rational integer
denominator for $\iota(Y_0)^{\pm1}$ is $\le B^{\mathsf{c}_0}$.
Call the union of both supports and those of the state
representatives the excluded support. A prime there counts as
a collision. Keep the original weights in all sums.
These polynomial bounds hold in particular for the fixed local
types at primes of product $B^{O(1)}$ and fixed compact conditions
elsewhere. For a subset of slots replace the standard cosets
there by the chosen contacts. This preserves the coarse class
$c$ by \eqref{eqn:classsur}. Write the result as
$Y_\fin c_{\mathfrak s}\bfK$ with frame $Y\in\bG(F)$.

\begin{defn}\label{defn:regular}
A block is {\em regular} if its primes are distinct and outside the
excluded support, $|Y_0|_\iota\le\mR$, and every subset admits
a frame of size $\le\mR$, where $1\le\mR=R_1^{o(1)}$.
\end{defn}

\begin{thm}
\label{thm:whole}
Let $\cV$ be a family of proper closed subvarieties of
$(X_\iota)_{\bar F}$ of total geometric degree $R_1^{o(1)}$.
Here total degree counts all geometric components in every
dimension. The regular blocks for which there exists a full
frame $Y=Y_0h$ satisfying
$$
 |Y|_\iota\le\mR,\qquad h\in\bigcup_{V\in\cV}V
$$
have relative weight $O(R_1^{-1/2})$, with no restriction on
the coefficients of the equations of the varieties.
The bound is uniform for fixed polynomial bounds and common
rates in the $o(1)$ exponents. In an iterated sum we may fix
all earlier blocks and auxiliary indices and choose $\cV$ in
terms of them. The family must be fixed throughout the sum
over the current block.
\end{thm}

\begin{proof}
For a single geometric irreducible $V$ meeting $\bG$ we prove
$O(R_\star^{-3/4})$ by induction on $d=\dim(V)$, allowing
$\deg(V)\le R_\star$ and at least $d+1$ remaining layers with
first scale $R_\star$. Earlier slots may be fixed or omitted,
with the test still relative to $Y_0$. Require regularity for
every subset of the remaining slots with these fixed insertions.
The asserted result follows by summing over components.

\medskip\no
{\em Removing one slot.}
Remove a slot $(k,j)$ in the first remaining layer and choose a
residual frame $Y_{\rm res}$ of size $\le\mR$ by a fixed rule whenever
possible. Write a full witness as $Y=Y_{\rm res}h_p$. At the removed place
$v$, $Y_{{\rm res},v}\in\bfK_v$ and $(h_p)_v$ has a prescribed double-coset
type. Elsewhere $h_p$ belongs locally to one of the fixed compacts
$c_{\mathfrak s}\bfK c_{\mathfrak t}^{-1}$. Thus in any fixed
representation its denominators divide $N_1p^{\mathsf{c}_1}$ for fixed
$N_1,\mathsf{c}_1$, by the finite list of cocharacters. Its size in $\iota$
is at most $\mR^2$, so its entries after clearing have house
$\widehat R_k^{O(1)}$. This also holds in every fixed representation
since $\iota$ is a closed embedding.

The possible $h_p$ therefore lie in a list of
$\widehat R_k^{O(1)}$ elements independent of the residual data,
by counting integral entries. We have $Y_0^{-1}Y_{\rm res}\in Vh_p^{-1}$.
Intersections of distinct such translates have dimension $<d$
and total degree $\widehat R_k^{O(1)}$ by B\'ezout. For $d=0$
they are empty. Otherwise fix the other slots in this layer
and apply induction on the later layers to each component.
Their first scale is at least $\widehat R_k^{\mathsf{c}_{\rm sep}}$,
so the total cost is $O(R_\star^{-1})$ for sufficiently large
$\mathsf{c}_{\rm sep}$. This works simultaneously for the bounded
number of slots, with the original product weights.

Off these exceptions, fixing residual data leaves at most one
translate through the residual point. Thus any two insertions
for the slot satisfy $h_0^{-1}h_p\in\Gamma_V$, where
$\Gamma_V=\{h\in\bG(F):Vh=V\}$. Partition insertions by reduction
at one fixed good unramified place of odd residue characteristic,
outside the supports of the state representatives and below
all slot scales. Within each
of these boundedly many classes the ratios belong to the subgroup
$\Gamma\subset\Gamma_V$ reducing to one there.

\medskip\no
{\em An invariant line of controlled height.}
The Zariski closure of $\Gamma$ is proper since it stabilizes
$V$, which meets the transitive open orbit but does not contain it.
The span of $\Ad(\Gamma)$ cannot contain $\Ad(\bG)$ over $\bar F$.
Indeed it preserves the Lie algebra of the closure. If that algebra
is an ideal, the closure acts through a finite group on its nonzero
complementary ideal (the Killing orthogonal, defined over $F$),
by vanishing of the differential there.
Each $\Ad(h)$ for $h\in\Gamma$ therefore acts trivially on that
ideal, since on its saturated local lattice it reduces to one and
the first congruence kernel is torsion free. Indeed for residue characteristic
$\ell>2$ a matrix $1+\ell^a A$ with $a\ge1$ and $A$ primitive
has the same first nonzero order after a prime-to-$\ell$ power
and order $a+1$ after the $\ell$th power, by binomial expansion.
The full adjoint action there is nonscalar. If the Lie algebra is
not an ideal, preservation by $\Ad(\bG)$ is already impossible.

In a fixed basis of $\mg$, span over $F$ the integral scalar
multiples of $\Ad(h)$, $h\in\Gamma$, of house at most
$\widehat R_k^{\mathsf{c}}$, for each position of this layer. Take $\mathsf{c}$
large enough to include a nonzero multiple for every insertion
ratio in a class at that position. The nested spaces contain
the identity, so two consecutive ones agree, say at $k,k+1$.
Their common space $\mA$ is an algebra, since products of two
smaller generators meet the larger bound. For the right action
$T\cdot g=\Ad(g^{-1})T$ on $\End(\mg)$ it cannot be $\bG$-stable,
by the preceding paragraph and the identity in $\mA$.
Wedge a basis from the smaller generators to obtain an integral
vector $u$ of house $\widehat R_k^{O(1)}$. Its line determines
$\mA$ and is preserved by every ratio at position $k+1$ within
a class, since the invertible adjoint matrix belongs to $\mA$
and left multiplication carries $\mA$ onto itself.

\medskip\no
{\em Testing a pole.}
For each witness choose at position $k+1$ a label $j$ with
$\pole_j(u\cdot Y^{-1})>0$. Remove that slot. For fixed residual
data and a class represented by $h_0$ the line
$$
 Fw=F(u\cdot Y^{-1})=F(u\cdot h_0^{-1}Y_{\rm res}^{-1})
$$
is fixed and has an integral representative of house $B^{O(1)}$
by the denominator bounds. Write $u\cdot Y^{-1}=\al_v w_v$
locally. Since $Y_v\in g_v\bfK_v$, the vector
$u\cdot(Y_v^{-1}g_v)$ is integral. If the minimum in
\eqref{eqn:polecontact} is at most $-\pole_j(w)$, then
$\ord_v(\al_v)\ge1$. As $Y_{{\rm res},v}\in\bfK_v$, all coordinates of
$u\cdot h_p^{-1}$ then belong to $\mfp_v$. Elsewhere their
denominators are bounded by a fixed integer. Taking the norm of
a cleared nonzero entry gives $p\ll\mR^{O(1)}\widehat R_k^{O(1)}$,
impossible by separation.

Apply \eqref{eqn:polecontact} to the full contact measure for this
one line, allowing weight one at its exceptional primes. Only
finitely many exterior powers occur. Summing over primes costs
$O(1+\log(B))$ times the maximum prime weight, hence
$R_\star^{-1+o(1)}$. Summing over the boundedly many classes and
slots proves the induction.
\end{proof}

\subsection*{Simultaneous interpolation}
Let $\exp(\log(B)^\al)\le Q=R_1^{o(1)}$ for fixed $\al>0$.
Take $\gg \log(B)^{-1/4}Q/\log(Q)$ primes $\cT$ in $[Q,2Q)$
with specified good places $v(q)$ of norm $q$. The ratio $h$
is integral there even if the background is nonstandard, since
the two cosets agree there and all state representatives are
trivial at these primes. For $R_1^{o(1)}$
possible records $a$ fix sets $\Omega_{q,a}\subset\bG(\F_q)$
of density $\le \log(B)^{-2n-4}$ before the block average,
allowing dependence on the background.
\begin{coro}
\label{coro:blockescape}
The average over the block, with zero contribution from irregular
blocks, of
$$
              \max_{h,a}\left(\frac{1}{|\cT|}
                 \#\{q\in\cT\mid  h\bmod v(q)\in \Omega_{q,a}\}\right)
$$
is $O(\log(B)^{-1/2}+R_1^{-1/2})$. The maximum includes every permitted full
frame and record.
\end{coro}
\begin{proof}
Following the interpolation method of
\cite[Section~3, especially Lemma~3.3 and (3.8)]{Walsh}, for
each $a$ use the monomials of degree $\le l=\lfloor Q/\log(B)^2\rfloor$
in $n$ algebraically independent matrix entries, homogenized
by the last coordinate. These entries exist since the matrix entries
generate the function field. With integer coefficients in
$[0,e^{Q/\log(B)}]$ the logarithm of the number of choices is
$\gg Q^{n+1}/\log(B)^{2n+1}$, whereas the combined evaluation lists
on the $\Omega_{q,a}$ have log cardinality
$O(Q^{n+1}/\log(B)^{2n+4})$ by the prime count and $|\bG(\F_q)|\ll q^n$.
A nonzero difference thus vanishes on every prescribed set.

Evaluate it at $(\iota(h),1)$ cleared by an integer of size
$B^{O(1)}$ supported on fixed and slot primes. If nonzero, the
value has log absolute norm 
$$
O_F(Q/\log(B)+l \log(B)+\log(l+2))=O_F(Q/\log(B)).
$$
Each hit forces divisibility by $q$, so a fraction $\ge \log(B)^{-1/2}$
of hits would require log norm $\gg Q/\log(B)^{3/4}$. Such frames
therefore lie on the corresponding sections of $X_\iota$,
of total degree $O(l\deg(X_\iota))$ times the number of records.
Apply Theorem~\ref{thm:whole}.
\end{proof}

\section{Convolution at a fixed prime power}
\label{sect:convolution}

The estimate just obtained controls only the reduction modulo $q$.
We show that a bounded number of convolutions suffices at any
fixed depth $\sfb\ge1$, even for measures supported on a single
lift of each residue.

\notetarget{finite}
At the specified degree-one place of a sufficiently large
distinguished completely split prime $q$, put
$$
 G_\sfb=\bG(\Z/q^\sfb\Z),\qquad
 G_\sfb^+=\pi(\tbG(\Z/q^\sfb\Z)),\qquad
 \red:G_\sfb\ra G_1 .
$$
Use the split models and the simply connected cover $\pi$.
We have $|G_\sfb|\asymp q^{n\sfb}$ by Bruhat decomposition
and smoothness. The quotient by $G_\sfb^+$ is abelian of bounded
order and unchanged by reduction. Indeed the kernel of reduction
lifts through the \'etale isogeny at the identity, and $G_\sfb^+$
maps onto $G_1^+$ by smoothness. Modulo $q$ the root groups
generate $G_1^+$, and adjoining the split torus gives $G_1$.
The torus normalizes the root groups and the isogeny of tori has
bounded cokernel on points by diagonalizing its cocharacter map.

\notetarget{projector}
Write $\sP(\mu)=\mu*u_{G_\sfb^+}$ for averaging over $G_\sfb^+$
with normalized counting measure. Use counting measure for norms.

\begin{prop}
\label{prop:genflat}
There is an integer $N_\sfb$ independent of $q$ such that the following
holds for $q$ sufficiently large. Let $\mu_1,\ldots,\mu_r$ be arbitrary
positive measures of mass one on $G_\sfb$, with $r\ge N_\sfb$, and suppose
\begin{equation}
\label{eqn:genflatproj}
              \|\red_*\mu_i\|_\infty\le q^{-n+1/12}
                        \qquad(1\le i\le r).
\end{equation}
Then $\mu_*=\mu_1*\cdots*\mu_r$ satisfies
$$
             \|\mu_*-\sP(\mu_*)\|_\infty
                     \ll q^{-1/4}|G_\sfb|^{-1}.
$$
The measures may differ and need not be symmetric. There is no
further restriction on the mass of individual lifts modulo $q^\sfb$.
\end{prop}

\begin{proof}
{\em Triple products.}
The root groups generate $G_\sfb^+$. Indeed in the simply
connected group the kernel of reduction is in the big cell
and the torus is generated by simple coroots on units, with
$\al^\vee(t)=w_\al(t)w_\al(-1)$ and
$w_\al(t)=x_\al(t)x_{-\al}(-t^{-1})x_\al(t)$.
Every complex irreducible representation nontrivial on $G_\sfb^+$
thus contains a nontrivial character on some root group.
Conjugating by $\al^\vee(t)$ scales its parameter by $t^2$,
giving at least $(q-1)/2$ distinct characters.

Following Gowers \cite[proof of Lemma~3.2]{gowers}, we get
\begin{equation}\label{eqn:genflatmix}
 \|(1-\sP)(\varphi_1*\varphi_2*\varphi_3)\|_\infty
 \le \left(\frac{2|G_\sfb|}{q-1}\right)^{1/2}
           \|\varphi_1\|_2\|\varphi_2\|_2\|\varphi_3\|_2 .
\end{equation}
Indeed left convolution by $\varphi_1$ has squared Hilbert--Schmidt
norm $|G_\sfb|\|\varphi_1\|_2^2$. On $\ker(\sP)$ each nonzero
singular value has multiplicity $\ge(q-1)/2$ by right invariance.
Use the resulting operator bound on $(1-\sP)\varphi_2$, then
Cauchy--Schwarz.

\medskip\no
{\em Lifting.}
For a symmetric set $\Sigma$ containing $1$ we claim, with
$l_\sfb$ bounded independently of $q$,
\begin{equation}\label{eqn:genflatlift}
 |\red(\Sigma)|\ge q^{n-1/6}
       \quad\Longrightarrow\quad G_\sfb^+\subset\Sigma^{l_\sfb}.
\end{equation}
Apply \eqref{eqn:genflatmix} modulo $q$ to three copies of
normalized counting measure on the largest part of $\red(\Sigma)$ in
a single coset of $G_1^+$. Its norm is $\ll q^{-(n-1/6)/2}$,
so the error is $O(q^{-1/4}/|G_1|)$. The triple product contains
the entire resulting coset. Hence $\red(\Sigma^6)\supset G_1^+$.

For $\sfb\ge2$ successive kernels of reduction from level $k+1$
to $k$ identify by the coefficient of $q^k$ with the additive
group of $\mg_q=\Lie(\bG)(\F_q)$, with conjugation through
$\Ad$ modulo $q$. Via $d\pi$ this Lie algebra is a direct sum
of simple nonabelian Lie algebras of the split factors for large
$q$. Indeed in each fixed split integral model the loci of
nonzero proper ideals are closed in the corresponding projective
Grassmannians. Their images omit the generic point by simplicity
in characteristic zero, hence exclude all sufficiently large primes.

Choose lifts $\tilde x\in\Sigma^6$ of $x\in G_1^+$ with
$\tilde1=1$. For each simple summand some defect
$\tilde x\tilde y(\widetilde{xy})^{-1}$ has first coefficient
$\xi$ nonzero in that summand. Otherwise the lifts give a
section at level two modulo the other summands. But for any
root $\al$ in the given factor, every lift $u x_\al(1)$ of
$x_\al(1)$ has $q$th power with first coefficient
$$
 e_\al+\sum_{t\in\F_q}\Ad(x_\al(t))\xi_u=e_\al\ne0 .
$$
Here $\xi_u$ is the first coefficient of $u$ and
$e_\al=dx_\al(1)$ for the differential at zero. The sum vanishes
since its entries have fixed degrees $<q-1$, while
$x_\al(1)^q=x_\al(q)$. This contradicts order $q$ in the section.

Choose a root of this summand with $[e_\al,\xi]\ne0$, possible
since the root vectors generate and the center is zero.
The nonconstant polynomial
$\Psi(t)=\Ad(x_\al(t))\xi-\xi$ takes values in this summand
represented by bounded words in $\Sigma$, by conjugating the
defect with the chosen lifts. For leading term $t^m\Psi_m$,
taking $m-1$ forward differences and subtracting the value at
zero gives $m!\,t\Psi_m$. Thus all multiples of $\Psi_m$ have
bounded representatives since $m$ is bounded. Its $G_1^+$-orbit
spans the summand by simplicity, since invariance under root
groups implies invariance under their differentials by polynomial
interpolation. Taking a basis from each orbit gives the entire
first layer in bounded length. Commutators of layers $1,k$ give
the bracket in layer $k+1$ by matrix multiplication. Perfectness
gives a basis of brackets and scalars can be absorbed in one
argument. Inducting and correcting successive layers proves
\eqref{eqn:genflatlift}.

\medskip\no
{\em Flattening.}
For some fixed $\delta>0$ and any two positive measures of mass one satisfying
\eqref{eqn:genflatproj} we have
\begin{equation}\label{eqn:genflatpair}
 \|\mu*\nu\|_2\le
 \max\big(q^{-\delta}\max(\|\mu\|_2,\|\nu\|_2),
                   q^{1/12}|G_\sfb|^{-1/2}\big).
\end{equation}
Otherwise put $\upsilon=(\mu+\nu+\widetilde\mu+\widetilde\nu)/4$,
with tildes denoting inversion. By positivity and Young's inequality
$\|\upsilon\|_2\ge\|\mu*\nu\|_2/4$ and
$\|\upsilon*\upsilon\|_2\ge\|\mu*\nu\|_2/16>
q^{-2\delta}\|\upsilon\|_2$ for large $q$.
Apply Bourgain--Gamburd flattening \cite{BG} in the form
\cite[Lemma~3.8 and Definition~4.2]{breuillard}
with $K=q^{2\delta}>2$. It gives a symmetric $\Sigma$ containing
$1$ and an absolute $\mathsf{c}$ with
$$
 |\Sigma^l|\le K^{\mathsf{c}(l-1)}|\Sigma|
       \le K^{\mathsf{c}l}\|\upsilon\|_2^{-2},\qquad
 \max_y(\upsilon(\Sigma y))\ge K^{-\mathsf{c}}.
$$
Indeed iterate the covering of $\Sigma^2$ and sum the lemma's
lower bound on $\upsilon*\widetilde\upsilon$ over $\Sigma$,
whose mass is $\sum_y\upsilon(y)\upsilon(\Sigma y)$.
Now $|\red(\Sigma)|\ge q^{n-1/12}K^{-\mathsf{c}}$.
Choose $2\delta\mathsf{c}l_\sfb<1/12$. By \eqref{eqn:genflatlift}
$$
 |G_\sfb|\ll|\Sigma^{l_\sfb}|
       \le 16 K^{\mathsf{c}l_\sfb} q^{-1/6}|G_\sfb|,
$$
a contradiction.

Condition \eqref{eqn:genflatproj} persists under convolution.
Pairing consecutive factors repeatedly gives norm at most
$$
\max(q^{-k\delta},q^{1/12}|G_\sfb|^{-1/2})
$$ 
for $2^k$ factors.
Take $k\delta>n\sfb/2$ and use \eqref{eqn:genflatmix} on three
such products. This gives $O(q^{-1/4}/|G_\sfb|)$, unchanged
as a bound by any remaining convolutions, so $N_\sfb=3\cdot2^k$
suffices.
\end{proof}

\section{Residue weights and convolution}
\label{sect:residueweights}

The weight of a tuple of blocks factors over the blocks.
The corresponding weight of a tuple of frame increments need
not factor, since each insertion uses the preceding frame.
We compare the two sums by refining finite partitions.
The idea of averaging over several lengths and telescoping
comes from \cite[Section~3]{TaoChowla}. Here we count the
residues whose relative weight increases under refinement.

\subsection*{The insertion rule}
\notetarget{slot}
Fix the background data and prime intervals. Sum over tuples
of blocks $\mathbf W_b$, $1\le b\le\nblocks$, of primes and
local cosets in disjoint ranges above the test primes $q\in[Q,2Q)$.
Use the product of the weights of Section~\ref{sect:avoidance}
before imposing any restrictions.
Within block $b$ the slot $(k,j)$ has position $k$ and boundary
label $j$.
Use the specified degree-one places, avoiding the fixed exceptional
places and supports of state representatives. At fixed scales
the sums are finite by compactness. Write
$$
 \sn_b=\prod_{p\text{ in }\mathbf W_b}p^\sfb,\qquad \log(\sn_b)\le U_b
$$
with fixed upper bounds $U_b$. Reduction modulo $m$ at these places
uses $\iota$ and has at most $m^{N^2}$ values.

Choose a minimum-size background frame $Y_0$ with state
$\mathfrak s'_0$ independently of $q$. Put $\sH_0=1$ and use
\begin{equation}\label{eqn:censorrule}
 \begin{aligned}
 (h_b,\mathfrak s'_b)&=\Ins_b(\mathbf W_b,\mathfrak s'_{b-1},\sH_{b-1}\bmod\sn_b),\\
 \sH_b&=\sH_{b-1}h_b,\qquad h_b\in\bG(F).
 \end{aligned}
\end{equation}
Indeed, for $Y=Y_0\sH_{b-1}$ and $\mathfrak s=\mathfrak s'_{b-1}$
use $Y_v^{-1}g_v\bfK_v$ at the new slots and
$c_{\mathfrak s,v'}\bfK_{v'}$ elsewhere. Take their state and
a minimum-size frame $h_b$ by \eqref{eqn:frame} and discreteness,
breaking ties by fixed order. On collisions within the block or
with the excluded support instead keep the state and put $h_b=1$.
Otherwise $Y_v\in\bfK_v$ at the slots, and the depth-$\sfb$
kernel fixes the inserted cosets, proving the stated dependence.
The element $h_b$ is integral at later slots and test primes,
$Yh_b$ is an updated frame and $|h_b|_\iota\le|Y|_\iota|Y'|_\iota$
for any updated frame $Y'$, by comparison with $Y^{-1}Y'$.
Mark $\sK_b=(\mathfrak s'_b,\text{cell of }h_{b,\infty})$
in a fixed partition with at most $\varkappa_b$ marks.
The choices so far precede the choice of $q$.

\subsection*{Auxiliary lists}
\notetarget{record}
Fix an integer $T\ge1$. At stage $b$ form a list with one copy
of each later block and, for every $a>b$, another $T$ lists
of the kind used at stage $a$. These are disjoint copies of the
index sets for summation. The list at the last stage is empty.
In a list at stage $b$ the number of copies of block $b'>b$ is
$$
 n_{b,b'}=1+T\sum_{b<a<b'}n_{a,b'}=(1+T)^{b'-b-1}.
$$
Sum over each copy with its block weights, multiplying the
weights. Together with the entries of a list at stage $b$ record
the reduction of $\sH_b$ at the modulus of each entry.

At each stage $b$ include $T$ such lists in the sum and average
also over $r_b=0,\ldots,T-1$, with weight $1/T$. Append to
$\mF_{b-1}$ the mark $\sK_b$, the integer $r_b$ and the first
$r_b$ lists with their reductions to form $\mF_b$. Start with
the empty record. Unused lists sum out with factor one. Thus the
average of any function of the original blocks is unchanged.

\notetarget{costbound}
The logarithm of the product of the moduli in one list is at most
\begin{equation}\label{eqn:censorcost}
 \Delta_b=\sum_{b'>b}n_{b,b'}U_{b'} .
\end{equation}
Fix the preceding blocks and records, $r_b$ and the entries of
the auxiliary lists at stage $b$. As $\mathbf W_b$ varies, only
the mark and the reductions can change. Hence the number of
possible records through $b$ is at most
\begin{equation}\label{eqn:censoralphabet}
 \varkappa_b\exp(N^2T\Delta_b).
\end{equation}

\subsection*{Refining a partition}
Let $\Omega$ be a finite set with positive weights of sum one.
Write $\wt(C)$ for the total weight of $C\subseteq\Omega$.
For a map $X_0$ with values in a set of size $m$ and a
partition $\cP$ of $\Omega$, put
$$
 p_C(x)=\frac{\wt(\{\omega\in C:X_0(\omega)=x\})}{\wt(C)}
 \qquad(C\in\cP).
$$
For $0<u\le1$ measure the excess above $u$ by
\notetarget{excess}
$$
 E_u(\cP)=\sum_{C\in\cP}\wt(C)\sum_x(p_C(x)-u)_+,\qquad
 z_+=\max(z,0).
$$
It increases under refinement by convexity, and
$$
 0\le 1-E_u(\cP)=
 \sum_{C\in\cP}\wt(C)\sum_x\min(p_C(x),u)\le\min(1,mu).
$$

\begin{lemm}\label{lemm:refine}
Let $\cP'$ refine $\cP$ and write $p,p'$ for the relative
weights of the value $X_0(\omega)$ in the two cells containing
$\omega$. For $t>0$, put $h=\min(t,1)/4$ and $u_k=e^{-kh}$.
Then
$$
 t\,\wt(p'>e^t p)
 \ll\sum_{k\ge0}\big(E_{u_k}(\cP')-E_{u_k}(\cP)\big).
$$
\end{lemm}
\begin{proof}
For a fixed $C$ and $x$ the contribution to the difference
at $u$ is nonnegative. If $p_C(x)\le u$ it equals
$$
 \sum_{\substack{C'\in\cP'\\C'\subseteq C}}
       \wt(C')(p_{C'}(x)-u)_+ .
$$
Write $r=p_{C'}(x)$. If $r>e^t p_C(x)$, at least $t/(4h)$
of the $u_k$ lie in $[re^{-t},re^{-t/2}]$, by taking logarithms.
For each of them $p_C(x)\le u_k$ and the summand is at least
$\wt(C')r(1-e^{-t/2})$. Since $1-e^{-t/2}\gg h$, summing
over these pairs $(C',x)$ proves the claim.
\end{proof}

\notetarget{resweights}
Fix $q$ and put
$$
 \sx_b=h_b\bmod\mfp_{v(q)}^\sfb\in G_\sfb(q),\qquad
 \mF_b^+=(\mF_\nblocks,\sx_{b+1},\ldots,\sx_\nblocks).
$$
Use each record also to denote the partition into its fibers.
Let $\mu_b(x)$ and $\mu_b^+(x)$ be the relative weights of
$\sx_b=x$ in the fibers of $\mF_b$ and $\mF_b^+$, respectively,
computed before any restrictions.

\begin{prop}\label{prop:refinement}
Uniformly in the insertion rules, for $t>0$,
\begin{equation}\label{eqn:refinement}
 \wt\big(\mu_b^+(\sx_b)>e^t\mu_b(\sx_b)
              \text{ for some }b\big)
 \ll_{\bG,\sfb,\nblocks}\frac{\log(2Q)}{Tt\min(t,1)} .
\end{equation}
\end{prop}
\begin{proof}
Fix $b$, take $X_0=\sx_b$ and $m=|G_\sfb(q)|$. For
$0\le a\le T$ let $\cP_a$ record $\mF_{b-1},\sK_b$ and the
first $a$ lists at stage $b$ with their reductions. We claim
$$
 E_u(\mF_b^+)-E_u(\mF_b)
 \le\frac1T\sum_{a=0}^{T-1}\big(E_u(\cP_{a+1})-E_u(\cP_a)\big).
$$
Indeed, on fixing $r_b=a$ the first record $\mF_b$ is
$\cP_a$. In the sum over the later blocks and their auxiliary
lists use the entries of list $a+1$ at stage $b$ instead.
There is one entry per later block and a separate copy of each
of its $T$ lists, with exactly the same product weights.
This is a relabeling of summation indices, since the unused
copies have total weight one.

Now $\cP_{a+1}$ and the later integers $r_{b'}$ determine
$\mF_b^+$. In fact, the list supplies the reductions of
$\sH_b$ needed in \eqref{eqn:censorrule}. At each subsequent
modulus multiply these reductions by the already determined
$h_{b+1},\ldots,h_{b'}$ to obtain those of $\sH_{b'}$.
This gives successively the later marks, residues and records.
Adjoining the later integers to $\cP_{a+1}$ does not change
the relative weights of $\sx_b$, since their weights factor
out. Monotonicity under refinement and averaging over $a$
prove the claim.

The sum telescopes, so the increase at $u$ is at most
$\min(1,mu)/T$. With $h$ as in Lemma~\ref{lemm:refine},
$$
 \sum_{k\ge0}\min(1,me^{-kh})\ll\frac{\log(2m)}h
$$
by splitting at $kh=\log(m)$. Apply the lemma and sum over
$b$, using $\log(2m)\ll_{\bG,\sfb}\log(2Q)$.
\end{proof}

\subsection*{Restriction before convolution}
\notetarget{good}
For $\delta,\delta'>0$ with $\delta+\delta'<1/12$ set
\begin{align*}
 \Omega_b&=\{y\in G_1(q):(\red_*\mu_b)(y)>q^{-n+\delta}\},\\
 m_b^\circ&=\mu_b(\red^{-1}(\Omega_b^c)),\qquad
 \nu_b=\one_{\{m_b^\circ\ge q^{-\delta'}\}}
                        \one_{\red^{-1}(\Omega_b^c)}\mu_b .
\end{align*}
Let $\cG$ consist of the tuples with $\red(\sx_b)\notin\Omega_b$
and $m_b^\circ\ge q^{-\delta'}$ for every $b$. In any fiber
of $\mF_b$ where the second inequality fails, the first
condition has relative weight $<q^{-\delta'}$. Each nonzero
$\nu_b$ after normalization satisfies \eqref{eqn:genflatproj}
by the choice of $\delta,\delta'$.

\begin{coro}\label{prop:censordom}
For $t>0$ let $\cG_t$ be the subset of $\cG$ on which
$\mu_b^+(\sx_b)\le e^t\mu_b(\sx_b)$ for every $b$.
For every nonnegative function $\Phi$ of the final record and
the residues,
$$
 \Av(\one_{\cG_t}\Phi)\le e^{\nblocks t}
 \Av\left(\sum_{x_1,\ldots,x_\nblocks}
       \Phi(\mF_\nblocks,x_1,\ldots,x_\nblocks)
       \prod_{b=1}^{\nblocks}\nu_b(x_b)\right).
$$
\end{coro}
\begin{proof}
Within a final record, specify the residues in reverse order.
The relative weight of a tuple occurring there is exactly
$\prod_b\mu_b^+(x_b)$, since the successive ratios of fiber
weights telescope. On $\cG_t$ this is at most
$e^{\nblocks t}\prod_b\nu_b(x_b)$. Extend the sum on the right
to all tuples and average over the records.
\end{proof}

\section{A Hecke estimate on the adelic quotient}
\label{sect:hecke}

Write $\tbG_i=\Res_{k_i/F}(\bH_i)$ with $\bH_i$ absolutely
almost simple simply connected, and $[\tbG]=\prod_i[\bH_i]$,
using Haar measures normalized to mass one on the quotients. Let $P_i$ project in $\sL^2([\bG])$
onto invariants of $N_i=\pi(\tbG_i(\A))$. Since conjugation lifts
and preserves each factor, $N_i$ is normal. Thus $P_i$ commutes
with translations, hence with the other projections. They preserve
level and class and their product averages over each $\cM_c$.
Use \eqref{eqn:fiber} throughout, with derivatives by right
translation, hence by $g\mapsto\exp(-tA)g$ in frame coordinates.

\begin{lemm}
\label{lemm:reduction}
There are constants $a_0,\mathsf{c}>0$ such that every $x\in\cM_c$ has a
representative $(g,\mathfrak{s})$ with
$$
 |g|_\iota\ll (1+\max_i(\la_i(x)^{-1}))^{\mathsf{c}}.
$$
For each factor $i$ the volume of the corresponding part of the cusp satisfies
$$
 m_c(\{x\in\cM_c\mid \la_i(x)<r\})\ll r^{a_0}\qquad(0<r\le1).
$$
The projection $P_i$ on each class is given on pullback to $[\tbG]$ by
integration in $[\bH_i]$. On this pullback $\la_i$ depends only on the
$i$th variable.
\end{lemm}
\begin{proof}
Choose $g_c$ representing $c$, equal to one off a fixed finite set by right $\bfK$ adjustment. The map
$(z,k)\mapsto\bG(F)\pi(z)g_c k$ on $[\tbG]\times\bfK$
gives normalized measure on the orbit over $c$. Indeed its image
is the orbit and the measure is invariant under $\bfK$ and
$N_*$, by conjugating translations by $g_c k$ for fixed $k$.
In this isometric pullback $N_i$-invariance means independence
of $z_i$, by disintegration (test first on a countable dense
subgroup). The closed pullback space is invariant under the action
and its inverses, so the projection restricts to it. At level
$\bfK$ the variable $k$ drops out. In particular the projections
are positive contractions on bounded functions and commute with
differentiation. For an adelic representative $y$, the minimum
$\la_i$ uses the finite lattices $\Ad_i(y_w)\mg_i(\mo_w)$
and the norm after $\Ad_i(y_\infty^{-1})$, by rational change
of variables. Thus only $z_i$ enters on the cover.

In each state take a product compact open in
$\pi^{-1}(c_{\mathfrak{s}}\bfK c_{\mathfrak{s}}^{-1})$ at finite
places. The corresponding arithmetic subgroups map into
$\Gamma_{\mathfrak{s}}$. Apply Borel reduction
\cite[Section~2.B and Theorem~2.2]{Orr} to
$\Res_{k_i/\Q}(\bH_i)$ and invert for our coordinates. Up to
finitely many fixed left translates (the archimedean covering image contains
the identity component), take products of representatives $k m a u d$
with $k,m,u$ in bounded parts of a compatible maximal compact,
the Levi centralizing the split torus and the positive unipotent
radical, respectively, and $d$ in a finite rational set. Here
$a$ is in the positive real part of the maximal $\Q$-split torus,
with $s_\alpha=\log(t/\alpha(a))\ge0$ for simple relative roots
and fixed $t\ge1$. Rank zero gives compact sets.

Put $\Sigma_i=\sum_\alpha s_\alpha$. The weight bounds in any
fixed representation of that factor and its inverse are $O(\exp(\mathsf{c}\Sigma_i))$,
so $\la_i\gg\exp(-\mathsf{c}\Sigma_i)$. Conversely, in positive rank the
highest relative root $\theta$ has full support by irreducibility.
A nonzero rational vector in its space is fixed by $u$, and its
transform by $\Ad_i(d^{-1})$ lies, up to a fixed multiple, in
$\La_{i,\mathfrak{s}}$. Thus $\la_i\ll\theta(a)\ll e^{-\Sigma_i}$,
which bounds the representative. Finally the Haar density after
inversion contains $\prod_{\alpha>0}\alpha(a)^{m_\alpha}$,
the determinant on the radical with root multiplicities $m_\alpha$.
It is $\ll e^{-\mathsf{c}_2\Sigma_i}$ in logarithmic coordinates. Integrate
over $\Sigma_i\ge \mathsf{c}^{-1}\log(1/r)-O(1)$, absorbing the polynomial
factor by decreasing the exponent. Overlaps only increase this
upper bound.
\end{proof}

\subsection*{Insertion at a split prime}
\notetarget{correspondence}
For $\detord_{j,i}>0$ choose a distinguished $q$, $v=v(q)$ away
from the fixed supports, including all $g_c,c_{\mathfrak{s}}$.
Take any Cartan representative $a_v=\mu(\varpi_v)$ occurring
for this label and extend by one to $a$. Its class is trivial
by \eqref{eqn:classsur} and the distinguished ray class. Set
$\cR_{q,a}=\bfK_v a_v\bfK_v/\bfK_v$ and
$T_{q,a}\phi(y)=\int_\bfK\phi(yka)\,dk$ on $\cM_\bfK$
with normalized Haar measure. Replacing the coset of
$c_{\mathfrak{s}}$ at $v$ by $\mc\in\cR_{q,a}$ gives a state
$\mathfrak{t}(\mathfrak{s},\mc)$ and frame $h_{\mathfrak{s},\mc}$.
By \eqref{eqn:frame},
\begin{equation}
\label{eqn:laststate}
 \begin{aligned}
 \cI_q(g,\mathfrak{s},\mc)&=(g h_{\mathfrak{s},\mc,\infty},\mathfrak{t}(\mathfrak{s},\mc)),\\
 (T_{q,a}\phi)(g,\mathfrak{s})&=\frac{1}{|\cR_{q,a}|}
                \sum_{\mc\in\cR_{q,a}}\phi(\cI_q(g,\mathfrak{s},\mc)).
 \end{aligned}
\end{equation}
The state and point are independent of the choice of $h_{\mathfrak{s},\mc}$. Changing
the representative $g$ by $\Gamma_{\mathfrak{s}}$ permutes the summands by the integral
action at $v$. This formula follows by left multiplication by
$h_{\mathfrak{s},\mc}^{-1}$ in the adelic quotient. Denote by $T_q$ any convex
combination of the operators $T_{q,a}$ for this label.

\begin{lemm}
\label{lemm:genhecke}
The group 
$$
G_\sfb^+=\im(\tbG(\Z/q^\sfb\Z)\ra \bG(\Z/q^\sfb\Z))
$$
at the
specified split model acts transitively on each $\cR_{q,a}$ for the chosen
depth $\sfb$. The operators preserve $m_c$. In the first two estimates
below $\phi$ is smooth on $\cM_c$ at level $\bfK$ and has finite norm on
the right-hand side. There exist fixed integers $d_*,\ell$ and a constant
$\mathsf{c}>0$ such that for $|g|_\iota\le R$, $R\ge1$,
\begin{align}
 \|T_q\phi\|_2 &\ll q^{-1/16}\|\phi\|_{d_*,2}
                      &&(P_i\phi=0),\label{eqn:orbitnorm}\\
 \big|(T_q\phi)(g,\mathfrak{s})-T_q(P_i\phi)(g,\mathfrak{s})\big|
   &\ll R^{\mathsf{c}} q^{-1/16}\|\phi\|_{\sC^\ell}
                      &&(\|\phi\|_{\sC^\ell}<\infty),\label{eqn:genhecke}\\
 T_q\one_{\{\la_i<r\}}(g,\mathfrak{s})
   &\ll r^{a_0}+R^{\mathsf{c}} q^{-1/16} &&(0<r\le1).\label{eqn:genhecketail}
\end{align}
Here $\|\phi\|_{d_*,2}$ is the sum of the $\sL^2(m_c)$-norms of
the archimedean derivatives of $\phi$ through order $d_*$. The $\sC^\ell$-norm takes the supremum of each derivative
through order $\ell$ on the class, including order zero. If $P_i\phi$ is
constant the main term in \eqref{eqn:genhecke} is $\int\phi\,dm_c$.
\end{lemm}
\begin{proof}
Fix $a$ and put $U_v=\tbG(\mo_v)$. We have
$\bfK_v=\pi(U_v)\mathrm T_v(\mo_v)$ for the split torus
containing $a_v$, by the root groups and smooth lifting as in
Section~\ref{sect:convolution}. The torus fixes $a_v\bfK_v$,
so $U_v$ acts transitively, through $G_\sfb^+$ by the congruence
bound of Section~\ref{sect:adjoint}. The operator is translation
compressed to level $\bfK$, preserving mass with adjoint
$T_{q,a^{-1}}$.

\smallskip\no
{\em The norm.}
Write $\phi_c(z)=\phi(\pi(z)g_c)$. The value of the adjoint
product at $\pi(z)g_c$ is the average of
$\phi(\pi(z)g_c k_1 a^{-1} k_2 a)$ over $k_1,k_2\in\bfK_v$.
For $i=1,2$ substitute $k_i=\pi(u_i)t_i$. By normality the
product of the two normalized Haar measures pushes forward
to normalized Haar measure on $\bfK_v$. Move both torus factors to the right. They commute
with $a_v$ and conjugation by $t_1$ preserves Haar measure on
$U_v$. Since $g_{c,v}=1$, the resulting convolution upstairs is
$m_{U_v}*\Int(a_v^{-1})_*m_{U_v}*m_{U_v}$, where $m_{U_v}$
is normalized Haar measure and the final average fixes $\phi_c$.
Only conjugation by $a_v$ has to lift. By $U_v$-invariance,
with $R$ denoting right translation,
$$
 \|T_{q,a}\phi\|_2^2
 =\int_{U_v}\langle R(\Int(a_v^{-1})u)\phi_c,\phi_c\rangle\,du .
$$

Choose an active factor $\bH_i(k_{i,w})$, $w\mid v$. The mass
for which $\Int(a_v^{-1})u$ is integral there is at most $1/q$.
Indeed $U_w=\bH_i(\mo_{k_i,w})$ intersects $\Int(a_v)U_w$ in
index at least $q$, as seen on a root group with positive pairing
with $\mu$. Elsewhere the dominant Cartan parameter at $w$ is
nonzero.

For $P_i\phi=0$ each slice in $[\bH_i]$ has mean zero almost
everywhere in the remaining variables. This removes all automorphic
characters. They are trivial at a split finite place by the root
commutator relations and everywhere by strong approximation away
from that place \cite[Theorem~2.3]{Ra}. Apply the mixing bound of
Gorodnik, Maucourant and Oh \cite[Theorem~3.27]{GMO} over $k_i$
at the fixed lifted product level. The highest root pairs positively
with the nonzero Cartan parameter and can be used in the strongly
orthogonal system. The corresponding product of root values
is therefore at least $q$, giving $\xi_w\ll q^{-1/4}$
with $\eps=1/4$. The rank-one adjustment loses at most a square
root, and all other factors are at most one
\cite[Section~3.1, Lemma~3.3, Definition~3.20 and proof of
Theorem~3.22]{GMO}, including anisotropic forms.

For each factor $i$ let $m_i$ be the dimension of its archimedean
maximal compact subgroup. Choose $r_{0,i}\ge1$ bounding the
exponents of the orbit dimensions in \cite[Theorem~3.22]{GMO}.
Put
$$
 a'_i=1+\lceil r_{0,i}(m_i+1)\rceil,\qquad d_*=\max_i(2a'_i).
$$
For a fixed $i$, the translates of a vector of type $\nu$ span
a space of dimension at most $\dim(\nu)^2$. For the eigenvalues
$c_\nu$ of one plus the compact Laplacian, Weyl's bound gives
$\sum_{c_\nu\le D}\dim(\nu)^2\ll D^{m_i/2}$. Thus
$\sum_\nu\dim(\nu)^{4r_{0,i}}c_\nu^{-2a'_i}<\infty$ by dyadic
summation. Cauchy--Schwarz over types gives Sobolev order $2a'_i$
for this factor. Integrating the product of the two slice norms by
Cauchy--Schwarz in the remaining variables costs
$O(\|\phi\|_{d_*,2}^2)$ by Fubini and the fixed twists by $g_c$.
The squared norm is therefore
$\ll(q^{-1}+q^{-1/8})\|\phi\|_{d_*,2}^2$, proving \eqref{eqn:orbitnorm}.

\smallskip\no
{\em Evaluation.}
On a small relatively compact identity chart $\Omega$ in the
archimedean covering image, $u\mapsto(ug,\mathfrak{s})$ has
multiplicity at most
$|\Gamma_{\mathfrak{s}}\cap g^{-1}\Omega^{-1}\Omega g|\ll R^{\mathsf{c}_2}$
since entries have bounded denominators and house $O(R^2)$.
Local Sobolev evaluation of order $\ell_0>\degF n/2$ therefore
costs a power of $R$ in global derivative norms. Apply
\eqref{eqn:orbitnorm} to the derivatives of $(1-P_i)\phi$
to get \eqref{eqn:genhecke} with $\ell=d_*+\ell_0$.

Average $\one_{\{\la_i<\mathsf{c}_3r\}}(ug,\mathfrak{s})$ against a smooth
nonnegative bump of integral one in $\Omega$, taking $\mathsf{c}_3$ to bound $\|\Ad_i(u)\|$.
This majorant has uniformly bounded derivatives by differentiation
of the bump. On the cover it depends only on $z_i$, so its
$P_i$-projection is constant and $O(r^{a_0})$ by
Lemma~\ref{lemm:reduction}. This proves \eqref{eqn:genhecketail}.
\end{proof}

\section{Comparison with a Hecke correspondence}
\label{sect:comparison}

In Corollary~\ref{prop:censordom} we take $t$ proportional to
the depth for cusp indicators and let $t\ra0$ for smooth tests.

\notetarget{stages}
Fix a factor $\bG_{i_0}$ and a label $j_\star$ with
$\detord_{j_\star,i_0}>0$. Use $\nblocks=N_\sfb$ blocks of
Section~\ref{sect:avoidance} with the product weights of
Section~\ref{sect:residueweights}, followed by a last contact of
label $j_\star$ at $q$. All primes are distinguished completely
split primes with the specified places and trivial ray classes
of Section~\ref{sect:ideals}. Thus the class $c$ of the background
is unchanged. Fix the background with the support and denominator
bounds of Section~\ref{sect:avoidance}. Scales increase by position
within each block, while successive blocks occupy decreasing
disjoint ranges above $[Q,2Q)$.

\notetarget{testedcoset}
Let $\omega$ denote a tuple of blocks, lists and integers as
in Section~\ref{sect:residueweights}. On the eligible primes
$\cT\subset[Q,2Q)$ take nonnegative weights $\xi_*$ of sum one with
$$
 |\cT|\gg \log(B)^{-1/4}Q/\log(Q),\qquad
 \|\xi_*\|_\infty\ll1/|\cT| .
$$
On the open contact cosets $\mc_q$ of label $j_\star$ at $q$
take nonnegative weights $\xi_q$ of sum one. Before restriction
we require the factorization
\begin{equation*}
\tag{LC}\label{eqn:lastweights}
 \wt(\omega,q,\mc_q)=\wt(\omega)\,\xi_*(q)\,\xi_q(\mc_q).
\end{equation*}
In block $b$ write $R_{b,k}$ for the scale $R_k$ of
Section~\ref{sect:avoidance}, so $R_{b,1}$ is the least scale.
For the integer $T\ge1$ and the bounds $U_b,\Delta_b$ of
Section~\ref{sect:residueweights}, assume with fixed $\al>0$
\begin{equation}\label{eqn:costcondition}
 \exp(\log(B)^\al)\le Q,\qquad
 \log(Q)+T\Delta_b=o(\log(R_{b,1}))\quad(1\le b\le\nblocks).
\end{equation}
\notetarget{restriction}\label{defn:last}
Let $\log(\log(B))\le d_{\max}=o(\log(Q))$. On $\cF_0$ require
all selected primes including $q$ distinct and outside the
excluded background support, and depth $\le d_{\max}$ after
inserting any subset of block contacts, including the empty and
full subsets, before $q$. Let $x_{\rm out}$ be the frame after
all insertions including $q$. We allow any further
restriction $\cF\subseteq\cF_0$.

\begin{prop}\label{prop:last}
Under \eqref{eqn:lastweights} and \eqref{eqn:costcondition} with the
data above, fix $\delta,\delta'>0$ with $\delta+\delta'<1/12$.
For every real depth threshold $1\le\dcut\le d_{\max}$ we have
\begin{equation}\label{eqn:tailcomparison}
 \wt\big(\cF,\ -\log(\la_{i_0}(x_{\rm out}))>\dcut\big)
 \ll \log(B)^{-1/2}+Q^{-\delta'}+\frac{1+\log(2Q)/T}{\dcut}.
\end{equation}
If $\log(2Q)/T=o(1)$, then for every smooth $\phi\ge0$ on
$\cM_c$ of finite $\sC^\ell$ norm as in Lemma~\ref{lemm:genhecke}
with $P_{i_0}\phi$ constant,
\begin{equation}\label{eqn:smoothcomparison}
       \Av\big(\one_{\cF}\phi(x_{\rm out})\big)
                       \le\int_{\cM_c}\phi\,dm_c+o(1).
\end{equation}
The estimates are uniform for common bounds and rates in the
hypotheses and for bounded $\sC^\ell$ norms. Neither estimate
requires a lower bound on $\wt(\cF)$.
\end{prop}

\begin{proof}
{\em The records.}
By Lemma~\ref{lemm:reduction} on $\cF_0$ every partial restoration
has a frame of size $\exp(O(d_{\max}))$. Thus the minimum-size
$Y_0$, the $h_b$ of \eqref{eqn:censorrule} and the successive
frames have size $\le\mR=\exp(\mathsf{c}_0d_{\max})$ for fixed
$\mathsf{c}_0\ge1$, by $|h_b|_\iota\le|Y|_\iota|Y'|_\iota$
and induction. Their denominators are polynomially bounded in
$B$ by the fixed local types. For the marks partition
$|w|_\iota\le\mR$ by an ambient matrix grid of diameter
$O(\mR^{-2\nblocks-4})$ and add one exterior cell. Including the
state costs $\log(\varkappa_b)=O(\log(\mR))$. Use these marks for
all tuples before the sum over $q$.

We claim
\begin{equation}\label{eqn:discard}
           \wt(\cF\cap\cG^c)\ll \log(B)^{-1/2}+Q^{-\delta'} .
\end{equation}
By Section~\ref{sect:residueweights} it remains to bound hits on
$\Omega_b$. Fix the preceding blocks and records, $r_b$ and the
entries of the lists at stage $b$. By the product weights this
leaves the sums over $\mathbf W_b$ and $q$ unchanged.
By \eqref{eqn:censoralphabet} and \eqref{eqn:costcondition} there
are at most $\varkappa_b\exp(N^2T\Delta_b)=R_{b,1}^{o(1)}$ possible
records through stage $b$. For each, the array of sets $\Omega_b$ at
all $q$ is computed on the entire record fiber and can thus be
fixed before summing over $\mathbf W_b$. Each set has size at most $q^{n-\delta}$, hence density
$\le \log(B)^{-2n-4}$ for large $B$. On $\cF$ this block is
regular with starting frame $Y_0\sH_{b-1}$, relative element
$h_b$ and bound $\mR=R_{b,1}^{o(1)}$. If the starting bounds fail
there is no contribution. Otherwise drop all restrictions except
regularity and the bound on the full frame. By \eqref{eqn:lastweights}
the average over $q$ costs at most a constant times the uniform
average, so Corollary~\ref{coro:blockescape} bounds the cost by
$O(\log(B)^{-1/2}+R_{b,1}^{-1/2})$ per stage.

\medskip\no
{\em A test on the recorded space.}
For each $(q,\mF_\nblocks)$ occurring on $\cF_0$, fix one possible
archimedean frame $g'$ just before $q$ on $\cF_0$. Write
$\mathfrak s=\mathfrak s'_\nblocks$. Every corresponding actual
$g=Y_{0,\infty}h_{1,\infty}\cdots h_{\nblocks,\infty}$ on $\cF_0$
satisfies
$$
 \|\iota(g'g^{-1})-1\|\ll\mR^\nblocks\mR^{-2\nblocks-4}\mR^{\nblocks+1}
                         =\mR^{-3}
$$
by telescoping within the recorded cells. Put
$$
 x'=\cI_q\big(g',\mathfrak s,
  ((Y_{0,v(q)}\bmod\mfp_{v(q)}^\sfb)\sx_1\cdots\sx_\nblocks)^{-1}\mc_q\big).
$$
By \eqref{eqn:laststate} replacing $g'$ by $g$ gives $x_{\rm out}$
on $\cF_0$. The common right multiplier cancels in the left
perturbation.
\notetarget{uppertest}
Thus $\phi(x_{\rm out})\le\phi^+(x')+e_\phi$ there, taking
$\phi^+=\one_{\{\la_{i_0}<2r\}}$, $e_\phi=0$ for
$\phi=\one_{\{\la_{i_0}<r\}}$ by $\|\Ad_{i_0}(g'g^{-1})\|\le2$,
and $\phi^+=\phi$, $e_\phi=o(1)$ uniformly for bounded $\sC^1$
norm in the smooth case. Set tests of $x'$ to zero on the
remaining records.

Write $\Av_\nu$ for the following weighted sum. At each final
record and last contact, sum over residue tuples with weights
$\prod_b\nu_b(x_b)$, then average over the record and last
contact by \eqref{eqn:lastweights}. We claim that
\begin{equation}\label{eqn:admissible}
 \Av_\nu(\phi^+(x'))\le
 (1+O(Q^{-1/4}))\sup_{q,g',\mathfrak s}
                  \big((T_q\phi^+)(g',\mathfrak s)\big)
\end{equation}
for $q\in\cT$, $(g',\mathfrak s)\in\cM_c$,
$|g'|_\iota\le\mR^{\nblocks+1}$, with double-coset weights from $\xi_q$.
Indeed the inner sum factors through the convolution
$\nu_1*\cdots*\nu_\nblocks$. If nonzero, normalize each factor,
increasing the nonnegative sum. By Proposition~\ref{prop:genflat}
the resulting convolution is a convex combination of normalized
counting measures on cosets of $G_\sfb^+$ up to pointwise error
$O(q^{-1/4}/|G_\sfb|)$. By Lemma~\ref{lemm:genhecke}, averaging over any such coset
or the full group gives the uniform average on the double
coset of the last contact. Summing over the
last cosets gives \eqref{eqn:admissible}. The restriction $\cF$
need not be determined by the record.

\medskip\no
{\em Removing the cutoff.}
Apply Proposition~\ref{prop:refinement} and
Corollary~\ref{prop:censordom} for each last contact and
sum using \eqref{eqn:lastweights}. On $\cF\cap\cG_t$ use the
pointwise comparison above. On $\cF\setminus\cG$ use
\eqref{eqn:discard}. This gives, for every $t>0$,
\begin{align*}
 \Av(\one_\cF\phi(x_{\rm out}))
 &\le e^{\nblocks t}\Av_\nu(\phi^+(x'))+e_\phi\\
 &\quad+O\left(\|\phi\|_\infty\left(
 \log(B)^{-1/2}+Q^{-\delta'}+\frac{\log(2Q)}{Tt\min(t,1)}
 \right)\right).
\end{align*}
For $r=e^{-\dcut}$, \eqref{eqn:admissible} and
\eqref{eqn:genhecketail} give
$$
 \Av_\nu(\phi^+(x'))\ll e^{-a_0\dcut}
          +\exp(O(d_{\max}))Q^{-1/16}\ll e^{-\mathsf c_4\dcut}
$$
for fixed $\mathsf c_4>0$, since $d_{\max}=o(\log(Q))$.
Take $t=\mathsf c_4\dcut/(2\nblocks)$. As $\dcut\ge1$,
$t\min(t,1)\gg\dcut$ and the first term in the comparison
is $O(e^{-\mathsf c_4\dcut/2})$. This proves \eqref{eqn:tailcomparison}.

For the smooth test take $t=(\log(2Q)/T)^{1/3}=o(1)$.
Then $e^{\nblocks t}=1+O(t)$ and the last fraction in the
error equals $t$. Now \eqref{eqn:admissible} and
\eqref{eqn:genhecke} give \eqref{eqn:smoothcomparison}.
\end{proof}

\begin{coro}\label{coro:cutoff}
In the setting of Proposition~\ref{prop:last} let $\phi$ be
a cusp indicator as above or any bounded nonnegative smooth
function with bounded first derivatives. With $\phi^+,e_\phi$
as above, for every $t>0$ we have
\begin{align*}
 &\Av(\one_\cF\phi(x_{\rm out}))\\
 &\quad\le (1+O(Q^{-1/4}))e^{\nblocks t}
               \sup_{q,g',\mathfrak{s}}\big((T_q\phi^+)(g',\mathfrak{s})\big)+e_\phi\\
 &\quad+O\left(\|\phi\|_\infty
   \left(\log(B)^{-1/2}+Q^{-\delta'}+
       \frac{\log(2Q)}{T(t-1+e^{-t})}\right)\right),
\end{align*}
with the supremum of \eqref{eqn:admissible} and $e_\phi=o(1)$
uniformly for bounded $\sC^1$ norm in the smooth case.
\end{coro}
\begin{proof}
Insert \eqref{eqn:admissible} in the comparison before the
choice of $t$ and use $t-1+e^{-t}\le t\min(t,1)$.
\end{proof}

\begin{rem}\label{rem:lastweights}
Uniform weights on the last cosets after summing over the
earlier cosets at fixed primes do not suffice in
\eqref{eqn:lastweights}. Take $\PGL_2\subset\P^3$ over $\Q$ at full
integral level with trivial background. Use product weights on
the block contacts and the last prime at the scales of
Section~\ref{sect:equidistribution}. At $p$ a first contact gives
the column lattice of a primitive representative of determinant
of valuation one, thus the preimage of a line in $\F_p^2$.
The line determines the coset. By integral invariance each line
has weight $1/(p+1)$.

Fix all primes. For a subset of block slots with product $\sn$
and corresponding lattice $M\subset\Z^2$, a nonzero vector $v$
with $g=\gcd(v_1,v_2,\sn)$ prescribes one line at each
$p\mid\sn/g$. The weight of the lattices containing $v$ is
therefore $\prod_{p\mid\sn/g}(p+1)^{-1}\le g/\sn$. There are
$O(u^2\sn/g^2)$ nonzero multiples of $g$ in the disk of radius
$u\sqrt\sn$. Thus the shortest length $m$ satisfies
$\wt(m\le u\sqrt\sn)\ll u^2\sum_{g\mid\sn}1/g$ and
$m\ll\sqrt\sn$ by the index. Extend a shortest vector to a
basis and reduce the second vector along it to length $O(\sn/m)$.
Conjugation by this basis or its inverse has norm $O(\sn/m^2)$,
so the adjoint minimum is $\gg m^2/\sn$. Taking
$u=\log(B)^{-1/4}$ simultaneously for the boundedly many subsets
gives $\wt(\cF_0)=1-o(1)$ with $d_{\max}=\log(\log(B))$.

Now use the full block product and choose a shortest vector $w$
by a fixed ordering. The tuples with primitive $w$ have
weight $1-o(1)$,
since a common divisor prime to $\sn$ permits division in $M$,
and $\sum_{g\mid\sn,\ g>1}1/g=o(1)$. For any line $a$ modulo $q$
we have
$$
 p_a=\wt(w\text{ primitive},\ [w\bmod q]=a)
        \ll (\sn/q+\sqrt\sn+q)/\sn\ll1/q
$$
by counting lifts of its $q$ residues in the disk of radius
$O(\sqrt\sn)$ and using the bound $1/\sn$ for primitive vectors.
Fix $\vartheta>0$ so small that $\vartheta p_a\le1/(q+1)$
for all $a$. For primitive $w$ assign weight $\vartheta$ to
its line modulo $q$. For each tuple distribute the remaining
weight, one for nonprimitive $w$, in the proportions
$$
 v_a=\frac{(q+1)^{-1}-\vartheta p_a}
             {1-\vartheta\sum_{a'}p_{a'}} .
$$
Each line then has total weight
$$
\vartheta p_a+(1-\vartheta\sum_{a'}p_{a'})v_a=1/(q+1).
$$
Yet on a subset of $\cF_0$ of weight at least
$\vartheta-o(1)$ the new lattice $M'$ contains $w$.
Since $\det(M',M')\subseteq\sn q\Z$, the nonzero traceless map
$v\mapsto\det(w,v)w/(\sn q)$ preserves $M'$ and has norm
$O(q^{-1})$. It belongs to the adjoint lattice up to a fixed
change of model, giving $\la_1(x_{\rm out})\ll q^{-1}$.
For $\dcut=\tfrac12\log(\log(B))$ the right side of
\eqref{eqn:tailcomparison} tends to zero with the terminal choice
of $T$. The weights above violate \eqref{eqn:lastweights}.
\end{rem}

\section{Successive bounds for the cusp}
\label{sect:improvement}

\subsection*{The two choices of parameters}
\notetarget{parameters}
Take $\nblocks=N_\sfb$ as in
Section~\ref{sect:comparison}, and put
$$
 \beta_*=\frac{1}{1000(\nblocks+1)^2},\qquad
 \gamma=\beta_*/2,\qquad s_{\rm f}=(1-\beta_*)\log(\log(B)) .
$$
For $s\le s_{\rm f}$ tending to infinity set
$$
 d(s)=\log(B) e^{-s},\qquad d_{\max}=2d(s),\qquad
 T=T(s)=\lceil e^{6\gamma s}\rceil .
$$

In both applications of Proposition~\ref{prop:last} take
$\sfb>2a_\iota$ and write $Q$ for the last dyadic scale. The
table gives ranges for $\log(p)$ before shrinking the windows,
with $d=d(s)$ and $w(u)=\beta_*+(1-\beta_*)u$.
\begin{center}
\small
\renewcommand{\arraystretch}{1.35}
\begin{tabular}{@{}lcc@{}}
 & Section~\ref{sect:improvement} & Section~\ref{sect:equidistribution}\\
\hline
round & $(1+\gamma)s\le s_{\rm f}$ & $s=s_{\rm f}$\\
last prime & $[d e^{\gamma s},d e^{2\gamma s}]$
           & $[\log(B)^{w(\gamma)},\log(B)^{w(2\gamma)}]$\\
block primes & $[d e^{us},d e^{u's}]$
             & $[\log(B)^{w(u)},\log(B)^{w(u')}]$\\
$d_{\max}$ & $2d$ & $2\log(B)^{\beta_*}$\\
$T$ & $\lceil e^{6\gamma s}\rceil$
    & $\lceil \log(B)^{6\gamma(1-\beta_*)}\rceil$\\
$\log(2Q)/T$ & $\ll d e^{-4\gamma s}$ & $\ll \log(B)^{-2\gamma+8\gamma^2}$\\
\end{tabular}
\end{center}
Here $2\gamma<u<u'<1/10$. We use \eqref{eqn:tailcomparison}
with $\dcut=d((1+\gamma)s)/2$ and in the last round use
\eqref{eqn:smoothcomparison} since $\log(2Q)/T=o(1)$.

\begin{thm}
\label{thm:subboost}
Assume \eqref{eqn:prelim} on the admissible boxes of
Definition~\ref{defn:box} for each fixed choice of the level,
exceptional places, cosets there, ray classes, interval shapes
and positive margin. Then for every such choice, uniformly in
the admissible scales,
\begin{equation}
\label{eqn:strong}
                 \wt(\sD(x)>\log(B)^{\beta_*})=o(1).
\end{equation}
\end{thm}
For a finite coset $z$ and deletions $\Pi$ of contacts we have
\begin{equation}\label{eqn:lip}
 |\sD(z\setminus\Pi)-\sD(z)|\le\mathsf{c}\sum_{p\in\Pi}\log(p) .
\end{equation}
Indeed by the pole bounds for $\Ad_i^{\pm1}$, multiplying by
$\prod_{p\in\Pi}p^{\mathsf{c}}$ takes each global lattice of
Lemma~\ref{lemm:reduction} into the other, even across states.

\subsection*{Choice of the windows}
For each factor $i_0$ use a separate copy of the slots of
Section~\ref{sect:comparison}, choosing $\detord_{j_\star,i_0}>0$.
Specify each window by $d(s)e^{us}\le\log(p)\le d(s)e^{u's}$,
keeping full dyadic intervals of distinguished primes.
Use $(\gamma,2\gamma)$ for the last slot and $\nblocks$ intervals of
width $\gamma$ above it separated by gaps $20(\nblocks+1)\gamma$,
including the first gap, with block one highest. All upper
endpoints are $<1/10$. Inside each block take disjoint closed
subintervals of positive length with positive gaps, one per slot,
in increasing order of position. We may shrink any of these
windows further.

In each chosen dyadic interval, or any fixed positive relative
subinterval, sum over primes with weights proportional to
$1/p$ and over contacts with weights $\omega_{j,\mfp}$.
Multiply these weights over the slots.
Chebotarev gives $\gg P/\log(P)$ choices at scale $P$, with weights
at most twice uniform, so \eqref{eqn:lastweights} holds before restriction.
All $\log(p)$ lie between $\log(B)^{\beta_*}$ and $\log(B) e^{-0.9s}$, with
every required fixed power separation. For the last scale $Q$,
$$
 \begin{gathered}
 d(s)e^{\gamma s}\ll\log(Q)\ll d(s)e^{2\gamma s},\\
 \frac{\log(Q)+T\Delta_b}{\log(R_{b,1})}
 \ll (1+T^\nblocks)e^{-20(\nblocks+1)\gamma s}=o(1).\end{gathered}
$$
Here we take $U_b$ in \eqref{eqn:censorcost} proportional to
the largest $\log(p)$ in block $b$. This gives
\eqref{eqn:costcondition} with $\al=\gamma$. Also
$\log(\log(B))\le d_{\max}=o(\log(Q))$.
\begin{lemm}
\label{lemm:joint}
Suppose $(1+\gamma)s\le s_{\rm f}$ and put
$d'=d((1+\gamma)s)$. For the above choices and the set
$\cF_0$ of Section~\ref{sect:comparison},
$$
 \wt\big(\cF_0,\ -\log(\la_{i_0}(x_{\rm out}))>d'/2\big)
             \ll \log(B)^{-1/2}+\log(B)^{-\beta_*}+e^{-3\gamma s}.
$$
\end{lemm}
\begin{proof}
Use \eqref{eqn:tailcomparison} with $\dcut=d'/2$.
We have $\log(B)^{\beta_*}\le d'=d(s)e^{-\gamma s}$ and
$\log(2Q)/T\ll d(s)e^{-4\gamma s}$. Thus the term
$(1+\log(2Q)/T)/\dcut$ is $O(\log(B)^{-\beta_*}+e^{-3\gamma s})$.
The prime power error is smaller than $\log(B)^{-1/2}$.
\end{proof}

\begin{proof}[Proof of Theorem~\ref{thm:subboost}]
By a diagonal choice in \eqref{eqn:prelim}, take $\bar s\ra\infty$,
$\bar s=o(\log(\log(B)))$, so slowly that uniformly with half the margin
\begin{equation}\label{eqn:initial}
 \wt(\sD(x)>\log(B) e^{-\bar s}/2)=o(1).
\end{equation}
From $s_m=s_{\rm f}$ divide by $1+\gamma$ until
$s_0\in(\bar s/(1+\gamma),\bar s]$. Thus $m=O_\gamma(\log(s_{\rm f}))$.
In this proof $k$ indexes rounds. Put $d_k=d(s_k)$ for $0\le k\le m$
and use the windows at $s_k$ for $0\le k<m$.

\smallskip\no
{\em One marking for all rounds.}
In the coordinate $a=1-u$ we have $\log(p)=\log(B) e^{-as_k}$,
$0.9<a<1$. Choose interior centers for all slot types and factors
so that no ratio of distinct centers is an integral power of
$1+\gamma$. Only finitely many powers can cause an overlap.
Shrinking once gives disjoint windows throughout, with
$$
m(\mathsf W)=\delta_{\rm sp}(u'-u)s_k+o(1)\asymp s_k,
$$
by Section~\ref{sect:ideals}.

Use the marked measure from the proof of Lemma~\ref{lemm:marks}(1).
Its projection differs from the box weights by $o(1)$ in total
variation. Indeed $\sum_k1/s_k=o(1)$, every marked prime is
at least $\exp(\log(B)^{\beta_*})$, and even two divisions per
window reduce the log norm by at most
$$
 O\Big(\log(B)\sum_k e^{-0.9s_k}\Big)=o(\log(B)).
$$
Thus the divided scales keep half the margin. If we delete prescribed slots and fix their primes,
division gives the marked measure on the remaining windows at
the divided scales, with residual collisions excluded and outer
weights 
$$
(1+o(1))\prod_{\mathsf W}1/(p_{\mathsf W}m(\mathsf W))
$$
over the deleted list, by Lemma~\ref{lemm:scalar}. For upper
bounds drop the collision exclusion.

\smallskip\no
{\em Deletions in $h$ consecutive rounds.}
Write $\Pi_k$ for the marks in round $k$, with $\Pi_k=\emptyset$
for $k\ge m$. Fix $h\in\Z_{>0}$ with $0.9(1+\gamma)^h>1+\gamma$.
Uniformly for $k<m$ we have
\begin{equation}\label{eqn:tail}
 \sum_{k'\ge k+h}\sum_{p\in\Pi_{k'}}\log(p)
 \ll \log(B) e^{-0.9(1+\gamma)^hs_k}=o(d_{k+1})
\end{equation}
by geometric decay. For $0\le k\le m$ let $E_k$ consist of the tuples for which
the depth is at most $d_k$ after deleting any subset of
$\Pi_k\cup\cdots\cup\Pi_{k+h-1}$.
The complement of $E_0$ has mass $o(1)$ by \eqref{eqn:initial}
and division as above for the boundedly many subsets.

On $E_k\setminus E_{k+1}$ choose deletions witnessing the
failure of $E_{k+1}$. Restore just those in $\Pi_{k+h}$.
By \eqref{eqn:lip} and \eqref{eqn:tail} some factor $i_0$ still
has depth $>d_{k+1}/2$. Remove its round-$k$ slots to form the
background. Every partial restoration has depth $\le d_k$ by
$E_k$. Thus Lemma~\ref{lemm:joint} applies to their full restoration.

Indeed sum over the factor and the deletions in the intervening
$h-1$ rounds. Keep just this last test, involving only those
deletions and the active slots. By the last paragraph in the proof of
Lemma~\ref{lemm:marks} the residual tuple and dyadic choices
carry bounded outer mass, irrespective of the unused marks.
The residual product $B^{O(1)}$ gives the denominator bound.
The deleted marks have total weight one. Use the product weights
on the active slots, discarding inadmissible insertions.
Summing over $k$ bounds the mass of $E_m^c$ by
$$
 o(1)+O\left(m(\log(B)^{-1/2}+\log(B)^{-\beta_*})
                       +\sum_{k<m}e^{-3\gamma s_k}\right)=o(1).
$$
Since $E_m$ just requires $\sD(z)\le \log(B)^{\beta_*}$, the comparison
of weights proves \eqref{eqn:strong}.
\end{proof}

\section{Equidistribution of the frames}
\label{sect:equidistribution}

\begin{prop}
\label{prop:frames}
Assume \eqref{eqn:strong} for each fixed choice of box data and
positive margin. For every bounded continuous $\psi$ on $\cM_c$,
uniformly over the admissible scales for these data,
$$
               \Av(\psi(x))\longrightarrow\int_{\cM_c}\psi\,dm_c .
$$
\end{prop}
\begin{proof}
Fix $i_0$ and use its windows at $s_{\rm f}$. Now
$d_{\max}=2\log(B)^{\beta_*}$ and
$$
 \log(2Q)/T\ll d(s_{\rm f})e^{-4\gamma s_{\rm f}}
                  =\log(B)^{-2\gamma+8\gamma^2}=o(1).
$$
By Lemma~\ref{lemm:marks}(1) we may sum over marked primes with
weights $\prod_{\mathsf W}(p_{\mathsf W}m(\mathsf W))^{-1}$,
average over the divided box and restore contacts with product
weights, at cost $o(1)$ in total variation. For each partial
restoration fix the omitted primes and use the same lemma on
the remaining windows. The divided scales retain half the
margin, so \eqref{eqn:strong} bounds the weight of depth
$>\log(B)^{\beta_*}$ by $o(1)$ uniformly. Averaging over the
omitted primes and summing over the boundedly many subsets
preserves this bound.

Subdivide the dyadic intervals using a fixed partition of
$[1,2]$ of mesh $\meshsize>0$ into nondegenerate intervals.
Replacing divisors by left endpoints costs $O(\meshsize)+o(1)$
by the same lemma and separates the background average from the
active slots. The background norm product $B^{O(1)}$ has
$O(\log(B))$ prime factors. Collisions have weight $o(1)$ since
each prime has weight $O_\meshsize(\log(P)/P)$ at scales
$\log(P)\gg\log(B)^{\beta_*}$. Thus on average
$\wt(\cF_0^c)\ll\meshsize+o(1)$.

For smooth nonnegative $\phi$ of bounded $\sC^\ell$ norm with
$P_{i_0}\phi$ constant, apply \eqref{eqn:smoothcomparison} with
$\cF=\cF_0$ at fixed background and subintervals. Averaging,
restoring the omitted mass and undoing the replacements gives
$$
\limsup_{B\ra\infty}(\Av(\phi))\le\int\phi\,dm_c+O_\phi(\meshsize).
$$
Apply this
also to $\|\phi\|_\infty-\phi$ and let $\meshsize\ra0$.

For smooth compactly supported real $\psi$ write
$$
 \psi-\int\psi\,dm_c=\sum_i P_1\cdots P_{i-1}(1-P_i)\psi .
$$
Each summand has bounded derivatives and vanishing $P_i$-average.
Add a constant and apply the preceding assertion for that factor.
This gives convergence on smooth compactly supported tests.
Since $m_c$ has mass one, smooth cutoffs give tightness and
uniform approximation on compact sets finishes the proof.
\end{proof}

Together with Theorem~\ref{thm:subboost} this proves the frame
assertion of Theorem~\ref{thm:framecriterion}.

\section{Counting on the semi-simple group}
\label{sect:groupconclusion}

Assume \eqref{eqn:prelim} and take smooth metrics. For
$\Phi\in\sC_c([\bG])$ of right level $\bfK$ its fiber mean is
$$
 \Av_\bfK(\Phi)=\sum_{\chi\in\widehat{\cQ}}
                  \left(\int_{[\bG]}\Phi\ovl\chi\,dy\right)\chi .
$$
This is unchanged on shrinking the level, since new characters
are nontrivial on the old level.

\begin{prop}
\label{prop:mix}
For $\phi\in\sC(X(\A))$, $\psi\in\sC_c(\dualspace)$ and $t/\log(B)$ in a fixed compact
subset of $\La_{\rm ad}^\circ$, we have
\begin{equation}
\label{eqn:mixgoal}
\int_{\bG(\A)}\phi(g)\psi(u(g)-t)
                 (\Phi-\Av_{\bfK}(\Phi))(g)\,d\nu(g)=o(1)
\end{equation}
as $B\ra\infty$.
\end{prop}
\begin{proof}
By \eqref{eqn:bound} and uniform approximation take $\phi$ a
product, trivial outside infinity and $S_\Q$. Include in $S_\Q$
the bad primes, those of the level and all primes up to a cutoff.
Here and at infinity truncate to compact sets by
Corollary~\ref{coro:delete}, using finite unions of right cosets
at finite places. Elsewhere retain $\bfK_p$ and the types of
\eqref{eqn:local}, giving each contact mass $k_p/p$ with the
same normalized coset weights. The local change has variation
$O(p^{-3/2})$. For any finite set of changes the complementary
box has uniformly bounded mass by the proof of
Corollary~\ref{coro:delete}, since $\prod k_p$ is bounded below.
Expanding over nonempty sets of changes and exhausting gives
total error $\ll\prod_{p\notin S_\Q}(1+\mathsf c p^{-3/2})-1
\ll\sum_{p\notin S_\Q}p^{-3/2}$.

Fix the truncated coordinates contributing $u_*$.
The remaining data give the squarefree tuples of
Lemma~\ref{lemm:scalar}, with
$$
 u=u_*+(\log(\Nm(\md_j)))_j,\qquad
 \text{mass}=\prod_{p\notin S_\Q}k_p\prod_j\Nm(\md_j)^{-1}.
$$
Separate the ray classes. Use the same finite partition of
$[1,2]$ of mesh $\meshsize$ on every dyadic norm interval. On cells meeting the support we have
$\log(\sN_j)=t_j+O(1)$, so the interior hypothesis gives a common
positive margin. Freeze the reciprocal weights and $\psi$ on
each cell. Their relative and absolute errors, respectively,
tend to zero with the mesh, and the total mass is bounded by the
same box estimate on a fixed enlargement.

Fixing the finite cosets over $S_\Q$ fixes $c$ in each ray
class tuple by \eqref{eqn:classsur}. The remaining test on frames is
$(z,\mathfrak{s})\mapsto\Phi(\bG(F)(z^{-1}g_\infty,c_{\mathfrak{s}}))$.
Its $m_c$-mean is $\Av_\bfK(\Phi)$ on $c[g_\infty]$ by translation.
Proposition~\ref{prop:frames} therefore gives $o(1)$ after
subtraction, uniformly on the cells and, by a finite net of
translates in the uniform norm, on the compact archimedean set.
Let $B\ra\infty$, then the mesh tend to zero and remove the cutoffs.
\end{proof}

\begin{proof}[Conclusion of the proof of Theorem~\ref{thm:framecriterion}]
We first make explicit the support bound \eqref{eqn:support}.
In boundary coordinates $\bh(\gamma)=u(\gamma)$ for $\gamma\in\bG(F)$.
The $u_j$ are bounded below, and \eqref{eqn:rationalslope} gives
a lower bound for each of the finitely many distinct forms in
\eqref{eqn:slopes}. Choose $v$ in the interior of $\La_{\rm ad}$,
for instance the class of an ample complete intersection.
All the defining forms are strictly positive on $v$. Thus for
a sufficiently large fixed $\mathsf{c}>0$ we have
$$
 \bh(\bG(F))\subset t_0+\La_{\rm ad},\qquad
 t_0=-\mathsf{c}v .
$$

In \eqref{eqn:groupaverage} replace $\Psi_\bump$ by its fiber
mean by Proposition~\ref{prop:mix}. Take $\bump$ supported in the
common kernel of $\cA_X$. The corresponding Fourier coefficients
are $1/\tau(\bG)$ by unfolding. The other terms are $o(1)$ by
Proposition~\ref{prop:volume}. Hence \eqref{eqn:orth} and
\eqref{eqn:tamagawa} give
$$
 \begin{aligned}
 \cS_{t,\bump}
 &=\frac{\beta(X)/s_\bG}{\tau(\bG)}
 \int_{\bG(\A)\cap\BM{X}}\phi(g)\psi(u(g)-t)\,d\nu(g)+o(1)
 \\&=\cS_t^{\rm ad}(\phi,\psi)+o(1).
 \end{aligned}
$$
Theorem~\ref{thm:cone} gives the required range. The bound
for all $t$ follows from \eqref{eqn:bound} and boundedness of
$\Psi_\bump$. Apply Proposition~\ref{prop:criterion}.

Conversely, over number fields the comparison recovers the dual
cone using only Step~1 of Theorem~\ref{thm:cone}. For $t=\log(B) u$ with
$u\in\La_{\rm ad}^{\circ}$, $\phi=1$ and $\psi\ge0$ of positive
integral, \eqref{eqn:meanlimit} gives a positive limit. Thus
$\bh(\gamma_B)=\log(B) u+O(1)$ for some rational point by
Lemma~\ref{lemm:variation}. Apply the first assertion of
Lemma~\ref{lemm:support} to any effective class, divide by $\log(B)$
and take closures. The interior is dense by the ample complete
intersection.
\end{proof}

\begin{proof}[Proof of Theorems~\ref{thm:main} and~\ref{thm:equi}
in case {\rm $\mathbf{(G)}$}]
Apply Theorem~\ref{thm:framecriterion}. Its hypothesis follows
from compactness in Corollary~\ref{coro:compact}, and in general
from Proposition~\ref{prop:initialdepth} via Theorem~\ref{thm:avg}
and \hyperref[nt:heightineq]{$(\mathrm V_0)$}. Positivity follows
from \eqref{eqn:orth} and full dimensionality of $\Eff(X)^\vee$.
\end{proof}

\begin{rem}[Adelic volumes]
\label{rem:adelic}
The adelic calculation is independent of the cusp estimate.
For $\chi\in\widehat{\cQ}$ put
$I_H(\chi)=\int_{X(\A)}\chi\,d\omega_H$ if $\chi\in\cA_X$,
and $I_H(\chi)=0$ otherwise. For $f_0\in\sC(\dualspace)$ we have
\begin{align*}
 &\lim_{B\ra\infty}\left(\frac{1}{B \log(B)^{\mathsf{b}-1}}
 \int_{H(g)\le B} \chi(g) f_0\left(\frac{u(g)}{\log(B)}\right)\,dg\right)\\
 &\hspace{28mm}=i_\bG I_H(\chi)\int_\Delta f_0(t)\,\frac{dt}{d\kappa} .
\end{align*}
Apply the proof of \eqref{eqn:slice} to the pushforward under
$g\mapsto(g,u(g))$ of $\chi(g)H(g)^{-1}dg$.
Proposition~\ref{prop:volume} gives the limits inside the
orthant, and the lower bounds on the $u_j$ give vanishing
outside. Thus $\Delta$ replaces $\Sigma_X$ and $du_0=i_\bG\,du$.
The untwisted measure bounds the tails and the mass near the
endpoints in $z$. This also gives the formula for indicators
with $\vol(\partial\Omega\cap\Delta)=0$ and, by uniform
approximation as in Section~\ref{sect:criterion}, for continuous
metrics.
\end{rem}

\paperpart{Examples}
\section{Group actions on quadrics and their blowups}
\label{sect:comparisons}

In this part we compute the invariants entering
Theorems~\ref{thm:main} and~\ref{thm:equi} in examples. They exhibit
the following features of the three cases.
\begin{itemize}
\item A given variety can be an equivariant compactification in
several ways. The resulting counts agree (this section).
\item In $\mathbf{(G)}$ the boundary of a one-sided compactification
need not generate $\Eff(X)$. The slice $\Sigma_X$ is then strictly
smaller than the simplex $\Delta$ of Section~\ref{sect:adjoint}
(Example~\ref{exam:pgl2}).
\item In $\mathbf{(H)}$ the colors and the character coordinates of
Remark~\ref{rem:characters} contribute inequalities to
$\Eff(X)^\vee$. There may be infinitely many rational orbits, and
the exceptional set of \cite{LST} may contain every rational point
of the boundary (Sections~\ref{sect:block}--\ref{sect:planes}).
\item In $\mathbf{(S)}$ a pole of an additive character of the
radical can be a function of the torus coordinate alone. This is
the reason for the subtraction in Lemma~\ref{lemm:relativepole}
(Section~\ref{sect:triangular}).
\item On a Schubert variety a boundary cell can dominate the count
(Section~\ref{sect:cellexamples}).
\item For twisted products over flag varieties, the count can exceed
the classical prediction on every dense open subset
(Section~\ref{sect:flagbundles}).
\end{itemize}
We use the notation $N(W,H;B)$ of Section~\ref{sect:bigbundles} for
the number of points of height at most $B$ in a set $W$ of rational
points. Whenever we give a numerical value of the leading constant,
the ground field is $\Q$ and the metrics are specified.

\subsection*{The volume of the slice}
We shall evaluate $\al(X)$ as follows. In the coordinates
$t=\kappa(t)(t_*+v)$ of Section~\ref{sect:criterion} we have
$dt=\kappa(t)^{\mathsf{b}-1}\,d\kappa\,dv$. Hence
\begin{equation}
\label{eqn:alphaint}
 \int_{\Eff(X)^\vee}e^{-\kappa(t)}\,dt=(\mathsf{b}-1)!\,\al(X).
\end{equation}
Suppose that $\Eff(X)$ is generated by linearly independent classes
$L_1,\ldots,L_{\mathsf{b}}$, spanning a sublattice of index $i$ in
$\Pic(X)$, and write $-K_X=\sum_k c_kL_k$. In the coordinates
$\langle L_k,t\rangle$ the cone $\Eff(X)^\vee$ is the positive
orthant, and the dual Picard lattice has covolume $i$, as in
\eqref{eqn:lattice}. Thus \eqref{eqn:alphaint} gives
\begin{equation}
\label{eqn:alphasimp}
 \al(X)=\frac{1}{i\,(\mathsf{b}-1)!\,c_1\cdots c_{\mathsf{b}}} .
\end{equation}

\subsection*{A quadric with three actions}
Consider the split quadric threefold
$$
 X=\{ad-bc=z^2\}\subset\P^4 ,
$$
in the coordinates $(a:b:c:d:z)$. We have $\Pic(X)=\Z[\cO_X(1)]$
and $-K_X=3[\cO_X(1)]$. The variety $X$ is an equivariant
compactification in three ways.

\medskip
\no
{\em Case $\mathbf{(G)}$.}
On $z\ne0$, setting $z=1$ identifies the open subset with $\SL_2$,
in the standard matrix coordinates. Right multiplication on the
matrix, fixing $z$, extends to $X$. The boundary is the smooth
quadric surface $z=0$.

\medskip
\no
{\em Case $\mathbf{(H)}$.}
The group $\SL_2\times\SL_2$ acts on the right by
$$
 M\cdot(g_1,g_2)=g_1^{-1}Mg_2
$$
on the matrix coordinate $M$, fixing $z$. Its open orbit is again
$z\ne0$. It is identified with the homogeneous space
$$
 \diag(\SL_2)\ba(\SL_2\times\SL_2),\qquad
 [(g_1,g_2)]\longmapsto g_1^{-1}g_2 .
$$
The stabilizer equals its derived group and is spherical, by the
open Bruhat cell.

\medskip
\no
{\em Case $\mathbf{(S)}$.}
On $a\ne0$ we have $d/a=(b/a)(c/a)+(z/a)^2$. Thus the coordinates
$(b/a,c/a,z/a)$ identify this open subset of $X$ with the unipotent
group $\ga^3$.
Translation by $(u,v,w)$ extends to the linear transformation
fixing $a$ and sending
\begin{align*}
 (b,c,z)&\longmapsto(b+au,c+av,z+aw),\\
 d&\longmapsto d+uc+vb+2wz+a(uv+w^2).
\end{align*}
The boundary $a=0$ is a quadric cone, with vertex $(0:0:0:1:0)$.
It is singular at the vertex. This is permitted for unipotent
groups: the arguments of Parts~I and~II use only the smooth locus
of a boundary divisor, see Sections~\ref{sect:volume}
and~\ref{sect:split}.

\medskip
In each case there is one boundary divisor, a hyperplane section.
Thus $\mathsf{b}=1$, $\kappa_1=3$ and $\beta(X)=1$. By
\eqref{eqn:alphasimp} we have $\al(X)=1/3$. In $\mathbf{(G)}$ the
index is $i_\bG=1$, since $\SL_2$ is simply connected.
For one and the same adelic metric on $-K_X$,
Theorem~\ref{thm:main} gives
$$
 N(\SL_2(F),H;B)\sim N(\ga^3(F),H;B)
          \sim \tfrac13\,\tau(-\cK_X)\, B .
$$
The same asymptotic holds on the intersection of the two open sets.
Indeed, fix a place $v$. The $F_v$-points of the hyperplane section
$a=0$ have $\omega_{H,v}$-measure zero. For $\eps>0$ choose
$0\le\phi\le1$ in $\sC(X(\A))$, depending only on the component at
$v$, equal to one on this section, with
$\int\phi\,d\omega_H<\eps$. By \eqref{eqn:angular} with $\psi=1$,
at most $(\eps+o(1))B$ points of $\SL_2(F)$ of height at most $B$
satisfy $a=0$. The same argument applies to the points of
$\ga^3(F)$ with $z=0$.

\subsection*{The boundary index and the effective cone}
Consider first the bi-equivariant compactification $\P^3$ of $\PGL_2$.
The boundary quadric has class $2\mathsf h$, where $\mathsf h$
is the hyperplane class. Thus $2\mathsf h$ generates
$\Eff(\P^3)$ over $\R$ and spans a sublattice of index two in
$\Pic(\P^3)$. Blowing up a right-stable line on the quadric gives the one-sided
compactification $X$ below. Its boundary classes still span a
sublattice of index two in $\Pic(X)$, but they no longer
generate $\Eff(X)$. The additional inequality
in Theorem~\ref{thm:cone} cuts the simplex $\Delta$ of
Section~\ref{sect:adjoint} down to $\Sigma_X$. On $X$ these two
regions have volumes $1/4$ and $1/12$, respectively.

\begin{exam}
\label{exam:pgl2}
Let $F=\Q$ and $\bG=\PGL_2\subset\P^3$,
$$
g=\begin{pmatrix}a&b\\ c&d\end{pmatrix}\longmapsto (a:b:c:d),
$$
with the right action. The boundary is the quadric $ad-bc=0$.
Right translations act on the rows of $g$. Hence the line
$$
 \ell_{ab}=\{a=b=0\}
$$
on this quadric is stable under right translations, but not under
left translations. Let $X$ be the blowup of $\P^3$ along $\ell_{ab}$, with
exceptional divisor $D_2$, and let $D_1$ be the strict transform of
the quadric. Interchanging the rows identifies this compactification
with the one in \cite{TBT}.

\medskip
\no
{\em The Picard group.}
Write $\mathsf h$ for the hyperplane class. Then
$$
 \Pic(X)=\Z \mathsf h\oplus\Z D_2,\quad D_1=2\mathsf h-D_2,\quad
 -K_X=4\mathsf h-D_2=2D_1+D_2 .
$$
Thus $\kappa_1=2$, $\kappa_2=1$ and $\mathsf{b}=2$. The boundary
classes span a sublattice of index two in $\Pic(X)$, in accordance
with $i_\bG=\#\Xstar_F(\bC_\pi)=2$. By \eqref{eqn:alphasimp}, the
simplex $\Delta$ has volume
$$
 \vol(\Delta)=\frac{1}{2\cdot2\cdot1}=\frac14 .
$$

\medskip
\no
{\em The parabolic class.}
We apply Corollary~\ref{coro:standard} with $m=2$. At the generic
point of $D_1$ the matrix $g$ itself is primitive, and $k_1=1$.
In the chart $a=a'b$ of the blowup, $D_2$ is given by $b=0$ and
$$
 A^{\rm st}_2=\begin{pmatrix}a'b&b\\ c&d\end{pmatrix},\qquad
 k_2=\ord_{D_2}\big(b(a'd-c)\big)=1 .
$$
Both reductions have rank one. Along $D_1$ the image of the
reduction is spanned by the column $(a,c)^{\rm t}$ over the
function field of the quadric. This line varies, and is not defined
over $F$. Along $D_2$ the image is the constant line $[0:1]$.
By Corollary~\ref{coro:standard}, the only line to test is
$W=F\cdot(0,1)^{\rm t}$. Its stabilizer $\bQ$ is the lower
triangular Borel subgroup. We have
$$
 \operatorname{adj}(A^{\rm st}_j)\begin{pmatrix}0\\1\end{pmatrix}
 =\begin{pmatrix}-b\\ a\end{pmatrix},\qquad
 e_1(W)=0,\quad e_2(W)=1 .
$$
Hence
$$
 C_{\bQ}=(k_1-2e_1(W))D_1+(k_2-2e_2(W))D_2=D_1-D_2 .
$$
Every other line gives the class $D_1+D_2$.

We now compute $D_1-D_2$ directly in the adjoint representation.
The space
$\Lie(\mathrm{R}_u(\bQ))$ is $F\cdot w$, with
$w=\begin{pmatrix}0&0\\ 1&0\end{pmatrix}$, and
$$
w\cdot g=\Ad(g^{-1})w=\frac{1}{ad-bc}\begin{pmatrix}-ab&-b^2\\ a^2& ab\end{pmatrix}.
$$
The numerators lie in $(a,b)^2$ and do not vanish simultaneously at
the generic point of the quadric. The denominator vanishes to order
one along the quadric and along $\ell_{ab}$. Thus the coordinates of
$w\cdot g$ have a pole of order one along $D_1$ and a zero of order
one along $D_2$. In the notation of the proof of
Theorem~\ref{thm:cone}, $m_1(w)=1$ and $m_2(w)=-1$. The effective
class
$$
 D_1-D_2=2(\mathsf h-D_2)
$$
is twice the class of the strict transform of a plane through $\ell_{ab}$.
It does not belong to the cone generated by $D_1$ and $D_2$.

\medskip
\no
{\em The cone and its slice.}
By Theorem~\ref{thm:cone}, with $x_j=\langle D_j,x\rangle$,
$$
 \Eff(X)=\R_{\ge0}[D_2]+\R_{\ge0}[\mathsf h-D_2],\qquad
 \Eff(X)^\vee=\{x_2\ge0,\ x_1\ge x_2\}.
$$
In particular $x_1-x_2\ge0$ is one of the inequalities
\eqref{eqn:slopes}. The section of the cone by $\kappa=2x_1+x_2=1$
is the interval $1/3\le x_1\le1/2$. By \eqref{eqn:lattice} the lattice measure is
$dx_1\,dx_2/2$. Hence
$$
 \al(X)=\vol(\Sigma_X)
       =\frac12\int_{1/3}^{1/2}dx_1=\frac1{12},
$$
as in \cite[Section~7.1]{TBT}. Equivalently, $\mathsf h-D_2$ and
$D_2$ form a basis of $\Pic(X)$, we have
$-K_X=4(\mathsf h-D_2)+3D_2$, and \eqref{eqn:alphasimp} applies.
Only one third of the simplex $\Delta$ contributes to the count.
\end{exam}

\subsection*{The cusp and the constant for the blowup}
In this example one can estimate the depth in the cusp directly,
without Theorem~\hyperref[nt:heightineq]{$(\mathrm V_0)$}.

\begin{prop}
\label{prop:rankone}
For Example~\ref{exam:pgl2}, the estimate \eqref{eqn:prelim}
holds unconditionally. In particular, both counting and joint
equidistribution hold for every continuous adelic metrization.
For the metric of \cite{TBT} the leading constant is $1/\zeta(3)$.
\end{prop}

\begin{proof}
Consider an admissible box as in Definition~\ref{defn:box}.
For a tuple of ideals in the box write $a_1,a_2$ for the two norms.
These are coprime squarefree integers. Admissibility for the
linear form $x_1-x_2$ of Example~\ref{exam:pgl2} gives
$a_1/a_2\gg B^\zeta$. Fix $a_1$ and $a_2$. All estimates below
are uniform in these norms.

\medskip
\no
{\em Contacts and column lines.}
Let $p\mid a_1a_2$. Since $k_1=k_2=1$, we first consider all
primitive integral matrices whose determinant has valuation one.
They represent the double coset $\bfK_p\diag(p,1)\bfK_p$.
The cosets $g\bfK_p$ in this double coset correspond bijectively
to lines $\ell_p\in\P^1(\F_p)$ by reduction of the column
lattice of $g$. Left
multiplication by $\bfK_p$ preserves Haar measure and permutes
the $p+1$ lines transitively, so all have equal mass.

The blowup equations determine which lines occur for each label.
After normalizing the measure for that label we obtain the
following weights.
\begin{itemize}
\item If $p\mid a_1$, then $(a,b)\not\equiv(0,0)$ modulo $p$.
This excludes $[0:1]$. Each of the $p$ lines $\ell_p=[1:t]$,
$t\in\F_p$, has weight $1/p$.
\item If $p\mid a_2$, then $a\equiv b\equiv0$ modulo $p$.
The only line is $\ell_p=[0:1]$, of weight one.
\end{itemize}
A further fixed open restriction of relative mass $1-O(1/p)$
changes the estimates below by at most a factor
$$
\prod_{p\mid a_1a_2}(1+O(1/p))=B^{o(1)}.
$$

\medskip
\no
{\em The first minimum.}
Put $A=a_1a_2$ and
\[
M=\{v\in\Z^2\mid v\bmod p\in\ell_p
\text{ for every }p\mid A\}.
\]
This lattice has index $A$ in $\Z^2$. Write $m$ for its first
minimum. Let $0<u\le1$ and $R=u\sqrt A$. We estimate the weight of
the lines for which $m\le R$.

Every $(x,y)\in M$ satisfies $a_2\mid x$. If $x=0$, then
$a_1\mid y$. Since $a_1/a_2\gg B^\zeta$, no nonzero vertical
vector occurs in the disk of radius $R$ for $B$ sufficiently
large. For $x\ne0$ put $e=\gcd(x,y,a_1)$. At a prime
$p\mid a_1/e$ the vector is nonzero modulo $p$ and lies on at most
one of the $p$ lines. By the product formula for the weights,
the weight of the terms with $(x,y)\in M$ is at most $e/a_1$.
A vector of this type has $ea_2\mid x$ and $e\mid y$, hence
requires $R\ge ea_2$. The number of such vectors in the disk is
$O(R^2/(e^2a_2))$, including those with $y=0$. Consequently
$$
 \wt_{a_1,a_2}(m\le u\sqrt A)
   \ll\sum_{e\mid a_1}\frac{e}{a_1}\cdot
                          \frac{R^2}{e^2a_2}
   =u^2\sum_{e\mid a_1}e^{-1}\ll u^2 B^{o(1)}
$$
uniformly, by the divisor bound. This includes $a_2=1$.

For the compactification $\P^3$ take $a_2=1$ and give all $p+1$
lines weight $1/(p+1)$. We must now include vertical vectors.
For every nonzero $(x,y)$ put $e=\gcd(x,y,a_1)$. The weight of
the choices for which $(x,y)\in M$ is
$$
 \prod_{p\mid a_1/e}\frac1{p+1}\le\frac{e}{a_1}.
$$
There are no such vectors in the disk for $e>R$ and at most
$O((R/e)^2)$ for each $e\le R$, since both coordinates are
divisible by $e$. Summing over $e\mid a_1$ gives the same
bound $O(u^2\sum_{e\mid a_1}e^{-1})$.

\medskip
\no
{\em The depth.}
A reduced basis of $M$ has lengths $m$ and $O(A/m)$. Its matrix
therefore has norm $O(A/m)$ and inverse of norm $O(1/m)$. The
conjugate by this matrix of the lattice of integral traceless
matrices consists of the traceless endomorphisms of $M$. It has
first minimum $\gg m^2/A$. Locally, this conjugate is the adjoint
lattice of the specified coset. At the fixed places and for a
different integral basis it agrees with that lattice up to bounded
denominators in both directions, independently of the norms.
Indeed, the selected cosets at the fixed places are fixed, and
the basis of $M$ is integral unimodular there. This identifies
the minimum up to fixed factors with \eqref{eqn:minimum}. Thus
$\sD(x)\le2\log(1/u)+O(1)$ whenever $m>u\sqrt A$.
Taking $u=B^{-\eps/4}$ proves \eqref{eqn:prelim}.
Theorem~\ref{thm:framecriterion} now applies.

\medskip
\no
{\em The constant.}
Here $\beta(X)=1$, and weak approximation holds by rationality.
The pencil of planes through $\ell_{ab}$ makes the blowup a $\P^2$-bundle
over $\P^1$, via $(a:b:c:d)\mapsto(a:b)$. Write
$$
 -K_X=3\mathsf h+(\mathsf h-D_2),
$$
and use the Euclidean norms at infinity and the maximum norms at
the primes, in the coordinates $(a:b:c:d)$ for $\mathsf h$ and
$(a:b)$ for $\mathsf h-D_2$. For a primitive integral matrix,
$$
 H(g)=(a^2+b^2+c^2+d^2)^{3/2}\,\frac{(a^2+b^2)^{1/2}}{\gcd(a,b)} .
$$
After interchanging the rows, this is the height of \cite{TBT}.
At a prime $p$ the local mass, including the convergence factor, is
\begin{align*}
 (1-p^{-1})^2\,\frac{\#X(\F_p)}{p^3}
 &=(1-p^{-1})^2(1+p^{-1})(1+p^{-1}+p^{-2})\\
 &=(1-p^{-2})(1-p^{-3}).
\end{align*}
In the chart $(1:x:y:z)$ the real mass is
$$
 \int_{\R^3}\frac{dx\,dy\,dz}
 {(1+x^2+y^2+z^2)^{3/2}(1+x^2)^{1/2}}
 =2\pi\int_\R\frac{dx}{1+x^2}=2\pi^2 .
$$
Thus
$$
\tau(-\cK_X)=\frac{2\pi^2}{\zeta(2)\zeta(3)}=\frac{12}{\zeta(3)},
\qquad
\al(X)\,\tau(-\cK_X)=\frac1{\zeta(3)} ,
$$
in agreement with \cite[Section~7.1]{TBT}.
\end{proof}

\section{The block embedding}
\label{sect:block}

We treat a homogeneous space in $\mathbf{(H)}$ whose stabilizer has
no characters. The boundary divisors of every compactification are
classified by two integers, and the two colors can cut the cone
$\Eff(X)^\vee$.

Let $n\ge3$ and $\bG=\SL_n$. Consider
$$
U=\{(x,y)\in\bA^n\times(\bA^n)^\vee\mid yx=1\},\qquad
(x,y)\cdot g=(g^{-1}x,yg),
$$
where $x$ is a column and $y$ a row. The stabilizer of
$(e_1,e_1^\vee)$ is the block subgroup $\bH=\SL_{n-1}$. Thus
$$
 \SL_{n-1}\ba\SL_n\longrightarrow U,\qquad
 \SL_{n-1}g\longmapsto(g^{-1}e_1,e_1^\vee g)
$$
is an equivariant isomorphism. Here $\bH=\bL$ is semi-simple, so
$P_U=\Xstar(\bH)=0$ in Proposition~\ref{prop:pic}.

Let $\bB$ be the upper triangular Borel subgroup. Under right
translation by $b\in\bB$ the functions $x_n$ and $y_1$ are
multiplied by $b_{nn}^{-1}$ and $b_{11}$. These characters are the
two end fundamental weights. The open subset $x_ny_1\ne0$ is one
$\bB$-orbit. Indeed, $\bB$ is transitive on the columns with
$x_n\ne0$. The stabilizer of $x=e_n$ acts on the first $n-1$
entries of $y$ through the upper triangular subgroup of
$\SL_{n-1}$, with open orbit $y_1\ne0$. Solving $yx=1$ for $y_n$
identifies this orbit with $\bA^{2n-3}\times\gm^2$. Hence
$\bL$ is spherical and we are in $\mathbf{(H)}$. The units on the
orbit, modulo constants, are generated by $x_n$ and $y_1$. Thus the
lattice of weights of rational $\bB$-eigenfunctions on $U_{\bar F}$
is spanned by the two end fundamental weights. It is saturated,
since $n\ge3$. The colors are the divisors $x_n=0$ and $y_1=0$
of $U$.

\begin{coro}
\label{coro:block}
Let $X$ be a smooth projective equivariant compactification of
$U$, with boundary divisors $D_i$. Put
$$
r_i:=-\min_j(\ord_{D_i}(x_j)),\qquad
s_i:=-\min_j(\ord_{D_i}(y_j)).
$$
\begin{enumerate}
\item
All geometric boundary divisors are defined over $F$. The classes
of the $D_i$ form a basis of $\Pic(X)$, and
$$
\beta(X)=1, \qquad \BM{X}=X(\A).
$$
\item
The pairs $(r_i,s_i)$ are distinct, different from $(0,0)$, and
satisfy $r_i+s_i\ge0$. In the coordinates
$t_i=\langle D_i,t\rangle$,
\begin{align}
\Eff(X)^\vee&=\Big\{t\ge0\ \Big|\ \sum_ir_it_i\ge0,\
          \sum_is_it_i\ge0\Big\},
\label{eqn:block}\\
-K_X&=\sum_i\big(1+(n-1)(r_i+s_i)\big)D_i .\notag
\end{align}
\item
The conclusions of Theorems~\ref{thm:main} and~\ref{thm:equi}
hold. If $-K_X$ is nef, \eqref{eqn:LST} holds as well.
\end{enumerate}
\end{coro}

\begin{proof}
No condition on the boundary is needed here. In $\mathbf{(H)}$ the
arguments of Parts~I and~IV use only the smooth loci of the
boundary divisors, see Section~\ref{sect:volume}.

\medskip
\no
{\em Step 1. Orbits over a discrete valuation ring.}
Let $R$ be a discrete valuation ring with uniformizer $\varpi$ and
fraction field $k$. For $(x,y)\in U(k)$ put
$$
a=-\min_j(\ord(x_j)),\quad c=-\min_j(\ord(y_j)),\quad m=a+c .
$$
The tuples $x'=\varpi^a x$, $y'=\varpi^c y$ are primitive and
$y'x'=\varpi^m$, so $m\ge0$. We claim that the pair $(a,c)$
determines the $\SL_n(R)$-orbit of $(x,y)$. To see this, send $x'$
to $e_1$ by completing it to a basis of determinant one. Write
$y'=(\varpi^m,w)$. For $m=0$ a shear fixing $e_1$ kills $w$. For
$m>0$ the row $w$ is primitive, and an element of $\SL_{n-1}(R)$
takes it to $(1,0,\ldots,0)$.

\medskip
\no
{\em Step 2. The boundary divisors.}
Over $\bar F$ each $D_i$ is $\bG$-invariant. Signed permutations
show that the orders within each tuple coincide. A transversal
formal arc at a general point of $D_i$ gives the pair $(r_i,s_i)$
over $\bar F[[\varpi]]$. In particular $r_i+s_i\ge0$. Two arcs
with the same pair have centers in the same $\bG(\bar F)$-orbit,
by Step~1 and separatedness. Taking the centers off the other
components shows that the pairs of distinct divisors are distinct.
The pair $(0,0)$ gives a center in $U$. Galois preserves the pairs
and hence each $D_i$. By \eqref{eqn:pic} the $D_i$ form an
integral basis of $P_X=\Pic(X)$. In particular $P_X$ is a trivial
Galois module. This proves the first assertion.

\medskip
\no
{\em Step 3. The cone.}
Besides the $D_i$, the Borel invariant prime divisors of $X$ are
the closures of the colors $x_n=0$ and $y_1=0$. Both colors are
irreducible. For instance, on $x_n=0$ the remaining pairing in
$n-1$ variables is one, and $y_n$ is a free coordinate.
The principal divisors of $x_n$ and $y_1$ show that the classes of
the two closures are
$$
 \sum_ir_iD_i\qquad\text{and}\qquad \sum_is_iD_i .
$$
By the description of the effective cone in
Section~\ref{sect:geom}, these classes and the $D_i$ generate
$\Eff(X)$. This gives \eqref{eqn:block}.

\medskip
\no
{\em Step 4. The anticanonical class.}
Use the invariant form
$$
\sigma^\vee=\Res_{yx=1}\left(
 \frac{dx_1\wedge\cdots\wedge dx_n\wedge dy_1\wedge\cdots\wedge dy_n}
      {yx-1}\right).
$$
At a good finite place $v$, with $q=q_v$, let $O_v(a,c)$ be the
set of points of $U(F_v)$ with pair $(a,c)$. By Step~1 it is one
orbit of $\SL_n(\mo_v)$. Its volume is
\begin{equation}
\label{eqn:orbitvol}
\int_{O_v(a,c)}|\sigma^\vee|_v
=q^{(n-1)m}(1-q^{-n})
\begin{cases}
1,&m=0,\\
1-q^{-(n-1)},&m>0 .
\end{cases}
\end{equation}
Indeed, the substitution of the primitive tuples contributes
$q^{nm}$ in the ambient measure and $q^{-m}$ in the residue.
The primitive column has volume $1-q^{-n}$. Once it is sent to
$e_1$, primitivity of the row imposes a condition on the remaining
entries exactly when $m>0$.

On $D_i$ take the smooth open away from the other components where
both tuples, after removal of their generic powers of a local
equation, are nonzero. This open is invariant. Spread out these
data and the divisor identity \eqref{eqn:sigma}. For all
sufficiently large good $v$, the open has $\asymp q^{2n-2}$ residue
points by Lang--Weil. Lifts meeting it to order one form a nonempty
invariant subset of $O_v(r_i,s_i)$, hence the whole orbit. Each
residue class has coordinate measure $q^{-(2n-1)}$, a fraction
$1-q^{-1}$ of the lifts are transversal, and the density of
$|\sigma^\vee|_v$ there is $q^{\kappa_i}$. Comparing
$q^{\kappa_i-1}$ with \eqref{eqn:orbitvol} as $q\ra\infty$ gives
$$
\kappa_i=1+(n-1)(r_i+s_i).
$$

\medskip
\no
{\em Step 5. Conclusion.}
The counting assertions follow from Theorems~\ref{thm:main}
and~\ref{thm:equi} in case $\mathbf{(H)}$. The weight lattice is
saturated, so Corollary~\ref{coro:saturated} gives \eqref{eqn:LST}
when $-K_X$ is nef.
\end{proof}

For $n=3$ we compute the constants on three compactifications of
the fivefold $U$. Here $\kappa_i=1+2(r_i+s_i)$.

\begin{exam}[A quadric]
\label{exam:quadric}
In $\P^6$ let $X_0$ be the smooth quadric $yx=t^2$, in the coordinates
$[x:y:t]$, with the action on $x$ and $y$ as above and fixing $t$.
The open orbit is given by $t\ne0$, with coordinates $(x/t,y/t)$.
The unique boundary divisor $D$, given by $t=0$, has pair $(1,1)$.
Thus $-K_{X_0}=5D$, in accordance with $-K_{X_0}=5[\cO_{X_0}(1)]$. Here
$\mathsf{b}=1$, $\al(X_0)=1/5$ and
$$
N(B)\sim\tfrac15\,\tau(-\cK_{X_0})\,B.
$$
\end{exam}

\begin{exam}[An incidence variety]
\label{exam:incidence}
Consider
$$
Y=\{([x:a],[y:c])\in\P^3\times\P^3\mid yx=ac\},
$$
with the action on $x$ and $y$, fixing $a$ and $c$. This is the
variety of incident lines and hyperplanes for $\SL_4$, a flag
variety. The open orbit is the chart $ac\ne0$, with coordinates
$(x/a,y/c)$. Zhang \cite[Theorem 8.1]{Zhang} uses this model to
count integral splittings with a height defined by length and
covolume. Here we count rational points on the chart. This gives a
check against the formula for flag varieties \cite{FMT,peyre}.

The boundary divisors $a=0$ and $c=0$ have pairs $(1,0)$ and
$(0,1)$. Hence
$$
 -K_Y=\cO_Y(3,3),\qquad \mathsf{b}=2,\qquad \al(Y)=\frac19 ,
$$
by Corollary~\ref{coro:block} and \eqref{eqn:alphasimp}.
The colors impose no condition in \eqref{eqn:block}.

Over $\Q$ take the projective height $H_2$ given by the Euclidean
norm at infinity and maximum norms at the primes. On the open
orbit put
$$
H(x,y)=H_2([x:1])^3H_2([y:1])^3 .
$$
This is an anticanonical height. By adjunction, the section
$\sigma$ dual to the form $\sigma^\vee$ of
Corollary~\ref{coro:block} is $(ac)^3$, up to sign.
Since $Y\ra\P^3$ is a $\P^2$-bundle, the local mass at $p$,
including the convergence factor, is
$$
(1-p^{-1})^2\,\frac{\#Y(\F_p)}{p^5}
=(1-p^{-4})(1-p^{-3}).
$$
At the real place the density of $\omega_{H,\infty}$ with respect
to $|\sigma^\vee|_\infty$ is
$(1+\|x\|^2)^{-3/2}(1+\|y\|^2)^{-3/2}$. Fix $x$ with $r=\|x\|>0$.
The plane $yx=1$ has distance $1/r$ from the origin, and the
residue measure on it is $1/r$ times the Euclidean area.
Integration in orthonormal coordinates $z$ on this plane gives
$$
\frac1r\int_{\R^2}(1+r^{-2}+\|z\|^2)^{-3/2}\,dz
=\frac{2\pi}{\sqrt{1+r^2}} .
$$
The real mass is therefore
$$
 2\pi\int_{\R^3}\frac{dx}{(1+\|x\|^2)^2}
 =8\pi^2\int_0^\infty\frac{r^2\,dr}{(1+r^2)^2}=2\pi^3 .
$$
Consequently
$$
N(B)\sim\frac{2\pi^3}{9\zeta(3)\zeta(4)}B\log(B)
        =\frac{20}{\pi\zeta(3)}B\log(B) .
$$
By Theorem~\ref{thm:equi}, for every interval $I\subseteq[0,1]$
the proportion of the points counted here for which
$$
 3\log(H_2([x:1]))/\log(B)\in I
$$
tends to the length of $I$.
\end{exam}

\begin{exam}[Two blowups of the quadric]
\label{exam:blowup}
We construct a compactification on which a color cuts the cone.
Let $X_0$ and $D$ be as in Example~\ref{exam:quadric}. The plane
$$
\Pi=\{x=t=0\}\simeq\P^2
$$
lies in $D$ and is invariant.

\medskip
\no
{\em The first blowup.}
Blow up $X_0$ along $\Pi$, with exceptional divisor $D_{\rm exc}$. Near $\Pi$, set
one coordinate of $y$ equal to one. In the $t$-chart write $x=tu$,
so that $yu=t$ and $D_{\rm exc}$ is given by $t=0$. The coordinates of the
open orbit are $x/t=u$ and $y/t$. Thus $D_{\rm exc}$ has pair $(0,1)$.

\medskip
\no
{\em The second blowup.}
The locus $u=0$ lies in $D_{\rm exc}$, since $yu=t$. It is a section of
$D_{\rm exc}\ra \Pi$, the direction of the $t$-axis in the projectivized normal
bundle. It is closed and invariant, and disjoint from the strict
transform of $D$. Let $X$ be the blowup along this section. At the
new exceptional divisor both $u$ and $yu=t$ have order one. This
gives the pair $(-1,1)$.

\medskip
\no
{\em The cone.}
Write $D_1,D_2,D_3$ for the strict transforms in $X$ of $D$ and
$D_{\rm exc}$, and for the new exceptional divisor. Their pairs are $(1,1)$,
$(0,1)$ and $(-1,1)$. By Corollary~\ref{coro:block},
$$
-K_X=5D_1+3D_2+D_3,\qquad
\Eff(X)^\vee=\{(t_1,t_2,t_3)\ge0\mid t_1\ge t_3\}.
$$
The inequality comes from the color $x_3=0$, whose closure has
class $D_1-D_3$. The second color has class $D_1+D_2+D_3$ and
imposes no condition.

\medskip
\no
{\em Nefness.}
For the pullback $L$ of a hyperplane, $L=D_1+D_2+D_3$ and
$$
-K_X=3L+2(L-D_2-2D_3).
$$
The second bundle is generated by the three coordinates of $x$
after removal of the fixed divisors. Indeed, after the first
blowup the residual base ideal is $(u_1,u_2,u_3)$ on the $t$-chart
and the unit ideal on the other charts. The second blowup makes
it invertible. Thus $-K_X$ is nef, and \eqref{eqn:LST} holds.

\medskip
\no
{\em The constant.}
The classes $D_1-D_3$, $D_2$, $D_3$ form a basis of $\Pic(X)$
generating $\Eff(X)$, and
$$
 -K_X=5(D_1-D_3)+3D_2+6D_3 .
$$
By \eqref{eqn:alphasimp},
$$
\al(X)=\frac{1}{2\cdot5\cdot3\cdot6}=\frac1{180},\qquad
N(B)\sim\frac{\tau(-\cK_X)}{180} B\log(B)^2 .
$$
The simplex $5t_1+3t_2+t_3=1$ in the positive orthant has volume
$1/30$. The inequality from the color leaves only one sixth of it.
Its wall $t_1=t_3$ has limiting mass zero by
Theorem~\ref{thm:equi}.
\end{exam}

\section{Symmetric ternary forms}
\label{sect:ternary}

In this section and the next we consider Fano compactifications in
$\mathbf{(H)}$ for which the exceptional set $\ZL$ of
Section~\ref{sect:exceptional} consists precisely of the rational
points of the boundary. By Proposition~\ref{prop:exceptional} no
point of $U(F)$ belongs to $\ZL$. To show that all rational
boundary points belong to $Z_1$ we use moving curves.

\begin{lemm}
\label{lemm:moving}
In $\mathbf{(H)}$ assume that $-K_X$ is ample. Let $V$ be a geometric
boundary orbit of positive dimension, defined over $F$, and
$f:Y\ra\ovl V$ a smooth projective equivariant resolution,
isomorphic over $V$. Suppose there is a family of integral curves
on $Y_{\bar F}$ parametrized by an integral variety, with dominant
evaluation map and general member $C$ satisfying
$$
 \big(K_Y+f^*(-K_X)\big)\cdot C<0 .
$$
Then $\mathsf{a}_Y>1$ for the divisor $f^*(-K_X)$, and
$f(Y(F))\subset Z_1$.
\end{lemm}

\begin{proof}
The divisor $f^*(-K_X)$ is big and nef, and $Y$ is spherical.
Since the evaluation map is dominant, for each effective divisor
a general member of the family is not contained in its support.
Thus the numerical class of $C$ pairs nonnegatively with every
class in $\Eff(Y)$, and $K_Y+f^*(-K_X)$ is not in this cone. Since
$f^*(-K_X)$ is effective, the same holds for $K_Y+a\,f^*(-K_X)$
with $a\le1$. The cone is closed, so $\mathsf{a}_Y>1$. In particular
$(\mathsf{a}_Y,\mathsf{b}_Y)>(1,\mathsf{b})$. The effective multiple
of the adjoint divisor in Section~\ref{sect:upper} gives
$d_Y\le\dim(Y)<d_X$. Thus $f(Y(F))\subset Z_1$ by definition.
\end{proof}

We turn to the example. For symmetric $3\times3$ matrices $M$ put
$$
X_0=\{[M:t]\in\P^6\mid \det(M)=t^3\},\qquad S_{\rm ver}=\{t=0,\ \rk(M)=1\},
$$
with the right action $M\cdot g=g^{\rm t}Mg$ of $\bG=\SL_3$,
fixing $t$. Let
$$
 X=\Bl_{S_{\rm ver}}(X_0).
$$
Write $L$ for the pullback of the hyperplane class, $D_2$ for the
exceptional divisor, and $D_1$ for the strict transform of $t=0$.
The open orbit is
$$
U=\{M\mid\det(M)=1\},
$$
embedded by $t=1$. This is a compactification of a symmetric space
of type $A_2$, see \cite{CFL,Ruz} for the geometry of related
models. We announced the following result in
Section~\ref{sect:unfolding}.

\begin{coro}
\label{coro:ternary}
The variety $X$ is a smooth Fano fivefold. For any adelic
metrization of $-K_X$,
$$
X(F)\setminus\ZL=U(F),\qquad
N(B)\sim\frac{1}{12}\,\tau(-\cK_X) B\log(B) .
$$
There are infinitely many $\bG(F)$-orbits on $U(F)$.
\end{coro}

\begin{proof}
\no
{\em Step 1. The homogeneous space.}
For $M_0=\diag(1,-1,-1)$ the map $g\mapsto g^{\rm t}M_0g$
identifies $U$ with $\SO(M_0)\ba\SL_3$. The stabilizer is
semi-simple and equals its derived group. Over $\bar F$ the upper
triangular Borel has open orbit where the first two leading minors
are nonzero, by triangular elimination. Thus we are in
$\mathbf{(H)}$, with $P_U=0$.

\medskip
\no
{\em Step 2. Rational orbits.}
At an odd finite place $v$ choose $a,c\in F^\times$ with $a$ a
nonsquare unit at $v$ and $\ord_v(c)=1$. The determinant-one form
$$
\diag(-a,-c,1/(ac))\simeq\diag(-a,-c,ac)
$$
is anisotropic at $v$. Indeed, $y^2-az^2$ is a norm from the
unramified quadratic extension, so in $-ax^2=c(y^2-az^2)$ the two
sides, if nonzero, have valuations of opposite parity.
Each fixed nonsingular ternary form is isotropic almost everywhere
by smooth reduction and the existence of points on conics over
finite fields. Thus there are infinitely many rational orbits.

\medskip
\no
{\em Step 3. Smoothness and the anticanonical class.}
The reduced singular locus of $X_0$ is the Veronese surface $S_{\rm ver}$.
In a chart with a diagonal entry equal to one, let
$\begin{pmatrix}a&b\\ b&c\end{pmatrix}$ be the Schur complement of
that entry. The equation of $X_0$ becomes
$$
 ac-b^2=t^3,
$$
with two free variables, and $S_{\rm ver}$ is given by $a=b=c=t=0$.
On blowing up $(a,b,c,t)$ the $t$-chart has equation
$a'c'-(b')^2=t$. The $a$- and $c$-charts each eliminate a variable.
The exceptional directions satisfy $a'c'=(b')^2$, so these three
charts cover them. Thus $X$ is smooth,
$D_2$ is a family of quadric cones over $S_{\rm ver}$, and $L=D_1+D_2$.
The center $S_{\rm ver}$ has codimension four in $\P^6$, and the cubic has
multiplicity two along it. On the blowup of $\P^6$ along $S_{\rm ver}$, with
exceptional divisor $D_{\rm exc}$, the canonical class is $-7L+3D_{\rm exc}$ and $X$
has class $3L-2D_{\rm exc}$. Adjunction gives
$$
-K_X=4L-D_2=4D_1+3D_2.
$$
The ideal sheaf of $S_{\rm ver}$ twisted by two is generated by the
$2\times2$ minors and the products of $t$ with linear forms.
The graph embedding of the blowup therefore makes
$2L+(2L-D_2)$ ample.

\medskip
\no
{\em Step 4. The cone.}
By \eqref{eqn:pic}, $D_1,D_2$ form a geometric Picard basis defined
over $F$. The remaining Borel invariant prime divisors are the
closures of the zero loci on $U$ of the first two leading minors.
Both are irreducible. For the first, write the first row as
$(0,p,q)$ with $(p,q)\ne(0,0)$. The determinant equation is an
affine hyperplane equation on the remaining symmetric block.
For the second use inversion and reversal of coordinates.
Their classes are $L=D_1+D_2$ and $2L-D_2=2D_1+D_2$, by their
orders along $S_{\rm ver}$. Thus $\Eff(X)$ is generated by $D_1$ and $D_2$.
Hence $\mathsf{b}=2$, $\beta(X)=1$, and \eqref{eqn:alphasimp} gives
$$
 \al(X)=\frac1{4\cdot3}=\frac1{12} .
$$

\medskip
\no
{\em Step 5. The divisor $D_1$.}
The divisor $D_1$ parametrizes a singular form together with a line
in its kernel. Indeed the graph of the adjugate on the rank-two
locus records the kernel line. Its closure is the incidence
variety of lines and forms on the corresponding quotients. In
particular $D_1$ is smooth. Over each line the fiber is a
projective plane, cut by $D_2$ in the conic of rank-one forms.
Thus
$$
D_1|_{\P^2}=(L-D_2)|_{\P^2}=\cO_{\P^2}(-1).
$$
By adjunction, the lines $C$ in these planes satisfy
$$
 (K_{D_1}-K_X)\cdot C=D_1\cdot C=-1 .
$$
They cover $D_1$.
Lemma~\ref{lemm:moving} gives $D_1(F)\subset Z_1$.

\medskip
\no
{\em Step 6. The divisor $D_2$.}
Resolve $D_2$ by blowing up its vertex section. In each cone
fiber take the sections by planes avoiding the vertex. These
conics sweep out the complement of the exceptional divisor on
$\widetilde{D}_2$, so the evaluation map is dominant.
On a cone the restriction of $\cO(D_2)$ is $\cO(-1)$.
Thus on the resolution $\widetilde{D}_2$ the sum of
$K_{\widetilde{D}_2}$ and the pullback of $-K_X$ has degree $-2$ on
these conics. By Lemma~\ref{lemm:moving} the image of
$\widetilde{D}_2(F)$ lies in $Z_1$. Every rational vertex lifts
to $\widetilde{D}_2(F)$, since its conic of directions is the split
Veronese conic of binary rank-one forms, as seen in the Schur
chart. Hence
$$
 D_1(F)\cup D_2(F)\subset Z_1 .
$$

\medskip
\no
{\em Step 7. Conclusion.}
By Proposition~\ref{prop:exceptional}, $\ZL\cap U(F)=\emptyset$.
Together with Steps~5 and~6 this gives $X(F)\setminus\ZL=U(F)$.
The asymptotic is Theorem~\ref{thm:main} with the values of
Step~4.
\end{proof}

\section{Complementary planes}
\label{sect:planes}

Here the stabilizer has a character. The corresponding coordinate
of Remark~\ref{rem:characters} enters the cone $\Eff(X)^\vee$,
although $\kappa$ does not depend on it. We also treat a
nonsplit form, for which this coordinate disappears.

Let $V$ be an $m$-dimensional vector space over $F$, $m\ge5$.
The case $m=4$ is excluded because $\SL_2\times\SL_2$ is not
spherical in $\SL_4$, as seen in Section~\ref{sect:unfolding}. Set
\begin{align*}
Y&=\Gr(2,V)\times\Gr(m-2,V),\\
\mathrm{Fl}&=\{(P,P')\in Y\mid P\subset P'\},\qquad X=\Bl_{\mathrm{Fl}}(Y).
\end{align*}
Write $L_1,L_2$ for the Pl\"ucker classes, $L=L_1+L_2$ and $D_2$
for the exceptional divisor. The open orbit $U$ consists of the
pairs of complementary planes, with right action
$$
(P,P')\cdot g=(g^{-1}P,g^{-1}P'),\qquad g\in\SL(V).
$$
Its complement in $Y$ is the divisor of pairs with
$P\cap P'\ne0$. Write $D_1$ for the strict transform of this
divisor. Over $\C$, $X$ is the wonderful compactification of a
symmetric space of type AIII, see \cite[Example 3.5]{Del}
and \cite{Ruz}.

For a quadratic extension $F'/F$ fix a nondegenerate Hermitian form
on $(F')^m$. The semilinear involution
$(P,P')\mapsto((P')^\perp,P^\perp)$ preserves $\mathrm{Fl}$ and is compatible
with the special unitary action. It defines a unitary form
$X^{\rm u}$ of the blowup, with open orbit $U^{\rm u}$.
A nondegenerate two-plane and its orthogonal complement give an
$F$-point of $U^{\rm u}$.

\begin{coro}
\label{coro:planes}
Both compactifications are smooth Fano varieties and $\ZL$ consists
precisely of their rational boundary points. For any anticanonical
metrizations,
\begin{align*}
N(U(F),H;B)&\sim
\frac{4m-3}{2m^2(2m-3)^2}\,\tau(-\cK_X) B\log(B)^2,\\
N(U^{\rm u}(F),H;B)&\sim
\frac{1}{m(2m-3)}\,\tau(-\cK_{X^{\rm u}}) B\log(B) .
\end{align*}
\end{coro}

\begin{proof}
\no
{\em Step 1. Sphericity.}
In the split case,
$$
 \bG=\SL_m,\qquad \bH={\rm S}(\GL_2\times\GL_{m-2}).
$$
In the unitary case, take
the corresponding special unitary group and its block subgroup.
It suffices to check sphericity of $\bL$ geometrically.
Choose $P$ spanned by $e_i+e_{m+1-i}$, $i=1,2$, and $P'$ spanned
by their differences and the $m-4$ middle basis vectors.
An upper triangular matrix preserving both planes commutes with
the involution acting by opposite signs on them. Comparing columns
gives the block form
$$
\diag(d_1,d_2,A_0,d_2,d_1),\qquad \det(A_0)(d_1d_2)^2=1,
$$
where $A_0\in\GL_{m-4}$ is upper triangular.
The Borel orbit has dimension $4(m-2)=\dim(Y)$.
The right action on $P$ has determinant $(d_1d_2)^{-1}$,
which ranges over the full multiplicative group since $m>4$.
Hence the orbit on $\bL\ba\bG$ has one more dimension and is
open.

\medskip
\no
{\em Step 2. The anticanonical class.}
The four entries of $P\ra V/P'$ cut out $\mathrm{Fl}$ regularly in
codimension four. Their determinant is a section of $L$ defining
the divisor of noncomplementary pairs. It vanishes to order two
along $\mathrm{Fl}$. Hence
\begin{align*}
 D_1&=L-2D_2,\\
 -K_X&=mL-3D_2=(m-3)L+3(L-D_2)=mD_1+(2m-3)D_2 .
\end{align*}
The ideal of $\mathrm{Fl}$ twisted by $L$ is generated by the entries of
the contraction of the Pl\"ucker bivector of $P$ with the Pl\"ucker
two-form of the annihilator of $P'$. Indeed, write the frames as
an $m\times2$ matrix $P_0$ and a $2\times m$ matrix $P_0'$.
Up to sign the contraction is
$$
P_0\operatorname{adj}(P_0'P_0)\,P_0' ,
$$
where $\operatorname{adj}$ denotes the adjugate.
Local one-sided inverses recover all four entries of $P_0'P_0$.
Thus $L-D_2$ is globally generated, and the graph embedding proves
ampleness of $-K_X$. Smoothness and ampleness descend to the
unitary form.

\medskip
\no
{\em Step 3. The boundary and $Z_1$.}
The strict transform $D_1$ is the smooth incidence variety marking
a line $\ell_0\subset P\cap P'$ and a hyperplane $R_0\supset P+P'$.
Away from $\mathrm{Fl}$ these marks are unique. Over $\mathrm{Fl}$ the transversal
model is the blowup of the $2\times2$ rank-one cone at its vertex.
A rank-one direction records its kernel and image. Over a fixed
flag $\ell_0\subset R_0$ the fiber is a product of dual projective
spaces of dimension $m-3$ each. There $D_2$ cuts out the incidence
divisor of class $(1,1)$ with multiplicity one. Thus $D_1$ restricts
to $(-1,-1)$. Also $D_2$ restricts to $\cO(-1)$ on the projective
three-space fibers over $\mathrm{Fl}$. By adjunction, the lines in these
fibers satisfy the hypothesis of Lemma~\ref{lemm:moving} for $D_1$
and for $D_2$. Both divisors are smooth and descend in the unitary
case, where the same inequalities hold. Consequently all rational
boundary points belong to $Z_1$ in both cases.

\medskip
\no
{\em Step 4. The effective cone.}
The geometric effective cone is generated by $L_1,L_2,D_2,D_1$.
Indeed a nonexceptional prime of class $a_1L_1+a_2L_2-cD_2$
has $a_i,c\ge0$ and $c\le2\min(a_1,a_2)$. For the latter bound
take a complementary pair off its image and keep $P'$ fixed.
Interpolate a basis of $P$ linearly to two independent vectors
in $P'$. The resulting Pl\"ucker curve has degree two, meets
$\mathrm{Fl}$, and is not contained in the divisor. Thus $c\le2a_1$.
Duality gives $c\le2a_2$. Subtract $(c/2)D_1$ to get the assertion.

\medskip
\no
{\em Step 5. The split case.}
The classes $D_1,D_2,L_1$ form a basis of $\Pic(X)$, and $L_1$
lifts a generator of $P_U=\Xstar(\bH)$. Thus $\mathsf{b}=3$,
$i_U=1$, and the coordinates of Section~\ref{sect:geom} are
$$
 t_1=\langle D_1,t\rangle,\qquad t_2=\langle D_2,t\rangle,\qquad
 a=\langle L_1,t\rangle .
$$
Since $L_2=D_1+2D_2-L_1$, Step~4 gives
\begin{align*}
 \Eff(X)^\vee&=\{t_1\ge0,\ t_2\ge0,\ 0\le a\le t_1+2t_2\},\\
 \kappa(t)&=mt_1+(2m-3)t_2 .
\end{align*}
The character coordinate $a$ ranges over an interval whose length
depends on the boundary coordinates. By \eqref{eqn:alphaint},
\begin{align*}
\al(X)&=\frac12\int_{t_1,t_2\ge0}(t_1+2t_2)\,
             e^{-mt_1-(2m-3)t_2}\,dt_1\,dt_2\\
      &=\frac12\left(\frac{1}{m^2(2m-3)}+\frac{2}{m(2m-3)^2}\right)
       =\frac{4m-3}{2m^2(2m-3)^2} .
\end{align*}

\medskip
\no
{\em Step 6. The unitary case.}
Galois exchanges $L_1,L_2$ and fixes $D_2$. The invariant classes
have the integral basis $L,D_2$, and also the basis $D_1,D_2$.
Thus $\mathsf{b}=2$, there is no character coordinate, and
$\Eff(X^{\rm u})$ is generated by $D_1$ and $D_2$. By
\eqref{eqn:alphasimp},
$$
\al(X^{\rm u})=\frac1{m(2m-3)} .
$$

\medskip
\no
{\em Step 7. Conclusion.}
Both Picard lattices are permutation lattices. Thus $\beta=1$
and there is no Brauer restriction on either compactification.
The asymptotics follow from Theorem~\ref{thm:main}. By
Proposition~\ref{prop:exceptional} no point of the open orbits
lies in $\ZL$, and Step~3 gives the assertion on $\ZL$.
\end{proof}

\begin{rem}
By \eqref{eqn:pic}, $\Pic(U^{\rm u}_{\bar F})$ is the sign lattice
for $F'/F$. Splitting the determinant by diagonal matrices identifies
$\bH_{\bar F}$, as a variety, with
$\gm\times\SL_2\times\SL_{m-2}$. Thus
$\Br(U^{\rm u}_{\bar F})=0$ by \cite[Proposition~2.10]{CTX}.
Hochschild--Serre gives
$$
\Br(U^{\rm u})/\Br(F)\simeq
\HH^1(F,\Z_{\rm sign})\simeq\Z/2\Z .
$$
The nonzero class is ramified and contributes zero in
Proposition~\ref{prop:volume}.
\end{rem}

\section{Upper triangular groups}
\label{sect:triangular}

We give examples in $\mathbf{(S)}$ for groups of upper triangular
matrices, including unipotent groups. The last example of this section
explains the subtraction in Lemma~\ref{lemm:relativepole}.

\subsection*{The projective space of matrices}
Let $\bG$ be the group of upper triangular matrices in $\PGL_n$,
$n\ge2$. Projectivizing the space of all upper triangular matrices
$(b_{ij})$ gives the equivariant compactification
$$
 X=\P^{n(n+1)/2-1} .
$$
Its boundary is the union of the coordinate hyperplanes
$D_i=\{b_{ii}=0\}$, $1\le i\le n$. For the torus coordinates
$a_i=b_{ii}/b_{nn}$, $i<n$, we have, in the notation of
Section~\ref{sect:split},
$$
 \dv(a_i)=D_i-D_n,\qquad
 v_i=e_i\ (i<n),\qquad v_n=-\sum_{i<n}e_i .
$$
In the chart $b_{nn}=1$, left multiplication has Jacobian
$\prod_{i<n}a_i^{n-i+1}$ by triangularity on each column. Thus
the invariant form is
$$
 \frac{\bigwedge_{i\le j,\,(i,j)\ne(n,n)}db_{ij}}
      {\prod_{i<n} b_{ii}^{n-i+1}} .
$$
It follows that $\kappa_i=n-i+1$ for $i<n$, and $\kappa_n=1$
by the degree of $-K_X$. Here $\dualspace=\ker(V_{D,\R})$ is the diagonal
line and $\Eff(X)^\vee$ is the diagonal ray. Thus $\mathsf{b}=1$ and
$$
 \al(X)=\frac{2}{n(n+1)} ,
$$
the reciprocal of the degree of $-K_X$.

On the unipotent radical $\bN$ the coordinates $x_i=b_{i,i+1}/b_{ii}$,
$i<n$, span the additive homomorphisms. As a function on $\bG$,
each $x_i$ has a simple pole on $D_i$. Its leading form there is
not constant on the fibers of the leading forms of the torus
coordinates. Thus no correction is needed in
Lemma~\ref{lemm:relativepole}, where one can take $P_f=0$ and
$m_f=1$.

\subsection*{Two split solvable examples over $\Q$}
For $n=2$ write the elements of the group as
$\begin{pmatrix}a&x\\0&1\end{pmatrix}$. The compactification above
is then
$$
 (a,x)\longmapsto[a:x:1]\in\P^2 ,
$$
the example of the affine group in \cite[Section~1]{TT}. Right
translation by $(u,v)$ sends $(a,x)$ to $(au,x+av)$. The embedding
$[a:a^{-1}x:1]$ of \cite[Section~4]{TT} has the same image in
$\P^2$, but only the right translations extend. In both cases
$\mathbf{(S)}$ applies, and the count concerns the same set of
points of $\P^2$.
\begin{coro}
\label{coro:affineplane}
For the anticanonical height induced by maximum norms everywhere
on $\cO(1)$ we have $N(B)\sim 4B/\zeta(3)$.
\end{coro}
\begin{proof}
The archimedean mass on the affine chart is
$$
   \int_{\R^2}\max(1,|x|,|y|)^{-3}\,dx\,dy=12 .
$$
The local mass at $p$, including the convergence factor, is
$1-p^{-3}$. Since $\al=1/3$ and $\beta=1$,
Theorem~\ref{thm:main} gives the assertion.
\end{proof}

A rank two example for the same group is
$X=\P^1\times\P^1$. For the law
$(u,v)(u',v')=(uu',v+uv')$, embed the group by
$(u,v)\mapsto(1/u,-v/u)$. Right translation in these coordinates
is
$$
 (a,b)\cdot(u,v)=(a/u,(b-v)/u).
$$
The boundary
$a=0,\ a=\infty,\ b=\infty$ has strict normal crossings.
With Euclidean norms at infinity and maximum norms at finite
places the mass of each factor, including the convergence factors,
is $\pi/\zeta(2)$. Thus $\mathsf{b}=2$, $\al=1/4$, $\beta=1$ and
$$
             N(B)\sim\frac{9}{\pi^2}B\log(B).
$$

\subsection*{A one-sided Heisenberg compactification}
Let $\bN$ have multiplication
$$
(x,y,z)(a,b,c)=(x+a,y+b,z+c+xb).
$$
In the coordinates $[t:x:y:z]$ on $\P^3$ right translation by
$(a,b,c)$ is the linear map
$$
 [t:x:y:z]\longmapsto[t:x+at:y+bt:z+ct+bx] .
$$
It fixes the point $o=[0:0:1:0]$. Let $X$ be the blowup of $\P^3$
at $o$. Right translations extend to $X$, so that we are in
$\mathbf{(S)}$, with trivial torus. Left translation with $a\ne0$ moves $o$ to
$[0:0:1:a]$ and does not lift. Indeed any lift
would map the exceptional surface into a single point, by
agreement on the dense orbit.

With $\mathsf h$ the hyperplane
class, the boundary consists of the strict transform $D_1$
of $t=0$ and the exceptional divisor $D_2$. We have
$$
 -K_X=4\mathsf h-2D_2=4D_1+2D_2,\qquad \mathsf{b}=2,\qquad \al(X)=\frac18 ,
$$
by \eqref{eqn:alphasimp}. Over $\Q$ write
$-K_X=2\mathsf h+2(\mathsf h-D_2)$ and take the squares of the two
projective heights corresponding to $[t:x:y:z]$ and $[t:x:z]$, with
Euclidean norms at infinity and maximum norms at the primes, and
multiply them. Projection from $o$ gives
a $\P^1$-bundle over $\P^2$. Hence the local mass at $p$, including
the convergence factor, is $(1-p^{-2})(1-p^{-3})$. The real mass is
$$
 \int_{\R^3}\frac{dx\,dy\,dz}{(1+x^2+y^2+z^2)(1+x^2+z^2)}
       =\pi\int_{\R^2}\frac{dx\,dz}{(1+x^2+z^2)^{3/2}}
       =2\pi^2 .
$$
Thus $\tau(-\cK_X)=12/\zeta(3)$, and
Theorem~\ref{thm:main} gives
$$
N(B)\sim \frac{3}{2\zeta(3)}\,B\log(B) .
$$

\subsection*{Upper unitriangular matrices of size four}
Let $\bN$ be the upper unitriangular group of size four.
With $X_{ij}$ the elementary matrices, its lower central series
is given by
$$
 \mn_k=\langle X_{ij}\mid j-i\ge k\rangle,\qquad 1\le k\le4.
$$
Indeed $[X_{ij},X_{jl}]=X_{il}$ for $i<j<l$.
Write $\ell_{ij}=\ell(X_{ij})$ for $j-i=k$, and $x_i$ for
the first superdiagonal coordinates, as above.
For $k=3$ and $\ell_{14}\ne0$, taking $\xi=X_{24}$ in
\eqref{eqn:bracket} gives $f=\ell_{14}x_1$. The absolute square
of this component is invariant under the center $\bN_3(\A)$, so we pass to $k=2$.
If $\ell_{13}\ne0$ take $\xi=X_{12}$ to obtain
$f=-\ell_{13}x_2$. Otherwise, for $\ell_{24}\ne0$, take
$\xi=X_{34}$ to get $f=\ell_{24}x_2$. The absolute square of each such
component descends to the abelianization, with coordinates $x_1,x_2,x_3$.

In the compactification $\P^9$ of the upper triangular group
in $\PGL_4$, $x_1$ and $x_2$ have their poles on $D_1$ and
$D_2$, respectively. These two hyperplanes therefore suffice
for both steps preceding the abelian quotient.

\subsection*{A flag and a point of the plane}
In the mixed case of $\mathbf{(S)}$ we assume that the boundary
has normal crossings. We give an example where
this fails, and relate the
necessary blowup to Lemma~\ref{lemm:relativepole}. For the group
$\bG$ of upper triangular matrices in $\PGL_3$ consider
$$
 X=\{(r,c)\in\P^2\times\check\P^2\mid r c=0\}\times\P^2,\qquad
 (r,c,s)\cdot g=(rg,g^{-1}c,sg).
$$
Here $r,s$ are rows and $c$ is a column. Write
$g=\diag(a_1,a_2,1)u(x,y,z)$ with $u$ unitriangular
and $u_{12}=x$, $u_{23}=y$, $u_{13}=z$. The orbit of
$((1:0:0),(0:0:1)^{\rm t},(1:1:1))$ is
\begin{align*}
 r&=(1:x:z),\qquad c=(xy-z:-y:1)^{\rm t},\\
 s&=(a_1:a_1x+a_2:a_1z+a_2y+1).
\end{align*}
Inverting these expressions gives $x=r_2/r_1$, $z=r_3/r_1$,
$y=-c_2/c_3$, and
$$
            (a_1:a_2:1)=(s_1:s_2-xs_1:sc/c_3).
$$
Thus the orbit is open and $\bG$ acts freely on it. The boundary
divisors $D_1,\ldots,D_5$ are given, in this order, by the
equations
$$
          r_1,\qquad c_3,\qquad s_1,\qquad
          r_1s_2-r_2s_1,\qquad sc .
$$
Consequently
$$
 \dv(a_1)=D_2+D_3-D_5,\quad
 \dv(a_2)=D_2+D_4-D_1-D_5 .
$$
In the three hyperplane classes $-K_X$ has coordinates $(2,2,3)$,
the sum of the five boundary classes. The inequalities
$\kappa_i\ge1$ of Lemma~\ref{lemm:big} thus give $\kappa_i=1$ for
all $i$.

\medskip
\no
{\em Failure of normal crossings.}
We have $D_1\cap D_3\subset D_4$. Blow up the smooth invariant
center $D_1\cap D_3$. The exceptional divisor $D_6$ has
$$
 \kappa_6=1+1+1-1=2,\qquad v_6=(1,0).
$$
Complete this to an
equivariant resolution of the boundary, preserving the generic
points of the divisors. Case $\mathbf{(S)}$ applies to the
anticanonical bundle of the resulting model. Already for the
first blowup $\pi:X'\ra X$,
$$
                 -K_{X'}=\pi^*(-K_X)-D_6 .
$$
Thus this argument gives no asymptotic for the original height
on $X$. For $X$ itself this is the flag variety problem
of \cite{FMT}. The asymptotic for the product also follows
from Corollary~\ref{coro:cells}, applied to the whole flag
variety for the product group. On $X$ the reductions in
$D_1\cap D_3$ have mass $O(q_v^{-2})$. Their sum is finite, so they
cannot supply the divergent family of
Proposition~\ref{prop:average}. An argument using variation of the
torus and unipotent radical together would need a different cancellation
estimate.

\medskip
\no
{\em The subtraction.}
This example explains the subtraction in
Lemma~\ref{lemm:relativepole}, and the role of normal crossings
there. Take $f=x$, of conjugation weight $a_1/a_2$ and hence
of right weight $a_2/a_1$ on $\bG$. On $X$ its only pole is
along $D_1$, and this pole disappears in
$$
 x+a_2/a_1=s_2/s_1 .
$$
Thus the polar part of $x$ along $D_1$ is a function of the torus
coordinate alone. Once this coordinate is fixed, the tube at $D_1$
does not detect $x$. Accordingly, the form
$dx+x\,d\log(a_1/a_2)$ considered in the proof of the lemma is
logarithmic at the generic point of each of $D_1,\ldots,D_5$.
Near the generic point of $D_6$
write $r=(\epsilon:1:\zeta)$ and $s=(\epsilon\sigma:p_2:1)$. Then
$x=1/\epsilon$ and $a_1/a_2=\epsilon\sigma/(p_2-\sigma)$, so that
$$
 dx+x\,d\log(a_1/a_2)=
 \frac1\epsilon\left(\frac{d\sigma}{\sigma}
                    -\frac{d(p_2-\sigma)}{p_2-\sigma}\right).
$$
This form is not logarithmic at $D_6$. In fact
$$
x-\mathsf{c}\,a_2/a_1=\epsilon^{-1}\big(1-\mathsf{c}(p_2-\sigma)/\sigma\big)
$$
has a pole there for every constant $\mathsf{c}$. By the leading
form calculation, the tube at $D_6$ detects $x$ even on fixing the
torus coordinate.

\section{Heights on Schubert cells}
\label{sect:cellexamples}

We return to the setting of Section~\ref{sect:schubert}, with $\bG$
split. For a metrized ample line bundle on the flag variety
$\bP\ba\bG$, Corollary~\ref{coro:schubert} gives the count on
each positive-dimensional Bruhat cell. The zero-dimensional cell
is a single rational point.
We compare the contributions of the cells in the closure of a
given one.

\subsection*{Boundary cells}
Let $\lambda$ be an ample weight on $\bP\ba\bG$. For a
positive-dimensional cell $X^\circ_{\varsigma'}$ write
$(\mathsf{a}_{\varsigma'},\mathsf{b}_{\varsigma'})$
for the pair of invariants \eqref{eqn:critical} of the pullback of
$L_\lambda$ to a Bott--Samelson resolution of $X_{\varsigma'}$.
They are computed by \eqref{eqn:roots}.

\begin{coro}
\label{coro:cells}
Let $\cL$ be a metrization of $L_\lambda$ and
$X_{\varsigma}$ a positive-dimensional Schubert variety. Then
$$
 N(X_{\varsigma}(F),H_{\cL};B)\sim
     \mathsf{c}\,B^{\mathsf{a}}\log(B)^{\mathsf{b}-1},
$$
where $(\mathsf{a},\mathsf{b})$ is the lexicographic maximum of
the pairs $(\mathsf{a}_{\varsigma'},\mathsf{b}_{\varsigma'})$ over
the positive-dimensional cells $X^\circ_{\varsigma'}$ with
$\varsigma'\le\varsigma$ in Bruhat order. The constant $\mathsf{c}$
is the sum of the constants of the maximizing cells.
\end{coro}
\begin{proof}
The Schubert variety is the disjoint union of the cells
$X^\circ_{\varsigma'}$ with $\varsigma'\le\varsigma$.
Sum Corollary~\ref{coro:schubert} over the positive-dimensional
cells. Every smaller pair gives a term of lower order,
and the zero-dimensional cell contributes $O(1)$.
\end{proof}

\subsection*{A boundary cell can dominate}
In the full flag variety of $\SL_3$, the Schubert variety
$X_{s_2s_1}$ is the blowup of $\P^2$ at one point. For the word
$s_2s_1$ the roots in \eqref{eqn:roots} are $\beta_1=\alpha_2$ and
$\beta_2=\alpha_1+\alpha_2$, so that $(\kappa_j)=(2,3)$. The weight
$\lambda=\omega_1+2\omega_2$ gives $(\lambda_j)=(2,3)$ as well.
Thus $L_\lambda$ restricts to the anticanonical class of
$X_{s_2s_1}$. On the open cell
$$
 \mathsf{a}=1,\qquad \mathsf{b}=2,
$$
and the count has order $B\log(B)$. For the boundary cell
$X^\circ_{s_1}$ we find $\lambda_1=1$, $\kappa_1=2$. Its closure is
the exceptional curve, of degree one for $L_\lambda$, and the count
on it has order $B^2$. The cell $X^\circ_{s_2}$ has
$\lambda_1=\kappa_1=2$ and contributes order $B$.

\subsection*{A singular Schubert divisor}
In the full flag variety of $\SL_4$, $X_{4231}$ is the inverse
image of the Pl\"ucker divisor of planes meeting a fixed two-plane.
Adjunction gives anticanonical weight
$2\omega_1+\omega_2+2\omega_3$. For the word $s_3s_2s_1s_2s_3$,
\eqref{eqn:roots} gives
$$
\renewcommand{\arraystretch}{1.15}
\begin{array}{c|ccccc}
 j&1&2&3&4&5\\ \hline
 \beta_j&\alpha_3&\alpha_2+\alpha_3&\alpha_1+\alpha_2+\alpha_3
        &\alpha_1&\alpha_1+\alpha_2\\
 \lambda_j&2&3&5&2&3\\
 \kappa_j&2&3&4&2&3
\end{array}
$$
Thus $\mathsf{a}=1$, the third component is not critical, and
$\mathsf{b}=4$. The count on the open cell is asymptotic to
$\mathsf{c}B\log(B)^3$.

The logarithmic exponent on the open cell equals the class group rank minus one.
Indeed the Pl\"ucker divisor is a projective cone over a smooth
quadric surface. Blowing up the vertex gives a $\P^1$-bundle
of Picard rank three. Quotienting by the exceptional section
gives class group rank two on the cone. Pullbacks of line bundles
from the cone restrict trivially to the section, leaving only
the hyperplane direction. Choosing a line in the plane and a
hyperplane through it gives two further $\P^1$-bundles. Thus
$X_{4231}$ has Picard rank three and class group rank four.
The group of the cell contains the noncommuting root groups
in positions $(1,2)$ and $(2,4)$. In particular it is not a vector
group.

For the whole divisor $X_{4231}$, Corollary~\ref{coro:cells}
gives a count of order $B^2$. Indeed, the cell of $s_2$ has
pair $(2,1)$. By \eqref{eqn:roots} the ratio
$\kappa_j/\lambda_j$ is two for $\beta_j=\alpha_2$ and at most
one for every other positive root. For a reduced word representing
$\varsigma'$, the $\beta_j$ are precisely the distinct positive
roots sent to negative roots by $(\varsigma')^{-1}$. Thus the pair
is $(2,1)$ exactly when $(\varsigma')^{-1}(2)>(\varsigma')^{-1}(3)$.
Applying this test to the reduced subwords of $s_3s_2s_1s_2s_3$
gives eight cells, indexed by
$$
 1324,\quad 1342,\quad 1432,\quad 3124,\quad
 3142,\quad 3214,\quad 3241,\quad 4132 .
$$

\subsection*{A cone which is not $\Q$-Gorenstein}
Finally, the two-planes in dimension five meeting a fixed two-plane
have at that plane a chart of $3\times2$ matrices of rank at most
one. Blowing up the vertex of this Segre cone gives the exceptional
divisor $\P^2\times\P^1$ with normal bundle $\cO(-1,-1)$. By
adjunction the canonical bundle restricts to $\cO(-2,-1)$,
which is not rationally proportional to the normal bundle.
Thus the cone is not $\Q$-Gorenstein. Corollary~\ref{coro:schubert}
still applies to pullbacks of ample heights.

\section{Bundles over flag varieties}
\label{sect:flagbundles}

We consider bundles over flag varieties whose fibers are equivariant
compactifications. We recall the asymptotic for toric fibers
and discuss the role of the twist for flag fibers.
We then give two Fano bundles with
flag fibers for which the count on every dense open subset exceeds
the classical prediction by at least one power of $\log(B)$.

\subsection*{Twisted products}
\notetarget{twist}
Let $\bP\subset\bG$ be a parabolic subgroup of a connected
split semi-simple group over $F$. Let $X$ be a smooth projective
variety with a right action of an algebraic group $\bH$. A
homomorphism
$$
\eta:\bP\ra\bH
$$
defines the {\em twisted product}
$$
 \pi:Y=X\times^{\bP}\bG\longrightarrow\bP\ba\bG,\qquad
 [x,g]\longmapsto\bP g ,
$$
where
$$
 (x,pg)\sim(x\cdot\eta(p),g),\qquad
 [x,g]\cdot k=[x,gk].
$$
Equivalently, we take the quotient of $X\times\bG$ by the
right action
$$
(x,g)\cdot p=(x\cdot\eta(p),p^{-1}g).
$$
Over the big cell a section of $\bG\ra\bP\ba\bG$ trivializes
$\pi$, and right translates of this cell cover the base.
Every $\bP$-invariant locally closed $X^\circ\subset X$ gives
a subbundle
$$
 Y^\circ=X^\circ\times^{\bP}\bG\subset Y .
$$

For a right $\bP$-linearized line bundle $L$ on $X$ write
$L^Y=L\times^{\bP}\bG$. Taking determinants in the relative
tangent sequence gives
$$
             -K_Y=(-K_X)^Y+\pi^*(-K_{\bP\ba\bG}),
$$
with the natural linearization on $-K_X$. In particular, the
action on the fibers of $-K_X$ enters the height on $Y$.
In the following two cases one can carry out the summation
over the rational points of the fibers.

\subsection*{Toric fibers}
Take $\bH=\bT$ a split torus, $X$ a smooth projective toric
compactification of $\bT$ and $X^\circ=\bT$. The orbit map at
the identity is the composite $\bP\xrightarrow{\eta}\bT\subset X$.
Assume $\bG$ simply connected and $\dim(Y)>0$.
There is no restriction on the homomorphism $\eta:\bP\ra\bT$.

\begin{thm}[Strauch--Tschinkel]
\label{thm:toricbundle}
For every big line bundle $L$ on $Y$ there is an adelic
metrization $\cL$ for which
$$
 N(Y^\circ(F),H_{\cL};B)\sim
       \mathsf{c}(\cL)B^{\mathsf{a}(Y,L)}\log(B)^{\mathsf{b}(Y,L)-1},\qquad \mathsf{c}(\cL)>0 .
$$
For $L=-K_Y$ this is Manin's asymptotic with Peyre's constant.
\end{thm}

Here, as in Section~\ref{sect:upper},
$$
\mathsf{a}(Y,L)=\inf(\{a\in\R\mid K_Y+aL\in\Eff(Y)\})
$$
and
$$
\mathsf{b}(Y,L)=\dim\big(\Eff(Y)^\vee\cap(K_Y+\mathsf{a}(Y,L)L)^\perp\big).
$$
See \cite[Theorems~1.4 and~1.5]{StrT} and
\cite[Theorem~5.6]{StrTor}. Poisson summation on $\bT(\A)$
expresses the fiber sum in terms of characters $\chi$ of
$\bT(F)\ba\bT(\A)$. The dependence on the base point enters
through $\chi\circ\eta$. Summation over the base then gives
Eisenstein series on $\bG$. The height zeta function has a
pole of order $\mathsf{b}(Y,L)$ at $\mathsf{a}(Y,L)$ and no other
pole in a half-plane $\Re(s)>\mathsf{a}(Y,L)-\delta$ for some
$\delta>0$.

\subsection*{Flag fibers}
Let $\bP_i\subset\bG_i$, $i=1,2$, be parabolic subgroups of
connected split semi-simple groups. Take $\bG=\bG_1$, $\bP=\bP_1$
and $X=\bP_2\ba\bG_2$. A homomorphism
$$
\eta:\bP_1\ra\bP_2
$$
defines the right action
$$
(\bP_2 g_2)\cdot p=\bP_2 g_2\eta(p),
$$
fixing $\bP_2 1$. Hence
$$
 Y=(\bP_2\ba\bG_2)\times^{\bP_1}\bG_1
       \longrightarrow\bP_1\ba\bG_1
$$
has the distinguished section $\bP_1g\mapsto[\bP_2 1,g]$.
The action on the rest of the fiber depends on $\eta$.

\medskip
\no
{\bf Strauch's theorem.}
For the twists and anticanonical heights considered
in \cite{StrThesis}, Strauch proves Manin's conjecture on
a dense open subset $Y^\circ\subset Y$. Writing
$\mathsf{b}_Y=\rk(\Pic(Y))$, one has
$$
 N(Y^\circ(F),H;B)\sim \mathsf{c}(H)B\log(B)^{\mathsf{b}_Y-1},\qquad \mathsf{c}(H)>0 .
$$
See also \cite[p.~275]{StrT} and \cite[Section~1.7]{StrTor}.
The restriction on $\eta$ is crucial to the scope of this
assertion. For comparison with our examples we use the following
formulation of chamber compatibility, in our conventions.
It is not a transcription of the hypotheses of \cite{StrThesis}.

Choose split maximal tori and Borel subgroups
$\bT_i\subset\bB_i\subset\bP_i$ with
$\eta(\bT_1)\subset\bT_2$. Let
$\La_i^+\subset\Xco(\bT_i)_\R$ be the corresponding closed
positive Weyl chambers. The condition is
\begin{equation}
\label{eqn:chambers}
              \eta_*(\La_1^+)\subseteq\La_2^+ .
\end{equation}
Equivalently, the pullback of each positive root of $\bG_2$
is nonnegative throughout $\La_1^+$. For a projective linear
target the weights, taken up to a common summand, must be
weakly decreasing on the whole source chamber in the order
specified by $\bB_2$. If $\bB_2$ varies inside $\bP_2$ with
$\bT_2$ fixed, the order must still respect the partial flag
defining $\bP_2$.

In Proposition~\ref{prop:bundles}
we give two twists for which \eqref{eqn:chambers} fails. Both give
an extra power of $\log(B)$ in a lower bound on every dense open
subset, even though the second twist preserves a full flag in the
fiber. Thus the classical asymptotic on a dense open subset
fails for arbitrary twists, even under this flag condition.
The examples do not decide whether \eqref{eqn:chambers} is
necessary or sufficient for that asymptotic.

\subsection*{Partial Eisenstein series}
For partial Eisenstein series in this problem see \cite{Strauch}.
We give the summation formula directly, specifying the metrics.
Choose maximal compact subgroups $K_{i,v}$ giving Iwasawa
decompositions $\bG_i(F_v)=\bP_i(F_v)K_{i,v}$, with the
standard integral choices at good places. Write $K_i=\prod_v K_{i,v}$.
For a character $\lambda$ of $\bP_i$ the homogeneous line
bundle $L_\lambda$ has the relation
$[t,pg]=[\lambda(p)t,g]$. The $K_{i,v}$-invariant norm with
$\|[1,1]\|_v=1$ is well defined since $|\lambda|_v$ is trivial on
$\bP_i(F_v)\cap K_{i,v}$.

On the base use this norm. On the fiber, for each basis
character $\mu$ of $\Xstar_F(\bP_2)$, take a norm invariant
under $\eta(\bP_1(F_v)\cap K_{1,v})$. At good places the above
norm suffices since the image lies in $K_{2,v}$. Elsewhere
average its logarithm on nonzero vectors over this compact
image with normalized Haar measure. Extend by tensor products
and duals. For these metrics put
$$
 \langle\lambda,H_{\bP_i}(g)\rangle
      =\sum_v\log(\|[1,g_v]\|_v) .
$$
For the invariant Iwasawa metrics this gives
$$
 \langle\lambda,H_{\bP_i}(pk)\rangle=\log(|\lambda(p)|_\A).
$$
In general the same transformation law under left multiplication
by $p$ follows from the defining relation. At a rational coset
with rational representative $g$ the exponential is the inverse
height.

For $g_1=p_1 k_1$ give $[u,g_1]\in L_\mu^Y$ the norm of
$u\cdot\eta(p_1)$ in $L_\mu$, place by place. This is independent
of the decomposition by the invariance just imposed, respects
the defining relation of the twisted product and gives the model
norms at good places. For each base point choose
$\gamma\in\bG_1(F)$ and write $\gamma=p_\gamma k_\gamma$
adelically.

\notetarget{partial}
Let $\bQ\subset\bG_2$ be a parabolic containing the image of
$\eta$. For a double coset representative $\varsigma$ in
$W_{\bP_2}\ba W_{\bG_2}/W_{\bQ}$, taken with respect to a common
split maximal torus of $\bP_2$ and $\bQ$, put
$$
 X^\circ_{\varsigma}=\bP_2\ba\bP_2\dot{\varsigma}\bQ\subset X .
$$
This Bruhat stratum is a union of cells for a Borel subgroup
in $\bQ$. Its partial Eisenstein series is
$$
 E_{\varsigma}(\mu,g)=\sum_{\delta\in X^\circ_{\varsigma}(F)}
          \exp(\langle\mu,H_{\bP_2}(\delta g)\rangle).
$$
Since $X^\circ_{\varsigma}$ is invariant under right translation
by $\eta(\bP_1)$, it gives a stratum of $Y$. Take characters
$\lambda$ of $\bP_1$ and $\mu$ of $\bP_2$. For the height
on $L_\mu^Y+\pi^*L_\lambda$ with these metrics, summation
over the fiber gives, in the domain
of absolute convergence,
$$
 \zeta_{\varsigma,\lambda,\mu}(s)=\sum_{\gamma\in\bP_1(F)\ba\bG_1(F)}
    \exp(\langle s\lambda,H_{\bP_1}(\gamma)\rangle)
        E_{\varsigma}(s\mu,\eta(p_\gamma)).
$$
Indeed the point $[\delta,\gamma]$ is represented adelically by
$[\delta\cdot\eta(p_\gamma),k_\gamma]$. For $p\in\bP_1(F)$
we have $[\delta,p\gamma]=[\delta\cdot\eta(p),\gamma]$.
The right translation $\delta\mapsto\delta\cdot\eta(p)$ permutes
the rational points of the stratum. This gives the indicated
translate in the partial series and proves independence of
the sum from the representatives.

For example, take the fiber $\bB\ba\SL_2$ over $\Q$ at full
level. In the usual upper half-plane normalization, with
$z=x+iy$ and $\Re(s)>1$, the open cell contributes
$$
 E_{\rm open}(s,z)=\sum_{c\ge1}\ \sum_{\substack{d\in\Z\\
                  \gcd(c,d)=1}}\frac{y^s}{|cz+d|^{2s}} .
$$
The missing closed cell contributes $y^s$. For each invertible
residue class of $d$ modulo $c$, translations of the interval of
integration tile $\R$. Thus, writing $\varphi$ for Euler's function,
\begin{align*}
 \int_0^1 E_{\rm open}(s,x+iy)\,dx
 &= y^s\sum_{c\ge1}\frac{\varphi(c)}{c^{2s}}
        \int_\R\frac{du}{(u^2+y^2)^s}\\
 &=\frac{\sqrt\pi\,\Gamma(s-1/2)}{\Gamma(s)}
     \frac{\zeta(2s-1)}{\zeta(2s)}\,y^{1-s}.
\end{align*}
Already here the two cells give different powers of the torus
coordinate. On a bundle that coordinate varies with $p_\gamma$.

Under \eqref{eqn:chambers} weights ordered by positive
roots on the target remain ordered on the whole base chamber. The abscissa alone
does not determine the power of $\log(B)$ in a counting formula.
For instance, both $B\log(B)^{\mathsf{b}_Y-1}$ and $B\log(B)^{\mathsf{b}_Y}$
give abscissa one.

Here and below the classical prediction allows one to delete
a proper closed subset. The distinction between this exceptional
set and a thin set arises already for the cubic bundles of
Batyrev and Tschinkel \cite{BTcubic}. For the contribution of thin
images to counts of rational points see also Le Rudulier
\cite{LR} and Browning and Heath-Brown \cite{BHB}. In the
examples below one can see the additional logarithm on the
variety parametrizing the two possible orderings of a secant.

\subsection*{Two Grassmannian bundles}

\begin{prop}
\label{prop:bundles}
There are smooth Fano bundles $Y$ over split flag varieties with
fiber $\Gr(2,6)$, of Picard ranks $\mathsf{b}_Y=3$ and $\mathsf{b}_Y=5$, for which
every dense open $W\subset Y$ and every anticanonical height
satisfy
$$
                 N(W(\Q),H;B)\gg_{W,H} B\log(B)^{\mathsf{b}_Y} .
$$
In the second example the homomorphism defining the twist takes
values in a Borel subgroup preserving a Bruhat cell of the fiber.
\end{prop}

\begin{proof}
\notetarget{bundle}
We use Grassmannians of subspaces.

\medskip
\no
{\em Step 1. The first bundle.}
Let $V_i=\Q^5$ and $S_i=\Gr(2,V_i)$ for $i=1,2$, and put
$S=S_1\times S_2$. Write $\cT_i$ for
the tautological two-plane bundles and $L_i=c_1(\det(\cT_i^\vee))$.
Put
$$
 \cV=(\cT_1\otimes\cT_2)\oplus\cO^{\oplus2},\qquad
 Y=\Gr_{S}(2,\cV),\qquad L=c_1(\det(\cU^\vee)),
$$
with $\cU$ the relative tautological bundle. To see the twist,
take $\bG_1=\SL(V_1)\times\SL(V_2)$ and let $\bP_1$ stabilize
the standard planes $T_i^0\subset V_i$. Put
$V^0=(T_1^0\otimes T_2^0)\oplus\Q^2$. The homomorphism
$\eta:\bP_1\ra\PGL(V^0)$ is given by the class of
$$
 \big(p_1|_{T_1^0}\otimes p_2|_{T_2^0}\big)\oplus 1_{\Q^2}.
$$
Its image lies in the stabilizer $\bP_2$ of the last two-plane.
The fiber is $X=\Gr(2,V^0)$. For $\widetilde T\in\Gr(2,V^0)$ the
right action is $\widetilde T\cdot p=\eta(p)^{-1}\widetilde T$.
For $g=(g_1,g_2)$ the point $[\widetilde T,g]$ corresponds to the plane
$$
 \big((g_1^{-1}\otimes g_2^{-1})\oplus 1_{\Q^2}\big)\widetilde T
 \quad\text{over}\quad (g_1^{-1}T_1^0,g_2^{-1}T_2^0).
$$
This is unchanged under the defining relation for $[\widetilde T,g]$ and
identifies the twisted product with the displayed relative
Grassmannian.

Since the relative tangent bundle is $\cU^\vee\otimes(\cV/\cU)$,
$$
 -K_{Y/S}=6L+2c_1(\cV)=6L-4(L_1+L_2),\qquad
 -K_Y=6L+L_1+L_2.
$$
The inclusion of $\cV$ in the trivial bundle with fiber
$(V_1\otimes V_2)\oplus\Q^2$ embeds $Y$ as a closed subvariety
of $S\times\Gr(2,27)$. The three classes are the ambient
Pl\"ucker classes, and their positive combination is ample.
The relative Picard group is generated by $L$, so $\mathsf{b}_Y=3$.

\medskip
\no
{\em Step 2. A rational secant.}
Choose independent vectors $a_i,b_i\in V_i$ and put
$T_i=\langle a_i,b_i\rangle$. For $z,z'\in\Q^2$ take the plane
\begin{equation}
\label{eqn:secant}
 \widetilde T=\langle(a_1\otimes a_2,z),(b_1\otimes b_2,z')\rangle
       \subset(T_1\otimes T_2)\oplus\Q^2 .
\end{equation}
It is a point of $Y$ over $(T_1,T_2)$.
Projection to $T_1\otimes T_2$ maps $\P(\widetilde T)$
isomorphically onto the secant of the Segre quadric through
$[a_1\otimes a_2]$ and $[b_1\otimes b_2]$. Conversely, a general
plane projects isomorphically onto a two-plane whose projective
line meets the quadric in two distinct points over $\bar\Q$.
Their two factors in each $\P(T_i)$ are distinct, since otherwise
the line would lie on the quadric. Once we order the points and
choose representatives of the factors, the lifts determine
$z,z'$ uniquely. This proves dominance of the parameter map
$$
 (a_1,b_1,a_2,b_2,z,z')\longmapsto\widetilde T ,
$$
also onto the double cover ordering the two intersections.
In particular this cover is geometrically irreducible and our
rational points lift to it.

\medskip
\no
{\em Step 3. Counting in a box.}
Fix scales $P_i,Q_i$ with $2P_i<Q_i$.
Choose $a_i,b_i$ primitive integral vectors in the maximum norm
ranges $[P_i,2P_i)$ and $[Q_i,2Q_i)$, respectively, with first
nonzero entry positive. Choose integral $z,z'$
of maximum norms at most $P_1P_2$ and $Q_1Q_2$. Put
$$
 \Pi=P_1Q_1P_2Q_2 .
$$
By M\"obius inversion there are $\asymp\Pi^5$ choices of
the four primitive vectors and $\asymp\Pi^2$ choices of
the pair $(z,z')$.
Primitivity, signs and disjoint ranges ensure independence and
recover both ordered pairs uniquely from the secant. Its two
lifts then recover $z,z'$. Thus the $\asymp\Pi^7$ parameters give
distinct points of $Y(\Q)$. Equip $L_i$ and $L$ with the maximum
norms in Pl\"ucker coordinates, giving $\cL_i$ and $\cL$.
The integral wedges give
$$
      H_{\cL_i}(T_i)\ll P_iQ_i,\qquad H_{\cL}(\widetilde T)\ll \Pi,\qquad H\ll \Pi^7 .
$$
Passing to primitive Pl\"ucker coordinates can only improve the
bounds.

\medskip
\no
{\em Step 4. Removing a closed subset.}
The inverse image of $Y\setminus W$ lies in a proper closed
subset of the parameter space, by dominance. A nonzero polynomial
vanishing there has at most $O(\prod_j n_j/\min_j(n_j))$ zeros
on a rectangular grid of side cardinalities $n_j$, by induction
on the number of variables. Apply this before imposing primitivity
on the enclosing boxes. If all scales grow, the discarded number
is $o(\Pi^7)$.

\medskip
\no
{\em Step 5. Summation over the boxes.}
Put $k=\lfloor\log_4(\mathsf{c}B^{1/7})\rfloor$ with
$\mathsf{c}>0$ sufficiently small and take $P_i=4^{p_i}$ and
$Q_i=4^{q_i}$. Choose integers
$$
 p_1,p_2\in[k/10,k/9],\quad q_1\in[k/5,k/4],\quad
 q_2=k-p_1-p_2-q_1 .
$$
Then $\Pi=4^k$, so that $H\le B$ on each box and
$\Pi^7\gg B$. The $\gg k^3$ boxes are disjoint in the count by the
recovery of the factor lines and primitive vectors. Each
contributes $\gg \Pi^7\gg B$ points of $W(\Q)$. Since
$k\asymp\log(B)$, this proves the first assertion.

\medskip
\no
{\em Step 6. A twist preserving a complete flag.}
Take instead $V_i=\Q^6$ and let $S_i$ parametrize flags
$\ell_i\subset T_i$ in $V_i$ of dimensions $1,2$. Write
$\mathsf h_i$ for the hyperplane class of the line $\ell_i$. Use
the same construction of $\cV$ and $Y$ over $S=S_1\times S_2$. The
two parabolics act triangularly on the
two-planes. Their tensor product preserves a complete flag,
which we extend by placing the fixed two-plane first.
Thus the image of $\eta$ lies in a Borel subgroup of $\PGL_6$
contained in $\bP_2$.
The projective bundle of lines in $\cT_i$ over $\Gr(2,6)$ has
relative anticanonical class $2\mathsf h_i-L_i$. Consequently
$$
              -K_Y=6L+2(\mathsf h_1+\mathsf h_2)+L_1+L_2 .
$$
Again the ambient embedding gives ampleness and now $\mathsf{b}_Y=5$.

Add the lines $\ell_i=\langle r_i a_i+s_i b_i\rangle$ to
\eqref{eqn:secant}. For scales $R_i$ choose coprime positive
integers $r_i,s_i$ in the intervals $[R_i/P_i,2R_i/P_i)$ and
$[R_i/Q_i,2R_i/Q_i)$. By M\"obius inversion there are
$\gg R_i^2/(P_iQ_i)$ choices when both lengths grow, with relative
error $O(\log(m)/m)$ for shorter length $m$. The projective height of $\ell_i$ is $\ll R_i$, and
coprimality recovers $r_i,s_i$ from $\ell_i$. The parameter map remains dominant. The vector,
lift and line choices now give
$$
      \Pi^6\cdot\Pi^2\prod_{i=1}^2\frac{R_i^2}{P_iQ_i}
                  =\Pi^7R_1^2R_2^2
$$
as the order of the count in each box. This is also an upper
bound, up to a constant, for the anticanonical height. The grid
estimate again removes only a vanishing proportion.

For $k=\lfloor\log_4(B/\mathsf{c})\rfloor$ with $\mathsf{c}$ large,
put $R_i=4^{u_i}$ and use the previous notation for $P_i,Q_i$.
Take integers
\begin{align*}
 p_i&\in[k/300,k/250],\qquad q_i\in[k/150,k/120],\\
 u_1&\in[k/12,k/10],\qquad
 u_2=\left\lfloor\frac{k-7\sum_i(p_i+q_i)-2u_1}{2}\right\rfloor .
\end{align*}
All lengths tend to infinity and
$4^{k-1}\le \Pi^7 R_1^2R_2^2\le4^k$. Recovery of the parameters
distinguishes the $\gg k^5$ boxes. This proves the second
assertion.

\medskip
\no
{\em Step 7. Other metrics.}
All adelic metrics on a given line bundle have comparable heights.
Thus the two lower bounds hold for every anticanonical height.
\end{proof}

\subsection*{The change of chamber}
We verify that \eqref{eqn:chambers} fails for both twists.
Let $x_1,x_2$ and $y_1,y_2$ denote the
diagonal characters of the two standard blocks in the matrix
homomorphism $\eta$, evaluated on real cocharacters. The chamber
condition concerns $\eta_*$, so we use the matrix characters
before inversion in the right action. Up to a common summand
the target weights are
$$
 x_1+y_1,\quad x_1+y_2,\quad x_2+y_1,\quad x_2+y_2,\quad 0,\quad 0.
$$
Every chamber of the target fixes their weak ordering. In the
positive chamber of the base the two differences $x_1-x_2$ and
$y_1-y_2$ vary independently through positive values. Indeed,
take regular dominant cocharacters in the two factors and scale
them independently. The root comparing the middle two tensor
weights pulls back to
$$
       (x_1+y_2)-(x_2+y_1)=(x_1-x_2)-(y_1-y_2).
$$
It has both signs in the interior. Relabelling the weights in
each plane gives the same obstruction for any choice of positive
systems. In the second example the two gaps can even be varied
on the split centers of the two flag Levi subgroups. Thus
\eqref{eqn:chambers} fails in both examples. The second twist
preserves a Bruhat cell, but the base chamber crosses a wall
for that cell's torus weights. Proposition~\ref{prop:bundles}
precludes extension of the dense-open conclusion to arbitrary
twists. It does not assert that every twist crossing a wall has
excess growth.

\subsection*{The ordered secants}
We now relate the extra logarithm to the exceptional set of
\cite[Definition~5.1]{LST}, recalled in
Section~\ref{sect:exceptional}. In the fiber $X=\Gr(2,V^0)$ let
$X^\circ$ be the open subset of planes whose projection to
$T_1^0\otimes T_2^0$ has rank two and is a transverse secant of
the Segre quadric. It is invariant under $\eta(\bP_1)$. Thus
$$
 Y^\circ=X^\circ\times^{\bP_1}\bG_1\subset Y
$$
is the locus where the projection of $\widetilde T$ has rank two
and gives a transverse secant. Write $\widetilde Y^\circ\ra Y^\circ$
for the double cover ordering the two intersections.

\begin{prop}
\label{prop:ordered}
For either bundle there is a smooth projective model
$f:\widetilde Y\ra Y$ of this cover, with $f^{-1}(Y^\circ)=\widetilde Y^\circ$, such
that for $M=f^*(-K_Y)$
$$
 \mathsf{a}(\widetilde Y,M)=1,\qquad \mathsf{b}(\widetilde Y,M)=\mathsf{b}_Y+1 .
$$
Moreover $f(\widetilde Y(\Q))\subset Z_2$ in the notation of
\cite[Definition~5.1]{LST} for $(Y,-K_Y)$.
\end{prop}

\begin{proof}
\no
{\em Step 1. The cover.}
Choose ordered pairs of distinct lines in $V_i$ and denote the
tautological lines by $\cA_i,\cB_i$. Their sum is $T_i$. The
base $S'$ of these choices is the product of the four projective
spaces with the two pairwise diagonals removed. Over $S'$ the
two lifts in \eqref{eqn:secant} are the graphs of linear maps,
so their parameters form the vector bundle
$$
 \Hom(\cA_1\otimes\cA_2,\cO^{\oplus2})\oplus
 \Hom(\cB_1\otimes\cB_2,\cO^{\oplus2}).
$$
In the flag case add the two projective bundles of lines in
$\cA_i\oplus\cB_i$. This proves that $\widetilde Y^\circ$ is geometrically
integral. The diagonals have codimension at least two, so homotopy
invariance and the projective bundle formula give
$$
 \rk(\Pic(\widetilde Y^\circ))=4\quad\text{and}\quad 6,
$$
respectively. In both cases this is $\mathsf{b}_Y+1$.

\medskip
\no
{\em Step 2. The model and its ramification.}
Resolve the normalization of $Y$ in $\Q(\widetilde Y^\circ)$ and the
graphs of the four projections, leaving $\widetilde Y^\circ$ unchanged.
The determinant of $df$ gives the ramification divisor $D_f$, with
$$
                 K_{\widetilde Y}+M\sim D_f,\qquad D_f\ge0 .
$$
Every contracted divisor lies in $D_f$. We check that the
boundary divisors of $\widetilde Y^\circ$ in $\widetilde Y$ are precisely
the components of $D_f$. The rank drop on $Y$ has codimension
three, since the two-plane must meet the fixed two-plane. On the
rank-two locus the projection to the relative $\Gr(2,4)$ is a
bundle of graphs. Lines contained in a smooth quadric surface
have codimension three in $\Gr(2,4)$. The tangent lines form
a geometrically irreducible divisor by the incidence of a point
of the quadric and a line through it in its tangent plane. The
discriminant vanishes simply at the generic point. Indeed the
pencil
$$
 \begin{pmatrix}s&t\\ t&us\end{pmatrix}
 \quad\text{has determinant}\quad us^2-t^2 .
$$
At $u=0$ this gives a simple zero of the discriminant in a
transverse family. Ordering the intersections adjoins a square
root of that discriminant. Thus the finite cover ramifies at the
generic point of the only boundary divisor downstairs. It is
\'etale on $Y^\circ$, proving the assertion about $D_f$.

\medskip
\no
{\em Step 3. Moving curves.}
Vary one of the four lines on a projective line in its parameter
space avoiding the fixed partner. The varying graph map is a
section of $\cO(1)^{\oplus2}$ and can interpolate a prescribed
value. In the second example take the corresponding flag line
as the graph of a map from the varying line to its fixed
partner, again interpolating at a general point. Keeping the
other data fixed gives four families of complete curves through
general points of $\widetilde Y^\circ$. For the flags we have in addition the
two projective lines obtained by varying one flag alone.

These moving curves define elements of the dual effective cone
over $\Q$. They avoid $D_f$ and have positive $M$-degree since
$f$ is finite on $\widetilde Y^\circ$ and $-K_Y$ is ample. Thus
$D_f-\eps M$ is not pseudoeffective for any $\eps>0$, proving
$\mathsf{a}(\widetilde Y,M)=1$.

\medskip
\no
{\em Step 4. The face.}
Pair the curves with the four hyperplane classes pulled back
from the resolved graphs and, when present, the two flag
hyperplane classes. The matrix is block triangular with identity
diagonal blocks. This gives $\mathsf{b}_Y+1$ independent classes in
$\Eff(\widetilde Y)^\vee\cap D_f^\perp$. By nonnegativity every
element of the face annihilates each component of $D_f$.
Localization for $\Pic(\widetilde Y)\ra\Pic(\widetilde Y^\circ)$
therefore bounds its dimension by
$\rk(\Pic(\widetilde Y^\circ))=\mathsf{b}_Y+1$, proving equality.

\medskip
\no
{\em Step 5. Rigidity.}
We have $\Gamma(\widetilde Y^\circ,\cO)=\Q$. Indeed, the flag factors have
only constant functions on their fibers. On the vector bundle,
every summand of positive degree in the symmetric algebra of its
dual has negative degree on at least one projective factor.
Sections extend across the deleted diagonals, so these summands
have no global sections. Dividing by the canonical section of
$mD_f$ on $\widetilde Y^\circ$ gives $h^0(\widetilde Y,\cO(mD_f))=1$
for $m>0$. Thus $K_{\widetilde Y}+M$ has Iitaka dimension zero and
$d_{\widetilde Y}=\dim(\widetilde Y)=\dim(Y)=d_Y$ in the notation of
Section~\ref{sect:exceptional}.

\medskip
\no
{\em Step 6. Conclusion.}
The degree-two map $f$ has no rational section. Since $f$ is
generically finite and $-K_Y$ ample, $M=f^*(-K_Y)$ is big and nef.
By Step~5, $d_{\widetilde Y}=d_Y$. The strict inequality
$(1,\mathsf{b}_Y+1)>(1,\mathsf{b}_Y)$ gives $f(\widetilde Y(\Q))\subset Z_2$
by Section~\ref{sect:exceptional}.
\end{proof}

All the points counted in the proof of Proposition~\ref{prop:bundles}
lift to $\widetilde Y^\circ(\Q)$. The disjoint size ranges distinguish the two
orders, so the count on the selected boxes loses no factor of two.
The lower bounds exceed the classical prediction by a factor
$\log(B)$ on every dense open. They give neither a matching upper
bound nor an asymptotic after removal of the thin image. In
particular, in the flag example the product of the open cells
cannot be a simply transitive unipotent orbit for an action
extending to $Y$, by Theorem~\ref{thm:main}.

More precisely, write $\ZL$ for the exceptional set of
\cite[Definition~5.1]{LST} for $(Y,-K_Y)$. It contains
$f(\widetilde Y(\Q))$ by Proposition~\ref{prop:ordered}.
The refined conjecture \cite[Conjecture~5.2]{LST} predicts
$$
 N(Y(\Q)\setminus \ZL,H;B)
 \sim\al(Y)\beta(Y)\tau(-\cK_Y)\,B\log(B)^{\mathsf{b}_Y-1}.
$$
We have not determined whether deleting the thin image
$f(\widetilde Y(\Q))$ alone suffices.

\relpenalty=500
\binoppenalty=700

\clearpage
\appendix

\section{The height inequality}
\label{sect:dictionary}

We deduce Theorem~\hyperref[nt:heightineq]{$(\mathrm V_0)$} from the bounded degree
assertion of \cite[Theorem~A]{OA}. See
also \cite{AAC}. The declaration identified in \cite{Su} is
\begin{center}
\small\ttfamily OAI.NumberTheory.Vojta.truncated\char95height\char95inequality.
\end{center}
Lines~252--262 of the challenge file in \cite{Su} give the full signature.
The proof in that file is a placeholder. The implementation is
in the separate solution module \texttt{OAI.NumberTheory.Vojta.Main}.
Sutherland \cite{Su} reports verification of the solution
and its comparison with the challenge statement. We spell out the hypotheses and the order of the
quantifiers relevant to the comparison.

Let $X$ be smooth, proper and integral over a number field $F$.
Fix a normal crossings divisor $D$, a big line bundle $L$,
a counting model $\cX$, an integer $r\ge1$ and $\eps>0$.
For $x\in X(\bar F)$ write $F'=F(x)$ for its minimal field
of definition over $F$.
The assertion gives a proper closed $E_{\rm V}$ containing $\supp(D)$.
For any absolute Weil heights $h_1^{\rm abs}$ and $h_2^{\rm abs}$
on algebraic points for $K_X+D$ and $L$, respectively, there is
a constant $\mathsf{c}$ such that
\begin{align*}
 h_1^{\rm abs}(x)
 &\le \frac{\log(|d_{F'}|)}{[F':\Q]}
   +N^{(1)}_{\cX}(D,x)+\eps h_2^{\rm abs}(x)+\mathsf{c}
\end{align*}
for every $x\in X(\bar F)$ off $E_{\rm V}$ with $[F':F]\le r$ and
every realization of the extension $F'/F$.
As in lines~161--183 of the challenge file in \cite{Su}, omit
the places of $F'$ above the finite set excluded by the counting
model $\cX$. Among the remaining finite places $w$ of $F'$,
$N^{(1)}_{\cX}$ counts those at which the reduction meets the
closure of $\supp(D)$, each with weight
$\log(\Nm(w))/[F':\Q]$. In particular $E_{\rm V}$ precedes the choice
of the two heights. The bound comparing each height with a
model formula in the definition of \texttt{Weil} must be
uniform in the point and its field of definition.

\begin{lemm}
\label{lemm:heightcomparison}
With the above conventions the bounded degree inequality for
the empty divisor and $r=1$ implies \eqref{eqn:vojta} for the
relative heights used in Section~\ref{sect:resolution}.
\end{lemm}
\begin{proof}
\medskip
\no
{\em The geometric data.}
Take the structural morphism of $X$ over $F$ and the unit ideal for the
divisor. Its local equation is the empty product of parameters. The
associated line bundle with section is $(\cO_X,1)$, so the log canonical
bundle is $\det(\Omega^1_{X/F})$. The Hilbert polynomial gives the required
growth of $h^0(X,L^{\otimes m})$ for a very ample $L$. The closure of $X$
in projective space over $\mo_F$ gives a proper model. The support of the
divisor has empty closure, so the truncated counting function vanishes
identically.

\medskip
\no
{\em Normalization of heights.}
For either line bundle choose a projective model and a continuous
conjugation-invariant Hermitian metric at infinity. For instance, write
the bundle as a difference of two very ample bundles, take the closure in
the product of the corresponding projective spaces over $\mo_F$ and
restrict $\cO(1,-1)$. A choice of basis at each stalk gives fiber
coordinates. At a complex point use the norm of the image of this basis as
the scale. In any local frame the scale times the modulus of the
coordinate is the continuous norm of the frame.

For $x\in X(\bar F)$ put $F'=F(x)$ and let $e$ be a nonzero
$F'$-vector in the fiber at $x$. At each finite place $w$ of $F'$,
properness gives a unique extension of $x$ to $\mo_{F'_w}$.
Write $\ord_w(e)$
for the order relative to the resulting lattice, with a uniformizer of
order one. This is independent of the model frame, and almost all these
orders vanish. The absolute logarithmic height is
$$
\frac{1}{[F':\Q]}\left(
 \sum_{w\nmid\infty}\ord_w(e)\log(\Nm(w))
 -\sum_{w\mid\infty}[F'_w:\R]\log(\|e\|_w)\right).
$$
Here the archimedean norm is the ordinary norm, with complex multiplicity
two supplied by $[F'_w:\R]$. The product formula gives independence of
$e$. Passing to a larger field multiplies both the numerator
and the denominator by the degree of the extension, by the local
degree formula. For the chosen metrizations $\cK_X$ and $\cL$ of $K_X$ and $L$,
this formula defines $h_1^{\rm abs}$ and $h_2^{\rm abs}$ on
all algebraic points. To compare with the model formula take for $e$ the vector
of stalk coordinate one. If an integral model frame has
coordinate $u_w$ in that basis, the order of $e$ is
$\ord_w(1/u_w)$. This is the valuation of the quotient in
\texttt{IsOrder}. At infinity the scale is precisely the norm
of $e$. Thus for these particular heights the model formula
has comparison constant zero for every field of definition.

\medskip
\no
{\em Rational points.}
Specialize this assertion to $r=1$ and these heights. Restrict
now to $X(F)$, so $F'=F$. With $\degF=[F:\Q]$ the discriminant term is
$\degF^{-1}\log(|d_F|)$. The counting term is zero. Multiplication by
$\degF$ gives, outside the proper closed exceptional set $E_{\rm V}$,
$$
 h_{\cK_X}(x)\le\eps h_{\cL}(x)+\log(|d_F|)+O(1).
$$
On $X(F)$ changing either fixed adelic metric costs $O(1)$ by
compactness at the finitely many places where the ratios differ
from one. This proves \eqref{eqn:vojta}.
\end{proof}

\interlinepenalty=10000
\begingroup
\raggedright
\let\originalbibliography\thebibliography
\renewcommand{\thebibliography}[1]{%
  \originalbibliography{#1}\setlength{\itemsep}{1.25pt plus 1pt minus .5pt}}
\bibliographystyle{plain}
\bibliography{Manin-tori}
\endgroup

\end{document}